\documentclass[11pt,reqno,a4paper]{amsart}
\usepackage{amssymb,mathtools}

\usepackage[width=154mm,height=239mm,headheight=14pt,headsep=15pt,centering]{geometry}
\usepackage{xcolor}
\definecolor{ink}{HTML}{153D59}
\definecolor{pine}{HTML}{11645D}
\usepackage[colorlinks=true,linkcolor=ink,citecolor=pine,urlcolor=pine,
pdfauthor={Hu Tan, Xukun Wang, Ying Zhang},
pdftitle={Weil-Petersson volumes for arbitrary cone angles},
pdfkeywords={Weil-Petersson volume, hyperbolic cone surface, wall crossing, stable graph, pluricanonical differential},
pdfsubject={Volumes and wall crossing on moduli spaces of hyperbolic cone surfaces}]{hyperref}
\newtheorem{theorem}{Theorem}[section]
\newtheorem{proposition}[theorem]{Proposition}
\newtheorem{corollary}[theorem]{Corollary}
\newtheorem{lemma}[theorem]{Lemma}
\theoremstyle{definition}
\newtheorem{example}[theorem]{Example}

\numberwithin{equation}{section}
\newcommand{\M}{\mathcal M}
\newcommand{\Mb}{\overline{\mathcal M}}
\newcommand{\PP}{\mathbb P}
\newcommand{\QQ}{\mathbb Q}
\newcommand{\ZZ}{\mathbb Z}
\newcommand{\CC}{\mathbb C}
\newcommand{\cO}{\mathcal O}
\newcommand{\dif}{\mathop{}\!d}
\newcommand{\ch}{\operatorname{ch}}
\newcommand{\logcan}{\omega_{\log}}
\newcommand{\wt}{\mathbf m}
\newcommand{\sC}{\mathsf S}
\newcommand{\xC}{\mathsf X}
\newcommand{\V}{\mathcal V}
\newcommand{\cR}{\mathcal R}
\DeclareMathOperator{\sinc}{sinc}
\newcommand{\arxiv}[1]{\href{https://arxiv.org/abs/#1}{arXiv:#1}}
\newcommand{\doilink}[1]{\href{https://doi.org/#1}{doi:#1}}
\allowdisplaybreaks[2]
\newcommand{\dc}{dd^c}
\newcommand{\Bbar}{\overline B}
\newcommand{\EE}{\mathbb E}
\newcommand{\ff}{\Phi}
\newcommand{\Tr}{\operatorname{tr}}
\newcommand{\ii}{\mathrm i}
\newcommand{\dA}{\dif x\,\dif y}
\newcommand{\obs}{\mathcal F_\Gamma}
\newcommand{\Tot}{\mathcal U}
\newcommand{\jump}{\Delta_W}
\newcommand{\Aut}{\operatorname{Aut}}
\newcommand{\pairing}[1]{\left\langle #1\right\rangle_\eta}
\title[Weil--Petersson volumes for arbitrary cone angles]{Weil--Petersson volumes for arbitrary cone angles}
\author{Hu Tan}
\address[Hu Tan]{Academy of Mathematics and Systems Science, Chinese Academy of Sciences, Beijing 100190, China}
\email{tanhu2020@amss.ac.cn}
\author{Xukun Wang}
\address[Xukun Wang]{School of Mathematical Sciences, Soochow University, Suzhou 215006, China}
\email{xukunwang@suda.edu.cn}
\author{Ying Zhang}
\address[Ying Zhang]{School of Mathematical Sciences, Soochow University, Suzhou 215006, China}
\email{yzhang@suda.edu.cn}
\date{27 December 2026}
\subjclass[2020]{Primary 32G15, 14H10. Secondary 14C17, 14H81}
\keywords{Weil--Petersson volume, hyperbolic cone surface, wall crossing, stable graph, pluricanonical differential}
\begin{document}
\begin{abstract}
We prove Sauvaget's comparison conjecture for positive cone angles
and treat cusps under the finite-area convention. The normalized
curvature integrals of the flat area metric converge coefficientwise
in $L^1$ on the Deligne--Mumford compactification to the normalized
powers of the Weil--Petersson form defined by holonomy. In fact
the horizontal forms converge in weighted $L^1$ before fiber
averaging, including mixed exterior powers from conditionally
independent samples. Mixed intersections of first moments admit
a sharp second-order remainder against closed tests. Their limits
extend with Lipschitz first derivatives to the closed angle simplex.
Mixed closed pairings of arbitrary fixed exterior degrees have a
uniform first-order error on admissible grids. Minimum rank forces
higher vanishing at zero area and bounds the absolute masses before
fiber averaging. For a single group, independent removal of cusp
cutoffs also recovers the limit on the full section space.

A quadratic minimization on the dual graph gives the limiting
classes and controls holonomy around pinching circles. We identify
the active walls and the first change of class. We determine the
leading volume jump on the sphere and prove fourth-order contact
at a generic two-turn wall in positive genus.

For cone angles $2\pi t_i$, division of the signed volume by
$\prod_i\big(\sin(\pi t_i)/(\pi t_i)\big)$ gives a strictly positive
locally Lipschitz function at positive area. It fails to be
differentiable exactly where a full turn and a cusp coexist.
We compute the first two derivatives after forgetting a full
turn and determine the logarithmic correction to the Hessian tail.
The first-order full-turn formula holds in total variation for
the normalized top-degree density.

We give sharp decay rates at zero area on spheres and tori,
and stronger uniform decay estimates in higher genus.
On a marked torus we compute cluster intervals and Lipschitz
remainders for the normalized leading coefficient. When two
integral angles $a\ge b\ge2$ carry the angle sum, we prescribe
the fraction of their decrease spent on area. The upper endpoint
is constant up to $2/(a+b)$ and then decreases with initial
deficit of order $a+1$. We determine the least degree of a
polynomial path to each limit and estimate the loss in terms of
distance to the maximizing set. As the fraction tends to zero,
this distance can vanish with a positive limiting loss precisely
when $a>2$ and $b=2$.
\end{abstract}
\maketitle
\section{Introduction}

We study the Weil--Petersson form on the moduli space of
hyperbolic surfaces with prescribed cone angles. We ask how to
recover this form and its powers from flat surfaces, how their
cohomology classes vary with the angles, and which walls actually
change the volume polynomial. These questions require different
information. Already for the first power in complex dimension at
least two, the cohomology class does not determine the pairing
with nonclosed test forms.

Tan, Wong and Zhang \cite{TWZ} generalized McShane's identity to
hyperbolic cone surfaces with all cone angles at most $\pi$,
allowing cusps and geodesic boundary components.
Mirzakhani \cite{Mir} expressed the volume for geodesic boundaries
as a polynomial in the squared lengths. For cone angles $\theta_i$,
Anagnostou and Norbury \cite[Corollary 1.2]{AN} justified the
substitution $L_i=\ii\theta_i$ when each angle and each pairwise
sum is less than $2\pi$. For angles below $2\pi$, Anagnostou,
Mullane and Norbury \cite[Theorem 2]{AMN} used weighted stable
curves to compute the corrections. A set $I$ of at least two
markings can coalesce precisely when the weights
$w_i=1-\theta_i/(2\pi)$ satisfy $\sum_{i\in I}w_i\le1$.

At a full turn the corresponding weight is zero. Beyond that
point the degree of the weighted log canonical bundle can be
negative even on a component meeting its complement in several
nodes. The distribution of degree among those nodes affects the
answer. We first illustrate this phenomenon on a twice-marked
torus and then give a formula valid in every genus.
\subsection*{The volume and its walls}
Put $B=\M_{g,n}$, $\Bbar=\Mb_{g,n}$, $K=2g-2+n>0$ and
$D=3g-3+n$. For $I\subseteq[n]=\{1,\ldots,n\}$ write
$t(I)=\sum_{i\in I}t_i$, where
\[
 t_i=\frac{\theta_i}{2\pi}\ge0,\qquad V=K-t([n])>0 .
\]
Each pointed curve in $B$ carries a unique conformal hyperbolic
metric with these angles and area $2\pi V$ \cite{Tro,Mon}.
A zero angle denotes a cusp. We take $\omega_t$ to be the
pullback by holonomy of the relative Goldman form, normalized
to agree with the usual Weil--Petersson form in the length--twist
convention below one turn. For marked surfaces see
\cite[Theorem 1.2]{Mon} and for closed surfaces see
\cite[Proposition 2.5 and \S2.7]{Gol}. At a positive integral
turn we retain the marking and fix the peripheral holonomy at
the identity.

Using the complex orientation, define
\[
 U_d(t)=\frac1{d!}\left(\frac{\omega_t}{4\pi^2}\right)^d,\qquad
 \V_{g,n}(t)=\int_B U_D(t),\qquad \V_n=\V_{0,n}.
\]
The integral of the absolute volume density is
$(4\pi^2)^D|\V_{g,n}(t)|$. Away from positive integral turns,
the sign of $\V_{g,n}$ is $(-1)^{\sum_i\lfloor t_i\rfloor}$.
In fact the nullity is the number of positive integral turns and
the negative index is $\sum_{t_i>0}(\lceil t_i\rceil-1)$.
See the proof of \eqref{eq:sign}. Theorem~\ref{thm:turns}
shows that each integral turn contributes exactly one simple
factor to the signed volume, even at intersections of walls.

Theorem~\ref{thm:graph} gives a finite sum over stable graphs
for the classes of the extensions by zero of all $U_d(t)$
to $\Bbar$. In particular, the signed volume $\V_{g,n}$ is
piecewise polynomial of degree at most $2D$ with rational
coefficients and locally Lipschitz first derivatives.
The only possible interior walls are
\[
 t(I)=h,\qquad h\in\ZZ,\qquad 1\le h<K .
\]
For a generic point of such a wall, Theorem~\ref{thm:activeall}
decides whether the signed volume has a nonzero polynomial jump
without computing any intersection numbers. It also identifies
the lowest codimension in which the class changes. The key is to
factor the jump of the graph sum along cuts. A cut with $R$
edges gives a factor $(h-t(I))^{2R}$, and the allowable values
of $R$ have the same parity. This prevents cancellation in the
volume formula once the signs of the factors are known.

For example, on a twice-marked torus fix $0<t_2<1$ and
increase $t_1$ from zero. At $t_1+t_2=1$ a rational tail
contributes a correction beginning with $(t_1+t_2-1)^2/96$.
At $t_1=1$ there is a further correction of
$-(t_1-1)^4/48$. It comes from two rational components meeting
at two nodes. Neither node alone separates the curve
(Example~\ref{ex:torus}).

In every genus the criterion has a simple threshold. Put
$r_W=h-|I|+2$. Every facet with $1\le r_W\le 2g+1$ is active.
Above this range, activity is equivalent to the existence of a
partition of $I^c$ into $r_W-2g$ blocks $J$ with
$|J|\ge2$ and $t(J)<|J|-1$. For $r_W\le0$ there is no jump.
Thus different facets of the same hyperplane can behave
differently, already on a five-pointed torus
(Example~\ref{ex:activeone}).

Even on two active facets of the same hyperplane the volume
jump can begin in different degrees. On the sphere its order
is $2r_W+h-1$, except when $|I|\ge3$ and the fractional parts of
the $t_i$ in $I$ sum to $|I|-1$. In that case the order increases
by $|I|-2$. The same rule holds in every genus for $r_W=1,2$
(Theorem~\ref{thm:rationalcontact}). The extra vanishing comes
from the volume of the central component as its area tends to zero.
For a single angle reaching two turns in positive genus, the
minimal cut has an elliptic center. The divisor class changes
to order two and the volume to order four
(Corollary~\ref{cor:twoturns}).

At finite order we compute the divisor class in every genus
by shifting the degree on a deficient side to its genus
(Proposition~\ref{prop:classes}). On the sphere we also obtain
a discrete star formula in all codimensions (Theorem~\ref{thm:star}).
Its leading part recovers the genus-zero case of the cut formula.
On the zero-area face the normalized limit of this leading part
determines the exact finite-order class, even at intersections of
walls (Corollary~\ref{cor:endpoint}).
In the region governing exceptional contact, even the finite-order
top intersection depends on the new flag orders only through their
sum. We compute it by iterated summation in Appendix~\ref{app:contact}.
For other volume recursions see Ancona and Gayet
\cite[Theorem 1.1]{AG} for spheres with angles in $[0,2\pi]$
and Jiang and Liu \cite[Theorem 1.1]{JL} for surfaces with
geodesic boundary and cone angles in $(0,\pi]$.

\subsection*{Comparison with flat metrics}
Sauvaget \cite[Definition 1.1 and Conjecture 1.2]{Sau} proposed a
construction of the Weil--Petersson currents using flat metrics
from pluricanonical differentials of increasing order. The
top-degree statement is the volume comparison in
\cite[Problem 2.4(1)]{CM}. In lower degrees the conjecture tests
the limit against every smooth form of complementary degree on
$\Bbar$. In particular, checking the tautological intersections
alone would leave the comparison of currents open.

Let $\pi$ be the universal curve with sections $x_i$ and put
$\logcan=\omega_\pi(\sum_i x_i)$. For positive integers $m_i$ set
\[
 L_k=\logcan^k(-\textstyle\sum_i m_i x_i),\qquad
 N=kK-\sum_i m_i,\qquad m=N-g,\qquad r=m+1 .
\]
For $N\ge2g+1$, $E_k=\pi_*L_k$ on $B$ has rank $r$.
An ordinary section $q$ has order $m_i-k$ at $x_i$ and
$N$ further simple zeros. Its flat metric $|q|^{2/k}$ has
angle $2\pi m_i/k$ at $x_i$. Each simple zero contributes
curvature $-2\pi/k$. As $m_i/k\to t_i$, their total curvature
tends to $-2\pi V$, the integral of the hyperbolic curvature
away from the markings.

On the bundle of lines $p\colon\PP E_k\to B$ let
\[
 \alpha_k=k\dc\log\int_C|q|^{2/k},\qquad
 \dc=\ii\partial\bar\partial/(2\pi).
\]
This is the first Chern form of $\cO(1)$ for the dual area
metric. We read the integral in \cite[(5)]{Sau} on the projective
bundle, as required by the domain of $p$ and the fiber degree
$r-1$. We integrate on its ordinary stratum with orbifold multiplicities.

There is also a comparison on the fibers themselves. The restriction
of $\alpha_k^m$ to each projective fiber is a probability measure
giving full mass to ordinary sections. At such a section the
vertical block of $\alpha_k$ is positive definite. Let $\alpha_{k,q}^{\rm hor}$ denote
the horizontal block on the $\alpha_k$-orthogonal complement of
the vertical space, viewed as a form on the tangent space of $B$.
For one sample from this law put
\[
 R_{k,d}(q)=\binom{m+d}{d}(-k^2)^{-d}(\alpha_{k,q}^{\rm hor})^d .
\]
Its conditional mean at the base point is $T_{k,d}$ below
(Section~\ref{sec:geometry}). We use the integrable cusp metric
$\Lambda$ of \eqref{eq:cusp} to measure the error up to the boundary.
\begin{theorem}[Comparison]\label{thm:comparison}
Let $t_i\ge0$, $V>0$, and let $m_i=m_i(k)$ be positive integers
such that $m_i/k\to t_i$. For every $0\le d\le D$,
\begin{equation}\label{eq:main}
 T_{k,d}:=(-k^2)^{-d}p_*(\alpha_k^{m+d})
 \longrightarrow U_d(t).
\end{equation}
For these limits we form products on $B$ and extend them
by zero to $\Bbar$. Convergence in \eqref{eq:main} holds in $L^1$
for the coefficients on relatively compact subcharts of every
compactification chart.

More generally, take $j\ge1$ lists of positive orders $\wt^{(i)}$
with $\wt^{(i)}/k_i\to t^{(i)}$ and $V(t^{(i)})>0$, and integers
$d_i\ge1$ with $s=\sum_i d_i\le D$. At a common base point draw
$q_i$ independently from the corresponding fiber laws. As
$\min_i k_i\to\infty$,
\begin{equation*}\tag{1.1a}\label{eq:jointwp}
 \int_B\EE\left|
  \bigwedge_{i=1}^j R_{k_i,d_i}(q_i)
   -\bigwedge_{i=1}^j U_{d_i}(t^{(i)})
 \right|_\Lambda\,\Lambda^D\longrightarrow0 .
\end{equation*}
In particular $\prod_i T_{k_i,d_i}$ converges to
$\prod_i U_{d_i}(t^{(i)})$ in the same chartwise $L^1$ sense.
The levels may grow at different rates. For standard rounding
$m_l=\max(1,\lceil kt_l\rceil)$ in each list, all these convergences
are uniform on compact subsets of the corresponding parameter domains.
\end{theorem}

On orbifold charts choose a common lift of the base point.
Simultaneous changes of charts preserve the product law.
Within each group all $d_i$ factors use the same sample. For
example, degree two from one sample has mean $T_{k,2}$. For
two independent draws from the same fiber law, the product of
the degree-one forms has conditional mean $(T_{k,1})^2$.
The absolute value in \eqref{eq:jointwp} is taken before averaging.
Thus one may test the difference even against measurable complementary
forms depending on all samples and bounded by one in $\Lambda$-norm.

The chartwise assertion is invariant under smooth changes of
coordinates. A finite partition of unity gives convergence
against arbitrary smooth tests on the compact stack. For positive
angles the rounding in the theorem agrees with the prescribed
order bound in \cite{Sau}. Thus the limsup there is a limit and
Conjecture~1.2 holds with the holonomy convention above.

There is a qualification at angle zero. A pole of order $k$,
allowed by the literal order bound in \cite{Sau}, gives a divergent
area integral $\int_0^\epsilon \dif r/r$. In Theorem~\ref{thm:comparison}, we take $k-1$ as the
largest allowed pole order. The same limit holds for every
sequence $1\le m_i=o(k)$ at that marking.

Proposition~\ref{prop:cusp-regularization} also gives a regularized
comparison on the full section space at cusp markings. Applying smooth
cutoffs to the area before taking its logarithm preserves the same limit
for every single pushforward of fixed degree, with independently diverging
cutoff depths. This statement does not extend the mixed-sample assertion
\eqref{eq:jointwp} to the cut metrics.

Sauvaget \cite[Theorem 1.4]{Sau} studied the cohomological limit
when one distinguished angle is at most $4\pi$ and all the others
are less than $\pi$. Theorems~\ref{thm:comparison} and
\ref{thm:graph} give the limiting tautological polynomials in
\cite[Claim 1.3]{Sau} throughout the positive-area domain with
the convention above. For general exterior degrees this comparison
is uniform on compact subsets. Theorem~\ref{thm:absolutemass}
extends absolute-error convergence to all admissible grids when
every group has degree greater than $g$, even as area tends to zero.
The grid restrictions in that theorem are essential; arbitrary
rounding near the face need not preserve the degree or rank conditions.
For literal ceiling orders with empty projectivizations assigned
zero, Example~\ref{ex:ceiling-zero} shows that global uniform
convergence can fail near the zero-area face. This does not
concern the admissible grids of Theorem~\ref{thm:uniformclosed}
or the floor extension in \cite[Lemma~4.1]{Sau}.

Example~\ref{ex:six} concerns a separate truncation in \cite{Sau}.

\subsection*{A first correction for mixed intersections}
For the first moments, testing against closed forms reveals a
correction that is invisible in the convergence statement.
Fix $1\le j\le D$ and a smooth closed $(D-j,D-j)$-form $\eta$
on $\Bbar$. For a tuple $\mathbf t=(t^{(1)},\ldots,t^{(j)})$
of angle lists in the positive-area part of the closed simplex
$\Delta=\{t\in\mathbb R_{\ge0}^n:\sum_l t_l\le K\}$ set
\[
 \mathcal I_\eta(\mathbf t)
 =\int_B\prod_{i=1}^j U_1(t^{(i)})\,\eta .
\]
In list $i$ write
\[
 u_i=\frac{\wt^{(i)}}{k_i},\qquad
 \sigma_i=1-\frac1{2k_i},\qquad
 \widetilde t^{(i)}=\frac{\wt^{(i)}-\mathbf1/2}{k_i-1/2},
 \qquad T_i=T_{k_i,1}(\wt^{(i)}).
\]
Here $\mathbf1$ has $n$ entries. Write $\mathbf u=(u_i)_i$
and $\widetilde{\mathbf t}=(\widetilde t^{(i)})_i$.

\begin{theorem}[Mixed first moments]\label{thm:correction}
The function $\mathcal I_\eta$ and its gradient extend continuously
to $\Delta^j$, with a globally Lipschitz gradient and a uniform
quadratic first-order Taylor remainder there. We use the same notation
for this extension. For positive integral orders with
$N_i=k_iK-\sum_l m_l^{(i)}\ge2g+1$, uniformly over all such
orders as $\min_i k_i\to\infty$,
\begin{equation}\label{eq:correction}
\begin{aligned}
 \int_B\prod_i T_i\,\eta
 &=\left(\prod_i\sigma_i^2\right)\mathcal I_\eta(\widetilde{\mathbf t})
      +O_\eta\left(\sum_i k_i^{-2}\right)\\
 &=\mathcal I_\eta(\mathbf u)
   +\sum_i\frac{(u_i-\mathbf1)\cdot\nabla_i\mathcal I_\eta(\mathbf u)
                    -2\mathcal I_\eta(\mathbf u)}{2k_i}
   +O_\eta\left(\sum_i k_i^{-2}\right).
\end{aligned}
\end{equation}
\end{theorem}

The expansion holds across walls and allows different growth
rates. For identical data omit the list index, writing
$u=\wt/k$, $\sigma=1-1/(2k)$ and
$\widetilde t=(\wt-\mathbf1/2)/(k-1/2)$. On the diagonal
$\mathcal I_\eta(t,\ldots,t)=A_j(t):=j!\int_B U_j(t)\eta$,
so the first main term is $\sigma^{2j}A_j(\widetilde t)$.

The two errors attain second order even for distinct lists on
the five-pointed sphere. On a twice-marked torus the mixed
limit need not be $C^2$ (Section~\ref{sec:mixedsharp}).
The estimate concerns products after fiber integration.
It gives no corresponding rate for the absolute error in
\eqref{eq:jointwp}; the uniform convergence in
Theorem~\ref{thm:absolutemass} is a separate conclusion. Indeed $T_{k,2}$ can differ from
$(T_{k,1})^2/2$ by a term of order $k^{-1}$ after integration,
as in \eqref{eq:fivecorrection}.

For independent lists the class of the product is computed on a
common modification (Proposition~\ref{prop:mixed}). Multiplying
the individual classes on $\Bbar$ can give a different number.
On a twice-marked torus the discrepancy depends on the greatest
common divisor of the two excess orders. The discrepancy can
persist in the limit, even when the two excesses occur at different
markings (Theorem~\ref{ex:torussquare}).

\subsection*{Minimum rank and uniform mass bounds}
The closed pairings admit a uniform extension beyond first moments.
For fixed positive degrees $d_i$ with $s=\sum_i d_i\le D$,
Theorem~\ref{thm:uniformclosed} gives an
$O_\eta(\sum_i k_i^{-1})$ error for mixed exterior powers,
without an area lower bound. Its algebraic form includes
$m_l^{(i)}\ge0$ and $N_i\ge\max(0,2g-1)$; its analytic form
requires $m_l^{(i)}\ge1$ and $N_i\ge2g+1$.

At a zero-area list $t^0$, the minimum-rank theorem
(Theorem~\ref{thm:minrank}) says that $g+1$ copies of the limiting
divisor vanish in every permitted closed pairing. In mesh notation,
\[
 \left\langle B_a(t^0)^{g+1}P\right\rangle_\eta=O_\eta(a^{-1}).
\]
The estimate holds uniformly with the controlled complementary
factors defined in Section~\ref{sec:uniformclosed}. It implies
$\V_{g,n}=O(V^{K-1})$ for $n\ge1$.

For independent samples and the analytic grid conditions above,
Theorem~\ref{thm:absolutemass} bounds the integrated absolute mass by
\[
 C\left(\prod_i V(m^{(i)}/k_i)^{(d_i-g)_+}
                  +\sum_i k_i^{-2}\right).
\]
Consequently the absolute error in \eqref{eq:jointwp}, evaluated
at the grid targets, tends to zero uniformly if every $d_i>g$.
This includes all positive degrees in genus zero. No global rate
for that error, or such uniformity for general lower degrees, is asserted.

\subsection*{Integral turns and the zero-area limit}
A change of signature forces the volume to vanish at a positive
integral turn. The signature alone gives no upper bound on the
order of this zero. At several such turns one also needs control
along paths almost tangent to one or more of the walls.

For $K\ge2$, Sauvaget \cite[(8) and Theorem 1.5]{Sau} studies
the quotient by $\prod_i\sin(\pi t_i)$ when $t_n\le2$ and
$t_i<1/2$ for $i<n$. For positive angles in that range he
obtains a continuous nonnegative extension across the integral
turns. We use
\[
 \sinc(x)=\frac{\sin(\pi x)}{\pi x}\quad(x\ne0),\qquad
 \sinc(0)=1 .
\]
The extra factors $\pi t_i$ allow the same normalization at cusps.

\begin{theorem}[Integral turns]\label{thm:turns}
On the domain $t_i\ge0$, $V>0$, the function
\begin{equation}\label{eq:turnquotient}
 \cR_{g,n}(t)=\frac{\V_{g,n}(t)}{\prod_i\sinc(t_i)}
\end{equation}
defined initially off the positive integral turns has a unique
strictly positive, locally Lipschitz extension. It is locally
$C^{1,1}$ where all $t_i>0$. Both regularity statements are sharp
in general.

If $V(t^0)>0$ and exactly $b\ge1$ entries of $t^0$ are positive
integers, the signed volume vanishes to order exactly $b$ along every line
through $t^0$ transverse to all $b$ coordinate walls and entering
the domain. For $n\ge1$ one has the uniform estimate
\begin{equation}\label{eq:turnbound}
  (K-\max_i t_i)\,\cR_{g,n}(t)\le C_{g,n} V^g .
\end{equation}
\end{theorem}

For example, at a generic wall $t_i=2$ in positive genus the
two volume polynomials have the same simple zero and agree
through degree three. Their difference starts in degree four
by Corollary~\ref{cor:twoturns}. The factor $K-\max_i t_i$ in
\eqref{eq:turnbound} is needed in general. On the once-marked
torus $(1-t^2)/(48\sinc(t))$ tends to $1/24$ as $t\uparrow1$.

The cut formula controls the common Taylor terms of all incident
chamber polynomials. On a fixed smooth curve an angle derivative
of the curvature form on its kernel is a point evaluation.
Together these give regularity and strict positivity without
differentiating an integral over moduli.

The weighted estimate \eqref{eq:turnbound} loses a power of $V$
at a vertex. Pairing the cuts on complementary walls produces an
integral over an interval of length $V$. In genus one we recover
a further power by computing the chamber polynomial at a vertex
and propagating its order to all intersections of walls.

\begin{theorem}[The zero-area face]\label{thm:face}
Let $n\ge1$ and $(g,n)\notin\{(0,3),(1,1)\}$. With $x_+=\max(x,0)$ put
\begin{equation}\label{eq:rates}
 a_{g,n}=
 \begin{cases}
 n-4 & g=0,\ n\ge4,\\
 n-1 & g=1,\ n\ge2,\\
 2g+n-4 & g\ge2.
 \end{cases}
\end{equation}
Writing $\alpha=a_{g,n}$, we have $\cR_{g,n}=O(V^\alpha)$
uniformly as $V\downarrow0$. If $\alpha\ge1$, the extension by
zero is Lipschitz on the closed angle simplex and
$|\nabla\cR_{g,n}|=O(V^{\alpha-1})$ in open chambers.
The value exponent is optimal in genera zero and one, and the
gradient exponent is optimal in genus one. For $g\ge2$, both exponents
increase by one locally near any point of the zero-area face with a
nonintegral coordinate. Optimality in higher genus is not asserted.

For $g=1$ write $m=n-1$, $t=(a,y_1,\ldots,y_m)$, $x=n-a$,
$T=\sum_j y_j^2$ and $P_m(a)=\prod_{j=1}^m(a-j)$.
In the chamber $a>m$ we have
\begin{equation*}\tag{1.5a}\label{eq:lasttorus}
 \V_{1,n}(t)=\frac{(-1)^m}{24m!}\,P_m(a)V^m
 \left(x-T-\frac{2xV}{n}+\frac{3V^2}{n(n+1)}\right).
\end{equation*}
The quotient $Q_n=\cR_{1,n}/V^m$ has a locally Lipschitz
extension to the relative interior of $V=0$ and to a neighbourhood
of each vertex $ne_i$ in the closed simplex. As $t\to ne_i$,
$Q_n=n/24+O(n-t_i)$. At $ne_i$ this extension is not differentiable
relative to the closed simplex.

For $n=2$, $Q_2$ extends to a strictly positive Lipschitz
function on the closed triangle. Its trace at $(1+d,1-d)$ is
\[
 \frac{1+d}{24}\left(\frac{\pi d(1-d)}{\sin(\pi d)}\right)^2
 \quad (0\le d\le1),
\]
with endpoint values $1/24$ and $1/12$, respectively.

For $n\ge3$ and any permutation $p_n$ of $(n-1,1,0,\ldots,0)$,
\begin{equation*}\tag{1.5b}\label{eq:toruscluster}
 \operatorname{Clust}_{t\to p_n,\,V>0} Q_n(t)
       =\left[\frac1{24},\frac{n-1}{24}\right].
\end{equation*}
Every value occurs along a path with positive angles.
For $n\ge4$ and every $0<\eta<1$, $Q_n$ also fails
to extend continuously at $(n-1-\eta,1,\eta,0,\ldots,0)$.
\end{theorem}

For $n=4$ on the sphere, boundedness does not imply continuity
at the vertices. For $n=3$ the quotient is unbounded there.
Section~\ref{sec:sharprates} gives the corresponding limits.

For three marks on the torus we obtain a positive lower bound
for $Q_3$ and locate all its boundary singularities.
Write $t=(a,b,c)$ and put
\[
 V=3-a-b-c,\qquad \mathcal D=\{t\ge0:V\ge0\},\qquad
 \mathcal E=\{\text{permutations of }(2,1,0)\}.
\]
Write $Q=Q_3=\cR_{1,3}/V^2$ on $V>0$, using Theorem~\ref{thm:turns}
at integral turns.

\begin{theorem}[Sharp boundary behaviour on the three-marked torus]\label{thm:torustrace}
There are constants $0<c_-<c_+<\infty$ such that
\[
              c_-V^2\le\cR_{1,3}(t)\le c_+V^2
                     \qquad(t\in\mathcal D,\ V>0).
\]
The function $Q$ has a unique strictly positive, locally Lipschitz
extension to $\mathcal D\setminus\mathcal E$. We have
$Q(1,1,1)=1/24$ and $Q(3,0,0)=1/8$, up to permutation.
At each $p\in\mathcal E$ the cluster set from $V>0$ is exactly
$[1/24,1/12]$. Every value occurs along a path with all angles
positive in a single open chamber.

Near each $p\in\mathcal E$ one has
\[
                    Q(p+h)=Q_0(h)+R_p(h),
\]
where $Q_0$ is homogeneous of degree zero, given up to permutation
by \eqref{eq:angularprofile}, and $R_p$ is Lipschitz with $R_p(0)=0$.
In open chambers $|\nabla Q|=O(\operatorname{dist}(t,\mathcal E)^{-1})$
and this order is sharp. For $1\le q\le\infty$,
\[
 \nabla Q\in L^{3,\infty}(\mathcal D^\circ)\setminus L^3(\mathcal D^\circ),
 \qquad Q\in W^{1,q}(\mathcal D^\circ)\ \Longleftrightarrow\ q<3 .
\]
\end{theorem}

With $n=3$ and $a>2$, formula~\eqref{eq:lasttorus} takes the
following form, where $x=3-a$ and $V=x-b-c$.
\begin{equation}\label{eq:toruschamber}
\begin{aligned}
 576\,\V_{1,3}(a,b,c)&=V^2(a-1)(a-2)R,\\
 R&=12x(a-2)+V\big(7x+9(b+c)\big)+24bc .
\end{aligned}
\end{equation}
In particular $Q=1/8+O(x)$ uniformly for $0\le b+c<x$ as
$x\downarrow0$. At $(2,1,0)$ the limits along straight rays
already fill the interior of the cluster interval. The sharper
remainder in Theorem~\ref{thm:torustrace} comes from controlling
the entire expansion on a fixed set of directions.

The next result gives the best constants in
Theorem~\ref{thm:torustrace}. The slope at the origin controls
one side, while an exceptional cluster value controls the other.

\begin{corollary}[Optimal bounds on the three-marked torus]\label{cor:optimal}
Let $s=a+b+c$ and $p_2=a^2+b^2+c^2$.
On $\mathcal D\setminus\mathcal E$ we have
\begin{equation}\label{eq:optimal}
 \boxed{\displaystyle
 \frac7{2592}+\frac7{3888}s
       \ \le\ Q(t)\ \le\
 \frac18-\frac{9-p_2}{96}=\frac{3+p_2}{96}.}
\end{equation}
Equality on the left holds only at $(0,0,0)$, and equality on the
right only at permutations of $(3,0,0)$. Among lower bounds
$7/2592+\alpha s$ and upper bounds $1/8-\beta(9-p_2)$,
the largest possible coefficients are $\alpha=7/3888$ and
$\beta=1/96$, even on $\mathcal D^\circ$.
In particular
\[
 Q(\{t\in\mathcal D:V>0\})=[7/2592,1/8),\qquad
 Q(\mathcal D^\circ)=(7/2592,1/8).
\]
\end{corollary}

The proof of Theorem~\ref{thm:torustrace} is analytic.
For Corollary~\ref{cor:optimal} we also use an exact calculation
on the $43$ chambers, given in Appendix~\ref{sec:certify}.

\subsection*{Inserting a full turn}
A mark of angle $2\pi$ is an ordinary point of the underlying
metric. The signed volume vanishes there. Its first derivative
recovers the volume with this point forgotten. The jump in the slope of
the quotient records the number of remaining cusps.

\begin{theorem}[Full-turn insertion]\label{thm:fullinsert}
Let $(g,N)$ be stable, $K=2g-2+N$, $t_i\ge0$ and
$V=K-\sum_i t_i>0$. Let $\pi\colon\Mb_{g,N+1}\to\Mb_{g,N}$
forget the last mark, of angle $2\pi c$. Then
\begin{equation}\label{eq:fullinsert}
 \begin{aligned}
 -\left.\partial_c\V_{g,N+1}(t,c)\right|_{c=1}
      &=V\V_{g,N}(t),\\
 \cR_{g,N+1}(t,1)&=V\cR_{g,N}(t).
 \end{aligned}
\end{equation}
More generally, set $z_+=0$ and $z_-=\#\{i:t_i=0\}$. For
$0\le j\le 3g-3+N$ and fixed $t$, as $\varepsilon\to0^\pm$,
\[
 \pi_*[U_{j+1}(t,1+\varepsilon)]
 =\left[-V\varepsilon+
       \left(j+1-g-\tfrac12 z_\pm\right)\varepsilon^2\right]
       [U_j(t)]+O_t(|\varepsilon|^3)
\]
in $H^{2j}(\Mb_{g,N},\mathbb R)$. With $+$ for the right derivative
and $-$ for the left derivative, we have
\[
 \begin{aligned}
 \partial_{c,\pm}^2\V_{g,N+1}(t,1)&=(2K-z_\pm)\V_{g,N}(t),\\
 \partial_{c,\pm}\cR_{g,N+1}(t,1)
   &=\left(-\sum_i t_i+\tfrac12 z_\pm\right)\cR_{g,N}(t).
 \end{aligned}
\]
On the torus, with $Q_1=\cR_{1,1}$, this gives
\[
 Q_{N+1}(t,1)=Q_N(t),\qquad
 \partial_{c,\pm}Q_{N+1}(t,1)=
       \left(1+\frac{z_\pm}{2V}\right)Q_N(t).
\]
\end{theorem}

For the polynomial of the initial chamber the dilaton equation
of Do and Norbury \cite[Theorem~2]{DN} gives the factor $2g-2+N$
in our normalization. For a light marking, Anagnostou, Mullane
and Norbury \cite[Theorem~3 and (27)]{AMN} obtain the area factor
in the range of positive weights. Formula~\eqref{eq:fullinsert}
holds for arbitrary old angles of positive total area. In the
proof, the pair walls change the initial factor by $-\sum_i t_i$.
Inserting the new mark at every vertex of a cut then propagates
both coefficients across the old walls.
For the pushed divisor Theorem~\ref{thm:quartic} determines the
two remaining coefficients, including the contribution of a
contracted rational bridge. Appendix~\ref{app:quarticgraph} gives
a second calculation valid over the full range of the new angle.

Proposition~\ref{prop:full-turn-tv} strengthens the first
identity in \eqref{eq:fullinsert} to convergence in total
variation of the normalized top densities. When the old volume
is nonzero, normalization by the signed total mass distributes
the inserted point according to hyperbolic area on the old surface.
The convergence
is uniform on compact positive-area angle sets, including
cusps and integral turns.

\subsection*{Boundary profiles on marked tori}
Fix $n\ge3$, let $m=n-1$ and write
\[
 \mathcal D_n=\{t_i\ge0,\ V=n-\textstyle\sum_i t_i\ge0\},
 \qquad \Omega_n=\mathcal D_n^\circ .
\]
A point on the zero-area face with a full turn and at least one
zero angle can have different limiting values of $Q_n$. The same
function describes the transition for each zero angle. Put
\begin{equation}\label{eq:profilekernel}
 \begin{aligned}
 F_V(v)&=\begin{cases}
 V/n-v &v\le0,\\
 (V-v)^n/(nV^m)&0\le v\le V,\\
 0&v\ge V,
 \end{cases}
 &G(V,W,z)&=\frac{z+V/n-F_V(W-z)}{W}.
 \end{aligned}
\end{equation}
For $V>0$, $z\ge0$ this is the mean of $-F'_V$ between $-z$
and $W-z$. Thus $0\le G\le1$, with $G(V,0,z)=1$.

\begin{theorem}[Cluster intervals and a Lipschitz remainder]\label{thm:moving}
Let $q=(d,1,0^\ell)$, up to permutation, where $1\le\ell\le m-1$
and $d$ consists of $m-\ell$ positive nonintegral entries of sum $m$.
We also allow $d=(m)$, so $q=p_n$. Set $q'=(d,0^\ell)$.
The lower trace $B=Q_m(q')$ exists and
\begin{equation}\label{eq:generalcluster}
 \operatorname{Clust}_{t\to q,\,V>0} Q_n(t)
                 =\left[\frac{m-\ell}{m}B,B\right].
\end{equation}
Every value is attained along a path in $\Omega_n$.

Write $d=(d_1,d_*)$ and $t=(a,b,1-W,z)$ near $q$, with $a$
near $d_1$, $b$ near $d_*$ and $z=(z_1,\ldots,z_\ell)$. Define
\[
 \widehat t=(a-W,b,z),\qquad
 H(t)=m-\ell+\sum_{j=1}^{\ell}G(V,W,z_j).
\]
Then $m-\sum_i\widehat t_i=V$. For $V>0$,
\begin{equation}\label{eq:moving}
 Q_n(t)=\frac{Q_m(\widehat t)}{m}H(t)+R_q(t).
\end{equation}
The remainder extends to a Lipschitz function on a relative
neighbourhood of $q$ in $\mathcal D_n$. It vanishes on $W=0$
and satisfies $|R_q(t)|\le C_q|W|$ throughout this neighbourhood.
In particular $Q_n(t)=BH(t)/m+O_q(\|t-q\|)$ uniformly as $t\to q$.
\end{theorem}

For example, let $d=(m-s,y_1,\ldots,y_k)$ with $k\ge1$,
$y_i>0$, $s=\sum_i y_i<1$, $\ell=m-1-k\ge1$ and $T=\sum_i y_i^2$.
Formula~\eqref{eq:lasttorus} with $m$ marks gives
\begin{equation}\label{eq:familyB}
 \frac{24B}{m}=
 \frac{(1-T/s)\prod_{j=1}^m(1-s/j)}
      {\sinc(s)\prod_{i=1}^k\sinc(y_i)} .
\end{equation}
Thus the interval is $[(k+1)B/m,B]$ and is nondegenerate.
In particular the last assertion of Theorem~\ref{thm:face} holds
for every $0<\eta<1$, by taking $k=1$ and $y_1=\eta$.
In general no strict positivity of $B$ is assumed in \eqref{eq:generalcluster}.
At $p_n$ one has $B=m/24$. For $n\ge4$ replacing the coefficient
at $q=p_n$ in \eqref{eq:moving} by the constant $1/24$ leaves a remainder
that tends to zero at $p_n$ but admits no continuous extension
to any full relative neighbourhood of $p_n$.

\begin{theorem}[Gradient distribution]\label{thm:gradtail}
Let $n\ge3$. On $\mathcal D_n$ put
\[
 \delta_n(t)=\min_{\substack{1\le b\le n-2,\ i\notin J\\ |J|=b}}
       \left(V+|t_i-b|+\sum_{j\in J}t_j\right),\qquad
 \mathcal E_n=\{\delta_n=0\}.
\]
The quotient $Q_n$ extends locally Lipschitz continuously to
$\mathcal D_n\setminus\mathcal E_n$, and $|\nabla Q_n|\le C_n/\delta_n$
in $\Omega_n$. The set where the interior limit fails to exist
has Hausdorff dimension $n-3$. For the Euclidean gradient and
Lebesgue measure in the $t$ coordinates there is a constant
$0<K_n<\infty$ such that
\begin{equation}\label{eq:gradtail}
 \lim_{L\to\infty}L^3\,\big|\{t\in\Omega_n:|\nabla Q_n(t)|>L\}\big|=K_n .
\end{equation}
Consequently $\nabla Q_n\in L^{3,\infty}(\Omega_n)\setminus L^3(\Omega_n)$
and, for $1\le p\le\infty$, $Q_n\in W^{1,p}(\Omega_n)$ exactly when $p<3$.
\end{theorem}

Only the codimension-three slices $V=0$, $t_i=1$, $t_j=0$ with
$i\ne j$ contribute to the limit. We use $\mathcal E_n$ as a
containing set for the exceptional points. For $n=3$ it consists
precisely of the six points of Theorem~\ref{thm:torustrace}.
Appendix~\ref{sec:gradconstant} evaluates $K_n$ as a product of
integrals and gives a rational enclosure of width $10^{-48}$ for $K_3$.

\subsection*{Integral angles and beta distributions}
An entry $b\in\mathbb Z_{>0}$ can contribute to $\mathcal E_n$
only if at least $b$ other entries vanish. When exactly one entry
meets this condition, each choice of $b$ zeros gives a term in the
profile. The coefficient of each term is the reciprocal of
$\binom{n-1}{b}$.

\begin{theorem}[Cluster interval for an integral angle]\label{thm:eligible}
Let $q=(d,b,0^\ell)$ up to permutation, where $1\le b\le\ell$ is
an integer, the entries of $d$ are positive with sum $N=n-b$,
and every integral entry of $d$ exceeds $\ell$. Write
$t=(a,x,b-W,z)$ near $q$, with $(a,x)$ near $d$ and
$z=(z_1,\ldots,z_\ell)$. For $V>0$ put
\[
 C(t)=Q_n(a-W,x,b,z),\qquad
 B_S(t)=Q_N(a-W,x,z_{S^c},Z_S),\qquad Z_S=\sum_{j\in S}z_j ,
\]
where $S$ ranges over the $b$-element subsets of $\{1,\ldots,\ell\}$.
These functions have Lipschitz extensions to a relative neighbourhood
of $q$ in $\mathcal D_n$. All $B_S(q)$ equal $B=Q_N(d,0^{\ell-b+1})$.
Then
\[
 \operatorname{Clust}_{t\to q,\,V>0}Q_n(t)
 =\left[C(q)-\frac{\binom{\ell}{b}}{\binom{n-1}{b}}B,\ C(q)\right].
\]
Every value is attained along a path in $\Omega_n$.

More precisely, let $Y$ have density $y^{b-1}(1-y)^{N-1}/\beta$
on $(0,1)$, where $\beta=\mathrm B(b,N)$, and put
\[
 G_S=\begin{cases}
  1 & W\le0,\\
  \EE\min\{1,(Z_S+VY)/W\}&W>0 .
 \end{cases}
\]
For $V>0$ we have
\[
 Q_n(t)=C(t)+\binom{n-1}{b}^{-1}\sum_{|S|=b}B_S(t)(G_S-1)+R_q(t).
\]
The remainder extends to a Lipschitz function near $q$ in
$\mathcal D_n$, vanishes on $W=0$ and satisfies $|R_q(t)|\le C_q|W|$.
\end{theorem}

Here $C(q)$ is the trace obtained by first restricting to $W=0$.
For $b=1$ the insertion identity \eqref{eq:fullinsert} identifies
$C(t)$ with every $B_S(t)$, recovering Theorem~\ref{thm:moving}.
Corollary~\ref{cor:allendpoints} expresses the lower endpoint using
only traces without cusps. For instance, let $q=(5/2,1/2,2,0,0)$.
Then $b=2$ and $B=Q_3(5/2,1/2,0)=5\pi^2/1024$
by \eqref{eq:familyB} with $m=3$, $k=1$ and $s=1/2$.
The interval is $[B,7B/6]$. Appendix~\ref{sec:checksD}
computes both endpoints independently.

On the four-marked torus two distinct turns can interact at the
same boundary point. For instance, fixing one of the full turns
at $(2,1,1,0)$ gives only the interval $[1/24,1/12]$ by insertion.
Varying both turns lowers the left endpoint.

\begin{theorem}[Cluster sets on the four-marked torus]\label{thm:fourlimits}
The set of points of $\mathcal D_4$ at which $Q_4$ has no limit
from $\Omega_4$ is exactly $\mathcal E_4$. Up to permutation the
complete list and the corresponding cluster intervals are
\[
\begin{array}{c|c}
 q&\operatorname{Clust}_{t\to q,\,t\in\Omega_4} Q_4(t)\\ \hline
 (1,0,a,3-a),\quad 0<a<3,\ a\notin\ZZ &[2B/3,B]\\
 (3,1,0,0)&[1/24,1/8]\\
 (2,2,0,0)&[1/12,1/9]\\
 (2,1,1,0)&[1/36,1/12].
\end{array}
\]
In the first row $B=Q_3(a,3-a,0)>0$.
\end{theorem}

\subsection*{Cusps and the distribution of the Hessian}
We return to arbitrary genus. The quotient $Q_n$ on the torus
measures a leading term at zero area. To isolate the effect of a cusp
at positive area, we study the Hessian of $R=\cR_{g,n}$ itself.
An angle approaching one full turn and a second angle tending to zero
produce a rank-one singularity. A third angle approaching a full turn more
slowly can share this
cusp. Its contribution produces a logarithmic correction.

Put $K=2g-2+n$, $V=K-\sum_i t_i$ and, for $i\ne j$, let
\[
 T_{ij}(t)=\frac{(1-t_i-t_j)_+^2}{2V(1-t_i)_+},\qquad 0/0=0.
\]
For $0<\eta<K$ set
\[
 A_\eta=\{t_i>0,\ V>\eta\},\qquad
 H_\eta(L)=\big|\{t\in A_\eta:\|D^2R(t)\|>L\}\big|.
\]
Both differentiation and Lebesgue measure use $t_i=\theta_i/(2\pi)$.
We allow either the Euclidean operator norm or the Frobenius norm.

\begin{theorem}[Cusp regularity and Hessian tails]\label{thm:hess}
On $t_i\ge0$, $V>0$, the function $R$ is relatively differentiable
exactly at points with no pair $t_i=1$, $t_j=0$. The function
$R\prod_{i\ne j}(1+T_{ij})$ is locally $C^{1,1}$ up to the cusp
faces, with gradient given by interior extension.

Assume $n\ge2$ and $K>1$. For $0<\eta<K-1$ and either norm,
\begin{equation}\label{eq:hesstail}
 H_\eta(L)=\frac{C_2}{L^2}
          +C_3\frac{\log L}{L^3}+O_{g,n,\eta}(L^{-3}) .
\end{equation}
Write $a(x)=\cR_{g,n-1}(0,x)$. The coefficients are
\[
\begin{aligned}
 C_2&=\frac{14}{15}n(n-1)\int_X a(x)^2\,\dif x,
 &X&=\{x\in(0,\infty)^{n-2}:\textstyle\sum x_i<K-1-\eta\},\\
 C_3&=\frac43 n(n-1)(n-2)\int_Y a(1,z)^3\,\dif z,
 &Y&=\{z\in(0,\infty)^{n-3}:\textstyle\sum z_i\le K-2-\eta\}.
\end{aligned}
\]
Use the second line for $n\ge3$ and set $C_3=0$ for $n=2$.
An admissible empty tuple has mass one. In particular $C_2>0$,
$D^2R\in L^{2,\infty}(A_\eta)\setminus L^2(A_\eta)$,
and $R\in W^{2,p}(A_\eta)$ exactly when $1\le p<2$.

At $\eta=K-1$ let $a_0=\cR_{g,n-1}(0,\ldots,0)$ and
$\Delta=\{r\in(0,\infty)^{n-1}:\sum r_j<1\}$. Then
\begin{equation}\label{eq:hessend}
 H_{K-1}(L)=\frac{a_0^n}{L^n}\int_\Delta m(r)^n\,\dif r+O_{g,n}(L^{-n-1}),
\end{equation}
where $m(r)=1+|r|^2$ for the operator norm and
$m(r)=\sqrt{(1+|r|^2)^2+n-2}$ for the Frobenius norm.
Here $D^2R$ belongs to weak $L^n$ but not to $L^n$, and
$R\in W^{2,p}$ exactly when $1\le p<n$. For $K-1<\eta<K$
the Hessian is essentially bounded.
\end{theorem}

For the twice-marked torus $C_2=7/8640$. For the three-marked torus
$a(1)=\cR_{1,2}(0,1)=\cR_{1,1}(0)=1/48$ by \eqref{eq:fullinsert}.
Consequently $C_3=1/13824$ for $0<\eta\le1$ and $C_3=0$ for
$1<\eta<2$. The logarithmic term in \eqref{eq:hesstail} is therefore
necessary even in genus one. All the estimates are for fixed $\eta$.

\subsection*{Erasing cusps and approaching two integral angles}
To compute the endpoints in Theorem~\ref{thm:eligible}, it is useful
to retain the sign of the volume. On the zero-area face of the
$n$-marked torus write
\[
 T_n(t)=\lim_{\substack{y\to t\\y\in\Omega_n}}
       \frac{\V_{1,n}(y)}{V(y)^{n-1}},\qquad
 F_n(t)=(n-1)!\,T_n(t).
\]
We use falling factorials for binomial coefficients with real upper
argument and put $P_j(X)=\prod_{\nu=1}^j(X-\nu)$.

\begin{theorem}[Cusp erasure on the torus]\label{thm:erase}
For $n\ge2$ the trace $T_n$ exists and is continuous on the closed
face. If $n\ge3$ and $x$ is a list of $n-1$ nonnegative entries
of sum $n$, then
\begin{equation}\label{eq:torerase}
 F_n(0,x)=-\sum_{i:\,x_i>1}(x_i-1)F_{n-1}(x-e_i).
\end{equation}
Now let $x$ have $k\ge2$ positive entries of sum $n$ and put
$\ell=n-k$. If every integral entry exceeds $\ell$, then
\begin{equation}\label{eq:erasedQ}
 Q_n(x,0^\ell)=\binom{n-1}{\ell}^{-1}
 \sum_{\substack{r\in\ZZ_{\ge0}^k,\ |r|=\ell\\r_i<x_i\ (1\le i\le k)}}
 \left(\prod_i\binom{x_i}{r_i}\right)Q_k(x-r).
\end{equation}
If all entries of $x$ are nonintegral and the ceilings
$u_i=\lceil x_i\rceil$ sum to $n+1$, then
\begin{equation}\label{eq:uppertrace}
 T_n(x,0^\ell)=
 \frac{(-1)^{n-1}(k-1)!(\ell+1)!}
      {24(n-1)!\prod_i(u_i-1)!}\prod_{i=1}^k P_{u_i}(x_i).
\end{equation}
\end{theorem}

The signed identity holds even where the normalized quotient
has several limits. Approaching such points through regular traces
gives the lower endpoint in Corollary~\ref{cor:allendpoints}.
We also use \eqref{eq:uppertrace} to determine the constant term
when two integral angles can interact with the same cusps.

Let $a\ge b\ge2$ be integers, $m=a+b$ and $q=(a,b,0^{m-2})$.
Near $q$ write $t=(a-W_1,b-W_2,z)$ and put
\[
 Z=\sum_jz_j,\qquad H=V+Z=W_1+W_2,\qquad M=\max\{H,W_1,W_2\}.
\]
For $i=1,2$ put $p_i=q_i$, $d_i=m-p_i$ and
$c_i=d_i(d_i-1)/[24(m-1)]$. Let $Y_i$ have the beta law with
parameters $(p_i,d_i)$. For a $p_i$-element subset $S$ of the
$m-2$ zero labels put $Z_S=\sum_{j\in S}z_j$ and define
\[
 G_{i,S}=
 \begin{cases}
  1 & W_i\le0,\\
  \EE\min\{1,(Z_S+VY_i)/W_i\} & W_i>0 .
 \end{cases}
\]
Write $\overline G_i$ for the average over these subsets and
$s_p(z)$ for the sum of the $p$ smallest entries of $z$. Put
\[
 \Psi=c_1\overline G_1+c_2\overline G_2,\qquad
 U=\frac{ab}{24(m-1)}+c_1+c_2
   =\frac1{24}\left(m-\frac{ab}{m-1}\right).
\]

\begin{theorem}[Two integral angles]\label{thm:twoangles}
For $V>0$ we have the uniform expansion
\begin{equation}\label{eq:twoexp}
 Q_m(t)=\frac{ab}{24(m-1)}+\Psi(t)+O_q(\|t-q\|).
\end{equation}
The cluster set at $q$ is $[b/24,U]$. Every value is attained along a path in $\Omega_m$. The limits
along straight rays into $\Omega_m$ fill this interval with the
left endpoint removed. Convergence to the left endpoint is
equivalent to $W_2/H\to+\infty$ if $a>b$ and to $M/H\to\infty$
if $a=b$. Along an arbitrary approach with $V>0$,
\[
 Q_m(t)\longrightarrow U\quad\Longleftrightarrow\quad
 \rho_i:=\frac{(W_i-s_{p_i}(z))_+}{V+(W_i)_+}\longrightarrow0
 \quad(i=1,2).
\]

Put $T=\sum_j z_j^2$, $R_d(x)=\prod_{\nu=1}^d(1-x/\nu)$ and
\[
 \Phi=\frac{1-T/H}{\sinc(H)\prod_j\sinc(z_j)},\qquad
 A_*=\Phi R_b(H)\frac{R_a(W_1)}{R_b(W_1)},
\]
with $T/H=0$ at $H=0$. Both $A_*$ and $Q_m-A_*\Psi$ extend
as Lipschitz functions on a relative neighbourhood of $q$ in
$\mathcal D_m$, with values $1$ and $ab/[24(m-1)]$ at $q$,
respectively. A Lipschitz multiplier $A$ gives a Lipschitz
remainder precisely when it agrees with $A_*$ on $\mathcal E_m$
near $q$. For this fixed profile a constant
multiplier works exactly when $a=2$. For $a=3$ an analytic
multiplier works. For $a\ge4$ no continuous multiplier making the
remainder continuous on such a neighbourhood is differentiable at
$q$ even relative to $\mathcal D_m$.
\end{theorem}

\subsection*{Prescribing the area fraction}
The total decrease $H$ of the two large angles is divided between
the area parameter $V$ and the sum $Z$ of the small angles.
How much of $H$ can go to $V$ while the limit is still $U$?
Set $n_0=m-2$, $\tau=V/H$ and write
\[
 t=(a-Hw_1,b-Hw_2,H\zeta),\qquad w_1+w_2=1,\qquad
 \sum_j\zeta_j=1-\tau .
\]
In $\Omega_m$ we have $0<\tau<1$ and $\zeta_j>0$. The $w_i$
are real. Holding the direction $(w,\zeta)$ fixed and letting
$H\downarrow0$ gives the ray limit
$\mathcal L_\tau(w,\zeta)=ab/[24(m-1)]+\Psi(t)$ by
\eqref{eq:twoexp}. The profile also makes sense for
$\zeta_j\ge0$ and $0<\tau\le1$.

Let $U_{a,b}(\tau)$ be the supremum over the open directions
for $0<\tau<1$. Put $U_{a,b}(0)=U$ and take the supremum at
$\zeta=0$ for $\tau=1$. Set
\[
 u_i=\frac{p_i(1-\tau)}{n_0},\qquad
 \delta=1-u_1-u_2=\frac{m\tau-2}{n_0},\qquad
 f_i(x,\delta)=\frac{c_i}{u_i+x}\EE(x-\tau Y_i)_+
 \quad(x\ge0),
\]
with value zero when $u_i=x=0$.

\begin{theorem}[Conditional limits and optimal rays]\label{thm:raymax}
For every $\tau_0\in[0,1]$,
\begin{equation*}\tag{1.19a}\label{eq:condclust}
 \operatorname{Clust}_{t\in\Omega_m,\ t\to q,\ V/H\to\tau_0}
       Q_m(t)=[b/24,U_{a,b}(\tau_0)] .
\end{equation*}
For a value $\ell$ in this interval the least degree of a polynomial
path realizing it with the prescribed limiting fraction is
\[
 1+\mathbf1_{\{\tau_0\in\{0,1\}\}}+\mathbf1_{\{\ell=b/24\}} .
\]
Here degree is the maximum of the coordinate degrees for a path
$t(h)$ with $t(0)=q$ and $t(h)\in\Omega_m$ for all small $h>0$.
If $0<\tau_0<1$ one may impose $V/H=\tau_0$ identically. Straight
rays with this fraction give exactly $(b/24,U_{a,b}(\tau_0)]$.

The supremum is attained for $0<\tau\le1$. It equals $U$ exactly
for $\tau\le2/m$. At $\tau=2/m$ the maximizing split is
$w_i=p_i/m$. For $2/m<\tau\le1$,
\begin{equation}\label{eq:raymin}
 U-U_{a,b}(\tau)=
 \min_{\substack{x_1+x_2=\delta\\x_1,x_2\ge0}}
     \bigl(f_1(x_1,\delta)+f_2(x_2,\delta)\bigr).
\end{equation}
The minimum is unique and interior. The maximizing split is
$w_i=u_i+x_i$, with $w_1>a/m$ if $a>b$ and $w_1=1/2$ if $a=b$.
For $\tau\ge2/m$ every maximizing direction has
$\zeta_j=(1-\tau)/n_0$ if $m>4$. For $m=4$ only the sum of
the two small coordinates matters.

On $(2/m,1]$ the optimal split and $U_{a,b}$ are real analytic,
extending analytically through $1$, and $U_{a,b}'<0$. At $\tau=1$
the optimal ratio $z=w_1/w_2$ is the unique positive root of
\begin{equation*}\tag{1.20a}\label{eq:odds}
 (b-1)\sum_{j=a+1}^{m}\binom mj z^j
   =(a-1)z^2\sum_{j=0}^{a-1}\binom mj z^j .
\end{equation*}
Both the split and the value there are algebraic.
Across $2/m$ the function $U_{a,b}$ is $C^{a,1}$ but not $C^{a+1}$.
More precisely, put
\[
 \kappa_{p,d}=\frac{d(d-1)}{24(m-1)}\,
 \frac{m}{p}\left(\frac m2\right)^p
 \frac{1}{p(p+1)\mathrm B(p,d)},\qquad p+d=m .
\]
As $\delta\downarrow0$,
\begin{equation}\label{eq:raysonset}
 U-U_{a,b}(\tau)\sim
 \begin{cases}
 \kappa_{a,b}\,\delta^{a+1}& a>b,\\
 2^{-a}\kappa_{a,a}\,\delta^{a+1}& a=b .
 \end{cases}
\end{equation}
If $a>b$, then $x_2\sim\lambda\delta^{a/b}$, where
$\lambda^b=(a+1)\kappa_{a,b}/((b+1)\kappa_{b,a})$ and $\lambda>0$.
\end{theorem}

For $a>b$, optimizing over $x_2$ improves the choice $x_2=0$
by a term of order $\delta^{a+a/b}$ (Corollary~\ref{cor:raygain}).
How accurately must a direction follow the optimizer to preserve
this improvement?

\subsection*{Stability of the optimal directions}
Below the threshold there may be many optimal directions. For
$0<\tau\le1$ let $R$ be the Euclidean distance in $(w_1,w_2,\zeta)$
to the full maximizing set at the same fraction, allowing zero
small coordinates. Write $G=U_{a,b}(\tau)-\mathcal L_\tau(w,\zeta)$.
Let $w^*$ denote the optimal split when $\delta>0$. For all fractions put
\[
 \alpha_i=
 \begin{cases}w_i^*-u_i&\delta>0,\\0&\delta\le0,\end{cases}
 \qquad E_i=\big(w_i-s_{p_i}(\zeta)-\alpha_i\big)_+ .
\]
For $\tau\ge2/m$ we also use the following centered coordinates,
taking $w_i^*=p_i/m$ at the threshold.
\[
 \begin{aligned}
 s&=w_1-w_1^*=w_2^*-w_2,&
 \xi_j&=\zeta_j-(1-\tau)/n_0,\\
 r^2&=s^2+\|\xi\|_2^2,&
 T_b&=\left(-s-\min_{|S|=b}\xi_S\right)_+ ,
 \end{aligned}
\]
where $\xi_S=\sum_{j\in S}\xi_j$. For $m=4$ take $r=|s|$,
since every subset in the profile contains both small labels.

\begin{theorem}[Sharp stability of optimal rays]\label{thm:raystable}
For all $0<\tau\le1$, real splits and nonnegative small
coordinates of the prescribed sum, $R\asymp_m E_1+E_2$ and
\begin{equation*}\tag{1.21a}\label{eq:allfractions}
 G\asymp_m\min\left\{1,\,
 \sum_{E_i>0}\frac{E_i^{p_i+1}}{w_i(\tau+E_i)^{p_i}}
 +\frac{\delta_+^a R^2}{\delta_+^{a/b}+R}\right\}.
\end{equation*}
One may replace $R$ on the right by $E_1+E_2$. A fraction with
vanishing denominator is taken to be zero. For $2/m\le\tau\le1$
the estimate takes the equivalent form
\begin{equation}\label{eq:raystability}
 G\asymp_m\min\left\{1,\ r^{a+1}
   +\frac{\delta^a r^2}{\delta^{a/b}+r}+T_b^{b+1}\right\},
\end{equation}
where the fraction is zero at $\delta=r=0$. At $\tau=2/m$ the
bounds $r^{a+1}\lesssim_m G\lesssim_m r^{b+1}$ for small $r$
are sharp. As $\delta\downarrow0$ from above,
\begin{equation}\label{eq:rayscales}
 \begin{aligned}
 G=o(\delta^{a+1})&\iff r=o(\delta)\ \text{and}\
               T_b=o(\delta^{(a+1)/(b+1)}),\\
 G=o(\delta^{a+a/b})&\iff r=o(\delta^{a/b}).
 \end{aligned}
\end{equation}
\end{theorem}

The first line of \eqref{eq:rayscales} preserves the leading
deficit in \eqref{eq:raysonset}. For $a>b$ the second also
preserves the first gain from optimizing the split. For $a=b$
the scales coincide. To transfer a comparison at scale
$\delta^\gamma$ to $Q_m(t)$ it suffices to have
$\|t-q\|=o(\delta^\gamma)$ by \eqref{eq:twoexp}.

At the opposite end, $R=o(\tau)$ implies $G\to0$ as $\tau\downarrow0$.
Under the weaker condition $R\to0$, the possible limiting losses
depend on which small coordinates vanish in the limiting direction.

\begin{corollary}[Loss at zero area fraction]\label{cor:zeroloss}
Over all paths with $\tau\downarrow0$ and $R\to0$ the cluster
set of $G$ is
\begin{equation*}\tag{1.23a}\label{eq:zerointerval}
 \begin{cases}
 [0,M_a],\qquad M_a=(a-1)(a-2)/(24(a+1)) & a>2,\ b=2,\\
 \{0\} & \text{otherwise}.
 \end{cases}
\end{equation*}
More precisely, prescribe a limiting direction $(w^0,\zeta^0)$
with $w_1^0+w_2^0=1$, $\zeta^0\ge0$, $\sum_j\zeta_j^0=1$
and $w_i^0\le s_{p_i}(\zeta^0)$. The set is $\{0\}$ unless
$a>2$, $b=2$ and $w_2^0=0$. In that case, with $r_0$ the
number of zero entries of $\zeta^0$, it is
\[
 \left[0,\frac{\binom{r_0}2}{12(a+1)}\right].
\]
All these sets are unchanged if every small coordinate must
remain strictly positive along the path.
\end{corollary}

For example, take $(a,b)=(3,2)$, $w_2=\tau$ and
$\zeta=(\tau^2,\tau^2,1-\tau-2\tau^2)$. Replacing $\zeta$ by
$(\tau/2,\tau/2,1-2\tau)$ gives an optimizer for small $\tau$,
yet the original direction has limiting loss $1/80$.
Section~\ref{sec:raystable} also characterizes the paths attaining $M_a$.

\subsection*{Degree transfer at the boundary}
On a nodal curve the limit of $\deg(L_k)/k$ is positive in
total but may be negative on a component. In the torus example
the component carrying the first marking has limiting degree
$1-t_1$. Its deficit can be supplied through either node.
For edge lengths $\ell_e$ on the dual graph, minimize
$\frac12\sum_e\ell_e b_e^2$ over transfers of degree $b_e$
leaving every component with nonnegative degree. For cylinders
of circumference $2\pi$ and width $T_e$ in logarithmic coordinates,
take $\ell_e=2T_e$. The final degrees approximate the areas cut
out by the middle circles, divided by $2\pi$. Even for a
nonseparating circle the squared trace of the holonomy is
$4\cos^2(\pi b_e)+O((\log T_e)/T_e)$. Corollary~\ref{cor:midflux}
sharpens the estimate when $2b_e$ is close to an integer.

What can happen when $b_e=0$? On a six-pointed sphere and a
four-pointed torus we fix the angles and vary just the width $S$
of one cylinder. Every other cylinder has width $T$. The minimizing
flow on every edge, the vertex potentials and the final degrees
remain unchanged as $S$ varies. Yet the holonomy of the chosen
circle passes from elliptic to hyperbolic through a nontrivial
parabolic element. The change occurs for $S$ comparable to
$e^{T/4}$ (Theorem~\ref{thm:three}). The proof combines the
energy estimate for the Deligne metric with a sharp cylinder
test (Proposition~\ref{prop:cyltest}).

Section~\ref{sec:formula} states the graph formula and the wall
criterion. In Section~\ref{sec:jumpgeneral} integration along
one edge gives a power of the distance to a feasible interval.
Differentiation yields deletion and contraction, hence polynomiality
and the jump formula. Sections~\ref{sec:bridge} and~\ref{sec:newton}
round the edge capacities to convert the minimum into a graph sum
assuming the intersection identity \eqref{eq:targetbridge}.

On the smooth locus we compare horizontal lifts
(Sections~\ref{sec:geometry} and~\ref{sec:entropy}). Entropy
controls the locations of the free zeros. Restriction to evaluation
hyperplanes gives the first moment of horizontal curvature. A
one-sided estimate and uniform integrability then yield local
convergence before averaging. When every $m_i\le k$, Hodge decomposition
gives a shorter proof up to the boundary
(Corollary~\ref{cor:one-turn}).

Sections~\ref{sec:nodes} and~\ref{sec:mass} compare two quantities
with the graph minimum. The hyperbolic Deligne weight agrees with
it up to bounded error, giving the intersection identity for
$\Omega$. A lower bound on the order of a determinant ideal gives
tightness. The reverse bound in Appendix~\ref{app:orders}
controls the remainder after subtracting half the relative
canonical degree on each component.
Appendices~\ref{app:moments} and~\ref{app:metric} supply the moment
estimate and the thick-part norm. Appendix~\ref{app:cusp-regularization}
proves the one-group comparison for the regularized full cusp
section space. For mixed powers we work on a fiber product. Section~\ref{sec:tail} bounds the effect of raising
one order. Section~\ref{sec:mixed} transfers tightness from products
of first moments to products of higher moments and proves the
comparison before averaging, including at cusps.
Section~\ref{sec:classes} identifies $\Omega$ by holonomy, completing
the comparison and the graph formula.
In Section~\ref{sec:jointfirst} we represent each derivative
of the graph cost by a difference of concave functions compatible
with contraction. This gives joint regularity and the expansion
in Theorem~\ref{thm:correction}. Section~\ref{sec:square} also
computes the mixed discrepancy on the torus.
Section~\ref{sec:uniformclosed} uses formal logarithms to prove
uniform closed-pairing estimates and recovery at prescribed levels.
Sections~\ref{sec:minrank} and~\ref{sec:absolutemass} turn the
minimum algebraic rank into vanishing and absolute mass bounds.
Section~\ref{sec:cutwalls} factors the class jump and uses
the sign of the volume. Sections~\ref{sec:zerolimit}--\ref{sec:torustrace}
combine the cut formula with variation on the kernel and division
on chamber cones to prove Theorems~\ref{thm:turns}--\ref{thm:torustrace}.
In genus one we determine the polynomial at each vertex by four
mixed derivatives and then propagate its vanishing order by
the cut formula. Section~\ref{sec:optimal} reduces Corollary~\ref{cor:optimal}
to two polynomial inequalities per chamber.
Section~\ref{sec:strictturns} proves Theorems~\ref{thm:fullinsert}
and~\ref{thm:quartic}. Section~\ref{sec:moving} treats
Theorems~\ref{thm:moving} and~\ref{thm:eligible} together, using
the critical cuts from Section~\ref{sec:sharprates}.
After the gradient law in Section~\ref{sec:gradtail}, we prove the
erasure identity in Section~\ref{sec:erase} and use it to fix the
constant in the two-angle expansion in Section~\ref{sec:twoangles}.
Section~\ref{sec:raymax} determines the optimal split and the
conditional cluster intervals. Section~\ref{sec:raystable}
relates the loss to distance from the maximizing set and
classifies its limiting values at zero fraction.
Section~\ref{sec:fourlimits}
completes the four-mark classification.
In Section~\ref{sec:hess} the first two homogeneous terms of the signed
volume yield a uniform Hessian estimate. Integration near a full
turn and a cusp gives Theorem~\ref{thm:hess}.
On the sphere, Sections~\ref{sec:walls}
and~\ref{sec:volume} solve a first-order recurrence in the Chow ring
and use the resulting tree integral to determine the order of the
volume jump. Appendix~\ref{app:checks} describes the exact checks.
Appendix~\ref{app:contact} derives the exceptional coefficient and
the flat trace from a single finite-order formula.

\section{A formula on stable graphs}\label{sec:formula}
Let $\Gamma$ be a connected stable graph of type $(g,n)$ with
labelled legs. Write $E=E(\Gamma)$ for its edges, $V_\Gamma$ for its
vertices and
$\zeta_\Gamma\colon\prod_v\Mb_{g_v,n_v}\to\Bbar$ for gluing, with
$n_v$ counting all incident flags. Put
\[
 d_v=2g_v-2+n_v-\sum_{i\mapsto v}t_i,\qquad
 X_e=-\psi_{e'}-\psi_{e''},\qquad
 \delta=\tfrac12(\kappa_1-\textstyle\sum_i t_i^2\psi_i).
\]
Here $e',e''$ are the two flags of $e$, $\psi$ denotes the
cotangent class and $\kappa_1=\pi_*c_1(\logcan)^2$.

Write $d=(d_v)_v$ in graph calculations. Orient edges temporarily and write $D_\Gamma$ for inflow minus
outflow. For $S\subseteq E$ and $x_e\ge0$, put
\[
 H_S(x)=
 {\bf1}\{\exists b\in\mathbb R^E,\ d+D_\Gamma b\ge0,\
                           b_e^2\le 2x_e\ (e\in S)\}.
\]
The signs of the flows are free. Edges outside $S$ can be
contracted, adding vertex degrees. Define
\begin{equation}\label{eq:capacity}
 K_\Gamma(X)=\int_{\mathbb R_+^E}
 e^{\sum x_e X_e}\sum_{S\subseteq E}(-1)^{|S|} H_S(x)
                \prod_e\dif x_e .
\end{equation}
For the edgeless graph with one vertex of positive degree use $K_\Gamma=1$.
Truncate the series by dimension when evaluating classes.
Here is a useful test for feasibility. Put $y_e=\sqrt{2x_e}$.
Then $H_S=1$ precisely when
\[
 d(C)+\sum_{e\in\partial C}y_e\ge0
 \quad\text{for every vertex set }C\text{ with }\partial C\subseteq S,
 \qquad d(C)=\sum_{v\in C}d_v ,
\]
where $\partial C$ consists of edges crossing the cut. Necessity
follows by summing over $C$. For $S=E$, separation of
$d+D_\Gamma\prod_e[-y_e,y_e]$ from the nonnegative orthant
would give $z\ge0$ with
$d\cdot z+\sum_{e=vw}y_e|z_v-z_w|<0$. This is impossible by
integrating the cut inequalities for $\{v:z_v>s\}$ over $s>0$.
For general $S$ give omitted edges radius $B_d=\sum_v|d_v|$.
Every cut through such an edge is automatic. Thus all radii
can be capped at $B_d$, and the alternating sum is supported in
$[0,B_d^2/2]^E$.

\begin{theorem}[Stable graph formula]\label{thm:graph}
The extensions by zero of $U_d$ are closed, and in cohomology
\begin{equation}\label{eq:answer}
 \boxed{\displaystyle\quad
 \sum_{d=0}^D[U_d(t)]=e^\delta
   \sum_{\Gamma}\frac{\zeta_{\Gamma*}K_\Gamma(X)}
                           {|\operatorname{Aut}\Gamma|}.\quad}
\end{equation}
In degree $2d$ the classes are piecewise polynomial of total degree
at most $2d$ in the angles, with rational tautological coefficients. Their first
derivatives are locally Lipschitz. The only possible interior
walls are $t(I)=h$, $1\le h<K$, $h\in\ZZ$.
\end{theorem}

Taking degree $2D$ and integrating computes $\V_{g,n}$.
The intersections needed after pullback to graph products involve
only log $\kappa$ and cotangent classes. They reduce by forgetting
markings to the usual descendant intersections \cite{Kont}.
The class identity follows from the calculation in
Sections~\ref{sec:bridge} and \ref{sec:newton} once we establish
\eqref{eq:targetbridge}. Its polynomiality and regularity follow
from the graph calculation of Section~\ref{sec:jumpgeneral}.

\subsection{Which walls contribute}
Write $\Tot_{g,n}(t)=\sum_{d=0}^D[U_d(t)]$. Consider a generic
point $t^*$ of a facet $W$ of $t(I)=h$, where $I$ is nonempty,
$1\le h<K$ is integral, $t_i^*>0$, $V(t^*)>0$, and no other
nonempty subset has integral sum. Set
\[
 u=h-t(I),\qquad r_W=h-|I|+2.
\]
For any piecewise polynomial $F$, let $\jump F$ be the polynomial
on $u<0$ minus the polynomial on $u>0$, both continued across
the facet. We call $W$ active if $\jump\V_{g,n}$ is nonzero.
The two values of the volume on the wall itself always agree.

\begin{theorem}[Active facets and first change of class]\label{thm:activeall}
The following criterion holds in every genus.
\begin{enumerate}
\item If $r_W\le0$, the facet is inactive.
\item If $1\le r_W\le 2g+1$, the facet is active.
\item If $r_W>2g+1$, the facet is active precisely when $I^c$
admits a partition into $r_W-2g$ blocks $J$ with $|J|\ge2$
and $t^*(J)<|J|-1$.
\end{enumerate}
On an inactive facet $\jump\Tot_{g,n}=0$. On an active facet put
\begin{equation}\label{eq:firstcodim}
 R_* = r_W-2\min\{g,\lfloor(r_W-1)/2\rfloor\}.
\end{equation}
The first nonzero jump is in complex codimension $R_*$. It is a
nonzero constant cohomology class times $u^{2R_*}$. Every higher
jump is divisible by $u^{2R_*}$. In particular, near $t^*$ both
$[U_{R_*}]$ and $\Tot_{g,n}$ are $C^{2R_*-1,1}$ and fail to be
$C^{2R_*}$ across $W$.
\end{theorem}

The class is given explicitly in \eqref{eq:lowestjump}. This
regularity assertion concerns cohomology. The top-degree volume
can have higher order of contact (Example~\ref{ex:contact}).
For a rational center, Theorem~\ref{thm:rationalcontact} gives
the exact order in genus zero and for $r_W\in\{1,2\}$ in any genus.
The theorem concerns generic interior facets. On a face with
fixed cusps one must first take traces of the adjacent chamber
polynomials and combine walls that coincide there.

\subsection{Two graph calculations}

\begin{example}[Separating and parallel edges]\label{ex:parallel}
For the one-edge graph with a separating node and deficient side of degree $-b<0$ the integral
is $(e^{b^2 X/2}-1)/X$. A loop contributes zero. For two vertices
joined by two parallel edges, with one vertex of degree $-b<0$,
either edge alone can be left unconstrained at no cost. Thus the
alternating sum is $-{\bf1}_{\sqrt{2x_1}+\sqrt{2x_2}<b}$ and
$K_\Gamma(0,0)=-b^4/24$. This codimension-two term is invisible
on the two coordinate rays.
\end{example}
\begin{example}[Two marked points in genus one]\label{ex:torus}
Take $t=(a,b)$ with $a+b<2$. Put $H=a^2+b^2$,
$z=(a+b-1)_+$ and $m=\max(0,a-1,b-1)$. Then
\[
 \V_{1,2}=\frac{(1-H)(3-H)+2z^2-z^4-4m^4}{192}.
\]
Indeed the term with no edges is $(1-H)(3-H)/192$ by
\cite{Mir}. The rational tail term is $z^2/96-z^4/192$ since
$\int_{\Mb_{1,1}}\kappa_1=\int_{\Mb_{1,1}}\psi_1=1/24$.
The only remaining loopless graph has two parallel edges, and
their interchange divides the correction $-m^4/24$ by two.
Thus even in dimension two the walls $a+b=1$ and $a=1$ have
different orders of contact.
\end{example}

\section{Differentiating the capacity integral}\label{sec:jumpgeneral}
Here $\Gamma$ is any finite graph, the degrees $d_v$ are
independent real variables and the $X_e$ are formal. There is no
stability condition or dimension cutoff in this section. We
use \eqref{eq:capacity} also on disconnected graphs. It gives
the product over components, with the factor
$\mathbf{1}_{d_v\ge0}$ for an isolated vertex and zero for a
component of negative total degree. A loop gives zero by
cancellation. All coefficients are locally bounded functions
of the degrees by the common flow bound after \eqref{eq:capacity}.

\subsection{Integration along one edge}
Orient $e$ and let $r_e$ be the unit vector of its tail minus
that of its head. Write
\[
 K_{\Gamma,\alpha}=[X^\alpha]K_\Gamma,\qquad
 p_e=2\alpha_e+2,\qquad c_e=\frac{(p_e-1)!}{2^{\alpha_e}\alpha_e!}.
\]
For a nonloop edge $e$, let $d/e$ add the degrees at the two
identified vertices and let $\alpha'$ omit the index at $e$.

\begin{lemma}[Edge derivatives]\label{lem:delete}
On every line parallel to $r_e$ the coefficient $K_{\Gamma,\alpha}$
is locally $C^{p_e-1,1}$ and satisfies almost everywhere on that line
\begin{equation}\label{eq:cutderivative}
 \partial_{r_e}^{p_e} K_{\Gamma,\alpha}(d)=c_e\big(
 K_{\Gamma/e,\alpha'}(d/e)-K_{\Gamma\setminus e,\alpha'}(d)\big).
\end{equation}
\end{lemma}
\begin{proof}
Fix the other radii
$y_f=\sqrt{2x_f}$ and $S\subseteq E\setminus\{e\}$. On the line
$d(t)=d+t r_e$ the feasible set
\[
 I=\{t:H_S^{\Gamma\setminus e}(d(t),x)=1\}
\]
is a closed interval, possibly empty, a point or unbounded, by
projection of a polyhedron. Allowing arbitrary flow through $e$
means that $I$ is nonempty. Bounding its magnitude by $y_e$
requires $I$ to meet $[t-y_e,t+y_e]$. Thus for $I\ne\emptyset$,
\begin{equation}\label{eq:interval}
 \int_0^\infty (H_S-H_{S\cup\{e\}})(d(t),x)
                  \frac{x_e^{\alpha_e}}{\alpha_e!}\,\dif x_e
    =\frac{c_e}{p_e!}\operatorname{dist}(t,I)^{p_e}.
\end{equation}
For $I=\emptyset$ the integral is zero. Since $p_e$ is even,
the result is locally $C^{p_e-1,1}$ with almost everywhere
$p_e$th derivative $c_e({\bf1}_{I\ne\emptyset}-{\bf1}_I(t))$.
These indicators test contraction and deletion, respectively.

Sum with signs $(-1)^{|S|}$ and integrate the remaining radii
with their coefficient weights. On a compact line segment the cut
test allows a common truncation of these radii for all three kernels.
On that box, whenever $I$ is nonempty it meets a fixed bounded
interval, by the flow bound for the free edge. Thus the one-variable
bounds are uniform, and Fubini and the fundamental theorem of
calculus give \eqref{eq:cutderivative}.
\end{proof}

\subsection{The jump of one graph}
For a connected graph of positive total degree use the arrangement
$d(C)=0$, where $d(C)=\sum_{v\in C}d_v$ and $C$ runs through
nonempty proper vertex subsets inducing a connected graph.
Let $B_C$ be the cut edges, oriented out of $C$, so that
$\partial_{r_e}d(C)=1$ for $e\in B_C$. Write $L_1,\ldots,L_m$
for the vertex sets of the connected components of the complement.

\begin{proposition}[Cut integral]\label{prop:kernel}
On each chamber $K_{\Gamma,\alpha}$ is a homogeneous polynomial
in $d$ of degree $M=\sum_e p_e$ with rational coefficients. It is locally
$C^{1,1}$ across the walls. At a generic point of $u=d(C)=0$
take the jump to mean the polynomial on $u<0$ minus that on
$u>0$. For small $u>0$ and $d'=d-\sum_{e\in B_C}y_e r_e$,
\begin{equation}\label{eq:kerneljump}
 [K_\Gamma]_{d(C)=0}
 =(-1)^{|B_C|+1}\!
 \int_{\substack{y_e>0\\ \sum_e y_e<u}}
 K_{\Gamma[C]}(d'_C)\prod_j K_{\Gamma[L_j]}(d'_{L_j})
 \prod_{e\in B_C} e^{X_e y_e^2/2} y_e\,\dif y_e ,
\end{equation}
where subscripts on $d'$ denote restriction to vertices. Here
the kernel of a component of negative total degree is zero. The
coefficient of $X^\alpha$ in this jump is divisible by $u^P$
for $P=\sum_{e\in B_C}p_e$.
\end{proposition}
\begin{proof}
First work on $\sum_v d_v=1$ with the walls of all nonempty
proper subsets. Induct on the number of edges.
Edgeless graphs are immediate, loops give zero and disconnected
graphs factor. In a connected graph the directions of a spanning
tree give coordinates on the slice. Along each coordinate line
in a chamber the right side of \eqref{eq:cutderivative} is
polynomial of degree at most $M-p_e$ by induction, since all
subset sums after deletion or contraction are original subset sums.
Thus $K_{\Gamma,\alpha}$ has degree at most $M$ in each coordinate
separately. Tensor-product interpolation on boxes and agreement
on overlaps give a polynomial throughout the chamber.

Near a point where only $u=d(C)$ vanishes, let $J_G$ be the
negative-side polynomial minus the positive-side polynomial
for any graph $G$ obtained by deleting some cut edges, with
indices restricted accordingly. For a remaining cut edge $e$,
contraction has no jump, since no subset lifts to $C$. Thus
$\partial_{r_e}^{p_e}J_G=-c_eJ_{G\setminus e}$. Moreover
$\partial_{r_e}^jJ_G=0$ at $u=0$ for $0\le j<p_e$ by
Lemma~\ref{lem:delete}. Taylor's formula along the line gives
\[
 J_G(d)=-\frac{c_e}{(p_e-1)!}\int_0^u
              y^{p_e-1}J_{G\setminus e}(d-y r_e)\,\dif y .
\]
After the last deletion the jump is zero if $C$ is disconnected,
since all component totals then stay nonzero. Otherwise the
$C$ factor vanishes on $u<0$, so the final jump on $u>0$ is the
negative of the component product. The successive upper bounds
give exactly $\sum y_e<u$. All other subset sums keep their signs
for small $u$, and $c_e/(p_e-1)!=1/(2^{\alpha_e}\alpha_e!)$.
Summing gives \eqref{eq:kerneljump}.

Putting $y_e=u z_e$ extracts $u^P$. By induction the remaining
integrand is polynomial in $d,z$ over $\QQ$, of total degree at
most $M-P$ in $d$. Integration of simplex monomials thus gives
a rational polynomial jump of total degree at most $M$.
For a graph with edges the kernel vanishes when all $d_v>0$.
Summing jumps along a generic path from this chamber gives the
same total degree bound and rationality on every chamber.
The zero jumps for disconnected $C$ allow us to omit their walls.
Scaling the radii restores homogeneity of degree $M$ and the
jump formula at every positive total.
As $P\ge2$, values and first derivatives match
across each facet. Indeed the kernel itself is continuous, since
each proper cut has a crossing edge, so equality in its cut test
has measure zero in the radii. The first derivatives also match at
intersections, by joining adjacent chambers in a small ball
about the point. The Hessians on the finitely many pieces are
locally bounded, so integrating along generic segments and taking
limits gives locally Lipschitz first derivatives.
\end{proof}

\subsection{Return to stable graphs}
For the degrees in Section~\ref{sec:formula}, a cut with labels
$I$ gives $d(C)=h-t(I)$ with
$h=\sum_{v\in C}(2g_v-2+n_v)$. Stability gives $1\le h<K$.
In the degree-$2d$ part of \eqref{eq:answer} a monomial
$X^\alpha$ uses $|E|+|\alpha|$ units of complex codimension
after gluing. Its coefficient has degree $2(|E|+|\alpha|)$ in
the vertex degrees. The remaining power of $\delta$ thus gives
total angle degree at most $2d$. This proves the polynomiality
and regularity assertions of Theorem~\ref{thm:graph} conditional
only on \eqref{eq:answer}.

For a generic facet of $t(I)=h$, sum \eqref{eq:kerneljump} in
\eqref{eq:answer} over all connected sets $C$ inducing that wall.
The proof of Proposition~\ref{prop:cutwall} justifies this sum
when several degree walls coincide in angle space. For the
absolute density apply the signs in \eqref{eq:sign} to the two
polynomials before subtraction.
An independent evaluation by chains of cuts is described in
Appendix~\ref{app:checks}.

\begin{example}[A cut with two complementary components]\label{ex:path}
Take a path of three vertices of degrees $a,b,c$ in this order,
and keep $V=a+b+c>0$ fixed. For the constant coefficient $F$
of the kernel put $x=\max(0,-a,a-V)$, $y=\max(0,-c,c-V)$
and $z=\max(0,-b-x-y)$. In the two radius variables $s,t$, the
one-edge constraints are separately feasible for $s\ge x$ and
$t\ge y$. Together they require in addition $s+t\ge-b$.
Thus the alternating sum integrates the rectangle
$[0,x]\times[0,y]$ minus a right triangle of leg length $z$
based at $(x,y)$, with density $st$. This gives
\[
 F=\frac{x^2y^2}4-\frac{xyz^2}2-\frac{(x+y)z^3}6-\frac{z^4}{24}.
\]
On each open chamber Lemma~\ref{lem:delete} gives
\begin{align*}
 \partial_a^2 F &=
 \tfrac12 y^2-\tfrac12{\bf1}_{0<a<V}\max(0,-b,-c)^2,\\
 \partial_c^2\partial_a^2 F &=
 1-{\bf1}_{0<a<V}-{\bf1}_{0<c<V}+{\bf1}_{a,b,c>0}.
\end{align*}
For instance, deleting the first edge leaves an isolated
vertex of degree $a$ and an edge of total degree $V-a$.
Deleting both edges requires all three degrees to be nonnegative.
The mixed derivative differentiates along both edges of the middle cut.
\end{example}

\section{Approximating the transfer cost by boundary divisors}\label{sec:bridge}
To prove the graph formula we will construct boundary divisors
$Z_a$ on smooth projective modifications $f_a:Y_a\to\Bbar$, for
integers $a\ge1$. We suppress pullbacks of base classes.
The precise link that we shall need is
\begin{equation}\label{eq:targetbridge}
 \int_B U_j(t)\eta
  =\frac{1}{j!}\int_{Y_a}(\delta+[Z_a])^j f_a^*[\eta]+O_\eta(1/a)
\end{equation}
for smooth closed tests. This approximation concerns ordinary
intersections. Its denominator $a$ is independent of the order
$k$ in Theorem~\ref{thm:comparison}. It separates the graph
calculation from the analysis of currents.

The closed convex set with indicator $H_E$ is determined by its
lower support function. For node lengths $\ell_e\ge0$ this function
is
\[
 \obs(\ell)=\min_{d+D_\Gamma b\ge0}\tfrac12\sum_e\ell_e b_e^2 .
\]
By the cut test this is a minimum over bounded
flows. It is concave, homogeneous and Lipschitz, and zero lengths
give contraction. Its dual for positive lengths is
\begin{equation}\label{eq:dual}
 \obs(\ell)=\max_{z\ge0}\left(-d\cdot z-
            \tfrac12\sum_{e=vw}(z_v-z_w)^2/\ell_e\right).
\end{equation}
Use the multipliers $-z$ and strict feasibility by equal
redistribution. The optimal slopes equal the flows up to sign.
Since $\min z=0$ one has $\max z_v=O(\sum\ell_e)$.

At the two parallel edges of Example~\ref{ex:parallel} the answer
is $b^2\ell_1\ell_2/(2(\ell_1+\ell_2))$, with value zero by
contraction when both lengths vanish. Even here no finite
subdivision makes the cost linear. We approximate the convex
set of capacities by rounding each coordinate upwards.

\subsection{Rounding capacities}
Let $P=\{x\ge0:H_E(x)=1\}$. This set is upward closed and convex
by convexity of the square. It is closed since feasible flows
may be chosen in a fixed bounded box. For $a\ge1$ integral and
node coordinates $x_ey_e=s_e$, put
\begin{equation}\label{eq:mesh}
 \mathcal A_a=\big(s^\nu:\nu\in\ZZ_{\ge0}^E,\ \nu/a\in P\big).
\end{equation}
The cut test caps each exponent at $\lceil aB_d^2/2\rceil$.
Moreover the inequalities involving only the retained edges are
exactly those of the contracted graph. Each point of its mesh
lifts by assigning the cap to the omitted edges. Projection
therefore commutes with passing to the mesh. This proves
compatibility with smoothing. Units, permutations of nodes and
changes of orientation preserve the ideals, so they glue on
the stack.

Let $P_a$ be the Newton polyhedron of $\mathcal A_a$ divided by
$a$, and $F_a(\ell)=\min_{x\in P_a}\ell\cdot x$. For every $x\in P$
the vector $\lceil ax\rceil/a$ belongs to $P_a$. Consequently
\begin{equation}\label{eq:approx}
 P+a^{-1}\mathbf{1}\subseteq P_a\subseteq P,\qquad
 0\le F_a(\ell)-\obs(\ell)\le a^{-1}\sum_e\ell_e .
\end{equation}
The normalized blowup of $\mathcal A_a$ carries its ideal divisor
divided by $a$. Denote this rational Cartier divisor and its
pullbacks by $Z_a$. For intersections take any smooth projective
principalization unchanged over $B$ \cite{BM}. It factors through
the normalized blowup. Let $H$ be a smooth K\"ahler form on $\Bbar$.
There is a weight $\lambda_a$ on $B$ such that
\begin{equation}\label{eq:meshmetric}
 \lambda_a=-F_a(l)+O_a(1),\qquad
 \dc\lambda_a\ \text{extends smoothly in class }-[Z_a],
 \qquad \dc\lambda_a\ge-C_0 H .
\end{equation}
Here $l_e=-\log|s_e|^2$ and $C_0$ is uniform. For the construction
use $a^{-1}$ times the logarithm of the sum of squared moduli
of the minimal monomial generators in each chart.
On overlaps the weights differ by a bounded constant independent
of $a$. Common node coordinates differ by bounded units, the other
coordinates stay away from zero locally on the overlap, and the
number of bounded exponent vectors is polynomial in $a$. Use relatively
compact subcharts in a finite cover. The contraction argument
applies in both directions on their overlapping closures.

For later use let $b_j$ be local plurisubharmonic weights with
overlap differences bounded by $B_0$. Choose smooth square cutoffs
$0\le\chi_j\le1$ equal to one on a smaller cover. For a positive
integer $M$ (here $a$) put
\begin{equation}\label{eq:glue}
 b=M^{-1}\log\sum_j\chi_j^M e^{Mb_j}.
\end{equation}
The Hessian dominates the weighted mean of the Hessians of
$b_j+\log\chi_j$. Where $\chi_j>0$ we have
$\chi_j\dc\log\chi_j\ge-CH$ and its normalized weight is at most
$\min(1,\chi_j^M e^{MB_0})\le e^{B_0}\chi_j$. This gives the uniform
lower bound, also at cutoff zeros by continuity. Sum over chart
groups for invariance. After principalization a common local squared equation
factors from the sum and the remaining sum is smooth and strictly
positive. Poincar\'e--Lelong gives the asserted class.

\smallskip\noindent\emph{Other concave functions of lengths.}
We record the precise scope of this construction for
Section~\ref{sec:jointfirst}. Suppose $P_\Gamma(\ell)$ is
nonnegative, nondecreasing, concave, homogeneous of degree one
and $L$-Lipschitz in the $\ell^1$ norm on each closed length
orthant. Assume invariance under labelled graph isomorphisms
and compatibility with contraction of zero lengths. Then
\eqref{eq:approx} in its support-function form and
\eqref{eq:meshmetric} hold with $\obs$ replaced by $P_\Gamma$,
with a common curvature bound for bounded $L$ at fixed $(g,n)$.

Indeed take the upper set
\[
 C_P=\{x\ge0:x\cdot\ell\ge P_\Gamma(\ell)
                         \text{ for all }\ell\ge0\}.
\]
At positive lengths a supporting supergradient belongs to
$[0,L]^E$ and gives equality by homogeneity. Compactness gives
equality also on the boundary. Projecting onto the retained
edges gives the upper set of the contraction. One inclusion
uses zero lengths on the omitted edges, and the reverse follows
by lifting with every omitted coordinate equal to $L$.
This argument also caps the integer exponents at $\lceil aL\rceil$.
Use $C_P$ in \eqref{eq:mesh} and denote the ideal divisor
divided by $a$ by $Z_a(P)$. Rounding a supporting vector
upwards gives at each prime over the boundary
\begin{equation*}\tag{4.6a}\label{eq:universalmesh}
 0\le\operatorname{ord} Z_a(P)-P_\Gamma(\ell)\le L_*/a,
 \qquad \ell_e=\operatorname{ord}(s_e),\quad L_*=\sum_e\ell_e .
\end{equation*}
On a relatively compact overlap each projected monomial is
divisible by a minimal generator of the other chart, up to
units. The units and the coordinates bounded away from zero
cost at most $\exp(O(a))$ in each direction. There are at
most $(aL+2)^{|E|}$ minimal generators. The logarithms of the
sums divided by $a$ thus differ by $O(1)$, as required in
\eqref{eq:glue}. In particular $C[H]-[Z_a(P)]$ has a smooth
semipositive representative on a principalization, for uniform $C$.

\section{From monomial ideals to capacities}\label{sec:newton}
We compute $(f_a)_*\exp([Z_a])$ degree by degree. The projection
formula then gives the intersections in \eqref{eq:targetbridge}.
The key step is to isolate, on each node chart, the terms that
involve every smoothing parameter. This removes contributions
already assigned to contractions of the graph.

\subsection{A face integral for the pushforward}
On a labelled chart use the normal fan of $N=P_a$ and write $f$
for the toric map of the normalized blowup \cite{KKMS}. Write $X_e$
for the equivariant first Chern classes of the smoothing lines.
A face $F$ of dimension $d$ corresponds to an orbit closure $V_F$
of the same dimension. With lattice measure on the affine span,
\begin{equation}\label{eq:laplace}
 f_*(e^{[Z_a]}\cap[V_F])=(-1)^d\Big(\prod_{e\in E}X_e\Big)
                       \int_F e^{x\cdot X}\,\dif x .
\end{equation}
Compare Laurent expansions along $X=s\xi$ for generic $\xi_e<0$
as $s\downarrow0$. At a vertex $x$ the divisor class restricts to
$x\cdot X$ and the fixed point pushes to the origin of class $\prod_e X_e$.

For $d>0$ choose a nonzero integral vector $w$ parallel to $F$.
The character $w$ on $V_F$ has equivariant divisor
\[
 (w\cdot X)\cap[V_F]=
 \sum_{G\text{ facet of }F}\langle w,n_{F,G}\rangle[V_G].
\]
Indeed the star of the normal cone to $F$ uses the quotient lattice
by the saturated span of that cone. Its primitive rays are the
primitive inward normals $n_{F,G}$ in the dual of the tangent
lattice of $F$ \cite{FultonT}. By projection this gives a recursion
for the left side after multiplication by $w\cdot X$. For each
facet the tangent lattice of $F$ splits as the tangent lattice
of $G$ plus the span over $\ZZ$ of a vector pairing to one with
$n_{F,G}$. Thus integration by parts along $w$ with lattice measure
gives the same recursion on the right, with no length factor.
The inward normal accounts for the sign and exponential decay
removes the term at infinity. Divide by $w\cdot X$ to conclude.

On a smooth subdivision an orbit closure maps birationally to the
corresponding $V_F$ if dimensions agree and pushes to zero otherwise.
The formula then follows by projection since $Z_a$ pulls back.

Apply the formula to the zero cone. Let $H_{a,S}$ indicate the
projection of $N$ to $S\subseteq E$, corresponding to contraction
outside $S$. Put $A_S=\sum_{T\subseteq S}(-1)^{|T|}H_{a,T}$,
with projection of arguments understood. Pairing terms at any
coordinate above the generator bound gives compact support in $S$.
Insert $H_{a,E}=\sum_S(-1)^{|S|}A_S$ and integrate omitted variables
using $\int_0^\infty(-X_e)e^{xX_e}\dif x=1$. Each resulting term
is analytic with monomials of support exactly $S$. The part
involving every variable is therefore
\begin{equation}\label{eq:mobius}
 \left(\prod_{e\in E}X_e\right)
 \underbrace{\int_{\mathbb R_+^E}e^{x\cdot X}
          \sum_{S\subseteq E}(-1)^{|S|}H_{a,S}(x)\dif x}_{K_{\Gamma,a}(X)} .
\end{equation}

\subsection{Gluing and symmetry factors}
By contraction compatibility the monomial ideal descends to the
Artin fan. Both blowup and normalization commute with smooth
base change to $\Bbar$, and flat pullback commutes with proper
pushforward. The principalization $Y_a$ maps properly and
birationally to the normalized blowup over $\Bbar$. Since $Z_a$
pulls back, the projection formula identifies the two pushforwards
to $\Bbar$. It thus suffices to apply
\eqref{eq:laplace} with $F=N$ on each labelled Artin cone, since
restriction to these cones is injective on the rational Chow ring
of the fan \cite[Lemma 55]{Log}.

The part with support $S$ is $\prod_{e\in S}X_e$ times the kernel
of the contraction outside $S$. By \cite[Lemma 54 and Proposition
57]{Log}, this product supplies the stratum class, with distinct
branches counted separately. Further powers restrict to powers of
$-\psi_{e'}-\psi_{e''}$ on the gluing source. Thus
\[
 (f_a)_*\exp([Z_a])=
 \sum_\Gamma\frac{1}{|\operatorname{Aut}\Gamma|}
            \zeta_{\Gamma*} K_{\Gamma,a}(X).
\]

A loop gives zero by cancellation in \eqref{eq:mobius}. With no
legs, all vertex degrees are positive and only the edgeless graph
contributes. Otherwise an automorphism fixing each edge fixes the
vertex of a labelled leg, hence every vertex by connectedness and
every flag in the absence of loops. For fixed retained edges the
isomorphisms from the contracted graph to $\Gamma$, if any,
form a torsor under $\Aut\Gamma$. The averaging in
\cite[Proposition 57]{Log} thus counts each retained set once.

\subsection{Taking the limit}
For $r=|S|>0$ let $P_S$ and $P_{a,S}$ be the projections of
$P$ and $P_a$ onto the coordinates in $S$.
In a common box of side $L\ge1$ as in \eqref{eq:mobius},
\eqref{eq:approx} gives
\[
 (P_S\cap[0,L-1/a]^S)+a^{-1}\mathbf1
 \subseteq P_{a,S}\cap[0,L]^S\subseteq P_S\cap[0,L]^S .
\]
The discrepancy has $r$-dimensional volume at most
$L^r-(L-1/a)^r\le rL^{r-1}/a$. The other coordinates contribute
a factor $L^{|E|-r}$ in the full box. The empty projection is
exact. Integrating bounded monomials gives
$K_{\Gamma,a}=K_\Gamma+O(1/a)$ coefficientwise.
Multiplying by $e^\delta$ and using \eqref{eq:targetbridge} gives
\eqref{eq:answer} once the comparison of intersections is proved.

\section{Horizontal curvature and lifts}\label{sec:geometry}
We first work over the moduli space of smooth curves. The two
metrics lead to variational formulas with the same positive term.
The flat minimization allows point sources at the moving zeros.
Approximating a hyperbolic trial by such lifts gives a one-sided
estimate. Section~\ref{sec:entropy} recovers equality in the mean.

Write $\dif\mu=\rho\,\dA$ for hyperbolic area divided by $2\pi V$
on a smooth fiber. On $L=K_\pi+\sum_i(1-t_i)x_i$ use the
hyperbolic weight $\phi=\log(2\pi V\rho)$, subtracting
$(t_i-1)\log|z|^2$ in the marked frame. Its curvature $\vartheta$
restricts to $V\mu$. Our intermediate target is
\[
 \Omega=\tfrac12\pi_*(\vartheta^2).
\]
For a smooth background of curvature $\theta_0$ and weight difference
$w$ this means, by the Deligne metric formula \cite{Del},
\begin{equation}\label{eq:deligne}
 \Omega=\tfrac12\pi_*\theta_0^2+
        \tfrac12\dc\pi_*\big(w(\vartheta+\theta_0)\big).
\end{equation}
Only vertical measures enter the change of weight. We first prove
\eqref{eq:main} with target $\Omega^d/d!$.
\subsection{Control at a moving cone point}\label{sec:conereg}
We use conical uniformization \cite{Tro,Mon} and the regularity
argument of \cite[Theorem 2.3]{ST}. For positive angles, after
extracting the prescribed powers in fixed marked disks the log density
depends smoothly on the base and real analytically on the angles
in $W^{2,p}$, locally for $p>1$ with $p(t_i-1)>-1$.
Indeed the powers are analytic in $L^p$ with a small margin in $p$.
The linearization is a Laplacian minus an a.e.\ positive $L^p$
potential, invertible by compact embedding and the energy identity.
The implicit function theorem applies also when an angle exceeds
one turn. Differentiating the implicit equation in the base
variables gives the same analytic dependence on the angles for
each base derivative, by induction with the same invertible
linearization. Off the marks use interior regularity.

Write $\mu_k,w_k$ for the data at $t_i^{(k)}=m_i/k$ with smoothly
convergent backgrounds, and $V_k=N/k$. On relatively compact smooth
families, in a marked disk put $l=\log(R/|z|)$ and $a=t_i^{(k)}$.
For fixed $0<A<B'$ the two model densities
\[
 \frac{a^2}{|z|^2\sinh^2(a(l+B'))},\qquad
 \frac{a^2}{|z|^2\sinh^2(a(l+A))}
\]
bound the hyperbolic density from below and above if $B'$ is large
and $A$ small. On the rim use a fixed admissible list with all
angles larger for the lower bound, and Schwarz comparison on disks
for the upper bound. Apply the maximum principle to bounded log
ratios in the disk. Since $a\ge1/k$, this gives
\begin{equation}\label{eq:tail}
 |w_k|\le C+2\log(1+\min(l,k)),\qquad
 \dif\mu_k\le C(1+l)^{-2}e^{-c l/k}\dif l\,\dif\theta .
\end{equation}
For arbitrary positive approximations $t'\to t$, the same bounds
hold with $k$ replaced by $1/\min(\{1\}\cup\{t'_i\}_i)$.
The limiting barriers at a cusp are both asymptotic to
$|z|^{-2}l^{-2}$. Uniqueness and elliptic compactness give smooth
convergence off the marks, total variation convergence of $\mu_k$
and convergence in \eqref{eq:deligne}.

This smooth convergence off the marks includes base derivatives.
In a trivialization fixing the marked disks, choose a smooth family
of background metrics, Euclidean on those disks. Write $q$ for
the hyperbolic area density relative to the background area
$\dif A_0$. For each positive-angle approximation a real base
derivative $h$ of $\log q$ of any positive order belongs to
$W^{2,p_k}\subset W^{1,2}\cap C^0$ for some $p_k>1$. The prescribed
logarithmic terms are independent of the base, so differentiation
introduces no point masses. Inductively on the order we have on
the whole fiber
\[
 (\Delta_0-2q)h=F,\qquad |F|\le Cq .
\]
On the disks $F/q$ is a polynomial in lower derivatives. Elsewhere
the extra terms from varying the background are controlled by
interior estimates for the lower derivatives and a uniform positive
lower bound for $q$. For $\epsilon=\pm1$ test the weak equation
with $v=(\epsilon h-C/2)_+$ to get
\[
 \int (|\nabla_0 v|^2+2qv^2)\,\dif A_0
 =-\int(\epsilon F+Cq)v\,\dif A_0\le0 .
\]
Thus $|h|\le C/2$ uniformly, even if $p_k$ tends to one. Interior
estimates on the fiber and the bounds one base derivative higher
give local compactness off the marks. Distributional differentiation
of the converging log densities identifies every limit there.
The integrable majorant in \eqref{eq:tail}, also after multiplication
by $1+\log(1+l)$, then permits base differentiation in
\eqref{eq:deligne} at cusp data. At a cusp $w$ is
$-2\log l+O(1/l)$ up to a smooth term. On unit cylindrical strips
the equation and the oscillation bound give gradient $O(1/l)$.
In particular its Dirichlet energy is finite.

\subsection{The hyperbolic lift and its cost}
For a matrix $G$ write $\ff(G)=\ii\sum G_{a\bar b}
\dif s_a\wedge\dif\bar s_b$. Define $G$ by
$\Omega=V\ff(G)/(2\pi)$. Along a base disk choose a smooth lift
$X=\partial_s+\xi\partial_z$ equal to $\partial_s$ in the marked
coordinates, and put
\[
 b=\xi_{\bar z},\qquad a_\rho=\partial_z\log\rho,\qquad
 A_b=\partial_z b+a_\rho b,\qquad c_0=\pi V .
\]
We suppress $\dif\bar z$ in $(0,1)$-forms. Their squared norm is
integrated against $\dA$. The coefficient $b$ represents the
Kodaira--Spencer class $v$ of $\partial_s$. We may prescribe any
smooth representative vanishing near the marks. Its difference
from $b$ is $\bar\partial u$ for a smooth vertical field vanishing
at the marks. Add $u$ to the lift and absorb its holomorphic germ
there by the coordinate change $z'=z-(s-s_0)u(z)$.

\begin{lemma}[Hyperbolic variation]\label{lem:lift}
For $J_t(f)=\int |f|^2\dif\mu+
c_0^{-1}\int|\bar\partial f-A_b|^2\dA$ one has
\begin{equation}\label{eq:trial}
 G(v,v)=\int |b|^2\dif\mu-\inf_f J_t(f)
\end{equation}
where $f$ ranges over smooth functions supported off the marks.
The infimum is attained in the energy completion by the
bounded logarithmic variation $f=X\phi+\partial_z\xi$, also
in the presence of cusps.
\end{lemma}
\begin{proof}
First take positive angles. Write $H=(\phi_{a\bar b})$ in coordinates
$(s,z)$ off the marks, so $H_{z\bar z}=c_0\rho$.
Differentiating the constant area gives $\int f\dif\mu=0$.
Differentiating once more along $\bar X$ and using
\[
 \bar X f=H(X,\bar X)+(\partial_z+a_\rho)(\bar X\xi)-|b|^2,
 \qquad H(X,\partial_{\bar z})=\bar\partial f-A_b
\]
gives $\int H(X,\bar X)\dif\mu=\int(|b|^2-|f|^2)\dif\mu$.
The divergence integrates to zero since $\xi=0$ near the marks.
Expanding $\det H=c_0\rho H(X,\bar X)-|\bar\partial f-A_b|^2$
in $\Omega_{s\bar s}/\ii=(2\pi^2)^{-1}\int\det H\,\dA$
gives $G(v,v)=\int |b|^2\dif\mu-J_t(f)$ for this variation.
This integral agrees with \eqref{eq:deligne} by smoothing the
regular parts of the weights in the marked charts. The vertical
second derivatives converge in $L^p$, the mixed ones in $L^2$,
and the two base derivatives uniformly, by the regularity above.

Differentiation gives
$\partial_z(\bar\partial f-A_b)=c_0\rho f$. Integration by parts
therefore cancels the cross term in $J_t(f+h)$ for compactly
supported variations $h$ off the marks. The bounded function
$f$ has finite energy and belongs to the completion, since
logarithmic cutoffs at finitely many points have arbitrarily
small Dirichlet energy. This proves minimality.

For cusp data take positive $t'\to t$. By the base derivative
estimates the variations $f'$ are uniformly bounded and converge
smoothly off the marks to $f$. Fatou's lemma and
$J_{t'}(f')\le J_{t'}(0)$ give finite energy for $f$, so the same
cutoffs apply. Optimality passes to the limit first for tests
off the marks and then by density. Finally, testing optimality
against the minimizer gives
\[
 J_t(f)=-c_0^{-1}\int(\bar\partial f-A_b)\overline{A_b}\,\dA .
\]
The analogous right side for $t'$ converges on the fixed compact
support of $b$. This proves \eqref{eq:trial} by continuity of $G$.
\end{proof}

\subsection{The flat lift and its point sources}
Let $Y_1,\ldots,Y_N$ be the extra zeros of an ordinary section $q$,
$Z_q=\sum_jY_j$, $\dif\nu_q=|q|^{2/k}/\int |q|^{2/k}=\rho_q\,\dA$
and $a_q=\partial_z\log\rho_q$. For an affine vertical variation
$\dot q$ the Hermitian Hessian of $k\log\int |q|^{2/k}$ is
\begin{equation}\label{eq:variance}
 k^{-1}\operatorname{Var}_{\nu_q}(\dot q/q).
\end{equation}
Indeed the mixed derivative of $|z|^{2/k}$ has locally integrable
density $k^{-2}|z|^{2/k-2}$ and no atom at zero. This proves the
formula by translation at a moving zero. It is strictly positive
modulo scaling. On the projective fiber the area weight is
continuous and plurisubharmonic across the exceptional analytic
locus by removability. Thus $\alpha_k^m$ has mass one and gives
full mass to ordinary sections by Bedford--Taylor theory \cite{BT}.
Denote its expectation by $\EE_k$.

Define $G_q$ by $\alpha_{k,q}^{\rm hor}=-k\ff(G_q)/(2\pi)$. Taking full vertical
degree uses the $m$ vertical factors and the horizontal block
for the remaining $d$ factors. Thus
\begin{equation}\label{eq:split}
 T_{k,d}=\EE_k R_{k,d}
       =\binom{m+d}{d}(2\pi k)^{-d}\EE_k[\ff(G_q)^d].
\end{equation}

\begin{lemma}[Flat variation]\label{lem:finite}
For a smooth Beltrami representative $b$ vanishing near the marks,
\begin{align}
 G_q(v,v)&=\int|b|^2\dif\nu_q-\min_{F,u_j}\int|F|^2\dif\nu_q ,
                       \label{eq:finitevar}\\
 \bar\partial F&=\partial_z b+a_q b+
               \frac{\pi}{k}\sum_j u_j\delta_{Y_j} .\label{eq:source}
\end{align}
The constraint holds distributionally on the whole curve, with
coordinate delta relative to $\dA$ and $u_j$ tangent vectors.
In particular $F$ is holomorphic near the marks and
$G_q(v,v)\le\|v\|_{\rm Teich}^2$.
\end{lemma}
\begin{proof}
On the canonical cyclic cover write $\lambda^k=q$ after pullback.
The root is holomorphic since all orders exceed $-k$, and a simple
zero ensures connectedness. The absolute periods are holomorphic
and area is their Hermitian
intersection norm divided by $k$ \cite[\S2 and (1)]{CMZ}.
In the chosen trivialization the root varies by
$\lambda(F\,dz+b\,d\bar z)$, writing $\lambda$ locally for its
coefficient. Let $\dot Y_j$ denote the velocity of the zero
relative to this trivialization. In a local holomorphic chart
it equals $Y'_j-\xi(Y_j)$, where $Y'_j$ is the coordinate
velocity of the zero and $\xi$ that of the trivialization.
Off the zeros, closedness gives $\bar\partial F=\partial_z b+a_q b$.
Since $F=-\dot Y_j/(k(z-Y_j))+O(1)$ and
$\partial_{\bar z}(1/z)=\pi\delta_0$, the source at $Y_j$ is
$\pi u_j\delta_{Y_j}/k$ with $u_j=-\dot Y_j$, as in
\eqref{eq:source}. Conversely,
subtract one lift, available by local freeness. The difference
is meromorphic with at most these simple poles, so multiplying
by $kq$ gives an allowed vertical variation. Solvability requires
exactly the $g$ pairings with holomorphic one-forms to vanish.

For the period pairing one can fix the moving branch points by
a vector field $\xi'$ supported off the marks with
$\xi'(Y_j)=-u_j$ and $\bar\partial\xi'=-b$ near them.
This adds $\dif(\lambda\xi')$ and cancels the poles.
To justify Stokes' theorem, put $z-Y_j=w^k$ and write the
coefficient of $dz$ in the root as $w h(w^k)$, with $h$ a
holomorphic unit. On the cover the root one-form is
$kw^k h(w^k)\dif w$, so the pole of $F$ gives a bounded term
in the pulled-back variation. The primitive
$w h(w^k)\xi'(Y_j+w^k)$ is smooth and vanishes at $w=0$.
Each boundary integral in the change of pairing on $|w|=r$
therefore has size $O(r^2)$, since it pairs this primitive or
its conjugate with a bounded one-form.
The normalized intersection norm of the derivative is therefore
$\int(|F|^2-|b|^2)\dif\nu_q$. Orthogonal projection off the period
line minimizes in the additive constant of $F$. Projection off
the positive vertical space then minimizes over all remaining
lifts. This proves \eqref{eq:finitevar}. For the upper bound take the infimum of $\|b\|_\infty$.
Truncation and smoothing suffice since fixed compactly supported
representatives correct the finitely many cotangent pairings
at arbitrarily small cost.
\end{proof}

In particular $\alpha_k/k$ is locally bounded below by a smooth
negative base form. The same holds across the exceptional set
by continuity and removability after adding a base potential.
All products below use continuous local potentials after such
shifts. They charge no proper analytic subsets \cite{BT}.

\subsection{The signature on the cyclic cover}
One calculation gives the one-turn bound, the determinant sign
and the rank loss at integral angles. Put
\[
 p_i=\lfloor(m_i-1)/k\rfloor,\quad P=\sum_i p_i,\qquad
 b_*=\#\{i:k\mid m_i\}.
\]
\begin{lemma}[Horizontal index bounds]\label{lem:hodge}
For sufficiently large $k$ on the ordinary stratum, $G_q$ has
at most $D-P-b_*$ positive and at most $P$ negative eigenvalues.
In particular, if $1\le m_i\le k$ for all $i$, then
$0\le G_q(v,v)\le\|v\|_{\rm Teich}^2$.
\end{lemma}
\begin{proof}
Write $\varpi:\widehat C\to C$ for the normalized cyclic cover
and $\chi$ for the character of $\lambda$, with
$\lambda^k=\varpi^*q$. We have
\begin{equation}\label{eq:eigenspace}
 \begin{aligned}
 H^{1,0}(\widehat C)_\chi
 &=\lambda\,\varpi^*H^0(C,\cO(Z_q+\textstyle\sum_i p_i x_i)),\\
 H^{1,0}(\widehat C)_{\chi^{-1}}
 &=\lambda^{-1}\varpi^*H^0\big(C,K_C^2
                (\textstyle\sum_i(1-\lfloor m_i/k\rfloor)x_i)\big).
 \end{aligned}
\end{equation}
For the first identity divide an eigenform by $\lambda$ to
obtain an invariant meromorphic function. For the second multiply
by $\lambda$ to obtain the pullback of a quadratic differential.
At $x_i$ write $g_i=\gcd(k,m_i)$ and $e_i=k/g_i$. Upstairs the
order of $\lambda$ is $m_i/g_i-1$. A pole of the function
of order $p$ is allowed exactly when $e_ip\le m_i/g_i-1$.
A quadratic differential of order $j$ must satisfy
$e_i j+2(e_i-1)\ge m_i/g_i-1$, or $j\ge\lfloor m_i/k\rfloor-1$.
At a free zero the index and the order of $\lambda$ are both $k$,
allowing a simple pole of the function and no pole of the quadratic
differential. This proves both identities for $k\ge2$.

Their dimensions are $r+P$ and $D-P-b_*$ by Riemann--Roch.
The first bundle downstairs has degree $N+P$, and the degree
of the second exceeds $2g-2$ by $K-\sum_i\lfloor m_i/k\rfloor
\ge N/k>0$. Complex conjugation identifies the second space
antilinearly with $H^{0,1}_\chi$. With the curve fixed, varying
$q$ gives the period derivatives
$\lambda\,\varpi^*(\dot q/(kq))$, as is seen by differentiating
periods on cycles avoiding the branch locus. Division by $q$
identifies these directions, including scaling, with the
$r$-dimensional space $H^0(C,\cO(Z_q))$ in the first line.
They are positive for the intersection form. Their orthogonal
complement thus has indices $(P,D-P-b_*)$. Pullback with the
minus sign in $\alpha_{k,q}^{\rm hor}=-k\ff(G_q)/(2\pi)$ proves the claim, using
Lemma~\ref{lem:finite} for the upper bound.
\end{proof}

The actual orders matter even when $m_i/k$ tends to one.
With the other orders fixed, raising $m_i$ from $k$ to $k+1$
lowers $r$ by one and raises $P$ by one. The positive index $r+P$
of the full eigenspace is unchanged. The extra positive direction
occurs in the orthogonal complement of the vertical period
derivatives, with scaling included among the vertical directions.

\section{Concentration on the smooth locus}\label{sec:entropy}
We use the probability measure $\alpha_k^m$ in two ways. Its
entropy bound describes the locations of the poles of admissible
lifts. The same bound identifies the average horizontal curvature.
These facts force concentration once the hyperbolic lift can be
approximated by admissible ones.
\subsection{Entropy and the distribution of the zeros}
Let $h_k$ be the hyperbolic metric on $L_k$ at the angles $m_i/k$,
so $c_1(h_k)|_C=N\mu_k$. On each fiber put
\[
 u_q=k^{-1}\log |q|_{h_k}^2,\qquad
 a=k\log\int e^{u_q}\dif\mu_k,\qquad b=k\int u_q\dif\mu_k .
\]
Here $b$ denotes a potential. We have $\dc a=\alpha_k$ since
$\int e^{u_q}\dif\mu_k=(2\pi V_k)^{-1}\int|q|^{2/k}$.
The difference $(a-b)/k$ is the relative entropy of $\mu_k$
with respect to $\nu_q$. The vertical curvature of $b$ samples
points independently.

\begin{lemma}[Concentration of the two measures]\label{lem:entropy}
On relatively compact smooth families,
$\EE_k(a-b)/k=O(\log(2k)/k)$, improving to $O(1/k)$ for
strictly positive target angles. In probability on each fiber,
$\nu_q\to\mu$ in total variation and $Z_q/N\to\mu$ weakly.
\end{lemma}
\begin{proof}
For two fiber weights $a,b$ of positive curvature their change
of energy is
\[
 \mathcal E(a,b)=\sum_{j=0}^m
 \int_{\PP E_k(C)}(a-b)(\dc a)^j(\dc b)^{m-j}.
\]
It is additive in successive changes. Integration by parts orders
the summands, giving, with $\beta=\dc b$ on the fiber,
\begin{equation}\label{eq:ordering}
 \int(a-b)\alpha_k^m\le \frac{\mathcal E(a,b)}{m+1}
                 \le\int(a-b)\beta^m.
\end{equation}
These facts hold for continuous weights by uniform approximation
using unitary averages. Continuity of $b$ follows from local
$L^s$ continuity of logarithms of moving linear factors for finite
$s$, since for each $k$ the density of $\mu_k$ belongs to some $L^p$,
$p>1$.

By Poincar\'e--Lelong, $\beta$ averages the hyperplanes $q(y)=0$
against $\mu_k$. To sample $\beta^m$, draw $m$ independent points of law $\mu_k$
and take the unique projective section vanishing at all of them.
This prescription concerns the auxiliary measure $\beta^m$.
It makes no independence assumption on the zeros under
$\alpha_k^m$. Indeed, as long as the linear system has positive
projective dimension, a point outside its finite base locus drops
the dimension by one. The next sampled point lies outside this
locus almost surely. On each intermediate
linear space the continuous potential restricts to the same
hyperplane average, ignoring finitely many base points. Induction
using $\dc(b\beta^{j-1})$ locally proves the assertion. The same
proof applies to mixed products for atomless sampling measures
whose hyperplane averages have continuous potentials.

Let $G_C$ be the symmetric Green kernel of a smooth probability
$\sigma$, with zero $\sigma$-mean and $\dc_xG_C=\delta_y-\sigma$.
Set $P_k(x)=\int G_C(x,y)\dif\mu_k(y)$ and center the kernel in both variables to obtain
\begin{equation}\label{eq:green}
 \begin{aligned}
 G_k(x,y)&=G_C(x,y)-P_k(x)-P_k(y)+\int P_k\dif\mu_k,\\
 u_q(x)-b/k&=k^{-1}\sum_{j=1}^N G_k(x,Y_j).
 \end{aligned}
\end{equation}
The second identity follows by curvature and zero mean.
For $v_k(x)=\int G_k(x,y)^2\dif\mu_k(y)$ we have
\[
 \|P_k\|_\infty=O(\log(2k)),\qquad \|v_k\|_\infty=O(k),\qquad
 \int v_k\dif\mu_k=O(\log(2k)).
\]
Near a mark factor $\max(|x|,|y|)$ out of $|x-y|$. The remaining
logarithm has bounded angular second moment uniformly in the ratio
of radii, by comparison with $C+|\log|\theta||$ on $[-\pi,\pi]$.
Use the angularly uniform density majorant in \eqref{eq:tail}.
The radial singularity has size $2\min(l(x),l(y))+O(1)$.
One height has tail at most $Ce^{-cs/k}/(1+s)$ at $s\ge0$,
and the minimum of two independent heights has the squared tail
bound. Integrating $s e^{-cs/k}(1+s)^{-j}$ for $j=1,2$ gives
$O(k)$ and $O(\log(2k))$, respectively. This yields
the claimed estimates first for the uncentered kernels and then
by Jensen for $G_k$. In particular $\iint |G_C|\dif\mu_k\dif\mu_k=O(1)$.
Off the disks use local square integrability of the logarithm.
For positive target angles all bounds are $O(1)$ by exponential tails.

Under $\beta^m$ the first $m$ terms on the right of \eqref{eq:green}
are independent and centered. All terms are bounded above by
$C\log(2k)/k$. For the first $m$ use $e^s\le1+s+C's^2$ for
$s\le1$. The other $g$ terms need only the upper bound. Thus
\[
 \EE_{\beta^m}e^{u_q(x)-b/k}
 \le e^{Cg\log(2k)/k}\exp(C'mv_k(x)/k^2)
 \le 1+O((\log(2k)+v_k(x))/k).
\]
Integrate in $x$ and use Jensen for the logarithm to get
$\EE_{\beta^m}(a-b)/k=O(\log(2k)/k)$, with the logarithm
omitted for positive targets.
Apply \eqref{eq:ordering}. Put $v_q=\log(\dif\nu_q/\dif\mu_k)$ and
$J(x)=e^x-1-x$. Then $\int J(v_q)\dif\mu_k=(a-b)/k$. Since
$|x|+|e^x-1|\le C(J(x)+\sqrt{J(x)})$ by Taylor expansion at
zero and comparison at infinity, Cauchy--Schwarz gives
\[
 \EE_k\int (|v_q|+|e^{v_q}-1|)\dif\mu_k
       =O\!\left(\sqrt{\log(2k)/k}\right).
\]
This controls total variation and also the zeros.
For any smooth test $f$ constant near each mark, $|\dc f|\le C_f\mu_k$.
Poincar\'e--Lelong gives
\[
 \EE_k\left|\int f\left(\frac{Z_q}{N}-\mu_k\right)\right|
 =\frac{k}{N}\EE_k\left|\int v_q\,\dc f\right|
 =O_f\!\left(\sqrt{\log(2k)/k}\right).
\]
The logarithm drops out for strictly positive target angles.
These tests are uniformly dense in the continuous functions,
which proves the assertion since $\mu_k\to\mu$.
\end{proof}

\subsection{The first moment by restriction to a hyperplane}
\begin{proposition}[First moment]\label{prop:first}
On $B$ one has $T_{k,1}\to\Omega$ in currents. Locally
$T_{k,1}-\Omega(t^{(k)})=\dc O(\log(2k)/k)$ in the sense of
potentials, improving to $\dc O(1/k)$ for positive target angles.
Here $t^{(k)}=\wt/k$.
\end{proposition}
\begin{proof}
Work on a relatively compact smooth family chart. Write
$\lambda(A)=\det R\pi_*A$ and give $\lambda(\cO)$ and
$\omega_\pi$ fixed smooth metrics. Equip $\lambda(A)$ with the
metric $D_A$ induced by
\begin{equation}\label{eq:detpair}
 \lambda(A)^2=\lambda(\cO)^2\otimes
       \langle A,A\otimes\omega_\pi^{-1}\rangle .
\end{equation}
To see this, set $B'=\omega_\pi\otimes A^{-1}$. The determinant
description of the Deligne pairing \cite{Del} gives
$\langle A,B'\rangle\lambda(A)\lambda(B')
=\lambda(\omega_\pi)\lambda(\cO)$. Now use Serre duality
and invert the pairing.
Use $h_k$ on $L_k$. The metric change formula \eqref{eq:deligne}
and \eqref{eq:tail} give
\[
 k^{-2}c_1(\det E_k,D_{L_k})\longrightarrow\Omega .
\]
In fact $\lambda(L_k)=\det E_k$ for large $k$. The self-pairing
divided by $2k^2$ gives precisely \eqref{eq:deligne}, and the
pairing with $\omega_\pi$ has local weights $O(k)$ since
$\int |w_k|\,|c_1(\omega_\pi)|$ on each fiber is uniformly bounded.
These metric identities hold by smoothing the regular parts of
the weights as in Lemma~\ref{lem:lift}.

For a metrized $A$ of degree $d\ge2g$ with curvature $d\mu_k$
write $b_A(q)=\int\log|q|_A^2\dif\mu_k$. If $c$ is any Hermitian
log squared norm on $H^0(A)$, put
\[
 D(c)=\log\frac{\|\cdot\|_{\det c}^2}{\|\cdot\|_{D_A}^2},
 \qquad e(A)=\mathcal E(b_A,c)+D(c).
\]
This is independent of $c$. Indeed $\mathcal E(c',c)=D(c')-D(c)$,
as differentiation along a path of Hermitian matrices $h$ gives
$s=h^0(A)$ times the Fubini--Study mean of $\dot c$, namely
$\Tr(h^{-1}\dot h)$ by unitary invariance. A constant shift in the
log squared metric of $A$ also cancels by \eqref{eq:detpair}.

Apply this with a smooth norm $c$ on $E_k$. Since
$p_*((\dc c)^{m+1})$ is minus its determinant curvature, we
telescope the powers of $\dc a$ and $\dc c$ on the total space.
On each fiber we then use additivity of energy through $b=b_{L_k}$
to obtain
\begin{equation}\label{eq:hilbert}
 k^2T_{k,1}=c_1(\det E_k,D_{L_k})
            -\dc\big(\mathcal E(a,b)+e(L_k)\big).
\end{equation}
The pushforward of the mixed sum with multiplier $a-c$ is the
fiber energy by local smoothing as in Appendix~\ref{app:metric}.
This argument uses $b$ only on the fibers. By \eqref{eq:ordering} and the proof
of Lemma~\ref{lem:entropy}, $\mathcal E(a,b)=O(k\log(2k))$
locally uniformly. It remains to bound $e(L_k)$.

Give $\cO(x)$ the metric $\log\|s_x(y)\|^2=G_k(x,y)$ from
\eqref{eq:green}, of curvature $\mu_k$, and $A(-x)$ the quotient
metric. Write $\epsilon(x)$ for the log squared norm of
$\lambda(A)$ minus the corresponding quantity on
$\lambda(A(-x))\otimes A_x$ under the restriction isomorphism.
Put $B'=\omega_\pi\otimes A^{-1}$. The restriction sequence and
its Serre dual are
\[
 \begin{aligned}
 0&\longrightarrow A(-x)\longrightarrow A\longrightarrow A_x\longrightarrow0,\\
 0&\longrightarrow B'\longrightarrow B'(x)\longrightarrow B'(x)_x\longrightarrow0,
 \end{aligned}
\]
where the quotients are skyscraper sheaves paired by residue.
Taking determinants gives
\[
 \frac{\lambda(A)\lambda(B')}{\lambda(A(-x))\lambda(B'(x))}
 \simeq A_x\otimes B'(x)_x^{-1}\simeq A_x^2 .
\]
Under Serre duality this is the square of the restriction
isomorphism up to sign. By \eqref{eq:detpair} the same quotient is
\[
 \frac{\langle A(-x),B'(x)\rangle}{\langle A,B'\rangle}
 =\frac{\langle\cO(x),A\rangle}{\langle\cO(x),B'(x)\rangle}
 =\frac{\langle\cO(x),A\rangle^2}{\langle\cO(x),\omega_\pi(x)\rangle}.
\]
Indeed, inserting $\langle A,B'(x)\rangle$ gives the middle
expression, whose two factors restrict to $A_x$ and
$B'(x)_x^{-1}$. The residue map $\omega_\pi(x)_x\simeq\CC$
need not be an isometry. Write $r_x$ for the element of residue
one. In the Deligne symbol formula the integrals of $G_k(x,\cdot)$
against $c_1(A)=d\mu_k$ and $c_1(\cO(x))=\mu_k$ vanish. Thus
\[
 2\epsilon(x)=-\log\|r_x\|^2
 -\int G_k(x,y)c_1(\omega_\pi)(y).
\]
Let $R_\sigma(x)$ be the log squared norm of $r_x$ computed
with $G_C$ in place of $G_k$ and the same metric on $\omega_\pi$.
Put $\bar P_k=\int P_k\dif\mu_k$. Subtracting
$\log|z(y)-z(x)|^2$ from each kernel in \eqref{eq:green} and
taking $y\to x$ gives
\[
 \log\|r_x\|^2=R_\sigma(x)-2P_k(x)+\bar P_k,\qquad
 2\int\epsilon\,\dif\mu_k=\bar P_k-\int R_\sigma\,\dif\mu_k .
\]
The second identity uses the zero $\mu_k$-mean of $G_k$ in $x$.
Both the regular part of $G_C$ and the metric on $\omega_\pi$
are smooth, so $R_\sigma$ is uniformly bounded on the chart.
The double integral bound on $|G_C|$ now gives
$\int\epsilon\,\dif\mu_k=O(1)$, independently of $A$.

For $d>2g$ evaluation is onto at every $x$. Take $c_A$ inducing
$D_A$ and let $c_x$ denote its restriction to the kernel
$H^0(A(-x))$. There $b_A=b_{A(-x)}$ by the zero mean of $G_k$.
Split off the pure Fubini--Study term of the energy. In every
other term one factor $\dc b_A$ averages the evaluation
hyperplanes by Poincar\'e--Lelong. This gives
\[
 e(A)=\int\left(\log\|\mathrm{ev}_x\|^2-H_{s-1}
             +\mathcal E(b_{A(-x)},c_x)\right)\dif\mu_k(x),
 \qquad H_j=\sum_{\ell=1}^j1/\ell .
\]
Here the mean of $\log|z_1|^2$ on the unit sphere in dimension
$s$ is $-H_{s-1}$ by the beta integral. Restriction of the mixed
powers follows by local uniform smoothing of the continuous
potential, or by moving one $\dc$ at a time onto the test form.
The evaluation norms are continuous and positive for each fixed
bundle. Let $\widetilde a$ be the orthogonal lift of a unit
vector $a\in A_x$ and take $0\ne\xi\in\det H^0(A(-x))$.
Since $\|\widetilde a\|^2=\|\mathrm{ev}_x\|^{-2}$, we have
\[
 \|\xi\|_{\det c_x}^2\,\|\mathrm{ev}_x\|^{-2}
 =\|\xi\wedge\widetilde a\|_{D_A}^2
 =e^{\epsilon(x)}\|\xi\|_{D_{A(-x)}}^2 .
\]
Thus $D(c_x)=\log\|\mathrm{ev}_x\|^2+\epsilon(x)$.
Substituting $\mathcal E(b_{A(-x)},c_x)=e(A(-x))-D(c_x)$
cancels the evaluation terms and gives
\begin{equation}\label{eq:grammean}
 e(A)=\int\big(e(A(-x))-\epsilon(x)\big)\dif\mu_k(x)-H_{s-1}.
\end{equation}

In degree $2g$ use smooth local Poincar\'e bundles of vertical
curvature $2g\sigma$ and smooth Hilbert norms over the compact
family of Picard varieties above the closed subchart. For a unit
section its log squared norm is a bounded constant plus $2g$
Green kernels $G_C$. Indeed the constant is the $\sigma$-mean,
bounded above by the uniform supremum bound and below by the
kernel upper bound and the uniform positive lower bound on the
supremum. Integration against $\mu_k$ costs $O(\log(2k))$ by the
bound on $P_k$. Changing the metric to curvature $2g\mu_k$
has weight $2gP_k$ up to a scalar. By \eqref{eq:detpair} in fixed
degree the determinant normalization costs only $O(\log(2k))$
as well. Hence $\sup|b_A-c_A|=O(\log(2k))$ for this choice and
$e(A)=O(\log(2k))$. Since $s=d-g+1$ and the averaged error
is independent of $A$, iterating \eqref{eq:grammean} down to
degree $2g$ gives
\[
 e(L_k)=-\sum_{j=g+1}^{r-1}H_j
         -(N-2g)\int\epsilon\,\dif\mu_k+O(\log(2k)).
\]
The harmonic sum is constant on the chart and the remaining
terms are $O(k)$. Now use
\eqref{eq:hilbert} and the bound on $\mathcal E(a,b)$, which
improves to $O(k)$ for positive targets by Lemma~\ref{lem:entropy}.
The mixed pairing with $\omega_\pi$ contributes only $\dc O(1/k)$
after normalization, proving both assertions.
\end{proof}

\subsection{A trial lift and a one-sided estimate}\label{sec:horizontal}
Knowledge of the mean alone would allow persistent fluctuations
in the horizontal curvature. We exclude downward deviations by
using the free zeros to realize the cost in \eqref{eq:trial}.

\begin{proposition}[Lower bound for the horizontal form]\label{prop:lower}
On a fixed smooth curve let $q=q_k$ be ordinary sections with
$Z_q/N\to\mu$ weakly and $\nu_q\to\mu$ in total variation.
Then $\liminf G_q(v,v)\ge G(v,v)$.
\end{proposition}
\begin{proof}
For a smooth trial $f$ in \eqref{eq:trial} put $D_\rho=\partial_z+a_\rho$ and
\[
 E=\bar\partial f-A_b,\quad u=E/(c_0\rho),\quad
 B=b-\bar\partial u,\quad R=f-D_\rho u .
\]
Here $u$ is a vector field and $R$ is a function, both supported
off the marks. Since $[\bar\partial,D_\rho]u=c_0\rho u$,
we have $\bar\partial R=A_B$. Moreover
\[
 \|B\|_\mu^2-\|R\|_\mu^2=\|b\|_\mu^2-J_t(f).
\]
Indeed integration by parts gives
$\|\bar\partial u\|_\mu^2-\|D_\rho u\|_\mu^2=c_0\int\rho|u|^2\dif\mu$
and the mixed term is $-2\operatorname{Re}\int E\bar u\,\dif\mu$.

We change $B$ within its Kodaira--Spencer class to make the flat equation solvable with all
point sources zero. Write $A^q_B=\partial_zB+a_qB$. For a
holomorphic differential $\eta$ and a smooth vector field $w$
supported off the marks we have
\begin{equation}\label{eq:remainder}
 \int A^q_{B-\bar\partial w}\eta\,\dA
 =\int A^q_B\eta\,\dA+\frac{\pi}{k}\sum_j\eta(w(Y_j)).
\end{equation}
Here products inside the integrals use local coefficients.
Indeed apply $\bar\partial$ to $\partial_z w+a_qw$ and pair
with $\eta$, using $\partial_{\bar z}a_q=(\pi/k)\sum_j\delta_{Y_j}$
off the marks.

Write $\rho_k$ for the density of $\mu_k$. By \eqref{eq:green},
$a_q-a_{\rho_k}$ is the convolution of
$(Z_q-N\mu_k)/k$ with $\partial_xG_C$. Thus $a_q\to a_\rho$
locally in $L^{3/2}$ off the marks. Indeed the Cauchy kernel
depends continuously on its pole in this space, so one can
approximate this map uniformly by finite sums using a partition
of unity and apply weak convergence with bounded total variation. The first
term on the right therefore tends to zero. Choose $g$ fixed vector fields
supported in one unmarked disk whose $\mu$-pairing matrix with
a basis of holomorphic differentials is invertible. They exist
by linear independence on the disk. The empirical matrix in
\eqref{eq:remainder} converges to $c_0$ times that matrix.
A combination $w_k$ with coefficients tending to zero therefore
annihilates the left side for every $\eta$. For $g=0$ take $w_k=0$.

Put $B_k=B-\bar\partial w_k$. The equation
$\bar\partial R_k=A^q_{B_k}$ now has solutions converging to
$R$ in $W^{1,3/2}$, by the bounded inverse modulo constants and
a choice of mean. Thus $R_k\to R$ in $L^2(\sigma)$ and,
by holomorphicity, uniformly on a union $D'$ of smaller marked
disks. On the complement the submean inequality for the
normalized flat density gives $\dif\nu_q\le C_{D'}\dif\sigma$.
Hence
\[
 \|R_k-R\|_{\nu_q}^2\le
 \sup_{D'}|R_k-R|^2+C_{D'}\|R_k-R\|_{L^2(\sigma)}^2\longrightarrow0 ,
\]
with the first term omitted if there are no marks. Since $R$
is bounded, $\nu_q\to\mu$ in total variation and $B_k\to B$
smoothly, Lemma~\ref{lem:finite} gives
\[
 \liminf G_q(v,v)\ge
 \lim_k(\|B_k\|_{\nu_q}^2-\|R_k\|_{\nu_q}^2)
 =\|B\|_\mu^2-\|R\|_\mu^2 .
\]
Taking the supremum over $f$ in \eqref{eq:trial} proves the proposition.
\end{proof}

\begin{lemma}[Moment bound]\label{lem:moments}
On each relatively compact smooth family chart, for each fixed
$1\le p<\infty$ and sufficiently large $k$,
$\sup_C\EE_k\|G_q\|^p\le C_p$.
\end{lemma}
For $m_i\le k$ this is immediate from Lemma~\ref{lem:hodge}.
In general a lift requires solving a $g$-dimensional linear
system. Its Gram matrix can have a small eigenvalue only if
many zeros cluster in one small disk. Appendix~\ref{app:moments}
bounds that event by comparing the projective area measure
with weights pulled back from a lower-dimensional space.

\begin{corollary}[Local convergence]\label{cor:local}
For any smooth compactly supported base density and the conditional
fiber laws in Theorem~\ref{thm:comparison}, the products
$\prod_i R_{k_i,d_i}$ converge in every finite joint $L^p$,
$p\ge1$, to $\prod_i\big(\Omega(t^{(i)})^{d_i}/d_i!\big)$.
The products of the conditional means converge to the same limit
in $L^p_{\rm loc}(B)$ for each such $p$.
\end{corollary}
\begin{proof}
Fix a smooth local vector field $v$ and set $Y=G_q(v,v)-G(v,v)$.
For every $\epsilon>0$ we have $\Pr(Y<-\epsilon)\to0$ at each
base point by Lemma~\ref{lem:entropy} and
Proposition~\ref{prop:lower}. Indeed, otherwise one could choose
a subsequence of ordinary differentials for which both measure
convergences hold and $Y<-\epsilon$ throughout. The moment bound
gives uniform integrability. Thus for every nonnegative smooth
compactly supported density $\chi$,
$\int\chi\,\EE_kY_-\to0$, where $Y_-=\max(-Y,0)$.
Proposition~\ref{prop:first} and \eqref{eq:split} with $d=1$ give
$\int\chi\,\EE_kY\to0$, since $(m+1)/(2\pi k)\to V/(2\pi)$.
Consequently
\[
 \int\chi\,\EE_k|Y|
 =\int\chi\,\EE_kY+2\int\chi\,\EE_kY_-\longrightarrow0 .
\]
Let $\Pi_k$ be the joint measure with base density $\chi$ and
fiber probability $\alpha_k^m$.
Polarization in a local frame gives $\|G_q-G\|_{L^1(\Pi_k)}\to0$.
For $1<p<u<\infty$ and $1/p=\theta+(1-\theta)/u$ we have
\[
 \|G_q-G\|_{L^p(\Pi_k)}
 \le \|G_q-G\|_{L^1(\Pi_k)}^\theta
      \|G_q-G\|_{L^u(\Pi_k)}^{1-\theta}\longrightarrow0
\]
by Lemma~\ref{lem:moments}. Pass to the conditional product of
the fiber laws. Each of these estimates holds for the corresponding
marginal. Telescope the exterior product of $s=\sum_i d_i$ factors
and apply H\"older's inequality with exponents $ps$ for the $s$
factors. The normalization follows from
$\binom{m+d}{d}(2\pi k)^{-d}\to(V/(2\pi))^d/d!$ in each group.
The zeroth powers agree identically. Conditional expectation
contracts $L^p$ and factors over independent groups, giving the
assertion for the means by \eqref{eq:split}.
\end{proof}

\begin{corollary}[A direct global bound up to one turn]\label{cor:one-turn}
If every prescribed order is at most its level, the preceding
joint convergence holds on all of $B$ for every finite $p\ge1$
with the metric $\Lambda$ and measure $\Lambda^D$. The averaged
products converge in $L^1$ in compactification charts. This includes
standard rounding when all target angles are at most one turn.
\end{corollary}
\begin{proof}
The proof of Corollary~\ref{cor:local} in this case uses only
Lemma~\ref{lem:hodge} for the moments. Use the integrable cusp
metric $\Lambda$ constructed at the start of
Section~\ref{sec:mass}, equation~\eqref{eq:cusp}. Its construction
is independent of the two boundary estimates below. Since
$\|v\|_{\rm Teich}^2\le C\Lambda(v,v)$, Lemma~\ref{lem:hodge}
bounds the norm of $G_q$ uniformly in this metric. In particular
$0\le R_{k,d}\le C_d\Lambda^d$ in the order of strongly positive
forms, since $m/k$ stays bounded. All the products, and hence
also their limits, have bounded $\Lambda$-norm.
Now $\int_B\Lambda^D<\infty$, so exhaustion gives the assertion
for each $p$. A smooth positive background metric is bounded by
a multiple of $\Lambda$. Each coefficient times coordinate volume
on a relatively compact subchart is a pairing with a smooth
complementary form of bounded $\Lambda$-norm, giving the last claim.
\end{proof}

For these sequences Section~\ref{sec:classes} completes the
comparison without the moment estimate in Appendix~\ref{app:moments}
or the uniform estimates in Appendix~\ref{app:metric}. We still need
the following argument for arbitrary orders and for the
intersection formula \eqref{eq:targetbridge}.

\section{Boundary estimates from the support function}\label{sec:nodes}
The two occurrences of $\obs$ have different origins.
A vertical subscheme gives the dual bound \eqref{eq:dual} by
adjunction. For the Deligne weight, the optimal vertex values give
a comparison function whose error we estimate in Dirichlet energy.
\subsection{The order of the determinant ideal}\label{sec:ord}
For the algebraic estimate allow $k\ge1$, $m_i\ge0$ and
$N\ge\max(0,2g-1)$. Put $\mathcal D_k=\det R\pi_*L_k$ on
$\Bbar$. The ambient bundle $\mathcal H_k=\pi_*\logcan^k$
is locally free by duality. For $k=1$ the degree condition
forces $n>0$, so $H^0(\cO(-\sum x_i))=0$ on each fiber.
The determinant inclusion over $B$ extends to
$\mathcal D_k\to\bigwedge^r\mathcal H_k$. Write $\mathcal I_k$
for its coefficient ideal.

For a divisorial valuation $\nu$ over the boundary put
$\ell_e=\nu(s_e)$ in the node charts $xy=s_e$. Contract edges
of length zero and set $L_*=\sum_e\ell_e$. On the resulting graph let
\[
 D_v=\deg_{C_v}L_k,\qquad
 \rho_v=2g_v-2+\operatorname{val}(v),\qquad
 P=\obs(\ell;\mathbf D-\rho/2).
\]
Here $\operatorname{val}(v)$ counts node branches only, $g_v$
is the normalization genus, and the second argument of $\obs$
specifies the degree vector in \eqref{eq:dual}.

\begin{proposition}[Order of the determinant ideal]\label{prop:ideal}
Put $\nu_k=\nu(\mathcal I_k)$. Then
\[
 P-L_*/8\le\nu_k\le P+c_g L_*,
 \qquad c_0=0,\qquad c_g=(2g-1)(6g+1)/8\quad(g\ge1).
\]
In particular, uniformly for $t$ in compact subsets of $V>0$,
\[
 k^{-2}\nu_k\ge
 \obs(\ell;d(t))-C\left(k^{-1}+\|\wt/k-t\|_\infty\right)L_* .
\]
\end{proposition}
\begin{proof}
Work over the discrete valuation ring at the generic point of the
divisor on a normal modification. One may first pass to a strict
henselization to split the components and the branches. This
unramified change does not alter lengths or orders. At this
generic point we use the graph of the special fiber, contracting
any edges of length zero. With uniformizer $s$ and subscript
$0$ denoting restriction to the special fiber, we have
\[
 H^0(L_k)/sH^0(L_k)\hookrightarrow H^0(L_{k,0})
 \hookrightarrow H^0((\logcan^k)_0)=\mathcal H_k/s\mathcal H_k .
\]
The first injection follows from multiplication by $s$, the
second from the marking equations, nonzero at every generic
point of the reduced fiber. The equality follows by base change
since $H^1((\logcan^k)_0)=0$. Thus $\pi_*L_k$ has saturated
image in $\mathcal H_k$. By derived base change and Smith form
the order of the determinant map is
$\operatorname{length}R^1\pi_*L_k$, each summand
$R\xrightarrow{s^a}R$ in degrees zero and one contributing $a$.
This proves extension in codimension one, hence everywhere by
normality, and computes the order after any modification.

Resolve $xy=s^{\ell_e}$, subdividing each edge into unit edges.
The length is unchanged by rationality of the double points.
Write $G$ for the subdivision, $A$ for its positive Laplacian
and extend $\mathbf D,\rho$ by zero at inserted vertices.
For $Z=\sum y_v C_v$ on the regular model we have
$Z\cdot C_v=-(Ay)_v$. Put
\[
 \Phi(y)=-(\mathbf D-\rho/2)\cdot y-\tfrac12y^tAy,\qquad
 M_{\ZZ}=\max_{y\in\ZZ_{\ge0}^{V(G)}}\Phi(y).
\]
The real maximum is $P$ by linear interpolation on each chain.
For effective integral $Z$, filtering by components and using
adjunction gives $-\chi(Z,L_k|_Z)=\Phi(y)$, with Euler
characteristic computed by lengths. Indeed adding $C_v$ to $Z'$
contributes $L_k(-Z')|_{C_v}$ to that characteristic.
Since $H^2(L_k(-Z))=0$ over the affine base, restriction gives
\[
 \nu_k=\Phi(y)+
 \operatorname{length}\frac{H^0(L_k)}{H^0(L_k(-Z))}
       +\operatorname{length}H^1(L_k(-Z)).
\]
Thus $\nu_k\ge M_{\ZZ}$. For a real maximizer $p$ take
$y_v=\lfloor p_v+U\rfloor$ with a common uniform $U\in[0,1)$.
Each coordinate has the correct mean and each unit edge
difference takes at most two consecutive values. Its variance
is at most $1/4$, so $M_{\ZZ}\ge\EE\Phi(y)\ge P-L_*/8$.

For the last assertion evaluate $\Phi$ at $kz$, where $z$
maximizes \eqref{eq:dual} for $d(t)$ and is interpolated on
the chains. Use $D_v=kd_v(t)+O(k\|\wt/k-t\|_\infty)$ at the
original vertices and $\max z_v=O(L_*)$. The upper bound is
proved in Appendix~\ref{app:orders}.
\end{proof}

\subsection{The hyperbolic weight to bounded error}
Use $L=K_\pi+\sum(1-t_i)x_i$ on the stable family. Fix smooth
metrics on the pairings of the individual factors $K_\pi,\cO(x_i)$.
By bilinearity they induce a metric on $\tfrac12\langle L,L\rangle$
with curvature $\delta_0$ quadratic in $t$ representing
$\delta=\tfrac12\pi_*c_1(L)^2$. Write $\Omega=\delta_0+\dc\Psi$
on $B$ using the difference of the hyperbolic and smooth weights.

\begin{proposition}[Growth of the Deligne metric]\label{prop:weight}
Near a fixed nodal curve, with $l_e=-\log|s_e|^2$, one has
$\Psi=\obs(l)+O(1)$ independently of the relative rates of
degeneration. For the background and piecewise linear function
$h_0$ below, the following bound holds on the smooth fibers,
with $\vartheta$ equal to hyperbolic area divided by $2\pi$:
\[
  \mathcal D(w-h_0)+\int_C |w-h_0|\,\vartheta=O(1).
\]
The bounds are uniform for $t$ in compact subsets of the
positive-area domain, including cusp angles. Write $l_*=\sum_e l_e$.
\end{proposition}
\begin{proof}
Choose smooth background metrics on the relative dualizing sheaf
and the marking bundles independently of the angle parameters.
In disjoint node neighborhoods $xy=s_e$ cut the weights to zero in
the frame $\dif x/x=-\dif y/y$ and the canonical nonvanishing frames
of the marking bundles, respectively. Combining these weights
gives a background metric on $L$ flat near each node.
For the resulting weight difference $w$ in \eqref{eq:deligne},
integration by parts gives
\begin{equation}\label{eq:energy}
 \Psi=\int_C w\,\theta_0-\tfrac12\mathcal D(w)+O(1),\qquad
 \mathcal D(w)=\frac{\ii}{2\pi}\int_C\partial w\wedge\bar\partial w .
\end{equation}
The bounded term comes from the smooth background pairing. In the
Deligne symbol formula \cite{Del} use meromorphic sections with
disjoint horizontal divisors off the nodes, obtained by differences
of relatively very ample bundles. Evaluations and integrals of
log norms against smooth curvature are bounded there, also on
collars where the norms stay away from zero and infinity.
Extend by bilinearity. All integration by parts is first done on
a fixed smooth fiber. At a cusp a cutoff falling from one to zero
on $L<l<2L$ has $\|w\,\dif\chi_L\|_2=O(\log L/\sqrt L)$ by
Section~\ref{sec:geometry}. The cross term is bounded by this
norm times a fixed multiple of $\|\dif w\|_2$ on that fiber.
We remove the cutoff before taking any degeneration limit.
Adding a constant near a mark gives the same conclusion.

Cut the necks at fixed radius $r_0<1$ inside the flat charts.
Their cylinder widths are $T_e=\log(r_0^2/|s_e|)$. The graph
lengths used in \eqref{eq:dual} are $2T_e=l_e+4\log r_0$.
Let $z$ maximize that expression at $2T$. For $e\colon v\to v'$ the optimal
flow is $b_e=(z_{v'}-z_v)/(2T_e)$. Its final masses
$m'=d+D_\Gamma b$ satisfy $m'\ge0$, $m'\cdot z=0$ and
$\sum m'_v=V$. Put $h_0=-z_v$ on thick piece $v$ and interpolate
linearly on each neck.

Write $\mathcal D(\ ,\ )$ for real polarization and $a_v(f)$ for
the average on a fixed interior disk in thick piece $v$, off the
marks. The integral of $\theta_0$ over this piece is exactly $d_v$.
Indeed transport it to the central normalization. Its boundary sweeps
out a chain in the flat charts, so Stokes and the flat caps give the
degree. The cylinder energy is
$(4\pi)^{-1}\int(f_s^2+f_\theta^2)\dif s\,\dif\theta$.
The slope of $h_0$ along $e$ is $-2b_e$. Thus
$\mathcal D(h_0)/2=\sum T_e b_e^2=\obs(2T)$, and the cross
term against $f$ is $b_e$ times the tail mean minus $b_e$ times
the head mean on the two rims. Poincar\'e and the trace inequality
on the uniformly smooth thick pieces, with the boundedness of $b$,
give
\[
 \int f\theta_0-\mathcal D(f,h_0)
       =m'\cdot a(f)+O\big(\sqrt{\mathcal D(f)}\big).
\]

Put $u=w-h_0$. Testing $\vartheta=\theta_0+\dc w$ against $u$
gives, since $m'\cdot z=0$,
\[
 \mathcal D(u)+\int u\,\vartheta
    =m'\cdot a(w)+O\big(\sqrt{\mathcal D(u)}\big).
\]
Schwarz comparison on slightly larger disks gives $a_v(w)\le C$
for each $v$, since the background area density there is bounded
below. To bound the negative part on the left,
use $h_0\le0$, so $u_-\le w_-$. We prove the stronger estimate
$\int e^{w_-/4}\vartheta\le C$. Write hyperbolic area as
$e^w\dif R$. Where $w\ge0$ use the total area. On the rest
the integrand in area coordinates is $e^{3w/4}\dif R$, harmless
on compact pieces away from the marks. On a neck or a punctured
marked disk write $\dif R=r\,\dif s\,\dif\theta$. On
each neck $r$ is constant and bounded above and below by positive
constants. On a marked disk $r\le C e^{-2t_i s}$. At distance
$x\ge1$ from the nearest finite end, the universal covering strip contains
a disk of radius $x$. The curvature $-1$ disk bound gives $f=e^w r\le4/x^2$.
Thus on $w<0$ we have $e^{3w/4}r=r^{1/4}f^{3/4}\le Cx^{-3/2}$
there. For $x<1$ use $r$. This proves the exponential bound and
in particular $\int u_-\,\vartheta=O(1)$.
The test identity now gives
$\mathcal D(u)\le C+C\sqrt{\mathcal D(u)}$ and hence
$\mathcal D(u)=O(1)$. Substitution bounds the positive part of
the integral as well, so $\int |u|\,\vartheta=O(1)$ and
$m'\cdot a(w)\ge-C$.

Expanding \eqref{eq:energy} at $h_0$ and using \eqref{eq:dual} gives
\[
 \Psi=-d\cdot z-\mathcal D(h_0)/2+\int u\,\vartheta
               +\mathcal D(u)/2+O(1)=\obs(2T)+O(1).
\]
Since $2T-l$ is bounded, Lipschitz continuity gives
$\obs(2T)=\obs(l)+O(1)$.
\end{proof}

\subsection{Flux and holonomy of the middle circle}\label{sec:middle}
\begin{corollary}[Area, flux and holonomy]\label{cor:midflux}
Use the notation of Proposition~\ref{prop:weight} and its proof,
with $T_e\ge4$ and graph lengths $2T_e$.
On a neck $e\colon v\to v'$ write the hyperbolic metric as
$f(\dif s^2+\dif\theta^2)$ with $s$ increasing from $0$ to $T_e$
and $\theta$ of period $2\pi$. Let $W_e(s)$ be the circle mean
of $\log f$ and $H_e$ the holonomy around the circle. Write
$\Tr^2 H_e$ for the squared trace of either lift to
$\mathrm{SL}_2(\mathbb R)$. With $L_e=(1+\log T_e)/T_e$ we have
\begin{align*}
 F_e&:=\tfrac12 W'_e(T_e/2)+b_e=O(L_e),\\
 \Tr^2 H_e&=4\cos^2(\pi b_e)
       +O\big(|\sin(2\pi b_e)|L_e+L_e^2\big).
\end{align*}
For a vertex set $I$, let $C_I$ consist of its thick pieces and
their incident half-necks, cut at the middle circles. Orient the
crossing edges $\partial I$ out of $I$. Then
\[
 \int_{C_I}\vartheta-\sum_{v\in I}m'_v
    =\sum_{e\in\partial I}F_e
    =O\Big(\sum_{e\in\partial I}L_e\Big).
\]
The constants are uniform on compact subsets of the positive-area
angle domain, independently of the relative widths.
\end{corollary}

The first two estimates apply even to a nonseparating circle.
If $T_e\to\infty$ and $\operatorname{dist}(b_e,\ZZ)$ stays bounded
away from zero, $H_e$ is eventually elliptic. When the limiting
squared trace is four, the density at the rims gives additional
information. The next result is local to a single cylinder.

\begin{proposition}[A sharp cylinder test]\label{prop:cyltest}
Let $f=e^{2u}$ be a smooth positive density up to both rims of
$[0,N]\times(\mathbb R/2\pi\ZZ)$ with $\Delta u=e^{2u}$.
Let $H\in\mathrm{PSL}_2(\mathbb R)$ be the developing holonomy
around the cylinder, $W(s)$ the circle mean of $\log f$ and
$m_N$ the minimum of $f$ over both rims. As $N\to\infty$ we have
the following conclusions.
\begin{enumerate}
\item If $\liminf N^2m_N>0$, then $H$ is eventually nonidentity.
If $\liminf N^2m_N>1$, it is eventually hyperbolic. The threshold
$1$ is sharp.
\item If $N^2m_N\to\infty$, then $W'(N/2)=o(N^{-1})$ and
\[
 \Tr^2 H=4+4\pi^4/N^2+o(N^{-2}).
\]
\item Suppose $f\asymp N^{-2}$ on both rims, with uniform
comparison constants. If $\Tr^2H=4$, then
\begin{equation}\label{eq:parrim}
 \left|e^{-W(0)/2}-e^{-W(N)/2}\right|=N+O(N^{-1}).
\end{equation}
The remainder has optimal order in this class of cylinders.
\end{enumerate}
\end{proposition}

To vary a single width, take four rational components numbered
$0,1,2,3$ with edges $e_i=(i-1,i)$ of widths $T,S,T$, respectively,
where $S\ge T$. Use the following angle parameters in turns.
In the second row add an edge from $0$ to $3$ of width $T$.
\[
\begin{array}{c|cccc}
 &0&1&2&3\\ \hline
 \text{chain}&(3/8-\varepsilon/2,3/8-\varepsilon/2)&5/4&5/4&(1/8,1/8)\\
 \text{cycle}&3/4-\varepsilon&5/4&5/4&1/4
\end{array}
\]
Each component has three special points. Fix plumbing coordinates
and phases and take $|s_e|=r_0^2e^{-T_e}$. The circle on $e_2$ is
separating on the six-pointed sphere and nonseparating on the
four-pointed torus.

\begin{theorem}[Three holonomy types at zero graph flow]\label{thm:three}
In both families, for each sufficiently small fixed $\varepsilon>0$,
the optimal flow on $e_2$ is zero. For fixed $T$ the full flow,
the potentials $z$ and the final masses $m'$ are independent of $S$.
There are constants $0<c_\varepsilon<C_\varepsilon$ such that for
all sufficiently large $T$ the holonomy $H$ around $e_2$ is elliptic
for $T\le S\le c_\varepsilon e^{T/4}$ and hyperbolic for
$S\ge C_\varepsilon e^{T/4}$. In the first range
$4-\Tr^2H\asymp_\varepsilon S^{-2}$. If $S e^{-T/4}\to\infty$,
then $S^2(\Tr^2H-4)\to4\pi^4$.
At least one intermediate $S$ has $\Tr^2H=4$. At every such
width $H$ is nontrivial parabolic and, in the direction $1\to2$,
\begin{equation}\label{eq:partransition}
 e^{-W(0)/2}-e^{-W(S)/2}=S+O_\varepsilon(S^{-1}).
\end{equation}
\end{theorem}
Here $W=W_{e_2}$. We make no assertion of uniqueness of the
parabolic width. Appendix~\ref{app:midflux} proves these results
and gives equal-width examples attaining both error orders
in Corollary~\ref{cor:midflux}.

\section{Excluding concentration at the boundary}\label{sec:mass}
Suppose $D>0$. We first control the mass of powers of a shifted
first moment. To estimate the error before averaging, we must
also control the mean of an exterior power of the random form.
We transfer the mass estimate between the two, allowing several
lists of orders and arbitrary exterior degrees of total at most $D$.

On a common smooth projective modification
principalize the graph ideal $\mathcal A_a$ and the determinant
ideal $\mathcal I_k$ using \cite{BM}, without changing $B$. Write
$P_k$ for the divisor of $\mathcal I_k$. Dividing the Pl\"ucker
coordinates by their common factor extends $E_k$ as a subbundle
$\mathcal E_k$ of the pulled back $\mathcal H_k$, with
$\det\mathcal E_k=\mathcal D_k(P_k)$. Denote the modified base
by $B_k$ and keep $p$ for the projection from $\PP\mathcal E_k$.
All intersection numbers are unchanged by further pullback.

\subsection{Four positive forms}
Take $\tau\ge1$ equal in boundary charts to $\sum_e\log l_e+O(1)$
so that for small $c>0$, $\Lambda=H-c\dc\tau$ is comparable to
\begin{equation}\label{eq:cusp}
 H+\ii\sum_e\frac{\dif s_e\wedge\dif\bar s_e}{|s_e|^2 l_e^2},
 \qquad \ii\partial\tau\wedge\bar\partial\tau\le C\Lambda .
\end{equation}
Indeed patch the local sums by a partition of unity. Replacing
$l_e$ by $l_e$ plus a smooth function changes the first and second
derivatives of $\log l_e$ by terms of lower order in the cusp
directions, absorbed by a small multiple of the cusp form plus
a smooth bound. Then $\Lambda^D$ is integrable. To bound the squared
Teichm\"uller norm by $C\Lambda$, interpolate a
variation $\dot s_e/s_e$ from one end of the collar to zero at
the other linearly in log radius, and use smooth trivializations
on the thick pieces. The interpolation has Beltrami coefficient
bounded by $C|\dot s_e/s_e|/l_e$ since the log width is comparable
to $l_e$.

Throughout the argument fix one sufficiently large constant
$\lambda$, independent of $k$ and of the orders with ratios in
a compact neighborhood of $t$ in the positive-area domain.
Set
\[
 A=\alpha_k/k+\lambda\Lambda,\qquad C_k=\lambda r/k,\qquad
 C=\lambda V.
\]
Lemma~\ref{lem:finite} gives $A\ge\Lambda$ on $p^{-1}B$.
We choose $\lambda$ also so that $\lambda H\ge(m_i/k)\Psi_i$
for fixed smooth representatives $\Psi_i$ of
$\psi_i=c_1(x_i^*\omega_\pi)$, possible since the ratios are bounded.
For a semipositive form $P$ of the same vertical class write
\[
 M_j(P)=k^{m-j}p_*P^{m+j},\qquad M_0(P)=1 .
\]
We record exactly what is needed of a smooth comparison metric.

\begin{lemma}[Hermitian comparison]\label{lem:model}
There is a smooth Hermitian norm on $\mathcal H_k$ whose restriction
makes $F=k^{-1}\dc\log\|q\|^2+\lambda H$ semipositive on $\PP\mathcal E_k$.
Over $B$ there is a continuous potential satisfying
\begin{align}
 A-F&=\dc u,\label{eq:scalarpotential}\\
 |u|&\le C'\big(1+\tau+\log(1/\epsilon)\big),
 \qquad \epsilon=\min\big(\{1\}\cup\{m_i/k\}_i\big).\label{eq:thickgrowth}
\end{align}
The norm is independent of the orders, and $C'$ is uniform for
$r/k$ in a fixed compact subinterval of $(0,\infty)$.
\end{lemma}
See Appendix~\ref{app:metric}. The first comparison below requires
only a bound at fixed $k$. We use uniformity in $k$ for strictly
positive target angles alone.

Put $\delta_k=k^{-2}c_1(\mathcal D_k)$ and
$\delta=\frac12\pi_*c_1(L)^2$. In relative Riemann--Roch use
the same representatives as in Section~\ref{sec:nodes} for the
quadratic terms and fixed smooth representatives for the remaining
Todd and divisor products. Then $\delta_{k,0}-\delta_0=O(\epsilon_k)$
in every fixed norm, with $\epsilon_k=k^{-1}+\|\wt/k-t\|_\infty$.
Also $C_k-C=O(\epsilon_k)$.
Write
\begin{align*}
 W_k&=M_1(A)=C_k\Lambda-T_{k,1},&
 W&=C\Lambda-\Omega,\\
 S&=M_1(F),&
 G_a&=CH-\delta_0+\dc\lambda_a.
\end{align*}
Since $r/k$ stays bounded away from zero, increasing $\lambda$
by a fixed amount ensures $W_k\ge\Lambda$. Also $W\ge\Lambda$
by \eqref{eq:trial} and the
collar representatives above, smoothed at the ends away from the
marks. The smooth forms $S,G_a$ on the modification are semipositive
for this same choice of sufficiently large $\lambda$, using the uniform
lower bound for $\dc\lambda_a$ and $\inf V>0$ on the chosen compact set.
We choose $\lambda$ so that $CH-\delta_0$ is semipositive as well.
By the projective bundle formula
\begin{equation}\label{eq:scalarclass}
 [S]=C_k[H]-\delta_k-[P_k]/k^2,\qquad
 [G_a]=C[H]-\delta-[Z_a].
\end{equation}
In particular $G_a$ uses the same normalization as \eqref{eq:targetbridge}.

For a strongly positive smooth closed form $\eta$ on $\Bbar$ of
complementary bidegree write $I_j(P)=\int P^j\eta$ on the domain
of $P$. We claim that, with a fixed $M$ and $e=a^{-1}+\epsilon_k$,
\begin{equation}\label{eq:squeeze}
 I_j(W_k)= I_j(S)\le I_j(G_a+MeH)\le I_j(W+MeH).
\end{equation}
The constants are uniform on compact angle sets.

\smallskip\noindent\emph{A mixed comparison.}
Work on $B$ or on a fiber product over $B$ of finitely many
projective bundles, pulling back base forms and tests. The projection
is proper. Put $L_\partial=-\log\|s_\partial\|^2$
for the reduced boundary in a smooth metric. Thus
$L_\partial=l_*+O(1)$ and $\dc L_\partial=\Theta_\partial\le MH$
on $B$. Consider positive closed $(1,1)$-currents $P_i,Q_i$ with
continuous local potentials and $P_i-Q_i=\dc h_i$ for continuous
$h_i$, $1\le i\le p_0$. The test $\eta$ is smooth, strongly positive and closed, of
complementary degree. The empty product is one. Suppose $\int\prod_i(P_i+H)\eta<\infty$.
If $\liminf h_i/L_\partial\ge-b$ at the boundary for every $i$,
with $b\ge0$, then
\[
 \int\prod_i Q_i\,\eta\ \le\ \int\prod_i(P_i+bMH)\,\eta .
\]
On a compact base use Stokes. Otherwise fix $\gamma>b$ and put
$g_i=h_i+\gamma L_\partial$, which tends to $+\infty$ off compact
sets. Choose local continuous plurisubharmonic potentials $p_i,q_i$
of $P_i,Q_i$ and a smooth potential $\varphi$ of $H$. Absorb a
pluriharmonic difference into $p_i$ so that $p_i-q_i=h_i$. Then
\[
 \begin{aligned}
 R_{i,T}&=P_i+\gamma MH+\dc(T-g_i)_+\\
 &=\dc\max\{p_i+\gamma M\varphi,\,
                   q_i+T+\gamma(M\varphi-L_\partial)\}.
 \end{aligned}
\]
Both entries of the maximum are plurisubharmonic since
$MH-\Theta_\partial\ge0$. Thus $R_{i,T}$ is positive and equals
$Q_i+\gamma(MH-\Theta_\partial)$ on $\{g_i<T\}$. The continuous potential
$(T-g_i)_+$ has compact support. In the telescoping sum each
difference, including the test, is $\dc\big((T-g_i)_+\Xi_i\big)$,
where $\Xi_i$ is the closed mixed product of the other factors
and $\eta$. Stokes for continuous potentials \cite{BT} gives
\[
 \int\prod_i(P_i+\gamma MH)\,\eta
   =\int\prod_i R_{i,T}\,\eta
   \ge\int_{\{\max_i g_i<T\}}\prod_i Q_i\,\eta .
\]
Let $T\to\infty$, then $\gamma\downarrow b$. The first integral
is a polynomial with finite coefficients by hypothesis.

If every $h_i=o(L_\partial)$ we have equality at $b=0$. Indeed
apply the bound also with $H$ added to every factor, using
$P_i+2H\le2(P_i+H)$ to obtain finiteness for the reverse comparison. In particular, given
$P-Q=\dc h$ with $h=o(L_\partial)$ and
$\int(Q+H)^{p_0}\eta<\infty$, start with factors $Q,H$ and
replace any of them by $P,\Lambda$ respectively. Since
$\Lambda-H=-c\dc\tau$ and $\tau=o(L_\partial)$, this gives
\begin{equation*}\tag{9.5a}\label{eq:mix}
 \int P^i Q^{p_0-s-i}\Lambda^s\eta=\int Q^{p_0-s}H^s\eta
 \qquad(0\le i\le p_0-s).
\end{equation*}

\smallskip\noindent\emph{The limiting form.}
For fixed $a$, write $W-G_a=\dc h$. Proposition~\ref{prop:weight}
and \eqref{eq:meshmetric} give
\[
 h=-\Psi-Cc\tau-\lambda_a
   = F_a(l)-\obs(l)-Cc\tau+O_a(1).
\]
Thus $-o(L_\partial)\le h\le L_\partial/a+O_a(1)$ by
\eqref{eq:approx}. Consequently
\[
 I_j(G_a)\le I_j(W)\le I_j(G_a+MH/a).
\]
Here the upper estimate on $h$ at fixed $a$ still has a linear
term in $L_\partial$, so we use the one-sided comparison twice.
For the upper bound take $(P,Q)=(G_a,W)$, with potential $-h$
and $b=1/a$. The mixed masses of $G_a,H$ are finite by smooth
extension on the modification. Adding $H$ to every factor in
this comparison first gives finiteness for $W+H$. We can now
take $(P,Q)=(W,G_a)$, with potential $h$ and $b=0$, for the
lower bound.
Both inequalities persist after any common nonnegative shift by
$H$. Dropping the effective subtraction in
\eqref{eq:scalarclass} bounds all mixed masses of $G_a,H$
uniformly, by factoring the difference of powers against
semipositive factors. Hence $I_j(W)-I_j(G_a)=O_\eta(1/a)$
by expansion, uniformly for smooth closed tests bounded in
$C^0$, by domination by powers of $H$. This argument uses no
convergence of first moments.

\smallskip\noindent\emph{Fixed levels on a fiber product.}
For any finite collection of lists resolve their ideals on a common
smooth modification $\widehat B$. Use subscripts $i$ for the lists,
write $h_i$ for the projective fiber dimensions and take
$e_i,s\ge0$ integral with $\sum_i e_i+s\le D$. For a smooth
strongly positive closed test $\eta$ of complementary degree,
\begin{equation*}\tag{9.5b}\label{eq:fixedfiber}
 \int_B\prod_i M_{i,e_i}(A_i)\,\Lambda^s\eta
   =\int_{\widehat B}\prod_i M_{i,e_i}(F_i)\,H^s\eta .
\end{equation*}
Indeed on the fiber product use $h_i+e_i$ factors in group $i$,
with normalization $\prod_i k_i^{h_i-e_i}$. Start with $F_i,H$.
The total integral remains finite after adding $H$ to each factor
by smooth extension. The comparison preceding \eqref{eq:mix}
allows any subset of these factors to be replaced by $A_i,\Lambda$
over $B$, since all potential differences are $o(L_\partial)$
at fixed levels by \eqref{eq:thickgrowth} and \eqref{eq:cusp}.

These positive products give no mass to the exceptional analytic
locus by continuity of their local potentials. On the ordinary
locus Tonelli's theorem and full vertical degree in each group
identify each fiber pushforward with its displayed coefficient
product. This identification also holds locally against positive
compactly supported tests, separately for the $A_i$ and $F_i$ metrics.
The equality between the two total masses in \eqref{eq:fixedfiber}
uses the global closed test on $\Bbar$; it is not a local equality
of their coefficient densities. Linearity identifies the signed
expansions within each metric, since every positive term is locally
integrable. This argument takes products before
fiber integration and requires no rule for multiplying currents.

Taking $j$ separate first-moment copies of the same list gives
$I_j(W_k)=I_j(S)$ with coefficient powers on $B$.
By Proposition~\ref{prop:ideal} and \eqref{eq:approx}, the divisor
$P_k/k^2-Z_a+C'e\partial$ is effective. Indeed at any prime over
the boundary the coefficients of $Z_a$ and of the pulled back
$\partial$ are exactly $F_a(\ell)$ and $\sum\ell_e$. Subtract
the effective class just obtained from $[G_a+MeH]-[S]$. The
remainder has representative
\[
 (C-C_k+Me)H+\delta_{k,0}-\delta_0-C'e\Theta_\partial,
\]
semipositive for fixed large $M$. Factoring the difference of
powers gives the first inequality of \eqref{eq:squeeze}. The
second follows from the preceding
comparison with common shift $MeH$.

Taking $a=k$ in \eqref{eq:squeeze} gives
$I_j(W_k)\le I_j(W+2M\epsilon_k H)=I_j(W)+O_\eta(\epsilon_k)$
by finiteness of the mixed masses. All boundary comparisons were
made at fixed $a,k$, so no uniformity in the bounded part of
$\lambda_a$ is needed. Local convergence and exhaustion give the
reverse lower limit. In particular, for $j=D$ and $\eta=1$,
\begin{equation}\label{eq:tight}
 \int_B W_k^D\to\int_B W^D,\qquad
 \lim_{T\to\infty}\limsup_k\int_{\tau\ge T} W_k^D=0 .
\end{equation}

\subsection{Recovering signed intersections}
Take $P=Q=W$ in \eqref{eq:mix} to replace $\Lambda$ by $H$
in integrals against powers of $W$ and closed tests. This holds
by linearity for real smooth closed tests of pure type, since
adding a large multiple of a power of $H$ makes such a test
strongly positive.

We will use the same criterion for both zero extensions. If a closed
form $R$ on $B$ has locally integrable coefficients and
$\int_B |R|_\Lambda\Lambda^D<\infty$, its extension by zero is
integrable and closed. Indeed $H\le C'\Lambda$ bounds the
$\Lambda$-norms of smooth tests on $\Bbar$, and the cutoff
$\chi(\tau/T)$, equal to one below $T$ and zero above $2T$, has
gradient $O(T^{-1})$ in $\Lambda$ by \eqref{eq:cusp}.
Thus the integration by parts error tends to zero. This applies
to $\Omega^d$, since $W\ge\Lambda$ and $-W\le\Omega\le CW$ give
$|\Omega^d|_\Lambda\Lambda^D\le C_d W^D$ by diagonalizing $W$
and bounding the minors in a $W$-orthonormal frame.
Hodge decomposition now allows arbitrary closed tests.
Expanding $(C\Lambda-W)^d$ and applying the preceding
comparison to each term gives
\begin{equation}\label{eq:graphint}
 \int_B\Omega^d\eta=
 \int_{B_k}(\delta+[Z_a])^d[\eta]+O_\eta(1/a).
\end{equation}
The right hand intersection can be taken on any resolution of
$\mathcal A_a$ alone. Indeed $[G_a]=C[H]-\delta-[Z_a]$,
and the common modification changes none of these intersection
numbers.

The same expansion for first moments at fixed levels gives
a useful identity. Write $T_i=T_{k_i,1}$ and
$X_i=c_1(\mathcal E_i)/k_i^2=C_{k_i}[H]-[S_i]$ by
\eqref{eq:scalarclass}. For any smooth closed complementary
test of pure type,
\begin{equation*}\tag{9.7a}\label{eq:fixedfirst}
 \int_B\prod_i T_i\,\eta
  =\int_{\widehat B}\prod_i(C_{k_i}H-S_i)\,\eta
  =\int_{\widehat B}\prod_i X_i\,[\eta].
\end{equation*}
Indeed expand each $T_i=C_{k_i}\Lambda-M_{i,1}(A_i)$,
apply \eqref{eq:fixedfiber} to each term and use linearity
in $\eta$. We will estimate the right hand side in
Section~\ref{sec:jointfirst} after proving the qualitative
comparison. In particular that comparison needs only the
lower bound of Proposition~\ref{prop:ideal}.

\subsection{Products and the cost of one jet}\label{sec:tail}
Take the $j$ lists of Theorem~\ref{thm:comparison}, with common
$H,\Lambda,\lambda$. Let $h_i$ be the dimension of the $i$th
projective fiber and $V_i=V(t^{(i)})$. Use subscripts $i$ on the
forms $A,F,S$ for that list, and put
\[
 M_{i,e}(L)=k_i^{h_i-e}p_{i*}L^{h_i+e},\qquad
 P_i=M_{i,1}(A_i),\quad S_i=M_{i,1}(F_i),\quad
 W_i=\lambda V_i\Lambda-\Omega(t^{(i)}).
\]
In particular $P_i,W_i\ge\Lambda$. On a common smooth modification
$f\colon\widehat B\to\Bbar$ resolve the determinant ideals and the
graph ideals with meshes $a_i=k_i$. Write $\mathcal E_i$ for the
extended bundles and $p_i$ for the projections of their projective
bundles. The modification may vary with the tuple. We can also
resolve any finite chain of successive increases of orders on it.

For $\mathbf d=(d_1,\ldots,d_j)$ of total degree $s\le D$ consider
the two positive masses
\[
 X_{\mathbf d}=\int_{\widehat B}\prod_i S_i^{d_i}H^{D-s},
 \qquad
 Y_{\mathbf d}=\int_{\widehat B}\prod_i M_{i,d_i}(F_i)H^{D-s}.
\]
Allow zero exponents, with $M_{i,0}=1$. The two operations in these
integrals are different. The first takes a power of a fiber integral,
the second integrates a power. By \eqref{eq:tracecontrol} in
Appendix~\ref{app:metric} we have $Y_{\mathbf d}\le X_{\mathbf d}$.
Indeed each $M_{i,e}(F_i)$ is strongly positive as a fiber integral
of a power of a semipositive form. Replace one factor at a time,
testing the inequality on planes against the remaining strongly
positive factors. We will use this observation also on divisors.

\begin{lemma}[One jet]\label{lem:jetmass}
Increase one prescribed order by one in a single list, keeping the
levels and the ambient metrics fixed. Use primes for the new masses.
As long as the ratios stay in the chosen compact set of positive
area and the levels are sufficiently large,
\begin{equation}\label{eq:jetmass}
 0\le Y_{\mathbf d}-Y'_{\mathbf d}
       \le X_{\mathbf d}-X'_{\mathbf d}.
\end{equation}
\end{lemma}
\begin{proof}
Suppose the change occurs in group $i$, with $d_i\ge1$, the other
case being immediate. Suppress this group index, write $k=k_i$,
$m=h_i$ and let $m_l$ be the old order at $x_l$. The inclusion
$E'\subset E$ of the modified bundles persists by closedness of
the flag condition in the common ambient bundle. The coefficient
of order $m_l$ in the logarithmic frame maps $J=E/E'$ to
$(x_l^*\omega_\pi)^{m_l}$. Lower jets vanish by density and the
logarithmic frame has canonical residue. The map is nonzero over
$B$ since $H^1(C,L_k(-x_l))=0$ for $N\ge2g$. Hence
$c_1(J)=m_l\psi_l-[Z]$ for an effective divisor $Z$. Our choice
of $\lambda$ makes
\[
 \beta=\lambda[H]/k-c_1(J)/k^2
\]
a sum of a semipositive class and $[Z]/k^2$.

The section of $\cO(1)\otimes J$ on $\PP E$ cuts out $\PP E'$
with class $k[F_E]-k^2\beta$, and $F_E$ restricts to $F_{E'}$.
The fiber dimension drops by one. For $e\ge1$,
\[
 \begin{aligned}
 [M_e(F_{E'})]
 &= k^{m-1-e}p_*\big([F_E]^{m-1+e}(k[F_E]-k^2\beta)\big)\\
 &= [M_e(F_E)]-\beta[M_{e-1}(F_E)] .
 \end{aligned}
\]
In particular $\beta=[S_i]-[S'_i]$. Restoring the indices gives
\[
 \begin{aligned}
 0\le Y_{\mathbf d}-Y'_{\mathbf d}
 &=\int_{\widehat B}\beta M_{i,d_i-1}(F_i)
        \prod_{\ell\ne i}M_{\ell,d_\ell}(F_\ell)H^{D-s}\\
 &\le\int_{\widehat B}\beta S_i^{d_i-1}
        \prod_{\ell\ne i} S_\ell^{d_\ell}H^{D-s}
 \le X_{\mathbf d}-X'_{\mathbf d}.
 \end{aligned}
\]
For the first comparison apply \eqref{eq:tracecontrol} also on
the regular locus of $Z$. The last bound follows by factoring
$S_i^{d_i}-(S'_i)^{d_i}$, since every remaining term pairs
nonnegatively with $\beta$.
\end{proof}

\subsection{Mixed exterior powers before fiber averaging}\label{sec:mixed}
Omit groups of degree zero, which contribute the factor one.
Let $\xi_i=c_1(\cO_{\PP\mathcal E_i}(1))$ and put
\[
 X_{i,e}=(-k_i^2)^{-e}p_{i*}(\xi_i^{h_i+e}),\qquad
 X_i=X_{i,1}=c_1(\mathcal E_i)/k_i^2 .
\]
Here $X_{i,e}$ is a class on $\widehat B$. Write $\Omega_i=\Omega(t^{(i)})$
and abbreviate
\[
 \mathcal R=\prod_i R_{k_i,d_i}(q_i),\qquad
 \mathcal U=\prod_i\frac{\Omega_i^{d_i}}{d_i!},\qquad
 J_{\mathbf d}=\prod_i d_i! .
\]

A tilde denotes extension by zero. For $T_i=T_{k_i,1}$ we
abbreviate $[\widetilde T_i]$ to $[T_i]$.

\begin{proposition}[Mixed comparison]\label{prop:mixed}
With the sampling of Theorem~\ref{thm:comparison},
$\int_B\EE|\mathcal R-\mathcal U|_\Lambda\,\Lambda^D\to0$.
The conditional means $\prod_i T_{k_i,d_i}$ converge to $\mathcal U$
in chartwise $L^1$ after extension by zero. For all sufficiently
large levels the zero extension is closed and
\begin{equation}\label{eq:mixedclass}
 \left[\widetilde{\textstyle\prod_i T_{k_i,d_i}}\right]
       =f_*\Big(\prod_i X_{i,d_i}\Big).
\end{equation}
\end{proposition}
\begin{proof}
We prove tightness of two measures on $B$,
\[
 \nu_X=\prod_i P_i^{d_i}\Lambda^{D-s},\qquad
 \nu_Y=\prod_i M_{i,d_i}(A_i)\Lambda^{D-s}.
\]
The first involves only products of first moments. The second
will control the absolute error before averaging.

Apply \eqref{eq:fixedfiber}
to get $\int_B\nu_Y=Y_{\mathbf d}$. With $d_i$ separate
degree-one copies for each group it gives $\int_B\nu_X=X_{\mathbf d}$.
Both equalities persist if we keep the base factor
$\Lambda^{D-s}$ over $B$ when replacing the fiber metrics.

\smallskip\noindent\emph{First moments.}
Write $G_i$ for the smooth comparison form $G_{a_i}$ of list $i$
and $\epsilon_i=2/k_i+\|\wt^{(i)}/k_i-t^{(i)}\|_\infty$.
The argument of \eqref{eq:squeeze}, with repeated factors, gives
\begin{equation}\label{eq:sumsqueeze}
 \begin{aligned}
 X_{\mathbf d}
 &\le\int_{\widehat B}\prod_i(G_i+M\epsilon_iH)^{d_i}H^{D-s}\\
 &\le\int_B\prod_i(W_i+M\epsilon_iH)^{d_i}\Lambda^{D-s}.
 \end{aligned}
\end{equation}
Indeed each $[G_i+M\epsilon_iH]-[S_i]$ is a sum of effective and
semipositive classes. Replace one factor at a time. For the second
inequality the potential of $W_i-G_i$ is bounded below by
$-o(L_\partial)$ and above by $L_\partial/a_i+O(1)$ at fixed
meshes. The upper bounds first give finiteness for the limiting
factors with $H$ added, by comparison from the smooth side, using
$H$ also for the $\Lambda$ factors. The lower bounds then allow
the reverse comparison with $b=0$ and the indicated shifts.

By Corollary~\ref{cor:local} and H\"older's inequality, $\nu_X$
converges locally in $L^1$ to
$\nu=\prod_i W_i^{d_i}\Lambda^{D-s}$. The last integral in
\eqref{eq:sumsqueeze} tends to $I=\int_B\nu$ by the finiteness
just proved. Exhaustion now gives $X_{\mathbf d}\to I$ and
tightness of $\nu_X$. This holds also with any exponents reduced.

\smallskip\noindent\emph{Higher moments.}
On the ordinary locus let
\[
 \mathcal B_i=\lambda\Lambda-\ff(G_{q_i})/(2\pi)\ge\Lambda,\qquad
 c_{i,e}=k_i^{-e}\binom{h_i+e}e .
\]
The horizontal block computation in \eqref{eq:split} gives
\[
 M_{i,e}(A_i)=c_{i,e}\EE\mathcal B_i^e,\qquad
 R_{k_i,e}=c_{i,e}(\lambda\Lambda-\mathcal B_i)^e .
\]
Since $c_{i,e}\to V_i^e/e!$ and
$\mathcal B_i\to W_i/V_i$ locally in every finite joint $L^p$
by the proof of Corollary~\ref{cor:local}, we have
$\nu_Y\to\nu/J_{\mathbf d}$ locally in $L^1$. It suffices to prove
$Y_{\mathbf d}\to I/J_{\mathbf d}$ to get tightness.

First suppose all target angles are positive. Define
$\nu_X^0,\nu_Y^0$ on $B$ by replacing $P_i,A_i$ with $S_i,F_i$
in the two measures, keeping $\Lambda^{D-s}$. They have the same
total masses as the original measures, and $\nu_Y^0\le\nu_X^0$
by \eqref{eq:tracecontrol}. Take
$\chi_T=\chi(\log(1+\tau)/T)$, where $0\le\chi\le1$ is smooth,
one up to $1$ and zero from $2$ on. By \eqref{eq:cusp},
$-C'\Lambda\le T(1+\tau)\dc\chi_T\le C'\Lambda$ for $T\ge1$.
We claim that
\[
 \left|\int_B\chi_T(\nu_Y-\nu_Y^0)\right|
 +\left|\int_B\chi_T(\nu_X-\nu_X^0)\right|\le C''/T .
\]

For the first difference telescope on the fiber product before
pushing down. Each replacement in group $i$ costs the potential
$u_i=O(1+\tau)$ from \eqref{eq:scalarpotential}, uniformly by
\eqref{eq:thickgrowth}. Integrate by parts against the compactly
supported cutoff. The bound on $\dc\chi_T$ leaves a positive
integral with one extra $\Lambda$ and one fewer fiber factor.
Use the total integral replacements above. The error for group
$i$ is at most
\[
 \frac{C'(h_i+d_i)}{k_i T}
 \int_{\widehat B}M_{i,d_i-1}(F_i)
   \prod_{\ell\ne i}M_{\ell,d_\ell}(F_\ell)\,H^{D-s+1}
 \ \le\ \frac{C'(h_i+d_i)}{k_i T}X_{\mathbf d-\mathbf e_i}.
\]
Here $\mathbf e_i$ is the $i$th unit vector. Deleting one factor
accounts for $1/k_i$ by the definition of $M_{i,e}$. The last
inequality uses \eqref{eq:tracecontrol}. The same argument for
the separate degree-one copies bounds the second difference,
with $h_i+d_i$ replaced by $d_i(h_i+1)$. All $h_i/k_i$ and
$X_{\mathbf d-\mathbf e_i}$ stay bounded, proving the claim.
By equality of total masses,
\[
 \int_B(1-\chi_T)\nu_Y
 \le\int_B(1-\chi_T)\nu_X+O(1/T).
\]
This proves tightness and hence $Y_{\mathbf d}\to I/J_{\mathbf d}$.

\smallskip\noindent\emph{Cusp targets.}
For fixed large $h$ raise every order at a zero target in list
$i$ to at least $\lceil k_i/h\rceil$, leaving larger orders
unchanged. Use primes for the resulting data and $I_h$ for the
integral $I$ with each zero target replaced by $1/h$. The
intermediate ratios remain in a fixed compact subset of the
positive-area domain, so use the same $\lambda$ throughout.
Summation of \eqref{eq:jetmass} gives
\[
 0\le Y_{\mathbf d}-Y'_{\mathbf d}
       \le X_{\mathbf d}-X'_{\mathbf d}.
\]
Let $\min_i k_i\to\infty$ at fixed $h$. Then $I_h\le I$ and
\[
 \frac{I_h}{J_{\mathbf d}}\le\liminf Y_{\mathbf d}
 \le\limsup Y_{\mathbf d}\le\frac{I_h}{J_{\mathbf d}}+I-I_h .
\]
The positive limiting densities converge pointwise on $B$ by
Section~\ref{sec:geometry}. Fatou gives $I\le\liminf_{h\to\infty}I_h$,
so $I_h\to I$. This proves tightness also at cusps.

\smallskip\noindent\emph{The error before averaging.}
Expand the factors $(\lambda\Lambda-\mathcal B_i)^{d_i}$ and
take absolute values of the scalar coefficients. Each resulting
form is strongly positive. Its $\Lambda$-norm times $\Lambda^D$
is bounded by a dimensional constant times its trace against
$\Lambda^{D-s}$. In each trace we can increase the bound by
replacing the $\Lambda$ factors in group $i$ by $\mathcal B_i$.
Independence conditional on the base point gives the measure bound
\begin{equation}\label{eq:jointbound}
 \EE|\mathcal R|_\Lambda\,\Lambda^D
 \ \le\ C'\prod_i c_{i,d_i}\,
    \EE\left[\prod_i\mathcal B_i^{d_i}\right]\Lambda^{D-s}
 = C'\nu_Y .
\end{equation}
Likewise $|\mathcal U|_\Lambda\Lambda^D\le C''\nu$, since
$\Omega_i=\lambda V_i\Lambda-W_i$ and $W_i\ge\Lambda$.
Corollary~\ref{cor:local} and exhaustion now give the joint
convergence. For every jointly measurable complementary form
$\eta$ of $\Lambda$-norm at most one,
\[
 \EE|(\mathcal R-\mathcal U)\wedge\eta|
 \le C_D\EE|\mathcal R-\mathcal U|_\Lambda\,\Lambda^D .
\]
Fixed coordinate tests have bounded $\Lambda$-norm on relatively
compact subcharts since $H\le C'\Lambda$. Using these tests after
rescaling and $|\EE Z|\le\EE|Z|$ gives chartwise $L^1$ convergence.

\smallskip\noindent\emph{The class at finite levels.}
Let $\pi_*$ denote projection from the fiber product to its
base. On $B$ we have
\[
 \prod_i T_{k_i,d_i}=
 \pi_*\left(\prod_i(-1)^{d_i} k_i^{h_i-d_i}
                     (A_i-\lambda\Lambda)^{h_i+d_i}\right).
\]
Expand in positive products with continuous local potentials.
As in \eqref{eq:fixedfiber}, pairing locally with positive
tests identifies this closed current with the coefficient
product. Its weighted norm is integrable by
\eqref{eq:jointbound}. The cutoff criterion following
\eqref{eq:tight} proves closedness after extension by zero,
also for the limit.

Against a smooth strongly positive closed complementary test
on $\Bbar$, apply \eqref{eq:fixedfiber} term by term.
The power of $F_i-\lambda H$ now represents
$(\xi_i/k_i)^{h_i+d_i}$. Fiber integration on the common model
therefore gives $\prod_i X_{i,d_i}$. Linearity, Hodge decomposition
and projection give \eqref{eq:mixedclass}.
\end{proof}

The conditioning in \eqref{eq:jointbound} matters. For example,
consider an abstract model with two coordinate rank-one forms
$E_{11},E_{22}$ on a probability base. On a strip of mass $1/N$
let $R_i=-NE_{ii}$ with conditional probability $1/N$ and zero
otherwise. Off the strip take $R_i=0$. The means and the mean
determinants of $I-R_i$ stay bounded. Each integrated first norm
tends to zero. The integral of the expected coefficient of
$R_1R_2$ in coordinate volume is $1/N$ for independent activations
and $1$ for simultaneous activations. Thus marginal bounds alone
cannot give the mixed conclusion for arbitrary couplings.

\section{Geometric identification and algebraic initial values}\label{sec:classes}
We first justify the pairing with closed tests at fixed order.
For the geometric identification only the normalization on a
nonempty open set of small angles is needed.
\subsection{Closed tests}
In the bundle $\PP\mathcal H_k$ over $\Bbar$ take the reduced
closure $\xC_{g,n}(\wt,k)$ of $\PP E_k$. Put $\xi=c_1(\cO(1))$,
and, writing $p$ also for the extended projection, define
\begin{equation}\label{eq:class}
 \sC_{g,n,d}(\wt,k)=p_*\big(\xi^{m+d}\cap[\xC_{g,n}(\wt,k)]\big).
\end{equation}
We work in rational Chow groups, taking cycle classes in pairings.
For positive orders as in Theorem~\ref{thm:comparison}, sufficiently
large $k$ and closed smooth $\eta$ of complementary degree,
\begin{equation}\label{eq:testclass}
 T_{k,d}(\eta)=(-1)^d k^{-2d}\int_{\Bbar}\sC_{g,n,d}[\eta].
\end{equation}
Indeed apply \eqref{eq:mixedclass} with a single group of degree
$d$. The natural map $\PP\mathcal E_k\to\xC_{g,n}(\wt,k)$
preserves $\cO(1)$ and is an isomorphism over $B$, so projection
gives \eqref{eq:testclass}. For $d=0$ the identity follows directly
from the fiber mass.
See also \cite[Theorem 1.4]{CMZ} for the area metric on the
multiscale compactification.

\subsection{A single twist calculation}\label{sec:singletwist}
Write $\psi_i=c_1(x_i^*\omega_\pi)$ and
$\kappa_j=\pi_*c_1(\logcan)^{j+1}$. For an oriented stable separating
split $(h,I)$ set $K_{h,I}=2h-1+|I|$ and use the reduced stack divisor
$\delta_{h,I}$. Define
\begin{equation}\label{eq:theta}
 \Theta(t)=\tfrac12\left(\kappa_1-\sum_i t_i^2\psi_i+
        \sum_{(h,I)}(t(I)-K_{h,I})_+^2\delta_{h,I}\right).
\end{equation}
Here $x_+=\max(x,0)$ and $t^{(k)}=\wt/k$. At most one side of
each split contributes.

\begin{proposition}[Initial classes]\label{prop:classes}
For $k\ge1$, $m_i\ge0$ and $N\ge\max(0,2g-1)$ set
$b_{h,I}=kK_{h,I}-\wt(I)$ and
$a_{h,I}=(h-b_{h,I})_+$. With $\lambda$ the Hodge class,
\begin{equation*}\tag{10.3a}\label{eq:divexact}
 \sC_{g,n,1}=-\lambda-\binom{k}{2}\kappa_1
 +\sum_i\binom{m_i}{2}\psi_i
 -\sum_{(h,I)}\binom{a_{h,I}}{2}\delta_{h,I}.
\end{equation*}
In particular $k^{-2}\sC_{g,n,1}=-\Theta(t^{(k)})+O(k^{-1})$
along the sequences of Theorem~\ref{thm:comparison}.
If also $m_i\le k$ for every $i$, the classes $\sC_{g,n,d}$ are polynomial
of degree at most $2d$ on the closed chambers cut out by stable
rational tails $\wt(I)=k(|I|-1)$, and
\begin{equation}\label{eq:small}
 k^{-2d}\sC_{g,n,d}=\frac{(-\Theta(t^{(k)}))^d}{d!}+O(k^{-1}).
\end{equation}
These statements include the algebraic endpoints $m_i=0,k$.
\end{proposition}
\begin{proof}
Let $E_{h,I}$ be the corresponding vertical side of the universal
curve and put $M=L_k(-\sum a_{h,I}E_{h,I})$, omitting zero terms.
At a general separating node at most one side is twisted since
$N\ge g$. Both corrected degrees are at least the respective genera.

On a side $C$ of genus $h$ gaining $a\ge0$ in degree, write
$b'$ for the corrected degree and $p$ for the node. For
$\epsilon=0,1$ start with
\[
 K_C^k\Big((k+a-\epsilon)p+\sum_{i\in I}(k-m_i)_+x_i\Big).
\]
In positive genus this has vanishing $H^1$ by degree if
$k+a-\epsilon+\sum_{i\in I}(k-m_i)_+>0$. Impose the orders $m_i-k$
for $m_i>k$ successively at general points. Each imposes independent
conditions up to the remaining dimension by the nonvanishing of
the Wronskian in characteristic zero. As $b'-\epsilon\ge h-1$,
Riemann--Roch gives $H^1(C,M|_C(-\epsilon p))=0$. In genus zero
the same conclusion follows from the final degree alone.

This always works for $\epsilon=0$. A side losing degree also has
vanishing $H^1$, since its corrected degree in its own genus $h$
is $N-(g-h)\ge2h-1$. For $\epsilon=1$ we need only one side.
If $a>0$ the gaining side evaluates bijectively since $b'=h$.
Without a twist either side works for $k\ge2$. For $k=1$ we have
$\sum_i(1-m_i)\ge1$, so choose a side carrying a mark with $m_i=0$.
Normalization gives $H^1(M_0)=0$ on the general split fiber.
On smooth and irreducible one-node fibers use duality. For $k=1$
the hypotheses force $n>0$, so the ambient bundle still has base
change. Thus the saturation and length argument of
Section~\ref{sec:ord} applies also at these endpoints.

Relative Riemann--Roch gives
$c_1(\pi_!L_k)=\lambda+\binom{k}{2}\kappa_1-\sum_i\binom{m_i}{2}\psi_i$.
Indeed the constant term is $c_1(\pi_!\cO)=\lambda$, and the
linear and quadratic terms come from
$\pi_*(c_1(L_k)(c_1(L_k)-c_1(\omega_\pi)))/2$.
At a generic split with $a=a_{h,I}>0$ we have
$H^0(C,M|_C(-p))=0$ by the evaluation above. This space
contains $H^0(C,L_k|_C(jp))$ for $0\le j<a$. Hence over the
local discrete valuation ring $H^0(M)=H^0(L_k)$ by restriction,
and $H^1(M)=0$ by Nakayama. Since $\rho_C=2h-1$ and
$b_{h,I}=h-a$, the length formula gives
$\nu_k=\Phi(a\mathbf1_C)=a(a-1/2)-a^2/2=\binom a2$,
with zero order at every untwisted prime.
Since $\det\mathcal E_k=\mathcal D_k(P_k)$,
pushing $-c_1(\mathcal E_k)$ down proves \eqref{eq:divexact}.
Each interior wall of \eqref{eq:theta} contributes a nonzero effective divisor
times a quadratic factor to the leading class.

Now let $p_i=k-m_i\ge0$. Only rational tails with $p(I)<k$
are twisted. Their maximal members are disjoint, since two
overlapping nonnested tails would cover a rational curve and
force $N<0$. All descendant tails of a twisted tail are twisted.
The twist on each such side adds $k-p(I)$ to its total
degree, making it zero. Internal twists preserve that total.
Subtracting child degrees gives zero on every removed component,
so $M$ is trivial on each removed tree. On the retained side
the attachment now has weight $k-(k-p(I))=p(I)$.

The remainder is nonempty. Otherwise contracting the disjoint
maximal removed trees would give a connected graph with every
vertex of valence one, hence a single edge. The two tails would
cover a genus-zero curve with $\sum_i p_i<2k$, contradicting
$N\ge0$. On the connected remainder $Y$ the restriction is
$\omega_Y^k(\sum P_jx_j)$ with the resulting weights. On a component
of genus $h$ with $l$ node branches and weight sum $P$, the dual
bundle $\omega_Y\otimes M^{-1}|_Y$ has degree
$-(k-1)(2h-2+l)-P\le0$. Indeed a rational tip has $P\ge k$ by
maximality, and on an isolated rational curve use $N\ge0$.
The total degree $2g-2-N$ is negative. A section vanishes on a
negative component and hence successively on all its neighbors.
Duality and reattachment give $H^1(M)=0$ on every fiber.
The map $M\to\logcan^k$ is generically nonzero on each retained
component. A section in the kernel on a fiber vanishes on those
components and hence on every removed tree, where it is determined
by its value at the attachment. Thus the map on sections is
injective on every fiber. By cohomology and base change,
$\pi_*M\subset\mathcal H_k$ is a subbundle. Its projectivization
agrees with the prescribed locus over smooth curves and is its
closure, with total class $c(\pi_*M)^{-1}$.
The class $c_1(M)$ is linear on each closed chamber. By
Riemann--Roch $\ch_j(\pi_*M)$ has degree at most $j+1$ in the
parameters. Hence only $d$ copies of $\ch_1$ can reach degree $2d$
in the inverse Chern class. This gives \eqref{eq:small} by
\eqref{eq:divexact}, since here every nonzero $a_{h,I}$ has $h=0$.
\end{proof}

\smallskip\noindent\emph{Sharpness on the five-pointed sphere.}
Take $k$ sufficiently large and divisible by four, with
$m_i=k/4$ and $\eta=1$.
All component degrees are positive both for $u$ and for
$\widetilde t$. Thus $P_k=Z_a=0$ and
$E_k=\pi_*L_k$ extends as a subbundle of $\mathcal H_k$.
Indeed normalization on a rational tree gives vanishing of
$H^1$ and the fiber maps are injective. We claim
\begin{equation*}\tag{10.4a}\label{eq:fivecorrection}
\begin{aligned}
 \int_B(T_{k,1})^2-\sigma^4 A_2(\widetilde t)
   &=\frac{65}{64k^2}-\frac5{16k^3}-\frac5{16k^4},\\
 \int_B T_{k,2}-\frac12\int_B(T_{k,1})^2
   &=\frac{59}{384k}-\frac{11}{64k^2}-\frac1{48k^3}.
\end{aligned}
\end{equation*}
The first difference shows that the first remainder in
\eqref{eq:correction} has optimal order. The second shows that $\int_B T_{k,2}$ differs
from $\sigma^4 A_2(\widetilde t)/2$ by a term of order $k^{-1}$.

Put $Q=\sum_i\psi_i$. The genus-zero descendant formula gives
$\int_{\Bbar}(\kappa_1^2,\kappa_1 Q,Q^2)=(5,15,45)$, where
the first entry follows by forgetting twice,
\[
 \int_{\Mb_{0,5}}\kappa_1^2
   =\int_{\Mb_{0,7}}\psi_6^2\psi_7^2
    -\int_{\Mb_{0,6}}\psi_6^3=6-1.
\]
Here we used $\pi^*\kappa_1=\kappa_1-\psi_6$ for the map
forgetting the sixth mark. Apply \eqref{eq:fixedfirst} with
$P_k=0$ and let $a\to\infty$ in \eqref{eq:graphint}, since
$Z_a=0$ for every $a$. The first line of \eqref{eq:fivecorrection}
subtracts the self-intersection of $\sigma^2\delta(\widetilde t)$
from that of $\delta_k$. The latter is $5c^2$ and the former is
$5(c-1/(4k^2))^2$ for $c=13/32-1/(8k)$.

By \eqref{eq:testclass} and the projective bundle formula the
second difference is $k^{-4}\int_{\Bbar}\ch_2(E_k)$. To compute
it put $J(u)=u(u-1)(2u-1)/12$. By Riemann--Roch,
$R(u)=\ch_2(\pi_!\logcan^u)$ is cubic with leading coefficient
$\kappa_2/6$. We have $R(0)=0$ in genus zero and
$R(1-u)=-R(u)$ by relative duality, since replacing
$\logcan^{1-u}$ by $\logcan^{1-u}(-\sum_i x_i)$ removes
only trivial lines by residue. Thus $R(u)=J(u)\kappa_2$.
At mark $i$ the successive quotients for the imposed orders
have first Chern classes $l\psi_i$, $0\le l<m_i$. Therefore
\[
 \int_{\Bbar}\ch_2(E_k)
   =\int_{\Bbar}\left(J(k)\kappa_2-\sum_i J(m_i)\psi_i^2\right)
   =J(k)-5J(k/4),
\]
which gives the second line of \eqref{eq:fivecorrection}.
The algebraic intersection identities hold for every positive
multiple of four. The analytic statement uses \eqref{eq:testclass}
for sufficiently large $k$.

\subsection{Relative holonomy at integral angles}
We describe the behavior of the relative cup product when a
peripheral rotation becomes the identity. Fix a topological
marking locally and a base frame off the marked points. Denote
the holonomy by $\rho_t$ and the positively oriented peripheral
loops by $\gamma_i$. For a variation in a base direction at
fixed angles, use the right logarithmic derivative
$u(\gamma)=\dot\rho_t(\gamma)\rho_t(\gamma)^{-1}$. It is a
cocycle with coefficients in the adjoint local system. The
relative condition asks for $Z_i$ with
\begin{equation}\label{eq:peripheral}
 u(\gamma_i)=(1-\operatorname{Ad}_{\rho_t(\gamma_i)})Z_i .
\end{equation}
We evaluate the relative Goldman pairing on such cocycles,
using the normalization fixed in the introduction.

\begin{lemma}[Dependence of the relative pairing on the angles]\label{lem:relative}
The holonomy pullback of the relative form is real analytic
in the positive angles, including at simultaneous positive integral
turns. It extends continuously to prescribed cusp angles when the
other angles are held fixed.
\end{lemma}
\begin{proof}
In a cone coordinate at a positive angle the developing map
on the universal cover of the punctured disk can be written,
up to a hyperbolic isometry, as
$\ii(1-z^{t_i})/(1+z^{t_i})$ \cite[\S4]{Mon}. This describes
the peripheral conjugacy class for each fixed metric.
On a compact core let $R_i=1-\operatorname{Ad}_{\rho_t(\gamma_i)}$
and $u_i=u(\gamma_i)$. These matrices and vectors are real analytic
in the positive angles by the frame equations along fixed paths
and Section~\ref{sec:geometry}. Away from the identity, $R_i$
has rank two and $u_i$ belongs to its image by constancy of the
peripheral conjugacy class along the base.

Near an integral turn $l>0$, put $x=t_i-l$. Both $R_i$ and $u_i$
vanish on $x=0$, since the peripheral element is identically the
identity there. Divide both by $x$ analytically. The eigenvalues
of $R_i/x$ off that hyperplane are $0,(1-e^{\pm2\pi\ii x})/x$.
Their limits $0,\mp2\pi\ii$ show that the divided matrix still
has rank two. Its image contains $u_i/x$ by continuity. Solving
with a nonzero minor of order two gives analytic primitives
$Z_i$ in \eqref{eq:peripheral}, even at simultaneous integral turns.

With the left-module convention
$\dif Z(\gamma)=\operatorname{Ad}_{\rho_t(\gamma)}Z-Z$,
\eqref{eq:peripheral} says that the boundary restriction of $u$
is $\dif(-Z_i)$. Cup the resulting relative lift with the second
absolute cocycle and evaluate on the relative fundamental class
using the invariant bilinear form.
A change of primitive pairs a parallel section of the boundary
circle with the restriction of the second class, which vanishes
by \eqref{eq:peripheral}. This computes the Goldman pairing on
the image of relative in absolute cohomology without a smoothness
assumption on a character variety. On a finite cell structure it
uses only finitely many matrix operations, proving analyticity.

At prescribed cusps the holonomies and base derivatives converge
by Section~\ref{sec:geometry}. A nontrivial parabolic still gives
$R_i$ of rank two, so the same minor argument gives continuous
primitives. For any other turn held at an integer take the zero
primitive throughout. This proves the cusp assertion.
\end{proof}

\subsection{Normalization and conclusion}\label{sec:identify}
\begin{proof}[Conclusion of the proof of Theorem~\ref{thm:comparison}]
For $D=0$ the assertion is the degree-zero mass identity.
Assume $D>0$. Take the open set $0<t_i<1/2$, $\sum t_i<1$.
Let $Q$ be a holomorphic quadratic differential with at most
simple poles at the marks. The representatives $b=\bar Q/\rho$
span the tangent space by the positive definite pairing with
quadratic differentials. Off the marks $A_b=0$. Cut $b$ off on
disks of radius $\epsilon$ using cutoffs with derivatives
$O(\epsilon^{-1})$. Since $b=O(|z|^{1-2t_i})$ there, the resulting
$b_\epsilon$ converge in class and in $L^2(\mu)$, with
$\|A_{b_\epsilon}\|_2^2=O(\sum_i\epsilon^{2-4t_i})$. In
\eqref{eq:trial}, comparison with $f=0$ now gives
$G([b],[b])=\|b\|_\mu^2$. For harmonic representatives $b_a$
of the coordinate tangents, polarization and
$2\pi V\,\dif\mu=\dif A_{\rm hyp}$ give
\[
 4\pi^2\Omega=\ii\sum_{a,b}
 \left(\int_C b_a\overline{b_b}\,\dif A_{\rm hyp}\right)
                  \dif s_a\wedge\dif\bar s_b .
\]
For $n>0$ the proportionality of the dual tensors in
\cite[Theorem 1.2]{Mon} makes $\Omega$ a constant multiple of
the holonomy pullback. For $n=0$ the calculation needs no cutoff
\cite{Wol}, and the same proportionality follows from
\cite[Proposition 2.5 and \S2.7]{Gol}. In both cases our
length--twist convention fixes the sign by positivity. We
determine the scale by integration. In this range every vertex
degree is positive, so
$\mathcal A_a=\cO$ and $Z_a=0$ for every $a$.
Letting $a\to\infty$ in \eqref{eq:graphint} gives
\[
 \int_B\frac{\Omega^D}{D!}
 =\int_{\Bbar}\frac{\delta^D}{D!}.
\]

For $n>0$ every pair of angles has sum less than $2\pi$.
Substituting $L_i=2\pi\ii t_i$ in \cite[Corollary 1.2]{AN} and
dividing the degree-two class by $4\pi^2$ gives precisely
$\delta$. For $n=0$ use the closed-surface volume formula
\cite{Mir}. We use orbifold integration on both sides, including
the generic stabilizer in types $(1,1)$ and $(2,0)$. Thus the right
side is the positive normalized Weil--Petersson volume.
The proportionality factor
between $\Omega$ and $\omega_t/(4\pi^2)$ has $D$th power one,
so it is one.

By \eqref{eq:deligne} and Lemma~\ref{lem:relative}, both forms
are real analytic in the angles on the connected domain
$t_i>0$, $\sum_i t_i<K$. They agree throughout that domain.
Continuity with the remaining angles fixed gives equality at
cusps. Apply this identification in Proposition~\ref{prop:mixed}
to obtain \eqref{eq:jointwp}, the mixed assertion for the means,
and in particular \eqref{eq:main}. Degree zero follows from the
fiber mass identity.

For uniformity write $t$ for a tuple of targets, $L(t)$ for
the corresponding product of the $U_{d_i}$ and $Z$ for the
random product. Given $t^{[l]}\to t$, choose rounded levels
with minimum at least $l$ such that
\[
 \int_B\EE|Z_l-L(t^{[l]})|_\Lambda\,\Lambda^D<1/l .
\]
The order ratios tend to $t$. Applying the sequence assertion
to $Z_l$ with limit $L(t)$ proves
$\int_B|L(t^{[l]})-L(t)|_\Lambda\,\Lambda^D\to0$. Failure of
uniform convergence on a compact set would now contradict this
continuity and the sequence assertion along a convergent subsequence
of target tuples. The argument works for any positive integer
rounding whose ratio errors tend uniformly to zero on that set.
\end{proof}

\subsection{Signature and orientation}\label{sec:signature}
Put $b_*=\#\{i:t_i\in\ZZ_{>0}\}$ and
$P=\sum_{t_i>0}(\lceil t_i\rceil-1)$. We claim that the positive,
negative and zero indices of $G$ are $(D-P-b_*,P,b_*)$.
For $m_i=\max(1,\lceil kt_i\rceil)$ these are eventually the two
upper bounds and the implied lower bound on nullity in
Lemma~\ref{lem:hodge}. They pass to $G$ by convergence in measure
in the proof of Corollary~\ref{cor:local}. Indeed a violation
at one point would persist on an open set, a positive distance
from the closed set of matrices satisfying the bounds.

For the upper bound on nullity we use a criterion that also
applies to the flat limit in Section~\ref{sec:rationalcontact}.
Choose representatives $b$ linearly, supported off the marks.
Let $f_b$ be the bounded minimizer of Lemma~\ref{lem:lift} and put
$\eta_b=(\bar\partial f_b-A_b)/c_0$. Optimality and polarization
of \eqref{eq:trial} give
\begin{equation}\label{eq:kerneltest}
 \partial_z\eta_b=\rho f_b,\qquad
 G(b,c)=\int b\bar c\,\dif\mu+\int\eta_b\overline{A_c}\,\dA
\end{equation}
for every smooth Beltrami tensor $c$ supported off the marks,
without restricting $c$ to the chosen representatives. Indeed
take the minimizer for this $c$ and use optimality against $f_c$.

Only \eqref{eq:kerneltest}, boundedness of $f_b$, linearity in
$b$ and $\eta_b\in L^2$ are needed now. Put $W_b=\eta_b/\rho$.
Then $(\partial_z+a_\rho)W_b=f_b$ and integration by parts gives
$G(b,c)=\int(b-\bar\partial W_b)\bar c\,\dif\mu$.
In the kernel $\bar\partial W_b=b$ distributionally off the marks.
The field is
holomorphic in every punctured marked disk and has at worst a
pole, since $\rho W_b$ is square integrable and $\rho$ has a
power lower bound. If the leading exponent $j$ is nonpositive,
then $\partial_z\log(\rho|W_b|^2)=f_b/W_b$ is bounded near the
puncture. For $z=re^{\ii\theta}$ the radial derivative of the
logarithm is $2\operatorname{Re}(e^{\ii\theta}f_b/W_b)$. Integration
along a radius gives a finite positive limit for $\rho|W_b|^2$.
This excludes a cusp and forces $j=1-t_i$ by the cone
asymptotic. Hence taking the coefficients of $z^{1-t_i}$ at the
positive integral turns injects the kernel into $\CC^{b_*}$.
Indeed, if they all vanish, $W_b$ extends smoothly and vanishes
at every mark, so $b$ represents zero. This proves the claim.

Consequently the top form is nowhere zero away from the positive
integral turns and vanishes at them. With the complex orientation,
\begin{equation}\label{eq:sign}
 \int_B|U_D(t)|=(-1)^{\sum_i\lfloor t_i\rfloor}\V_{g,n}.
\end{equation}
The integral of the absolute Weil--Petersson density is
$(4\pi^2)^D|\V_{g,n}|$. If $b_*>0$, \eqref{eq:split} also gives
$T_{k,d}=U_d=0$ for $d>D-b_*$ for the indicated rounding and large $k$.

By the identification just proved, \eqref{eq:graphint} gives
\eqref{eq:targetbridge} for all closed tests. For $D=0$ this is
the degree-zero identity. The calculation of
Section~\ref{sec:newton} gives \eqref{eq:answer}, and
Proposition~\ref{prop:kernel} with its degree count proves
the remaining assertions of Theorem~\ref{thm:graph}.
By \eqref{eq:testclass} the limits of $k^{-2d}\sC_{g,n,d}$ in
cohomology are $(-1)^d[U_d(t)]$ in the stated finite-area
convention. The graph formula concerns these limits, with no
assertion of finite-order polynomiality in arbitrary genus above
one turn.

\subsection{Joint variation of mixed first moments}\label{sec:jointfirst}
We prove Theorem~\ref{thm:correction}. To compare gradients
when all lists vary, we write a derivative of the graph cost
as a difference of two concave functions of the lengths. The
curvature estimate of Section~\ref{sec:bridge} will then apply
to the cost and both terms of this difference.

\smallskip\noindent\emph{A sharp graph estimate.}
First work with one list $t$. Write $v(l)$ for the vertex
carrying leg $l$ and
\[
 K_v=2g_v-2+n_v,\qquad
 f_v=-d_v=\sum_{v(l)=v}t_l-K_v .
\]
Here $n_v$ counts all flags, including the legs. Contract all zero-length edges first, adding the sources at each
merged vertex. On the resulting connected graph let $A$ be the
Laplacian with conductances $1/\ell_e$ and $A^+$ its Moore--Penrose
inverse. Put
\[
 R_{\rm eff}=\max_{v,w}(e_v-e_w)^tA^+(e_v-e_w)\le L_* ,\qquad
 B(b)=\tfrac12\bigl(\|b\|_1+|\textstyle\sum_v b_v|\bigr).
\]
Set $R_{\rm eff}=0$ for one vertex. The path-current comparison
proves the inequality. For $\sum f_v\le0$ maximize
$f\cdot z-z^tAz/2$ over $z\ge0$, normalizing $\min z=0$.
The optimizer is unique with this normalization, and satisfies
$Az\ge f$, with equality wherever $z_v>0$. At zero total source
it is the normalized solution of $Az=f$; its currents realize
the primal minimum as well. Write $\mathcal F_t$ for the value.

For a change $t\mapsto t+h$, let $b=f'-f$ and $w=z'-z$.
The two variational inequalities give $q:=w^tAw\le b\cdot w$.
Both optimizers have minimum zero, so $\min w\le0\le\max w$.
The resistance inequality and a decomposition into positive and
negative entries of $b$ give
\[
 (\operatorname{osc}w)^2\le R_{\rm eff}q,\qquad
 b\cdot w\le B(b)\operatorname{osc}w,
 \qquad \|w\|_\infty\le R_{\rm eff}B(b).
\]
Testing the old optimizer and completing the square prove
\begin{equation*}\tag{10.7a}\label{eq:costderivative}
 \begin{aligned}
 0\le\mathcal F_{t+h}-\mathcal F_t-b\cdot z
 &\le b\cdot w-\tfrac12q\le\tfrac12 R_{\rm eff}B(b)^2,\\
 \mathcal F_{t+h}-\mathcal F_t-b\cdot z
 &\le\tfrac12b^tA^+b\le\tfrac18 R_{\rm eff}\|b\|_1^2
                  \quad\text{if }\sum_v b_v=0.
 \end{aligned}
\end{equation*}
For the second line maximize $b\cdot w-w^tAw/2$ over all $w$
modulo constants. In particular the first line is at most
$R_{\rm eff}\|h\|_1^2/2$; at fixed total angle the second is at
most $R_{\rm eff}\|h\|_1^2/8$.
Both constants are attained. On one edge of length $\ell$ separating
the pairs $(1/2,1/2,1/4,1/4)$ on a sphere, the increments
$(\epsilon,0,0,0)$ and $(\epsilon,0,-\epsilon,0)$ give cost
$\ell\epsilon^2/2$ for $0<\epsilon<1/4$.

On $\Delta$, $\|f\|_1\le2K$ and $B(f)\le K$.
Comparison with the zero source gives $\|z\|_\infty\le K R_{\rm eff}$.
The same estimates hold for bounded signed lists of total at most
$K$. They also show that the normalized zero-total potential is
the continuous limit from negative total sources. This normalization
fixes the derivative pointing into the closed simplex.

\smallskip\noindent\emph{Grounded graphs.}
For each nonempty set $S$ of vertices fix the potential to
zero on $S$. Let $G_S$ be the inverse of the principal submatrix
of $A$ off $S$, extended by zeros. The maximum principle gives
$z\ge G_S f$ since $z-G_S f$ is superharmonic off $S$ and
nonnegative on $S$. Equality holds when $S$ is the zero set
of $z$. Thus $z_i=\max_S(G_S f)_i$.

The energy $E_S(b)=b^tG_S b$ is the minimum of
$\sum_e\ell_e x_e^2$ over flows with divergence $b$ prescribed
off $S$, by the normal equations. It is concave, homogeneous
and nondecreasing in the lengths. Each optimal flow has
$|x_e|\le\|b\|_1$ at positive lengths. For an edge with nonzero flow, cut at
a nonzero potential level strictly between the endpoint values
and take the side disjoint from $S$. All crossing flows have the same sign.
This gives uniform Lipschitz bounds for bounded sources.
Contraction adds sources and grounds a merged vertex if any
constituent is grounded. Route the remaining internal demands on spanning trees of the
zero-length components, letting a grounded vertex absorb the balance
when present. This gives a chosen minimizing lift of the contracted
flow. Arbitrary zero-cost circulations need not be bounded.
The energy agrees with the contracted value: a fixed such lift gives
the upper limit as the zero lengths decrease, and monotonicity gives
the lower limit.

Fix $i=v(l)$, write $e_i$ for its coordinate vector, and put
\[
 P_S=\tfrac14 E_S(f+e_i),\qquad Q_S=\tfrac14 E_S(f-e_i),\qquad
 c(S)=\prod_{v\in S}(2^{K_v}-1),
\]
\[
 P_l^+=\sum_{S\ne\varnothing}c(S)P_S,\qquad
 P_l^-=\min_{S\ne\varnothing}(P_l^+-P_S+Q_S).
\]
Polarization gives $z_i=P_l^+-P_l^-$. Since $K_v\ge1$,
every term inside the minimum is a nonnegative combination
of energies. A minimum of concave functions is concave.
For any contraction $\pi$, additivity of $K_v$, including
under loop contraction, gives
\[
 \sum_{\pi(S)=T}c(S)
  =\prod_{u\in T}\left(\prod_{v\mapsto u}2^{K_v}-1\right)=c(T).
\]
Every nonempty $T$ occurs. This accounts for the multiplicities
when distinct sets become identical under contraction. Both
$P_l^\pm$ therefore satisfy the hypotheses of
\eqref{eq:universalmesh}. The constants are uniform since
$\sum_v K_v=K$ and we work at fixed $(g,n)$.

\smallskip\noindent\emph{An estimate for intersections.}
Write $\langle\prod_i A_i\rangle_\eta$ for pairing with
$[\eta]$ on a common smooth modification. We allow bounded
linear combinations of $[H]$, the classes $C[H]-[Z_a(P)]$
above and bounded families of smooth base classes.
All products of $j$ such factors have uniformly bounded
pairings. Indeed take $\eta$ strongly positive and closed,
split the smooth classes into differences of semipositive
ones by adding multiples of $H$, and replace the semipositive
factors successively by $C[H]$, dropping effective subtractions.
For general closed $\eta$ add a multiple of $H^{D-j}$ separately
to its real and imaginary parts and use linearity.

If one factor is a boundary divisor $E$ whose coefficients have
absolute value at most $\epsilon L_*$, then its pairing with
$j-1$ allowed factors is $O_\eta(\epsilon)$. Indeed
$\epsilon\partial\pm E$ are effective for the total boundary
pullback $\partial$, whose class has a fixed smooth representative
downstairs. In this argument only one error divisor is paired
at a time, against semipositive factors before taking linear
combinations. By \eqref{eq:universalmesh}, changing the mesh
denominator from $a$ to $a'$ one factor at a time costs
$O_\eta(1/a+1/a')$ on a common refinement. Thus the pairings
for a fixed tuple of functions and base classes have limits
with error $O_\eta(1/a)$.

\smallskip\noindent\emph{Joint regularity.}
Define
\[
 B_a(t)=\delta(t)+[Z_a(\mathcal F_t)],\qquad
 J_\eta(\mathbf t)=\lim_{a\to\infty}
      \left\langle\prod_i B_a(t^{(i)})\right\rangle_\eta .
\]
Here $B_a(t)$ denotes a class and the mesh $a$ is independent
of the levels. Put
\[
 D_{a,l}(t)=\partial_l\delta(t)+[Z_a(P_l^+)]-[Z_a(P_l^-)].
\]
For a change $h$ in coordinate $l$ of one list,
$B_a(t+h e_l)-B_a(t)-hD_{a,l}(t)$ has a smooth base part
$O(h^2)$ and boundary coefficients $O((h^2+1/a)L_*)$ by
\eqref{eq:costderivative} and \eqref{eq:universalmesh}.
Pair with the other factors and first send $a$ to infinity.
The linear coefficient has a limit by the same mesh estimate,
so
\begin{equation*}\tag{10.7b}\label{eq:jointgradient}
 \partial_{i,l} J_\eta(\mathbf t)=\lim_{a\to\infty}
 \left\langle D_{a,l}(t^{(i)})
               \prod_{q\ne i}B_a(t^{(q)})\right\rangle_\eta .
\end{equation*}
At a zero coordinate this gives the right derivative.

Compare two tuples at distance $r$ by changing the factors on
the right one at a time. In the derivative factor use the
estimate on $z'-z$ before rounding. For the others use
$|\mathcal F_{t'}-\mathcal F_t|\le C L_*\|t'-t\|_1$
by \eqref{eq:dual}. In either case the smooth change is $O(r)$
and the boundary coefficients are $O((r+1/a)L_*)$.
The remaining factors involve at most one $D_{a,l}$, a bounded
combination of allowed classes. Thus \eqref{eq:jointgradient}
varies by $O_\eta(r)$. Integration along coordinate segments
through the interior of the simplex gives the joint Taylor estimate
with uniform quadratic remainder. The graph constants above are
uniform on $\Delta$ and on bounded signed lists of total at most $K$.
Density therefore extends both the value and its Lipschitz gradient
to $\Delta^j$, including the zero-area face. At fixed mesh the
resistance and mesh estimates give the same face value as this
continuous extension.

\begin{proof}[Conclusion of the proof of Theorem~\ref{thm:correction}]
For one list use the notation on the diagonal of
\eqref{eq:correction}.
The same shift removes the linear terms from both the
determinant class and the boundary orders. In the rational Picard
group of the universal curve we have
\[
 c_1(L_k)-\tfrac12 K_\pi
   =(k-\tfrac12)\big(c_1(\logcan)-\textstyle\sum_i\widetilde t_i x_i\big).
\]
Consequently $\mathbf D-\rho/2=k\sigma d(\widetilde t)$,
$r=k\sigma V(\widetilde t)$, and relative Riemann--Roch gives
\[
 \delta_k=\sigma^2\delta(\widetilde t)+k^{-2}
 \left(\lambda_{\rm Hodge}-\tfrac18
       (\kappa_1-\textstyle\sum_i\psi_i)\right).
\]
Here $\lambda_{\rm Hodge}=c_1(\det R\pi_*\cO)$ and
$\pi_* K_\pi^2=\kappa_1-\sum_i\psi_i$.

Now take $a=\max_i k_i^2$ and resolve the determinant ideals
and the mesh ideals at all $\widetilde t^{(i)}$ together.
For each list, suppressing its index, Proposition~\ref{prop:ideal}
and \eqref{eq:universalmesh} give
\[
 \left|\operatorname{ord}\big(P_k/k^2
       -\sigma^2 Z_a(\mathcal F_{\widetilde t})\big)\right|
 \le \left(\frac{\max(c_g,1/8)}{k^2}
               +\frac{\sigma^2}{a}\right)L_* .
\]
Indeed the cost for $\mathbf D-\rho/2$ is
$k^2\sigma^2\mathcal F_{\widetilde t}$. The smooth class
error is $O(k^{-2})$ by the preceding Riemann--Roch identity.
For the analytic grid, all shifted lists lie in $\Delta$, since
$V(\widetilde t)=r/(k-1/2)>0$. The uniform pairing bounds used here,
including at bounded rank, are established in
Section~\ref{sec:uniformclosed}.
The factors $X_i=C_{k_i}[H]-[S_i]$ in \eqref{eq:fixedfirst}
are allowed in our intersection estimate as well. In fact
$S_i$ is semipositive and $L[H]-[S_i]$ is a sum of an effective
and a semipositive class for uniform $L$ by \eqref{eq:scalarclass}.
Replacing $X_i$ by $\sigma_i^2 B_a(\widetilde t^{(i)})$
successively and using $1/a\le1/k_i^2$ proves the first line
of \eqref{eq:correction} with $J_\eta$ in place of $\mathcal I_\eta$.

To identify $J_\eta$, take a common level and standard rounding
for any tuple of targets. Theorem~\ref{thm:comparison} gives
$\mathcal I_\eta$ as the limit of the mixed integrals. The estimate
just proved and continuity of $J_\eta$ give $J_\eta$ as the same
limit.
Finally $\widetilde t^{(i)}-u_i=(u_i-\mathbf1)/(2k_i-1)$ and
$(\sum_i k_i^{-1})^2\le j\sum_i k_i^{-2}$ give the second
line by the joint Taylor estimate.
\end{proof}

\subsection{Finite first moments and the mixed discrepancy}\label{sec:square}
For a fixed order the first moment defines a class on $\Bbar$.
By \eqref{eq:mixedclass}, products on $B$ are computed on a
common modification. We first give a condition under which
the individual classes can be multiplied directly on $\Bbar$.

\begin{proposition}[Exact first correction]\label{prop:exactfirst}
In the diagonal case of Theorem~\ref{thm:correction}, for
sufficiently large $k$ put
\[
 B_-=\sum_{b_{h,I}<h}\delta_{h,I},\qquad
 R_k=\lambda_{\rm Hodge}-
      \tfrac18\big(\kappa_1-\textstyle\sum_i\psi_i+B_-\big).
\]
The sum runs over oriented stable separating splits as in
\eqref{eq:theta}. In cohomology,
\begin{equation}\label{eq:firstremainder}
 [T_{k,1}]=\sigma^2\Theta(\widetilde t)+k^{-2}R_k .
\end{equation}
If $1\le m_i\le k$ for every $i$, then for $1\le j\le D$ and
every smooth closed test $\eta$ of complementary bidegree,
\begin{equation}\label{eq:pullpower}
 \int_B (T_{k,1})^j\eta
 =\int_{\Bbar}\big(\sigma^2\Theta(\widetilde t)+k^{-2}R_k\big)^j[\eta].
\end{equation}
\end{proposition}

\begin{proof}
Since $(k-\tfrac12)(\widetilde t(I)-K_{h,I})=h-b_{h,I}-\tfrac12$,
the contributing sides are exactly those in $B_-$. For
$a=(h-b_{h,I})_+$ one has
\[
 \binom a2-\tfrac12(a-\tfrac12)_+^2=-\tfrac18{\bf1}_{a>0}.
\]
Apply \eqref{eq:testclass} and \eqref{eq:divexact}, using
$\binom x2=(x-1/2)^2/2-1/8$ for the other coefficients.
This gives \eqref{eq:firstremainder}. Under the additional
hypothesis, the subbundle in Proposition~\ref{prop:classes}
pulls back to $\mathcal E_k$ on $B_k$, since the maps to the
Grassmannian agree over $B$. Thus $X=c_1(\mathcal E_k)/k^2$
in \eqref{eq:fixedfirst} is the pullback of $[T_{k,1}]$ and
the projection formula gives \eqref{eq:pullpower}.
\end{proof}

With four marks on the sphere and $m_i=k/4$ for $4\mid k$,
the integrated correction in \eqref{eq:firstremainder} is
$3/(8k^2)$. Thus the order of the error in the first line of
\eqref{eq:correction} is already sharp for $j=1$.

\begin{theorem}[Mixed discrepancy on a twice-marked torus]\label{ex:torussquare}
Let $(g,n)=(1,2)$. Take positive order vectors $\wt,\wt'$ at
levels $k,\ell$ with both ratio vectors in a fixed compact subset
of the positive-area domain. Write $T_1,T_2$ for the first moments.
Set
\[
 q=\max(0,m_1-k,m_2-k),\qquad
 r=\max(0,m'_1-\ell,m'_2-\ell),\qquad d=\gcd(q,r),
\]
using $\gcd(0,0)=0$. For sufficiently large levels the square satisfies
\begin{equation}\label{eq:squaredefect}
 \int_B T_1^2-\int_{\Bbar}[T_1]^2
       =-\frac{q^2(q^2-1)}{24k^4}.
\end{equation}
More generally, even if the excesses occur at different marks,
\begin{equation}\label{eq:mixeddefect}
 \int_B T_1T_2-\int_{\Bbar}[T_1][T_2]
       =-\frac{q^2r^2-q^2-r^2+d^2}{24k^2\ell^2}.
\end{equation}
For any two positive-area targets $t,s$, put
$p(t)=\max(0,t_1-1,t_2-1)$. Then
\begin{equation}\label{eq:mixedlimit}
 \int_B U_1(t)U_1(s)-\int_{\Bbar}\Theta(t)\Theta(s)
       =-\frac{p(t)^2p(s)^2}{24}.
\end{equation}
\end{theorem}

At $\wt/k=(5/4,1/4)$ with $4\mid k$, the difference in
\eqref{eq:squaredefect} is $-1/6144+1/(384k^2)$. The limiting
value is twice the parallel-edge contribution in
Example~\ref{ex:torus}, as required by $U_1(t)^2=2U_2(t)$.

\begin{proof}
\emph{Exceptional divisors.}
On the common modification $f\colon Y\to\Bbar$ put
$E_q=P_k-f^*f_*P_k$ for the first list, and define $E'_r$
similarly for the second. By \eqref{eq:scalarclass} and
\eqref{eq:mixedclass} with one factor,
$X_1=f^*[T_1]+[E_q]/k^2$ and $X_2=f^*[T_2]+[E'_r]/\ell^2$.
Apply \eqref{eq:mixedclass} with both factors. Projection shows
that the discrepancy is $(k^2\ell^2)^{-1}\int_Y E_q E'_r$.
The fixed-level identity holds uniformly for large levels on
the given compact set, since any countersequence with
$\min(k,\ell)\to\infty$ has a subsequence on which both ratios
converge. If $q=0$, the subbundle in the proof of
Proposition~\ref{prop:exactfirst} gives $[E_q]=0$, and similarly
if $r=0$. We may therefore suppose $q,r>0$.

Consider the first list, labelling its deficient component first.
Put $N=2k-m_1-m_2>0$.
The only point supporting a discrepancy is the curve with two
rational components, each carrying one mark, joined by two nodes.
Indeed, on irreducible fibers $H^1(L_k)=0$ by degree.
At a separating node the rational tail carries both marks.
Twist by subtracting $(m_1+m_2-k)$ times the tail. The corrected
bundle is trivial on the tail and has degree $N$ on the
irreducible genus-one side, which may be nodal. Its $H^1$ vanishes
by normalization at the separating node and duality on the
genus-one side. A section mapping to zero in $\logcan^k$
vanishes on the genus-one side and hence on the tail.
As in Section~\ref{sec:singletwist}, this gives a subbundle
locally. Its Pl\"ucker coordinates have no common zero after removal
of the divisorial factor. These cases exhaust the remaining stable curves.

On a labelled chart at the two-node point let $s_1,s_2$ smooth
the nodes. Each component has two node branches, and the degrees
are $-q,N+q$. For a divisorial valuation centered at the point
the unit subdivision is a cycle of rational components. After
the component additions of Appendix~\ref{app:orders}, all degrees
are nonnegative with positive sum. The dualizing bundle has degree
zero on every component, so a dual section vanishes first on a
component of positive corrected degree and then on the whole
cycle. Thus $H^1$ vanishes by Nakayama, so the length identity of
Section~\ref{sec:ord} gives $\nu_k=M_{\ZZ}$.

Orient both edges toward the first component. In
\eqref{eq:integerflow} the constraints reduce to
$q-1\le a_1+a_2\le N+q-1$. Replacing negative entries by zero
and then reducing positive entries to reach sum $q-1$ cannot
raise the cost. With $c(i)=i(i+1)/2$, the determinant ideal
therefore has the same pullback on a common principalization as
\[
 J_q=\big(s_1^{c(i)}s_2^{c(q-1-i)}:0\le i<q\big).
\]
Indeed the divisorial orders agree above the point and both
ideals have order zero along every divisor on the chart.
For the second list the same calculation gives $J_r$ in the
same two smoothing parameters. If the deficient component
changes, reversing both edges negates each half-integral flow
$a+1/2$ and leaves $c(a)=c(-a-1)$ unchanged.
For $q=1$ or $r=1$ one of the ideals is the unit ideal and
\eqref{eq:mixeddefect} follows.

\smallskip\noindent\emph{Edge valuations.}
Assume $q,r\ge2$. The successive edges of the lower Newton
boundary of $J_q$ have displacements $(i,-(q-i))$,
$1\le i<q$, in order of increasing slope. The $i$th edge has
lattice length $g_i=\gcd(q,i)$ and primitive inward normal
$(q-i,i)/g_i$. On the normalized blowup of $J_q$ the degree
of $-E_q$ on the corresponding curve is $g_i$ by the
one-dimensional case of \eqref{eq:laplace}. Pass to a common
toric refinement for both ideals. Curves contracted by the first
map pair trivially with the pullback of $E_q$. The coefficient
of $E'_r$ on the remaining curve is the minimum of its monomial
valuations. Thus on the labelled chart
\begin{equation}\label{eq:edgepair}
 -E_q E'_r\big|_{\rm chart}
   =\sum_{i=1}^{q-1}\min_{0\le s<r}
       \big\{(q-i)c(s)+i\,c(r-1-s)\big\}.
\end{equation}
The factor $g_i$ has cancelled the denominator of the normal.
Intersections on any further common resolution have the same value.

The difference between the expressions at $s$ and $s-1$ is
$qs-ir$, so $s=\lfloor ir/q\rfloor$ minimizes the expression.
Writing $\alpha_i=\{ir/q\}$, the minimum is
\[
 \frac{r^2 i(q-i)}{2q}-\frac q2\alpha_i(1-\alpha_i).
\]
For $0\le i<q$ the residues $ir\bmod q$ run $d$ times through
the multiples of $d$ below $q$. Hence
$\sum_i\alpha_i(1-\alpha_i)=(q^2-d^2)/(6q)$.
Using $\sum_{i=1}^{q-1}i(q-i)=q(q^2-1)/6$ gives
$(q^2r^2-q^2-r^2+d^2)/12$ in \eqref{eq:edgepair}.
The labels distinguish the two vertices. The only nonidentity
symmetry interchanges the two nodes simultaneously, so we divide
by two once. This proves \eqref{eq:mixeddefect}, and taking the
two lists equal gives \eqref{eq:squaredefect}.

Finally let $\wt/k\to t$ and $\wt'/\ell\to s$. The terms involving
$q^2,r^2,d^2$ alone contribute $O(k^{-2}+\ell^{-2})$. Apply
Theorem~\ref{thm:comparison} to the mixed product and
\eqref{eq:firstremainder} to the individual classes to obtain
\eqref{eq:mixedlimit}.
\end{proof}

\begin{corollary}\label{cor:nofan}
For two varying lists the mixed discrepancy multiplied by
$24k^2\ell^2$ need not be piecewise quasi-polynomial on a finite
polyhedral fan in the orders and levels.
\end{corollary}
\begin{proof}
Take $k=\ell=4r$, $\wt=(4r+q,r)$ and $\wt'=(5r,r)$ for
$r/2<q<r$. The ratios stay in a compact subset of $V>0$.
By \eqref{eq:mixeddefect}, on an open subsector $\gcd(q,r)^2$
would be a quasi-polynomial. Let $P$ be its polynomial on the
zero residue class for a common period. For any primitive integral
vector $v$ in this sector, $P(mv)=m^2$ for all sufficiently large
multiples $m$ of the period. Thus the homogeneous quadratic part
$Q$ satisfies $Q(v)=1$. Choose $w\in\ZZ^2$ with $\det(v,w)=1$.
Then $mv+w$ is primitive and inside the sector for every large $m$,
whereas $Q(mv+w)$ has leading term $m^2$. This is impossible.
\end{proof}

\subsection{Sharpness for distinct angle lists}\label{sec:mixedsharp}
Two different effects enter the error in \eqref{eq:correction}.
On the twice-marked torus, subtract the shifted limiting
discrepancy in \eqref{eq:mixedlimit} from \eqref{eq:mixeddefect}.
Since $\sigma p(\widetilde t)=q/k$ and similarly for the second
list, the exceptional contribution to the first remainder in
\eqref{eq:correction} is precisely
\[
 \frac{q^2+r^2-d^2}{24k^2\ell^2}.
\]
It is $O(k^{-2}+\ell^{-2})$, including excesses at different
marks. The classes downstairs have their own corrections
given by \eqref{eq:firstremainder}.

Even when all boundary corrections vanish, neither level can
be omitted from the first error bound in \eqref{eq:correction}.
On the five-pointed sphere take $\eta=1$, all entries $1/4$
at level $k$ and all entries $1/5$ at level $\ell$, with
$4\mid k$ and $5\mid\ell$. Put
\[
 c=13/32-1/(8k),\qquad e=11/25-1/(5\ell).
\]
For large levels the mixed integral is $5ce$. Its differences
from the two main terms in \eqref{eq:correction} are respectively
\begin{equation}\label{eq:mixedorders}
 5\left(\frac c{4\ell^2}+\frac e{4k^2}
                  -\frac1{16k^2\ell^2}\right),
 \qquad \frac1{8k\ell}.
\end{equation}
Indeed all component degrees are positive and the factors in
\eqref{eq:fixedfirst} come from downstairs. By \eqref{eq:divexact}
and the intersection matrix of $\kappa_1,Q$ following
\eqref{eq:fivecorrection}, a list with constant entry $v$ at
level $k$ contributes the scalar
$(1-3v^2+(3v-1)/k)/2$ in this pairing. The shifted scalar is
smaller by $1/(4k^2)$. Multiplication gives the first difference,
and the product of the two linear corrections times five gives
the second. In particular both errors attain second order
on the subsequence $k=\ell$ divisible by $20$.

Finally set $s=(1/8,1/8)$ and $t=(1/2+x,1/2)$ on the twice-marked
torus. Near zero \eqref{eq:mixedlimit} gives
$\mathcal I_1(t,s)$ equal to a polynomial plus $x_+^2/96$.
In fact the only wall term in $\Theta(t)$ is $x_+^2/2$ times
the rational tail. There $\Theta(s)$ has degree $1/48$ by
restriction to $\Mb_{1,1}$ as in Example~\ref{ex:torus}.
The second derivative jumps by $1/48$, so even for distinct
lists joint regularity cannot in general be raised to $C^2$.

\subsection{Uniform closed pairings on the closed simplex}\label{sec:uniformclosed}
Fix $K=2g-2+n>0$, $D=3g-3+n$ and
$\Delta=\{t\in\mathbb R_{\ge0}^n:\sum t_l\le K\}$.
Take $d_i\ge1$, $s=\sum_{i=1}^j d_i\le D$, and a smooth closed
$(D-s,D-s)$-form $\eta$ on $\Bbar=\overline{\mathcal M}_{g,n}$.
On a common smooth modification resolving the determinant ideals set
\[
 X_{i,e}=(-k_i^2)^{-e}p_{i*}\xi_i^{h_i+e},\qquad
 \xi_i=c_1(\mathcal O_{\mathbb P\mathcal E_i}(1)),\quad
 N_i=k_iK-\sum_l m_l^{(i)},\quad h_i=N_i-g .
\]
Write $\pairing{P}=\int_{\widehat B}P[\eta]$ with pullbacks understood.
Put $u_i=\wt^{(i)}/k_i$ and let $\mathbf u^{[\mathbf d]}$ repeat $u_i$ exactly $d_i$
times. The function $\mathcal I_\eta$ of Theorem~\ref{thm:correction} is taken with $s$ slots.

\begin{theorem}[Uniform mixed closed pairings]\label{thm:uniformclosed}
The function $\mathcal I_\eta$ and its gradient have a unique continuous
extension to $\Delta^s$. Denote the extended function by $J_\eta$.
Its gradient is Lipschitz and its first order Taylor remainder is
uniformly quadratic on this product. For nonnegative integer orders
and $N_i\ge\max(0,2g-1)$, uniformly as $\min_i k_i\to\infty$,
\begin{equation}\label{eq:uniformclosed}
 \pairing{\prod_i X_{i,d_i}}=
 \frac{J_\eta(\mathbf u^{[\mathbf d]})}{\prod_i d_i!}
       + O_\eta\!\left(\sum_i k_i^{-1}\right).
\end{equation}
For positive integer orders and $N_i\ge2g+1$, the left side equals
$\int_B\prod_i T_{k_i,d_i}\,\eta$. In this range both lines of
\eqref{eq:correction} hold uniformly for first moments without a lower bound on $N_i/k_i$.
The order in \eqref{eq:uniformclosed} is sharp already for one group of degree two.
\end{theorem}

\smallskip\noindent\emph{Scope.}
The value on the face $\sum t_l=K$ is defined by continuation of
pairings. The analytic assertion allows $N_i$ to stay fixed. At $m_l=0$
we use only the algebraic formula. For general degrees this closed pairing estimate alone gives no
uniform control of the absolute error in \eqref{eq:jointwp}. Even at positive target angles, unrestricted rounding can
produce inadmissible levels near the face. For instance on the four-pointed
sphere take all entries $1/2-1/(8k)$ and $k$ odd. Rounding up gives
$N=-2$. Corollary~\ref{cor:affinerecovery} gives admissible orders for every target at large levels.
The extra degree hypothesis for the analytic proof matters. For
$g=1$, $n\ge1$, $k\ge2$, use $\wt=(k-1,k,\ldots,k)$. Here $N=1$
and $L_k\simeq\mathcal O(x_1)$ on each smooth fiber. Its unique
section up to scale has an extra zero at the first mark. The ordinary
locus is empty, although the algebraic rank is one.
\smallskip\noindent\emph{Consequence for rounding.}
Any admissible approximation with $\|u_i-t_i\|_1=O(k_i^{-1})$
also has the error in \eqref{eq:uniformclosed} relative to the prescribed targets
$t_i\in\Delta$, with constants uniform for a fixed rounding bound.
For one group in the interior the limiting term is
$\int_B U_{d_1}(t_1)\eta$. The algebraic normalization includes
the sign $(-1)^{d_1}$. For several groups all products are taken
before pushforward from the common modification.

\begin{proof}
Use products of bounded smooth base classes of type $(p,p)$ and semipositive divisor
classes $L$ such that $C[H]-L$ is semipositive plus effective for
uniform $C$, and linear combinations with bounded sums of absolute coefficients. Call these factors permitted. Products have total degree at most $D$ in complex codimension.
This includes $B_a,D_{a,l}$ by \eqref{eq:universalmesh} and the curvature construction
in Section~\ref{sec:bridge}. The pairings are bounded by replacing one positive divisor
at a time by $C[H]$. Smooth factors can be decomposed by adding
multiples of powers of $H$. For one extra divisor $E$ with
$|\operatorname{ord} E|\le\epsilon L_*$, pair
$\epsilon\partial\pm E\ge0$ with the positive factors, where
$\partial$ is the total pullback of the reduced boundary. Its class
comes from a fixed smooth class. This gives $O_\eta(\epsilon)$.

We work on any common refinement and omit the group index.
Choose $\lambda$ independent of both levels and orders so that the ambient metric of
Appendix~\ref{app:metric} gives $F$ semipositive, with $[F]=\xi/k+\lambda[H]$.
Only the disk norms, the $C^k$ bound on frame changes and the gluing
with exponent $k$ are needed here. These precede any estimate of
the area integral, and restrict to every extended subbundle. Set
$M_b=k^{h-b}p_*F^{h+b}$, $S=M_1$, $r=h+1$ and $X=X_1$. By \eqref{eq:scalarclass},
\[
 [S]=\lambda r[H]/k-X,\qquad X=\delta_k+[P_k]/k^2.
\]
Here $P_k$ is effective, $r/k$ is bounded above, and the normalized
determinant $\delta_k$ has bounded smooth base representatives by
relative Riemann--Roch. Hence $[S]$ is among the permitted positive
classes of Section~\ref{sec:jointfirst} and $X$ is a bounded linear combination of permitted
classes.

\smallskip\noindent\emph{Allowing higher degrees.}
Enlarge the products in Section~\ref{sec:jointfirst} by allowing any factors $X_e$ of total
degree at most $D$ together with the previous factors. Indeed
\begin{equation}\label{eq:uniforminverse}
 X_e=\sum_{b=0}^e(-1)^b\binom{h+e}{e-b}
                (\lambda/k)^{e-b}[H]^{e-b}[M_b].
\end{equation}
The coefficients are uniformly bounded because $h/k$ is bounded. Each $M_b$ is a fiber integral of a power of a semipositive form, hence belongs to the closed cone of strongly positive forms, and $M_b|_L\le S^b|_L$ on every
$b$-plane by \eqref{eq:tracecontrol}. Replace the $M_b$ one at a time against the
remaining strongly positive forms. The same argument on the regular
loci of effective divisors proves the bound with one error divisor.
Arbitrary closed tests of the specified type follow by linearity,
adding multiples of powers of $H$ to real and imaginary parts.
All bounds are independent of the refinement.

\smallskip\noindent\emph{Another proof of boundedness.}
One can also use the identity $[M_b]-[M'_b]=\beta[M_{b-1}]$
from the proof of Lemma~\ref{lem:jetmass}. The old degree before
a step is at least $2g$ (at least one in genus zero), so the jet
is nonzero and $\beta$ is semipositive plus effective for our fixed
large $\lambda$. Against positive factors, bound each $M_b$ by its
value at zero orders, where Riemann--Roch applies. For an error
divisor first use $\epsilon\partial\pm E$, then split the smooth
representative of $\partial$ before applying the jet identity.
This avoids intersecting two effective remainders.

\smallskip\noindent\emph{A single change.}
Write $E=O_{\rm div}(\epsilon)$ for the sum of a smooth base divisor
class of size $O(\epsilon)$ and a boundary divisor whose coefficients
are $O(\epsilon L_*)$. For $a=k^2$ write
$\sigma=1-1/(2k)$ and $\widetilde t=(\wt-\mathbf1/2)/(k-1/2)$. Proposition~\ref{prop:ideal},
\eqref{eq:universalmesh} and the determinant calculation in Section~\ref{sec:jointfirst} give
\begin{equation}\label{eq:uniformshift}
 X=\sigma^2 B_a(\widetilde t)+O_{\rm div}(k^{-2}).
\end{equation}
Indeed $\|\widetilde t\|_1\le2K+n$ and $K-\sum\widetilde t_l=r/(k-1/2)>0$,
even when a zero order gives a negative shifted coordinate.
If a prime means increasing $m_l$ by one within the allowed range,
the graph estimate in Section~\ref{sec:jointfirst} gives
\begin{equation}\label{eq:uniformjet}
 L=X-X'=-(\sigma/k)D_{a,l}(\widetilde t)+E,\qquad E=O_{\rm div}(k^{-2}).
\end{equation}
The coefficient is $\sigma^2/(k-1/2)=\sigma/k$ before the minus sign.
Both $L$ and $D_{a,l}$ are bounded combinations of permitted factors.

\smallskip\noindent\emph{Formal logarithms for higher degrees.}
For a one-order increase the common model carries a flag
$\mathcal E'\subset\mathcal E$ with line quotient $Q$.
Both ranks are constant. The divisor $\mathbb P\mathcal E'$ in
$\mathbb P\mathcal E$ has class $\xi+c_1(Q)$, hence, with $X_0=1$,
\[
 X_e-X'_e=LX_{e-1},\qquad L=c_1(Q)/k^2=X-X'.
\]
Write $H(z)=\sum_{e=0}^D X_ez^e$ modulo $z^{D+1}$. Each step
multiplies $H$ by $1-Lz$. At zero orders the bundle is
$\mathcal H_k$. For $k>1$, the duality bundle
$\omega_\pi\otimes\omega_{\log}^{-k}$ has degree
$-(k-1)K_v$ minus the number of legs on each component, so
$R^1\pi_*\omega_{\log}^k=0$. Grothendieck--Riemann--Roch gives
$\operatorname{ch}_b(\mathcal H_k)$ of degree at most $b+1$ in $k$,
with fixed smooth representatives for its coefficients. Thus
\[
 [z^b]\log H(z)=
 \frac{(b-1)!\operatorname{ch}_b(\mathcal H_k)}{k^{2b}}
              -\frac1b\sum_{\rm steps}L^b.
\]
There are at most $kK$ steps, all with rank at least the final rank.
For $b\ge2$ the initial term is $O_\eta(k^{-1})$ in every permitted
pairing. Put $L_0=-(\sigma/k)D_{a,l}(\widetilde t)$ in
\eqref{eq:uniformjet}. The identity
\[
 L^b=L_0^b+(L-L_0)\sum_{q=0}^{b-1}L^qL_0^{b-1-q}
\]
contains only one error divisor in each summand. The preceding
pairing estimate bounds every increment by $O_\eta(k^{-2})$,
also against permitted complementary products fixed on a common
resolution of the entire path. Summing bounds every logarithmic
coefficient of index at least two by $O_\eta(k^{-1})$.
Each is also a fixed polynomial in the permitted classes $X_e$.
In the exponential expansion, select one such coefficient and
absorb all other bounded factors into the complementary product.
Consequently
\begin{equation}\label{eq:uniformexterior}
 \pairing{(X_e-X^e/e!)P}=O_\eta(k^{-1}).
\end{equation}
This argument applies uniformly to bounded families of permitted
$P$, and requires only the algebraic rank condition in
Theorem~\ref{thm:uniformclosed}.

Replace one $X_{i,d_i}$ at a time by $X_i^{d_i}/d_i!$.
Equation~\eqref{eq:uniformshift} and the first-difference estimate
replace $X_i$ by $B_a(u_i)$ at cost $O_\eta(k_i^{-1})$.
Use the common mesh $a=\max_i k_i^2$ and
\begin{equation}\label{eq:uniformmeshpair}
 J_\eta(t_1,\ldots,t_s)
 =\pairing{\prod_{i=1}^s B_a(t_i)}+O_\eta(a^{-1}),
 \qquad t_i\in\Delta.
\end{equation}
The estimate follows from Section~\ref{sec:jointfirst}; its constants
remain uniform at the face by the resistance estimate and density.
This proves \eqref{eq:uniformclosed} and the asserted global jet.

\smallskip\noindent\emph{Analytic identification at fixed levels.}

Assume now $m_l\ge1$, $N\ge2g+1$ in each list.
Very ampleness gives a dense ordinary locus. Lemma~\ref{lem:finite} and the four positive forms in Section~\ref{sec:mass}
allow a common fixed $\lambda$ with $A\ge\Lambda$. The continuous
potentials extend positivity across the exceptional analytic locus.
At each fixed level the area estimate of Appendix~\ref{app:metric} gives
$O_k(1+\tau)=o(L_\partial)$ for the potential difference, since
$\min_l m_l/k\ge1/k$ when there are markings. With no markings the
marked-disk estimate is vacuous. On each fiber product apply \eqref{eq:fixedfiber}
to the positive expansion, then extend by linearity. Terms with fewer
than $h_i$ vertical factors available in any group vanish. This proves
the pairing identity at fixed levels by the proof of \eqref{eq:mixedclass}. Only the
identification of each pushforward with its coefficient product is local.
The replacement of metrics is global and uses a closed test on $\Bbar$. It uses
neither a lower bound for $r/k$ nor the stronger inequality $W_k\ge\Lambda$.
For first moments $\widetilde t\in\Delta$. Equations \eqref{eq:uniformshift} and
\eqref{eq:uniformmeshpair} give the first line of \eqref{eq:correction} with a uniform error.
Taylor expansion using the global jet estimate in Section~\ref{sec:jointfirst} gives the second.
\end{proof}

\smallskip\noindent\emph{Sharpness.}
On the five-pointed sphere, all $t_l=1/4$, take large $4\mid k$.
With $c=13/32-1/(8k)$, \eqref{eq:fivecorrection} and $\int T_{k,1}^2=5c^2$ give
\begin{equation}\label{eq:uniformsharp}
 \int_B(T_{k,2}-U_2(t))=
 -\frac{77}{768k}-\frac{17}{128k^2}-\frac1{48k^3}.
\end{equation}
Indeed the limiting term is $5(13/32)^2/2$.
Taking the absolute value after integrating out the sample and the
base gives a lower bound, up to a dimension constant, for \eqref{eq:jointwp}
with $j=1,d_1=2$. Thus no general $o(k^{-1})$ upper bound holds there.

\begin{corollary}[Recovery at sufficiently large prescribed levels]\label{cor:affinerecovery}
For $j$ first moments at levels $k_iK\ge n+2g+2$, at most $nj+1$ admissible tuples
suffice to recover $J_\eta(\mathbf t)$ to $O_\eta(\sum_i k_i^{-2})$ uniformly
on $\Delta^j$, using signed weights independent of $\eta$.
\end{corollary}
\begin{proof}
Set $x_i=(k_i-1/2)t_i+\mathbf1/2$. Start with $b_{il}=\max(1,\lfloor x_{il}\rfloor)$.
If necessary decrease entries while keeping them positive to ensure
$\sum_l b_{il}\le k_i K-2g-2$. The stated bound on $k_iK$ makes this possible
and costs at most $g+3+n/2$ units since $\sum_l x_{il}\le k_iK+1-g$.
Flatten all coordinates. Use nodes $\mathbf b,\mathbf b+\mathbf e_\nu$ with weights
$1-\sum_\nu(x_\nu-b_\nu)$ and $x_\nu-b_\nu$, respectively.
Their total variation is bounded by $1+j(3n+2g+6)$.
The shifted nodes have weighted barycenter $\mathbf t$ and each list is
within $O(1/k_i)$ of its target. Take the weighted sum of the integrals
and divide by $\prod_i\sigma_i^2$. The uniform first line of \eqref{eq:correction}
and cancellation of the linear terms prove the assertion.
\end{proof}
At the four cusps on the sphere the weights are $3,-1/2,-1/2,-1/2,-1/2$.
Formula \eqref{eq:divexact} gives the exact error $15/[8(k-1/2)^2]$ for $\eta=1$.
Indeed the two values of the unnormalized estimator's input are
$(k-1)/(2k)$ at the all-ones vector and $(k-1)/(2k)-1/k^2$ after
a single increase. Dividing their weighted sum by $\sigma^2$ and
subtracting $1/2$ gives the stated error.

\begin{example}[Ceiling orders with zero completion]\label{ex:ceiling-zero}
Read the order bound in \cite[\S1.2 and Claim~1.3]{Sau} literally.
At level $k$ the order of a $k$-differential at $x_i$ is at least
$kt_i-k$, so the integral log orders are $m_i=\lceil kt_i\rceil$.
Write
\[
 L_k=\logcan^k\Big(-\sum_i m_i x_i\Big),\qquad
 N=k(2g-2+n)-\sum_i m_i.
\]
Use the projective bundle of lines and $\xi=c_1(\cO(1))$.
Wherever the incidence construction applies, let $\sC_{g,n,1}$ be
the pushforward of $\xi^{N-g+1}$ as in \eqref{eq:class}.
Assign the zero class when the entire projectivization is empty.
For this literal ceiling-and-zero completion, $k^{-2}\sC_{1,2,1}$
is not uniformly Cauchy on the positive-area domain, even on its
part with $0<t_1<1/2$ and $0<t_2<2$. The conclusion is unchanged
by the overall sign in the curvature normalization
\eqref{eq:testclass}. No convention at other inadmissible levels
can affect this counterexample.

\smallskip\noindent\emph{Two levels, one angle vector.}
For $j\ge1$ put
\[
 k=3j+1,\qquad \ell=6k,\qquad
 t=t^{(j)}=\left(\frac13,\frac53-\frac1{2k}\right).
\]
Here $2-t_1-t_2=1/(2k)>0$. At level $k$ the ceiling orders are
$(j+1,5j+2)$, so $N=-1$. The line bundle has negative degree on
every smooth elliptic curve. The assigned class is zero.

At level $\ell$ both $m_i'=\ell t_i$ are integers and $N'=3$.
Thus $\operatorname{rank}E_\ell=3$, and the class in question is
the pushforward of $\xi^3$. Set
\[
 P=\ell-m'_1=4k,\qquad Q=\ell-m'_2=3-4k,\qquad P+Q=3.
\]

\smallskip\noindent\emph{A fixed test curve.}
Fix a smooth elliptic curve $E$ and vary $(E,0,p)$ with $p\in E$.
Stabilize at $p=0$ by blowing up the intersection of the constant
section and the diagonal in $E\times E$ over the second factor.
The resulting map $f:E\to\Mb_{1,2}$ is independent of $j$.
On this family
\[
 \deg f^*\lambda=0,\qquad
 \deg f^*\psi_1=\deg f^*\psi_2
 =\deg f^*\delta_{0,\{1,2\}}=\deg f^*\kappa_1=1.
\]
Indeed the elliptic component is constant, the two sections have
self-intersection $-1$ after the blowup, and the rational tail
occurs transversally once. For the log convention on $\kappa_1$,
let $S,T$ be the original two sections, $b$ the blowdown and $R$
the exceptional curve. The relative log canonical class is
$b^*(S+T)-R$, with square $2-1=1$.

\smallskip\noindent\emph{Pairing at the second level.}
In \eqref{eq:divexact} of Proposition~\ref{prop:classes}, the
rational side of the separating split has
$a_{0,\{1,2\}}=\ell-3$ and the opposite side contributes zero.
The degree hypothesis $N'\ge\max(0,2g-1)$ holds; in fact $N'=3$
also meets the analytic degree bound $2g+1$ of
Theorem~\ref{thm:uniformclosed}. Thus
\[
 \begin{aligned}
 \deg f^*\sC_{1,2,1}(\wt',\ell)
 &=-\binom{\ell}{2}+\binom{\ell-P}{2}
   +\binom{\ell-Q}{2}-\binom{\ell-3}{2}\\
 &=-PQ.
 \end{aligned}
\]
Consequently the difference between the two normalized classes,
paired with the same fixed curve at the same $t^{(j)}$, is
\[
 -\frac{PQ}{\ell^2}=\frac49-\frac1{3k}\longrightarrow\frac49.
\]
Both levels tend to infinity. A single continuous linear
functional on the fixed finite-dimensional cohomology group
therefore contradicts the uniform Cauchy criterion.

\smallskip\noindent\emph{Scope.}
The angle varies between pairs of levels, never within a pair.
In particular $V(t^{(j)})\downarrow0$. This example concerns only
the literal ceiling-and-zero completion. It does not concern
pointwise convergence, convergence on compact subsets of positive
area, or the admissible-grid estimates of
Theorem~\ref{thm:uniformclosed}. It does not test the floor
extension in \cite[Lemma~4.1]{Sau}. The empty-fiber value is an
additional convention, not an assertion attributed to that paper.
\end{example}


\subsection{Minimum rank at the zero-area face}\label{sec:minrank}

Assume $n\ge1$. Write $V(t)=K-\sum t_l$. All implicit constants below
are uniform for permitted products $P$ of complementary degree with
fixed bounds as in Section~\ref{sec:uniformclosed}. We use a common smooth refinement.
\begin{theorem}[Minimum-rank vanishing]\label{thm:minrank}
If $t^0\in\Delta$ and $V(t^0)=0$, then, whenever the degree permits,
\begin{equation}\label{eq:minrank}
 \pairing{B_a(t^0)^{g+1}P}=O_\eta(1/a).
\end{equation}
For $d>g$ and $t_i\in\Delta$ the corresponding bound is
\begin{equation}\label{eq:rankdistance}
 \left|\pairing{\prod_{i=1}^d B_a(t_i)P}\right|
 \le C_\eta\left(a^{-1}+\max_i\|t_i-t^0\|_1^{d-g}\right).
\end{equation}
\end{theorem}
\begin{proof}
For $g\ge1$ take $k=a$ large and round $(kK-2g+1)t^0/K$ to
nonnegative integers with that same total, by flooring and distributing
the deficit among the largest fractional parts. Now $N=2g-1$, $r=g$. This is an algebraic approximation;
no ordinary-locus or analytic comparison assertion at this rank is used.
If $\alpha_i$ are the Chern roots of the extended subbundle, then
\[
 \left(\sum_{e\ge0} X_e z^e\right)^{-1}
       =\prod_{i=1}^g(1-\alpha_i z/k^2).
\]
The coefficient of degree $g+1$ vanishes. In its universal polynomial
replace $X_e$ by $X^e/e!$ one occurrence at a time by \eqref{eq:uniformexterior}. Paired
with $P$, the error is $O_\eta(1/k)$ and the resulting coefficient is
$(-X)^{g+1}/(g+1)!$. By \eqref{eq:uniformshift}, the first-difference estimate and the mesh comparison,
$X-B_a(t^0)=O_{\rm div}(1/a)$. Telescoping proves \eqref{eq:minrank}.

For $g=0$ the graph is a tree. Write $b_i=1-t_i^0$, so $\sum b_i=2$.
The balanced current across the split $I|I^c$ has magnitude
$|b(I)-1|$, where $b(I)=\sum_{i\in I}b_i$. Thus, up to
$O_{\rm div}(1/a)$, twice the divisor is
\begin{align*}
 &\kappa_1-\sum_i (1-b_i)^2\psi_i+\sum_{I|I^c}(b(I)-1)^2\delta_I\\
 &\quad=\sum_{i<j}b_i b_j
 \left(\psi_i+\psi_j-\sum_{\text{splits separating }i,j}\delta_I\right)=0 .
\end{align*}
Count stable splits once. Use $\kappa_1=\sum_i\psi_i-\partial$ and
the two $\psi$ formulas obtained by fixing $i,j$ and a third mark
and forgetting the others. The third mark lies on exactly one side.

For $h=t-t^0$, $\rho=\|h\|_1>0$, average the unrounded $P_l^\pm$
of Section~\ref{sec:jointfirst} on $t^0+\theta h$, $0\le\theta\le1$, with weights $|h_l|/\rho$,
interchanging the signs for $h_l<0$. The two averages $Q^\pm$ preserve
the support-function hypotheses of Section~\ref{sec:bridge} by convexity and integration.
The fundamental theorem of calculus gives
$\mathcal F_t-\mathcal F_{t^0}=\rho(Q^+-Q^-)$. Hence \eqref{eq:universalmesh} gives
\begin{equation}\label{eq:strongdifference}
 B_a(t)-B_a(t^0)=\rho C_a+O_{\rm div}(1/a),\quad
 C_a=\frac{\delta(t)-\delta(t^0)}{\rho}+[Z_a(Q^+)]-[Z_a(Q^-)] .
\end{equation}
Here $C_a$ is uniformly permitted. Take $C_a=0$ when $\rho=0$.
Telescope away one error at a time, then expand. By \eqref{eq:minrank}
every term with more than $g$ face factors is $O_\eta(1/a)$,
and the others contain at least $d-g$ distances.
\end{proof}

\subsection{Absolute mass near zero area}\label{sec:absolutemass}

Keep $n\ge1$ and fix $j\ge1$, $d_i\ge1$ with $s=\sum_i d_i\le D$.
Use independent samples conditional on the base point as
in \eqref{eq:jointwp}. Assume $m_l^{(i)}\ge1$, $N_i\ge2g+1$ and write
$V_i=V(u_i)$, $p_i=(d_i-g)_+$, $\mathcal A=\prod_i R_{k_i,d_i}(q_i)$.
The symbol $|\cdot|_\Lambda$ denotes the fixed pointwise norm used in Theorem~\ref{thm:comparison}.
\begin{theorem}[Absolute masses and uniform comparison]\label{thm:absolutemass}
For the fixed degrees and all sufficiently large levels,
\begin{align}
 \int_B\EE|\mathcal A|_\Lambda\,\Lambda^D
 &\le C\left(\prod_i V_i^{p_i}+\sum_i k_i^{-2}\right),\label{eq:absolutemass}\\
 \int_B\left|\prod_i U_{d_i}(t_i)\right|_\Lambda\,\Lambda^D
 &\le C\prod_i V(t_i)^{p_i} \qquad (V(t_i)>0,\ t_i\in\Delta).\label{eq:limitabsmass}
\end{align}
If every $d_i>g$, then
\[
 \sup_{\text{admissible orders}}
 \int_B\EE\left|\mathcal A-\prod_i U_{d_i}(u_i)\right|_\Lambda
          \Lambda^D\ \longrightarrow\ 0
 \qquad(\min_i k_i\to\infty).
\]
The supremum uses the analytic conditions just stated.
\end{theorem}
\begin{proof}
Choose a common $\lambda$ as in the analytic identification in Section~\ref{sec:uniformclosed}. Write $\mathcal B_i\ge\Lambda$
for the horizontal block of $A_i$ and
$c_{i,d}=k_i^{-d}\binom{h_i+d}{d}$. Then
$M_{i,d}(A_i)=c_{i,d}\EE\mathcal B_i^d$ and
$R_{k_i,d}=c_{i,d}(\lambda\Lambda-\mathcal B_i)^d$.
As in Section~\ref{sec:mass}, expand and dominate every positive term by its trace,
replacing copies of $\Lambda$ in the groups by $\mathcal B_i$.
Independence, \eqref{eq:fixedfiber} and \eqref{eq:tracecontrol} give
\[
 \int_B\EE|\mathcal A|_\Lambda\,\Lambda^D
 \le C\int_{\widehat B}\prod_i M_{i,d_i}(F_i)\,H^{D-s}
 \le C\int_{\widehat B}\prod_i S_i^{d_i}\,H^{D-s}.
\]
The metric comparison here is for total masses at fixed levels.

Set $v_i=V(\widetilde t^{(i)})=r_i/(k_i-1/2)\le4 V_i$ and
$t_i^0=\widetilde t^{(i)}+v_i\mathbf e_1$. For an arbitrarily large common mesh
denominator $a$, \eqref{eq:universalmesh}, \eqref{eq:uniformshift} and \eqref{eq:strongdifference} give
\[
 [S_i]=-\sigma_i^2 B_a(t_i^0)+v_i L_i+
 O_{\rm div}(k_i^{-2}+a^{-1}),\qquad
 L_i=\lambda\sigma_i[H]-\sigma_i^2 C_{a,i} .
\]
All displayed main factors are permitted, as is $S_i$. Replace the
$S_i$ one at a time before expanding, at cost
$O(\sum_i k_i^{-2}+1/a)$. A term with more than $g$ copies of
$B_a(t_i^0)$ for some $i$ is $O(1/a)$ by \eqref{eq:minrank}, even with all
the other lists present. Every remaining term contains at least
$p_i$ factors $v_i$ in each group. Let $a\to\infty$ at fixed levels.

For fixed positive-area targets use \eqref{eq:jointwp} with standard rounding
in \eqref{eq:absolutemass} to obtain \eqref{eq:limitabsmass}. If all $p_i>0$, for
$\min_i V_i<\epsilon\le1$ the triangle inequality gives a bound
$C(\epsilon+\sum_i k_i^{-2})$. On $\min_i V_i\ge\epsilon$ use
the compact uniformity in Theorem~\ref{thm:comparison}, as follows. Choose targets satisfying
$(m_l^{(i)}-1)/k_i<t_l^{(i)}\le m_l^{(i)}/k_i$.
Standard rounding returns precisely the same integer data and
$V(t^{(i)})\ge V(u_i)\ge\epsilon$. Apply compact uniformity, then
let these targets increase to the grid points. The weighted $L^1$ continuity
of the limiting products, obtained in the proof of
Theorem~\ref{thm:comparison}, passes the same bound to the grid targets. Let the levels tend to infinity, then $\epsilon$ to zero.
\end{proof}
No global rate for the absolute error is inferred. For $g=0$ every
positive degree meets the condition. For $n=0$ there is no face.

\begin{corollary}[Uniform volume vanishing]\label{cor:volumeorder}
For $n\ge1$, uniformly on the angle simplex as $V\downarrow0$,
\begin{equation}\label{eq:volumeorder}
                         \V_{g,n}=O(V^{K-1}).
\end{equation}
\end{corollary}
\begin{proof}
Take one group of degree $D$ in \eqref{eq:limitabsmass} and use
$D-g=K-1$ and the signed-volume identity \eqref{eq:sign}.
For $D=0$ use $\V_{0,3}=1$.
\end{proof}
The exponent is not asserted to be optimal in higher genus.
For example the last chamber polynomial for $(g,n)=(2,1)$ begins
with $V^3/2880$, one order beyond \eqref{eq:volumeorder}.

\section{Wall crossing and the zeros of the volume}\label{sec:cutwalls}
We now prove Theorem~\ref{thm:activeall}. Throughout this section
$W,t^*,u,r_W$ and $\jump$ are as in Section~\ref{sec:formula}.
We first factor the jump in cohomology. If the sum is nonempty,
all contributions to the top integral have the same strict sign
on the side $u>0$.

\subsection{Graphs associated to a cut}
The formula uses connected stable graphs $Q$ with a distinguished
central vertex of genus $g_0$ carrying the legs $I$. The remaining
vertices, indexed by $j=1,\ldots,m$ with $m\ge1$, have genera $g_j$,
carry disjoint sets $J_j$ covering $I^c$, and are joined to the
center by $r_j\ge1$ edges each. There are no other edges. The sets
$J_j$ may be empty. Put $R=\sum r_j$. Require
\begin{equation}\label{eq:quotientdata}
 \begin{aligned}
 h&=2g_0-2+|I|+R,&
 g&=g_0+\sum_jg_j+R-m,\\
 2g_j-2+|J_j|+r_j&>t^*(J_j)&& (1\le j\le m).
 \end{aligned}
\end{equation}
Take one representative of each isomorphism class preserving the
center and the leg labels. Let $y=(y_e)_{e\in E(Q)}$ and let $y_j$
be the sublist at $j$. The central vertex contributes the total
class $\Tot_{\rm c}(t_I,y)=\Tot_{g_0,|I|+R}(t_I,y)$.
For each outer vertex take the chamber polynomial of
$\Tot_{g_j,|J_j|+r_j}$ with the original angles near $t^*_{J_j}$
and all new flag angles small and positive. Write its evaluation
at the negative flag arguments as $\Tot_j^0(t_{J_j},-y_j)$.
Use the same convention for the corresponding volumes. Negative
arguments are only used in polynomial evaluation.

The outer chamber is well defined by genericity and the strict
inequalities in \eqref{eq:quotientdata}. In the center, for
$y_e>0$ with $\sum_e y_e<u$ the area parameter is
$u-\sum_e y_e>0$. A sum containing all of $I$ and any new flags
stays below $h$, while a sum containing a nonempty proper subset
of $I$ stays away from the integers. Sums of flags alone are
small. Thus one central chamber works on the whole open simplex.

\begin{proposition}[Factorization across a cut]\label{prop:cutwall}
For $t$ sufficiently near $t^*$ with $u>0$, put
$\Sigma_Q(u)=\{y_e>0:\sum_e y_e<u\}$ and
$\dif\lambda_Q=\prod_e y_e\,\dif y_e$. In cohomology we have
\begin{equation}\label{eq:classcut}
 \jump\Tot_{g,n}=
 \sum_Q\frac{(-1)^{R+1}}{|\Aut Q|}\,
 \zeta_{Q*}\!\int_{\Sigma_Q(u)}
 \Tot_{\rm c}(t_I,y)\otimes
 \bigotimes_j\Tot_j^0(t_{J_j},-y_j)\,\dif\lambda_Q ,
\end{equation}
where the tensor products are exterior products. In particular
\begin{equation}\label{eq:cutwall}
 \jump\V_{g,n}=
 \sum_Q\frac{(-1)^{R+1}}{|\Aut Q|}
 \int_{\Sigma_Q(u)}
 \V_{\rm c}(t_I,y)\prod_j\V_j^0(t_{J_j},-y_j)\,\dif\lambda_Q .
\end{equation}
Each summand is divisible by $u^{2R}$.
\end{proposition}

\begin{proof}
\emph{Coincident cuts.}
At the degree vector of a fixed stable graph $\Gamma$ over $t^*$,
any nonempty subset $C$ with $d(C)=0$ must carry exactly the
legs $I$ and satisfy $\sum_{v\in C}(2g_v-2+n_v)=h$. Indeed the
integer on the left is positive by stability. Such subsets are
pairwise incomparable, again by strict positivity of every
summand. In particular no proper nonempty subset of $C$ has
degree zero, and no subset of the complement carries $I$.

Thus for each connected vanishing set $C$ the right side of
\eqref{eq:kerneljump} uses fixed chamber polynomials in a common
neighborhood in degree space. Indeed all proper nonempty internal
sums and all nonempty sums in the complement stay away from zero,
even after transfers of size at most $|d(C)|$. Denote the resulting
jump polynomial by $J_C$. Then
$K_\Gamma-\sum_C{\bf1}_{d(C)<0}J_C$ has zero polynomial jump
across every generic facet there, hence is a single polynomial
by adjacency. Restriction to $d(C)=u$ for all these sets therefore
adds each connected cut exactly once.

\smallskip\noindent\emph{Refinements and gluing.}
Contract $\Gamma[C]$ and the complementary components $\Gamma[L_j]$,
retaining their arithmetic genera. If one complementary total is
negative, \eqref{eq:kerneljump} vanishes. Otherwise all are
strictly positive at $t^*$. Summing the vertex degrees in each
component and using $g=g_0+\sum_j g_j+R-m$ gives precisely
\eqref{eq:quotientdata}.
Conversely each refinement by connected stable graphs at these
vertices recovers a graph with a specified cut. The log
$\kappa_1$ class is additive under gluing by normalization of the
universal curve. Hence $e^\delta$ pulls back to the product of
the vertex factors with zero angles at the new flags.
Multiplication by $e^{X_e y_e^2/2}$ assigns squared angle $y_e^2$
to both flags, and the shifted degree vector $d'$ assigns angle $y_e$ on the central side
and $-y_e$ on the other side. This accounts for the stated
polynomial continuations.

For a fixed graph, summing its cuts with weight
$1/|\operatorname{Aut}\Gamma|$ gives weight
$1/|\operatorname{Aut}(\Gamma,C)|$ for each orbit of cuts.
For fixed $Q$, first label its flags and vertices. The kernel
of the action of $\operatorname{Aut}(\Gamma,C)$ on $Q$ is the
product of the automorphism groups of these labelled refinements.
The image is the stabilizer in $\operatorname{Aut}Q$ of their
isomorphism classes, since compatible isomorphisms glue.
Orbit--stabilizer therefore gives exactly the product of the
refinement weights and $1/|\operatorname{Aut}Q|$ when summing
over all labelled choices. This includes permutations of parallel
edges and of identical unmarked vertices.
Applying \eqref{eq:answer} to each vertex now gives
\eqref{eq:classcut}. Only the top class on each vertex can
contribute to the integral in top degree, proving
\eqref{eq:cutwall}. Finally $y_e=u z_e$ extracts a factor
$u^{2R}$ from the measure.
\end{proof}

\subsection{Noncancellation and the first nonzero class}\label{sec:noncancel}
\begin{proof}[Proof of Theorem~\ref{thm:activeall}]
For $u>0$ sufficiently small, no original angle is a positive
integral turn. This includes the case $|I|=1$, for which floors
are taken on this side of the wall. On the open simplex all
central flag angles lie strictly between zero and one turn.
Every outer volume at zero flag angles is nonzero, since it has
positive area and its original angles avoid positive integral
turns. By \eqref{eq:sign} and the strict sign proved there,
the sign of each factor at these data is
$(-1)^{\sum\lfloor t_i\rfloor}$ over its own original labels.
Each outer polynomial retains this sign at small negative flag
arguments by continuity. As $R=r_W-2g_0$, the full sign of each
term in \eqref{eq:cutwall} is
$(-1)^{r_W+1+\sum_i\lfloor t_i\rfloor}$.
Thus activity is equivalent to the existence of a graph in
\eqref{eq:quotientdata}. An empty list gives zero in every
degree by \eqref{eq:classcut}.

For $r_W\le0$ the condition $R\ge1$ fails. If $1\le r_W\le2g+1$,
take $g_0=\lfloor(r_W-1)/2\rfloor$, $R=r_W-2g_0\in\{1,2\}$ and one
outer vertex of genus $g-g_0-R+1\ge0$ carrying $I^c$. Its degree
at the wall is $V>0$.

Suppose $q=r_W-2g\ge2$. A partition as in the theorem gives
a graph with $g_0=g$ and a singly attached rational tail for
each block. Conversely set $q_j=2-2g_j-r_j$. By
\eqref{eq:quotientdata},
\[
 q_j\in\ZZ,\qquad q_j\le1,\qquad \sum_j q_j=q,\qquad
 |J_j|-t^*(J_j)>q_j .
\]
At least $q$ indices have $q_j=1$. Keep any $q-1$ of their sets
as separate blocks and unite all remaining sets into one block.
The remaining $q_j$ sum to one. Thus every block $J$ satisfies
$|J|-t^*(J)>1$, which also forces $|J|\ge2$.

For an active facet we have $R=r_W-2g_0\ge1$ and $g_0\le g$.
These inequalities give $R\ge R_*$ in \eqref{eq:firstcodim},
and the constructions in the two active cases attain equality.
Gluing adds $R$ to complex codimension. At codimension $R_*$
each vertex must therefore contribute its degree-zero class $1$.
Since $\int_{\Sigma_Q(u)}\dif\lambda_Q=u^{2R}/(2R)!$, we get
\begin{equation}\label{eq:lowestjump}
 \jump[U_{R_*}]=
 \frac{(-1)^{R_*+1}u^{2R_*}}{(2R_*)!}
 \sum_{\substack{Q\\R=R_*}}\frac{\zeta_{Q*}1}{|\Aut Q|}.
\end{equation}
Every gluing map is generically finite onto its image. Pairing
the sum with the $(D-R_*)$th power of the pullback of an ample
class on the projective coarse moduli space gives a strictly
positive number. Hence this class cannot vanish. The divisibility
in Proposition~\ref{prop:cutwall} gives agreement of the two
polynomials through order $2R_*-1$ in all degrees, and the bounded
piecewise derivatives of order $2R_*$ give local Lipschitz
continuity at the preceding order. The normal derivatives of
order $2R_*$ in \eqref{eq:lowestjump} differ. This proves the
claimed exact regularity.
\end{proof}

\smallskip\noindent\emph{Specialization at integral turns.}
In any open chamber fix a set of labels $S$ and integers
$1\le j_i\le\lfloor t_i\rfloor$ for $i\in S$. Its polynomial for
$[U_d]$ vanishes identically after setting $t_i=j_i$ for $i\in S$
whenever $d>D-|S|$. In particular the signed volume is divisible by
\[
                  \prod_i\prod_{j=1}^{\lfloor t_i\rfloor}(t_i-j).
\]
Induct on $K$, the case $K=1$ being vacuous. From a general
interior point decrease the selected angles along a segment to
their prescribed values, keeping the others fixed. At each
positive fraction of the distance from the endpoint back to the
initial point, the map from initial points to segment points is
invertible affine. Thus segments meeting a codimension-two wall
intersection before the endpoint have initial points in a set of
measure zero, by varying that fraction in one dimension. A general
segment therefore crosses one facet at a time. At its endpoint
only subsets of $S$ have integral sum. We approach these walls
from above, so the last chamber contains a relatively open set of
the specializations in its closure. The assertion there follows
from Section~\ref{sec:signature}. Retrace the segment. In each
term of \eqref{eq:classcut},
$\sum_v d_v=d-R$ and $\sum_v D_v=D-R$, writing $d_v,D_v$ here
for codimension and dimension at the vertices of $Q$. Some vertex
therefore has $d_v>D_v-|S_v|$, where $S_v$ consists of the selected
labels at that vertex. Its complexity is smaller than $K$, and
the selected angles still exceed their targets at the crossing.
By induction its polynomial specializes to zero, even at negative
flag arguments. Substituting $y=uz$ fixes the simplex of integration,
so the specialization kills the polynomial jump term by term.
The top-degree assertion follows by taking singletons and using
relative primality.

\subsection{Examples}
\begin{example}[Two walls on a torus]\label{ex:twowalls}
For $g=1$, $n=2$ and $I=\{1\}$, $h=1$,
one obtains $R=2$, $m=1$. Both factors are three-point spheres.
Dividing the integral of $y_1 y_2$ on the two-simplex by the
edge symmetry factor $2$ gives $-u^4/48$ with the jump sign.
For $I=\{1,2\}$ and $h=1$ the outer component instead has
genus one and a single flag. Its normalized volume is
$(1-y^2)/48$, since the two intersection numbers are $1/24$
and the class carries a factor $1/2$. The integral is
$u^2/96-u^4/192$. The two results agree with Example~\ref{ex:torus}.
\end{example}

\begin{example}[A partially active wall in positive genus]\label{ex:activeone}
Let $g=1$, $n=5$ and $t_1=3$. Here $r_W=4$ and we must pair
the four remaining labels so that each pair has sum less than
one. For $(t_2,t_3,t_4,t_5)=(3,3,3,3)/10$ all three pairings
work. Each minimal graph has an elliptic center with two rational
tails. Thus $\jump[U_2]=-u^4\sum_Q\zeta_{Q*}1/24$, where $Q$
runs over these three graphs. For $(8,3,3,3)/10$ no pairing works
and the jump vanishes in every degree. Both points have positive
area and lie on no other wall.
\end{example}

\begin{example}[Exact volume contact at a rational tail]\label{ex:contact}
In any genus let $h=|I|-1$ and $t_i^*<1$ for all $i\in I$.
Then $r_W=1$ forces a rational center and a single edge.
On the center vary its flag $a=y$ in \eqref{eq:backward}
below, where $U=u$. Every proper subset $J\subsetneq I$ satisfies
$\sum_{j\in J}(1-t_j)<1$ near the wall, so it cannot be a leaf.
Taking all of $I$ as a leaf would leave an unstable center.
Thus $\V_{\rm c}=((u^2-y^2)/2)^{h-1}/(h-1)!$. Integrating
\eqref{eq:cutwall} along the normal with the outer angles fixed gives
\[
 \jump\V_{g,n}=
 \frac{u^{2h}}{2^h h!}\V_{g,|I^c|+1}(t_{I^c},0)+O(u^{2h+1}).
\]
The leading coefficient is nonzero by the proof of \eqref{eq:sign}.
On the five-pointed sphere take the first three angles equal to
$2/3$ at the wall and the other two equal to $1/10$. The outer
volume is identically one, giving
\[
 \jump\V_5=u^4/8,\qquad \jump[U_1]=u^2\zeta_{Q*}1/2 .
\]
\end{example}

\subsection{Fourth-order volume contact at two turns}
A single edge suffices to detect the first change of class here.
To find the order of the volume jump we also need the vanishing
of the volume on the elliptic side of that edge.

\begin{corollary}\label{cor:twoturns}
Let $g\ge1$ and let $t^*$ be a generic interior point of the wall
$t_i=2$ in the positive-area domain. Put $u=2-t_i$ and
$J=[n]\setminus\{i\}$. Near $t^*$ the signed normalized volume
satisfies
\begin{equation}\label{eq:twoturns}
 \jump\V_{g,n}(t)=-\frac{u^4}{144}\,\V_{g-1,n}(t_J,0)+O(u^5).
\end{equation}
The coefficient is nonzero at the wall. Along any transverse
line through $t^*$ one may replace $t_J$ by $t_J^*$ in this
formula. The first class jump has codimension one and order two.
\end{corollary}

\begin{proof}
Here $r_W=3$, so \eqref{eq:quotientdata} gives $R=3-2g_0$.
All terms with $R=3$ are $O(u^6)$ by \eqref{eq:cutwall}.
For $R=1$ there is just one graph $Q$. The center has genus one
and carries $i$. Its neighbor has genus $g-1$, carries $J$ and
has one extra flag. The area parameter there at flag angle zero
is $2g-4+n-t(J)$, positive at $t^*$. This also gives stability.
The marking fixes the center, so $|\Aut Q|=1$. The sign in
\eqref{eq:cutwall} is positive.

For $0<y<u$ and $u>0$ small, Example~\ref{ex:torus} gives uniformly
\[
 \V_{1,2}(2-u,y)
 =-\frac{(1-u)(u-y)(2u-u^2-y^2)}{48}
 =-\frac{u(u-y)}{24}+O(u^3).
\]
The outer polynomial at $-y$ is $\V_{g-1,n}(t_J,0)+O(y)$.
Its constant term is nonzero by Section~\ref{sec:signature},
since the original angles in $J$ avoid integral turns.
The leading multiplier is
\[
 -\frac{u}{24}\int_0^u y(u-y)\,\dif y=-\frac{u^4}{144}.
\]
The integrated error is $O(u^5)$ uniformly for $t_J$ near $t_J^*$.
Polynomial continuation gives the same expansion on both sides.
On a transverse line $t_J-t_J^*=O(u)$, so freezing the coefficient
at $t_J^*$ preserves the error bound. Finally \eqref{eq:lowestjump}
gives $\jump[U_1]=u^2\zeta_{Q*}1/2$.
\end{proof}

For $(g,n)=(2,1)$ the outer factor is $(1-y^2)/48$.
Keeping the next term $(u-y)(3u^2+y^2)/48$ in the central
volume gives
\[
 \jump\V_{2,1}=-\frac{u^4}{6912}+\frac{11u^5}{46080}+O(u^6).
\]
Thus the remainder in \eqref{eq:twoturns} is sharp. At the other
wall $t=1$ put $u=1-t$. The rational center has volume one.
Its two edges lead either to one elliptic vertex or to two distinct
elliptic vertices. Both graphs have symmetry factor $1/2$, giving
\[
 [u^4]\jump\V_{2,1}
 =-\frac{\V_{1,2}(0,0)+\V_{1,1}(0)^2}{2\cdot4!}
 =-\frac{37}{110592}.
\]
The volume jumps begin in the same degree at the two walls,
although the first class jumps have different codimensions.

\subsection{Vanishing as the area tends to zero}\label{sec:zerolimit}
We turn to Theorems~\ref{thm:turns}--\ref{thm:torustrace}.
The minimum-rank estimate \eqref{eq:volumeorder} gives boundary
divisibility in every adjacent chamber. A complementary bound from
the signature determines the common Taylor terms, and the cut formula
transfers the stronger vanishing order to all incident chambers.

\begin{lemma}\label{lem:smallarea}
Put $P=\sum_{t_i>0}(\lceil t_i\rceil-1)$. For $0<V\le1$ one has
\begin{equation}\label{eq:smallarea}
 \int_B|\Omega^j|_\Lambda\,\Lambda^D\le C V^{(j-P)_+}
 \quad(0\le j\le D),\qquad
 |\V_{g,n}(t)|\le C V^{D-P}\le C V^g .
\end{equation}
Here the cusp metric $\Lambda$ in \eqref{eq:cusp} is fixed and
the constant is independent of the angles.
\end{lemma}

\begin{proof}
The case $D=0$ is immediate. Otherwise, the collar representatives
used for \eqref{eq:cusp}, the fact that $\mu$ has mass one and
$\inf_f J_t(f)\ge0$ in \eqref{eq:trial} give $\Omega\le C_0 V\Lambda$.
Fix $L>2C_0+1$ and set $W_0=L\Lambda-\Omega$.
For each $t$ expand $\Omega=C(t)\Lambda-W$ with the auxiliary
shift of Section~\ref{sec:mass}. Taking both forms in \eqref{eq:mix}
equal to $W$ replaces $\Lambda$ by $H$ in mixed integrals against
powers of $W$. Expanding in the same way on both sides gives
$\int_B\Omega^j\Lambda^{D-j}=\int_B\Omega^j H^{D-j}$.
Thus
\[
 \int_B W_0^D=\sum_{j=0}^D\binom Dj L^{D-j}(-1)^j j!
       \int_{\Bbar}[U_j(t)] [H]^{D-j}.
\]
The right side is uniformly bounded by Theorem~\ref{thm:graph},
since only finitely many polynomials occur on a bounded simplex.
The auxiliary shift $C(t)$ has disappeared.

In a $\Lambda$-unitary eigenbasis the eigenvalues of $W_0$
are at least one and dominate the absolute values of the
corresponding eigenvalues of $\Omega$. By Section~\ref{sec:signature}
each nonzero product of $j$ distinct eigenvalue entries of $\Omega$
has at least $(j-P)_+$ positive factors. Bound that many by
$C_0 V$ and the rest by the corresponding eigenvalues of $W_0$.
This bounds $|\Omega^j|_\Lambda\Lambda^D$ by a constant times
$V^{(j-P)_+}W_0^D$. For $j=D$ use $P\le K-1$ and $D=K+g-1$.
\end{proof}

At a point $t^0$ of the closed angle simplex put
\[
 S=\{i:t_i^0\in\ZZ_{>0}\},\qquad b_*=|S|,\qquad
 d_i=t_i-t_i^0,\qquad D_S=\prod_{i\in S}d_i .
\]
An incident polynomial is the continuation of the volume from
a full-dimensional chamber whose closure contains $t^0$.
Use the full arrangement of the hyperplanes $t(I)=h$,
$1\le h<K$, including inactive facets. We call a chamber
\emph{adjacent} to the face $V=0$ if its closure contains a
relatively open subset of that face. Orders refer to Taylor
expansions in all the variables $d_i$. Set
\[
 e=e(g,n)=K-1.
\]

\begin{lemma}[Boundary divisibility and common Taylor terms]\label{lem:commonturns}
Every volume polynomial adjacent to $V=0$ is divisible by $V^e$.
If $V(t^0)>0$, the incident polynomials agree through degree $b_*$
and their common truncation is divisible by $D_S$. If all
$t_i^0>0$ as well, this holds through degree $b_*+1$.

If $V(t^0)=0$, put $F=\sum_i\{t_i^0\}$, $\delta_*={\bf1}_{F=0}$
and $q=b_*+g-1+F$. Every incident polynomial $P_0$ satisfies
\[
 \operatorname{ord}_{t^0} P_0\ \ge\
                 \max\{q,\,e+b_*-\delta_*\}.
\]
The degree-$q$ term is common to these polynomials and has the form
\begin{equation}\label{eq:leadingturns}
 H_q=
 \begin{cases}
 c\,V^{g-1+F}D_S & F>0,\\
 c\,V^g & F=0,\ b_*=1,\\
 0 & F=0,\ b_*\ge2 .
 \end{cases}
\end{equation}
Here $V=-\sum d_i$ and $c$ may vanish.
\end{lemma}

\begin{proof}
We prove all assertions by induction on $K$. For $K=1$ use
$\V_{0,3}=1$ and $\V_{1,1}=(1-t^2)/48$.

\smallskip\noindent\emph{Adjacent chambers.}
The uniform estimate \eqref{eq:volumeorder} implies that every
polynomial adjacent to $V=0$ is divisible by $V^{K-1}=V^e$:
all lower normal coefficients vanish on the relatively open
face patch in its closure. For $n=1$ this and
\eqref{eq:smallarea} also give both Taylor order bounds at
$t_1=K$. Suppose henceforth that $n\ge2$.

We retain the paired-cut identity used below. At a general wall
in the induced arrangement on the relative
interior of the face, the only proper nonempty integral sums are
$t(I)=h$ and $t(J)=K-h$ with $J=I^c$. Two nonconstant subset
sums have proportional linear parts on the face only for equal
or complementary subsets, as is seen from their indicator vectors
modulo the all-ones vector. Put
\[
 u=h-t(I),\qquad v=K-h-t(J),\qquad u+v=V .
\]
Inside $V>0$ the chambers $u<0$ and $v<0$ are separated by the
chamber $u,v>0$. Their difference, in that order, is the jump
for $I$ minus the jump for $J$.

In \eqref{eq:cutwall} the outer areas tend to nonnegative numbers
with sum zero. Each outer leg set therefore has sum equal to its
positive integral complexity. None can be empty, and no proper
subdivision of $J$ is possible. Thus every graph has two vertices.
Interchanging them gives exactly the graphs on the complementary
wall, since on either open facet the outer area is $V>0$.
The common weight is $(-1)^{R+1}/R!$ as both leg sets are labelled
and nonempty. At each vertex there is just one incident chamber.
Indeed no nonempty proper subset of its old angles has integral
sum, and a sum involving only flags or all old angles equals
zero or the vertex complexity at the limit. Neither is an internal
wall value. This chamber is adjacent to its own face, as one sees
by increasing the flags slightly and decreasing one old angle
by their total. This also identifies its outer polynomial.

Write $A,B$ for these two volume polynomials, respectively.
Set $y=Yz$ with $z_i\ge0$, $\sum z_i=1$. Apart from the common
weight the paired contribution is
\begin{equation*}\tag{11.6a}\label{eq:pairedcuts}
 \int_{\Delta_{R-1}}\!\Big(\prod_i z_i\Big)\,\dif z
 \int_{-v}^{u}Y^{2R-1}A(t_I,Yz)B(t_J,-Yz)\,\dif Y .
\end{equation*}
Use $R-1$ simplex coordinates and unit mass for $R=1$.
The first jump integrates from $0$ to $u$. In the second the
substitution $Y\mapsto-Y$ and the odd power give the integral
from $0$ to $-v$. These identities hold by polynomial continuation.
Induction supplies factors $(u-Y)^{e_A}(v+Y)^{e_B}$ in the
integrand. Substituting $Y=-v+Vx$ extracts $V^{e_A+e_B+1}$,
where $e_A=K_A-1$ and $e_B=K_B-1$. Since $K_A+K_B=K$,
\[
                         e_A+e_B+1=K-1=e .
\]
Thus the paired-cut identity also preserves the boundary
divisibility across the induced face arrangement.
For instance, at $(1,1)$ in Example~\ref{ex:twowalls}, the two
jumps $-u^4/48$ and $-v^4/48$ yield the factor $u+v$ in their
difference.

\smallskip\noindent\emph{An initial chamber for the Taylor terms.}
At positive area increase all coordinates slightly. The resulting
polynomial contains $D_S$ by the specialization at the end of
Section~\ref{sec:noncancel}. At zero area with $n\ge2$, decrease
a positive entry $i$, choosing a nonintegral entry if $F>0$.
Increase all the other coordinates so that the sum of their
increases is slightly smaller than the decrease.
Each proper subset sum through a wall moves strictly to one side
even when the two amounts are equal. Hence the chamber is adjacent.
By divisibility and the same specialization, its polynomial contains
\[
                  V^e\prod_{j\in S\setminus\{i\}}d_j .
\]
The factors are relatively prime apart from the repetitions of $V$,
giving order at least $e+b_*-\delta_*$. Moreover
$P=K-F$ if $F>0$ and $P=K-1$ otherwise. Applying
\eqref{eq:smallarea} along the open patch also gives the factor
$V^{D-P}=V^{g-1+F+\delta_*}$. With the same coordinate factors
this gives order at least $q$.

\smallskip\noindent\emph{All incident chambers.}
To pass between incident chambers, perturb a segment in a small
convex neighborhood inside the simplex to cross one facet at a time.
Only walls through $t^0$ occur there. In \eqref{eq:cutwall} put
$y=uz$ to extract $u^{2R}$ and fix the simplex. At $t^0$ the
center has zero area and the $m$ outer vertices have nonnegative
areas summing to $V(t^0)$. The vertex polynomials are incident
at their respective data with the new flags set to zero. Indeed
one can approach $t^0$ along the open facet, taking the flag
angles sufficiently small at each step and approaching the center
from $u>0$. For fixed $z$ the substitutions in the increments
are linear, even for the negative outer flags, and cannot lower
the Taylor order. The vertex complexities are positive and sum to
$K$, so each is smaller than $K$.

If $V(t^0)=0$ every vertex has zero area. The integral marks and
the fractional parts split among the vertices. By \eqref{eq:quotientdata}
and induction the jump has order at least
\[
 2R+\sum_v q_v
 =2R+b_*+(g-R+m)-(m+1)+F=q+R .
\]
This proves agreement through degree $q$. To carry the stronger
order bound across the same facet, use $e_v=K_v-1$ at the
$m+1$ vertices. Then
\[
 \sum_v e_v=K-m-1,\qquad
 \sum_v b_{*,v}=b_*,\qquad \sum_v\delta_{*,v}\le m+\delta_* .
\]
For the last inequality, if $F>0$ at least one vertex has a
nonintegral angle. The jump therefore has order at least
\[
 \begin{split}
 2R+\sum_v(e_v+b_{*,v}-\delta_{*,v})
 &\ge K-1+b_*-\delta_*+2(R-m)\\
 &\ge e+b_*-\delta_* .
 \end{split}
\]
Here $R\ge m$ because each outer vertex meets the center.
This proves both order bounds.
In the initial chamber the degree-$q$ term is a multiple of
$V^{g-1+F+\delta_*}\prod_{j\in S\setminus\{i\}}d_j$.
For $F=0$ and $b_*\ge2$, varying $i\in S$ gives nonproportional
products. Their common degree-$q$ term must vanish, proving
\eqref{eq:leadingturns}.

At positive area each
zero-area vertex loses at most one order relative to its count of
integral marks. At least one outer vertex has positive area, so at
most $m\le R$ vertices can lose an order. The jump therefore has
order at least $b_*+R$. If every original angle is positive, only
$R=1$ needs further consideration. A center of positive genus
loses no order. A rational center then has $t^0(I)=|I|-1$, forcing
a nonintegral positive entry in $I$ and hence $F_{\rm c}\ge1$.
Thus the jump has order at least $b_*+2$ in this case.
\end{proof}

\subsection{Division at intersections of walls}\label{sec:division}
An estimate only in the distance to $t^0$ would lose control
along paths nearly tangent to a coordinate wall. We use the
orders on all faces of a chamber cone.

\begin{lemma}\label{lem:conediv}
Let $D_0$ be a product of $a$ nonzero linear forms with nonnegative
coefficients on the orthant $s_i\ge0$, allowing repetitions.
Suppose the Taylor order of a real analytic function $A$ at each point of
the orthant near zero is at least the number of factors vanishing
there. If its order at zero is at least $a+h$, $h\ge0$, then
\[
                 |A(s)|\le C\|s\|^h D_0(s)
\]
near zero on the orthant.
\end{lemma}

\begin{proof}
On the face $s_i=0$ for $i\in J$ the factors supported in $J$
vanish. For each monomial $s^\alpha$ in the Taylor series of $A$, the sum
$\sum_{i\in J}\alpha_i$ is at least their number. Otherwise
a normal derivative of lower order would be a nonzero analytic function
on the face. On $s_1\ge\cdots\ge s_n>0$ replace each factor of
$D_0$ by the first variable in its support. The product $s^\beta$
is comparable to $D_0$. Taking $J=\{j,\ldots,n\}$ gives
$\sum_{i\ge j}\alpha_i\ge\sum_{i\ge j}\beta_i$, so
\[
 \frac{s^\alpha}{s^\beta}
 =s_1^{|\alpha|-a}\prod_{j=2}^n
 (s_j/s_{j-1})^{\sum_{i\ge j}(\alpha_i-\beta_i)}
 \le s_1^{|\alpha|-a}.
\]
Since $|\alpha|\ge a+h$, absolute convergence on a smaller
polydisc permits summation after factoring out $s_1^h$.
Permute the coordinates and use continuity on the faces.
\end{proof}

Near $t^0$ cut the chamber cones by coordinate orthants in the
increments $d_i$ and subdivide into simplicial cones.
In coordinates along the generating rays each factor of $D_S$
has coefficients of one sign. Change signs individually for
Lemma~\ref{lem:conediv}, retaining the signed product when
differentiating.

Suppose $V(t^0)>0$. Write $D_0=D_S$ and $P_0$ for an incident
polynomial. At each nearby point $x$ of the closed cone where
$r$ factors vanish, Lemma~\ref{lem:commonturns} gives
\[
 P_0=L_xD_0+O(\|t-x\|^{r+1})
\]
with the same constant $L_x$ in all incident chambers, absorbing
the nonzero factors. For all angles positive we can instead take
a common affine $L_x$ with error of order $r+2$.
Apply Lemma~\ref{lem:conediv} to $P_0-L_{t^0}D_0$ to get continuity
of $P_0/D_0$ at $t^0$. The derivative numerator
$N_i=D_0\partial_iP_0-P_0\partial_iD_0$ has order at least $2r$
at $x$. The same lemma with product $D_0^2$ bounds the derivatives.
In the affine case $N_i-(\partial_i L_{t^0})D_0^2$ has order
at least $2r$ at $x$ and $2b_*+1$ at $t^0$, giving convergence
of the gradients. Over $D_0^3$ the numerator of a second derivative
has order at least $3r$, since the affine part cancels.
Thus the Hessians are bounded. Integrate along generic segments
piece by piece, using the common values and, in the affine case,
the common gradients. Approximation gives the same bounds on all
segments. Since $\prod_i\sinc(t_i)/D_0$ is a smooth unit, this
proves the regularity assertions of Theorem~\ref{thm:turns}.

\smallskip\noindent\emph{Division at zero area.}
Fix $t^0$ on $V=0$. Suppose that for a nonnegative integer $a$
all incident polynomials at every nearby point $x$ of this face
have order at least $r+a$, where $r$ counts the positive integral
entries of $x$. After shrinking the neighborhood, $r$ is the
number of factors of $D_S$ vanishing at $x$. On each subdivided
cone, $V$ has nonnegative coefficients. Apply
Lemma~\ref{lem:conediv} to $P_0$ with product $|D_S|V^a$,
using order at least $r$ at points of positive area. For $a\ge1$
the numerator $N_i$ above has order at least $2r+a-1$ on the
face and $2r$ inside by cancellation. Use $D_S^2 V^{a-1}$ for
this numerator. Removing the smooth unit gives, in open chambers,
\begin{equation*}\tag{11.7a}\label{eq:divideface}
 \cR_{g,n}=O(V^a),\qquad
 |\nabla\cR_{g,n}|=O(V^{a-1})\quad\text{if }a\ge1
\end{equation*}
with the value bound also valid for $a=0$.

Away from the vertices $Ke_i$, \eqref{eq:leadingturns} gives
order at least $r+g$, even when $F=0$ since then $r\ge2$.
Thus $|\cR_{g,n}|\le C V^g$ locally there. Near $Ke_i$ the
absolute sinc product is comparable to $K-t_i$, so
\eqref{eq:smallarea} suffices. Compactness gives
\eqref{eq:turnbound} with absolute values.

By Lemma~\ref{lem:commonturns} we may take $a=e-1=K-2$
globally when $e\ge1$, and $a=e=K-1$ locally wherever
$F>0$. This proves \eqref{eq:rates} for $g=0$ and $g\ge2$.
In higher genus it also gives the improvement by one in both
exponents near a face point with a nonintegral coordinate.
For $g=1$ it remains to gain one order at integral data.
We do this in Section~\ref{sec:sharprates}.
A finite cover gives uniform constants. Whenever $a\ge1$,
continuity at $V=0$ and integration on generic segments as above
give a Lipschitz extension by zero on the whole closed simplex.

\subsection{Variation on the kernel and strict positivity}\label{sec:strictturns}
The common degree-$b_*$ term at positive area must still be shown
to be nonzero. We first work on a fixed smooth pointed curve.
Write $r=V\rho$ and $M=VG$, so $\Omega=\ff(M)/(2\pi)$.
In a local chart fix lifts of the coordinate tangent frame with vertical
components zero in common marked disks, independently of the
angles. Extend them linearly. For a tangent vector $v$ let $b$
be the resulting Beltrami representative, and write $f=f_b$,
$A_b$ and $W=W_b$ as in Lemma~\ref{lem:lift} and
Section~\ref{sec:signature}.

\begin{lemma}[First variation on the kernel]\label{lem:turnvariation}
Let all angles be positive and let $v\in\ker M$ at the given
angle vector. The scalar $Q=r|W|^2$ extends continuously to the
marked points. Holding $v$ fixed, one has
\begin{equation}\label{eq:turnvariation}
                (\partial_{t_j}M)(v,v)=-\pi Q(x_j).
\end{equation}
\end{lemma}

\begin{proof}
Freeze the optimizer $f$ at the given angle vector. It is bounded
and has finite Dirichlet energy. Logarithmic cutoffs therefore
approximate it in the energy norm at every nearby positive angle
vector $t'$. By \eqref{eq:trial},
\[
 M_{t'}(v,v)\ge
 \int r_{t'}(|b|^2-|f|^2)\,\dA
 -\frac1\pi\int|\bar\partial f-A_{b,t'}|^2\,\dA .
\]
Equality holds at the given angles. Both sides are differentiable
there by Section~\ref{sec:conereg}, using the local integrable
power bounds with one logarithm on the right. Their derivatives
agree. Put $h=\partial_{t_j}\log r$. Since $\partial_{t_j}A_b=h_z b$,
\eqref{eq:kerneltest} and the definition of $W$ give
\begin{align*}
 (\partial_{t_j}M)(v,v)
 &=\int rh(|b|^2-|f|^2)\,\dA
       +2\operatorname{Re}\int r h_z b\overline W\,\dA\\
 &=\int h(\pi rQ-Q_{z\bar z})\,\dA .
\end{align*}
Indeed, off the marks we have
\[
 \bar\partial W=b,\qquad
 (\partial_z+\partial_z\log r)W=f,\qquad
 \bar\partial f=A_b+\pi rW.
\]
Consequently $Q_z=r(f\overline W+W\bar b)$ and
\[
 Q_{z\bar z}=r\big(|b|^2+|f|^2+
          2\operatorname{Re}(A_b\overline W)\big)+\pi rQ .
\]
The integration by parts uses
$\partial_z(rb\overline W)=r(A_b\overline W+|b|^2)$,
supported off the marks.

Near $x_i$ write $r=e^{\lambda_i}|z|^{2(t_i-1)}$ with
$\lambda_i\in W^{2,p}$ for some $p>1$. Unless $W$ vanishes
identically there it has the form $z^m w$ with $w$ holomorphic
and nonzero at zero. By Section~\ref{sec:signature},
$\alpha=t_i-1+m\ge0$. Hence $Q=e^{\lambda_i}|w|^2|z|^{2\alpha}$
belongs to $W^{2,p'}$ for some $1<p'\le p$. For $\alpha>0$
take $p'(1-\alpha)<1$ and for $\alpha=0$ the power is constant.
In particular $Q_{z\bar z}$ has no atom. In distributions,
\[
 h_{z\bar z}=\pi rh+\pi\delta_{x_j},
\]
because the singular part of $h$ is $\log|z|^2$ at $x_j$.
Smooth approximation of $Q$ in $W^{2,p'}$ is uniform, and $h$
lies in every finite $L^q$. Transferring the derivatives to $h$
therefore gives \eqref{eq:turnvariation}.
\end{proof}

\begin{proof}[Conclusion of the proof of Theorem~\ref{thm:turns}]
Off the integral walls \eqref{eq:sign} gives strict positivity
of the quotient. Assume $S\ne\varnothing$ and first take $t^0$
with all entries positive. In the chosen tangent basis define
a linear map $L$ to $\CC^{b_*}$ by integration on fixed small
circles about the marks,
\[
 (Lv)_j=\frac{1}{2\pi\ii}
     \oint_{|z|=\epsilon}z^{t_j^0-2}W_v\,\dif z,\qquad j\in S .
\]
We use holomorphicity of $W_v$ on punctured disks only for
$v\in\ker M$. There $L$ extracts the coefficients of
$z^{1-t_j^0}$ and is an isomorphism by Section~\ref{sec:signature}.
In particular $Q_v(x_j)=e^{\lambda_j(0)}|(Lv)_j|^2$ on the kernel.

Let $\chi_S$ be the indicator vector of $S$ and let $L^*L$
denote the form $v\mapsto\|Lv\|^2$. In the fixed chart put $M=M_{t^0}$.
Then
\begin{equation}\label{eq:turndeterminant}
 \lim_{s\downarrow0}\frac{\det M_{t^0+s\chi_S}}{s^{b_*}}
 =(-\pi)^{b_*}\det(M+L^*L)
                 \prod_{j\in S}e^{\lambda_j(0)}\ne0 .
\end{equation}
Indeed split off the kernel by a unitary change of basis.
The complementary block $M_\perp$ is invertible and the off-diagonal
blocks are $O(s)$. By \eqref{eq:turnvariation} the kernel block
to first order is the form
$-\pi s\sum_{j\in S}e^{\lambda_j(0)}|(Lv)_j|^2$.
The Schur complement gives the limit, since
$\det(M+L^*L)=\det M_\perp\,|\det(L|_{\ker M})|^2$.

On a relatively compact coordinate ball the absolute density of
$U_D$ is $\pi^{-D}|\det M_t|$ times coordinate volume, with the
usual finite group weight. Its integral over the whole moduli
space equals $|\V_{g,n}(t)|$ by \eqref{eq:sign}. The absolute
sinc product divided by $s^{b_*}$ on this ray tends to
\[
 C(t^0)=\prod_{j\in S}(t_j^0)^{-1}
          \prod_{j\notin S}|\sinc(t_j^0)|>0 .
\]
Divide the absolute density by the absolute sinc product and
apply Fatou's lemma on the ball as $s\downarrow0$. By continuity,
$\cR_{g,n}(t^0)$ is bounded below by the integral of the absolute
right side of \eqref{eq:turndeterminant} divided by
$\pi^D C(t^0)$, with the same group weight. This is strictly positive.

If some angles are zero, approximate just these angles by small
positive ones. The set $S$ stays fixed. At each smooth curve
Section~\ref{sec:geometry} gives convergence of $M$ and smooth
convergence of $W_v$ on the fixed circles. Hence $L$ converges
and $\det(M+L^*L)$ has nonzero limit by the kernel criterion
at the cusp data. For $j\in S$ the lower barrier of
Section~\ref{sec:conereg} bounds $e^{\lambda_j(0)}$ away from
zero, and $C(t^0)$ varies continuously to a positive value.
A second application of Fatou's lemma to the lower bound just
obtained proves strict positivity also at cusps. Since every
positive integral zero of $\sinc$ is simple, the asserted order
along transverse lines follows.

Finally specialize \eqref{eq:theta} to $\Mb_{0,4}$.
At a generic positive pair wall of sum one the volume changes by
a nonzero quadratic and the denominator is a smooth unit. Thus
the quotient need not be $C^2$. For $0<a<1/2$ and small $x$,
\[
 2\V_4(1+x,0,a,a)=(4a-2)x+x^2+x_+^2 .
\]
Since $\sinc(1+x)=-x\sinc(x)/(1+x)$, the right derivative of
$\cR_{0,4}(1+x,0,a,a)$ at zero minus its left derivative is
$-1/(2\sinc(a)^2)$. Thus $C^1$ can fail at a cusp.
\end{proof}

\begin{proof}[Proof of Theorem~\ref{thm:fullinsert}]
We compute the pushforward of the total class
$\Tot_{g,N+1}(t,c)$, with $\varepsilon=c-1$. First assume that
the old angles are positive with no nonempty integral subsum.
For the initial calculation take them pairwise distinct, so that
the pair walls are crossed separately. Ties follow by continuity
of the chamber polynomials near $c=1$. At
$c=1$ the only possible wall is the singleton. There $r_W=2$,
so every cut has at least two edges, and by \eqref{eq:classcut}
the jump is divisible by $\varepsilon^4$. We may therefore use
either side for the first two derivatives.

\smallskip\noindent\emph{Old angles of sum less than one.}
This includes $K=1$ and also the empty old list. Put
$\delta=(\kappa_1-\sum_i t_i^2\psi_i)/2$ on the target and
write $D_i$ for the section where mark $i$ and the new mark
lie on a three-pointed rational tail. By the forgetful formulas
for log kappa and cotangent classes, the initial chamber polynomial
upstairs is
\[
 \exp\left(\pi^*\delta+
      (-\varepsilon-\varepsilon^2/2)\psi_c
      -\tfrac12\sum_i t_i^2D_i\right).
\]
Here $D_iD_l=0$ for $i\ne l$, $\psi_cD_i=0$ and
$\pi_*D_i^r=(-\psi_i)^{r-1}$ for $r\ge1$. Thus the terms
containing a section push forward to
$e^\delta\sum_i(1-e^{t_i^2\psi_i/2})/\psi_i$. All quotients by
cotangent classes stand for series truncated by dimension.

As $c$ increases to one from below, the only active crossings
are $t_i+c=1$ by \eqref{eq:quotientdata}. The three-pointed
tail contracts upon forgetting $c$. Its attaching flag becomes
mark $i$, so by \eqref{eq:classcut} the corresponding change
after pushforward and division by $e^\delta$ is
\[
 \int_0^{-t_i-\varepsilon} y e^{(t_i^2-y^2)\psi_i/2}\,\dif y
 =\frac{e^{t_i^2\psi_i/2}
       -e^{-(t_i\varepsilon+\varepsilon^2/2)\psi_i}}{\psi_i}.
\]
The upper limit uses polynomial continuation from the wall.
Adding the section terms and using $\pi_*\psi_c^r=\kappa_{r-1}$
for $r\ge1$ gives, for $c<1$ sufficiently close to one,
\[
 e^{-\delta}\pi_*\Tot_{g,N+1}(t,c)
 =\sum_{r\ge1}\frac{(-\varepsilon-\varepsilon^2/2)^r}{r!}\kappa_{r-1}
  +\sum_i\frac{1-e^{-(t_i\varepsilon+\varepsilon^2/2)\psi_i}}{\psi_i}.
\]
The constant terms have cancelled. Since $\kappa_0=K$, the
expansion starts with $-V\varepsilon+(\delta+1-g)\varepsilon^2$.
Multiplication by $e^\delta$ and projection to codimension $j$
give the asserted coefficients, as $[U_j(t)]=\delta^j/j!$ here.

\smallskip\noindent\emph{Propagation across an old wall.}
Induct on $K$. At a generic old facet put $u=h-t(I)$ and take
$\varepsilon>0$ small. Decreasing $u$ by varying one coordinate
in $I$, we cross $t(I)+c=h+1$ at $u=\varepsilon$ and $t(I)=h$
at $u=0$. All other nonempty old subsums stay away from integers.
We add the two jumps as polynomials in the same variables.

At the first crossing, deleting $c$ from the center leaves
complexity $h>0$. At the second, an outer vertex carrying $c$
has $K_j+1>t(J_j)+1+\varepsilon$ with $K_j$ its complexity
after deletion. Thus it too remains stable, even for $J_j$ empty.
Conversely, taking $\varepsilon$ below every positive outer
margin in \eqref{eq:quotientdata}, each old cut $Q$ lifts by
placing $c$ at the center or at any outer vertex. The sign in
\eqref{eq:classcut} is unchanged. The automorphism group of
a lift is the stabilizer of the chosen vertex. Summing over
orbits gives a sum over all vertices with weight $1/|\Aut Q|$.

No vertex contracts in these lifts. Forgetting therefore commutes
with gluing, so we first push forward on the vertex carrying $c$.
Each old vertex has complexity strictly between zero and $K$.
On an outer vertex first extract the coefficients in $\varepsilon$
by induction for small positive flags. Continue these polynomial
identities in the flags to their reversed values.
At the center fix $u>0$ small, write $w=u-\sum_e y_e$ and
apply induction for $0<\varepsilon<w$. The central polynomials
are fixed throughout this open region, since proper nonempty
subsets of $I$ have sums away from integers and
$t(I)+c+\sum_e y_e<h+1$. The coefficient identities thus
extend polynomially over the old simplex.

In particular the pushed central class has zero constant term
and linear term $-w\varepsilon$ times the old central class.
All its polynomial coefficients are bounded on the fixed closed
simplex. On the strip $0<w<\varepsilon$ the linear term itself
is $O(\varepsilon^2)$, so the continued integrand has this bound.
Replacing the upper bound $u-\varepsilon$ by $u$ therefore costs
only $O(\varepsilon^3)$.
The vertex area factors are $w$ at the center and
$K_j-t(J_j)+\sum_{e\text{ at }j}y_e$ outside. They sum to $V$.
For old vertex codimensions $j_v$, the gluing map contributes
codimension $R$, the number of edges. Hence
\[
 j=R+\sum_v j_v,\qquad
 g=\sum_v g_v+R-|V_Q|+1,\qquad
 \sum_v(j_v+1-g_v)=j+1-g .
\]
Thus each coefficient of the pushed jump through order two
has the asserted multiple of the old jump. Chamber adjacency
proves the expansion for generic positive angles.

\smallskip\noindent\emph{Cusps and intersections.}
Suppose first that no subset of the positive old angles has
positive integral sum. Perturb the zero angles to distinct small
generic values $\delta_i>0$. Continue the polynomial just below
$c=1$ to fixed small $\varepsilon<0$. To obtain the actual value
subtract the jumps at $c+\delta_i=1$ with $\delta_i<-\varepsilon$.
Walls involving $c$ and two or more small marks have $r_W\le0$.
Take the perturbations to zero before expanding in $\varepsilon$.
For each pair, contraction again identifies the outer flag with
mark $i$. At flag angle zero its limiting outer class is
$\Tot_{g,N}(t)$ by continuity. Integrating the constant flag
coefficient against $y\,\dif y$ from $0$ to $-\varepsilon$
therefore subtracts $\varepsilon^2\Tot_{g,N}(t)/2$ per cusp.
The remaining terms are $O_t(|\varepsilon|^3)$ since the finitely
many outer polynomials have bounded coefficients nearby. No such
wall is crossed on the right.

Finally keep the zeros fixed and perturb every positive old angle
with the same sign as $\varepsilon$. In a sufficiently small
one-sided box every formerly integral subsum involving a positive
angle moves to that side. On each such relative chamber the
coefficient identities extend to its closure by polynomiality.
Taking the top integral gives the volume derivatives since
$3g-3+N+1-g=K$.

On the same box the signed polynomial vanishes whenever any
one of the old integral turns is restored with the others still
in the box, and also at $c=1$, by Theorem~\ref{thm:turns}.
It is divisible by the product of the corresponding coordinate
differences. After cancellation the sinc quotient extends
analytically on this piece. Thus the formulas obtained off the
old turns by dividing by $\sinc(1+\varepsilon)
=-\varepsilon+\varepsilon^2+O(\varepsilon^3)$ hold at the corner
as well. On the torus divide further by $(V-\varepsilon)^N$
to obtain the assertions for $Q_{N+1}$.
\end{proof}

For a direct check in codimension zero, only the three-pointed
tails carrying the new mark and one old mark dominate the target
among the separating divisors in \eqref{eq:theta}. The opposite
side has positive area since $\sum_i t_i<K$. Thus
\[
 2\pi_*[U_1(t,c)]
 = K(1-c^2)-\sum_i t_i^2+\sum_i(t_i+c-1)_+^2 .
\]
For three old cusps on the sphere the right and left second
derivatives of the signed volume are consequently $2$ and $-1$.

\smallskip\noindent\emph{The exact polynomial in codimension one.}
For a divisor on the target the degree bound of
Theorem~\ref{thm:graph} leaves two more coefficients to determine.
The cubic term only involves the old divisor and its first derivatives.
The quartic term also detects the contraction of a rational bridge.

Retain the notation of Theorem~\ref{thm:fullinsert} and put
\[
 A=[U_1(t)],\qquad L=\sum_i(t_i-1)\partial_{t_i},\qquad
 Z_+=\varnothing,\qquad Z_-=\{i:t_i=0\}.
\]
Thus $z_\pm=|Z_\pm|$. For a side $H=(h,I)$ of a stable separating
split let $k_H=2h-1+|I|$, $s_H=t(I)-k_H$ and $D_H=\delta_{h,I}$
as in \eqref{eq:theta}. Write
\[
 \mathcal A_+=\{H:s_H\ge0\},\qquad \mathcal A_-=\{H:s_H>0\}.
\]
The two excesses sum to $-V$, so either set selects at most one
side per divisor. Let $\Delta_{\rm bal}$ be the sum of the
nonseparating divisor (zero in genus zero) and the separating
divisors with both excesses strictly negative. All divisors are
reduced stack classes, each counted once.

\begin{theorem}[Quartic insertion formula]\label{thm:quartic}
Suppose $3g-3+N\ge1$. For fixed old data of positive area and
sufficiently small $\varepsilon$ of sign $\pm$, in
$H^2(\Mb_{g,N},\mathbb R)$ we have
\[
 \pi_*[U_2(t,1+\varepsilon)]
 =\big[-V\varepsilon+(2-g-z_\pm/2)\varepsilon^2\big]A
    +C_\pm\varepsilon^3+E_\pm\varepsilon^4 .
\]
With $\chi_+=1$ and $\chi_-=0$, the coefficients are
\begin{align*}
 C_\pm&=\frac{\kappa_1-\sum_i t_i\psi_i}{2}
     +\sum_{H\in\mathcal A_\pm}s_H
         \left(\frac{1-2h}{2}-\frac{|I\cap Z_\pm|}{3}\right)D_H,\\
 E_\pm&=\frac{\kappa_1-\sum_{i\notin Z_\pm}\psi_i}{8}
      -\frac{\chi_\pm}{24}\Delta_{\rm bal}
      +\sum_{H\in\mathcal A_\pm}\frac{1-4h-|I\cap Z_\pm|}{8}D_H .
\end{align*}
Equivalently, taking derivatives at zero angles from $t_i\ge0$,
\[
 C_+=A-\tfrac12 LA,\qquad
 C_-=C_+-\tfrac13\sum_{i\in Z_-}\partial_{t_i}A .
\]
The one-sided third and fourth derivatives at $c=1$ are
$6C_\pm$ and $24E_\pm$, respectively.
\end{theorem}

\begin{proof}
Theorem~\ref{thm:fullinsert} gives the terms through degree two.
Taking the first-degree part of \eqref{eq:answer} gives
$A=\Theta(t)$ in \eqref{eq:theta}. As $Ls_H=s_H+2h-1$, this
also proves the equivalence of the two cubic formulas.

First take positive old angles with no nonempty integral subsum.
For any such data the right polynomial minus the left one at $c=1$
is $-\varepsilon^4\Delta_{\rm bal}/24$. Indeed the singleton cut in
\eqref{eq:classcut} has a trivalent rational center carrying $c$
and two edges. Only constant vertex classes occur in codimension two.
The integral of $y_1y_2$ over $y_i>0$, $y_1+y_2<w$ is $w^4/24$,
continued to $w=-\varepsilon$, and the cut has negative sign.
Forgetting $c$ contracts the center to a node. Two outer vertices
require positive area on both sides. A single outer vertex gives
the nonseparating divisor, since the exchange of the parallel edges
corresponds to the exchange of its two flags. The same matching of
symmetry factors applies to two indistinguishable outer vertices.

For $\sum_i t_i<1$, the pushed exponential in the proof of
Theorem~\ref{thm:fullinsert} gives the left coefficients
\[
 C_-=(\kappa_1-\textstyle\sum_i t_i\psi_i)/2,\qquad
 E_-=(\kappa_1-\textstyle\sum_i\psi_i)/8.
\]
All separating sides have negative excess here. The singleton
calculation gives the right coefficients as well. This includes
the empty old list.

Now propagate the right polynomial across a generic old wall.
In the two lifts described above all vertices remain stable after
deletion. A cut with two edges then pushes to zero, since the
moving vertex carries the constant class. Only single-edge cuts
remain. For such a cut take the central side $H=(h,I)$, write
$u=-s_H$ and denote the outer genus by $j=g-h$. Suppressing $D_H$,
the changes as $u$ decreases through $\varepsilon$ and zero are
\begin{align*}
 &\int_0^{u-\varepsilon}
    y\big[-(u-y)\varepsilon+(1-h)\varepsilon^2\big]\,\dif y
   =-\frac{\varepsilon(u-\varepsilon)^3}{6}
    -\frac{h\varepsilon^2(u-\varepsilon)^2}{2},\\
 &\int_0^u y\big[-(V-u+y)\varepsilon+(1-j)\varepsilon^2\big]\,\dif y .
\end{align*}
These follow from the exact degree-zero pushforward above, first
for $0<\varepsilon<u$ and then by polynomial continuation. For the
outer factor we take the polynomial for a small positive flag
before evaluating at $-y$. The second integral has degree at most
two in $\varepsilon$. Thus the cubic change is $(h-1/2)u$ and
the quartic change is $(1-3h)/6$. The latter adds to the previous
$-1/24$ on this divisor to give $(1-4h)/8$. Chamber adjacency
proves the right formula. Subtracting the singleton change at
the new data recovers the left formula.

Finally allow cusps, initially with no positive integral subsum
among the other angles. As in Theorem~\ref{thm:fullinsert}, each
cusp $i$ requires subtracting one pair contribution on the left.
The outer divisor is quadratic in the flag on this piece, so the
term to subtract is exactly
\[
 \int_0^{-\varepsilon}y\big(A-y\partial_{t_i}A+
                 \tfrac12 y^2\partial_{t_i}^2 A\big)\,\dif y
 =\tfrac12\varepsilon^2 A+\tfrac13\varepsilon^3\partial_{t_i}A
      +\tfrac18\varepsilon^4\partial_{t_i}^2 A .
\]
Here $\partial_{t_i}^2 A=-\psi_i+
\sum_{H\in\mathcal A_-,\,i\in I}D_H$ on the chosen piece.
At intersections keep the cusps fixed and move all positive angles
in the direction of the sign of $\varepsilon$ before restricting
the resulting polynomial to the closure. If $s_H=0$, then
$t(I)=k_H>0$, so this side is selected on the right and excluded
on the left. This argument only differentiates the individual
pieces twice and completes the proof.
\end{proof}

Appendix~\ref{app:quarticgraph} gives a direct graph calculation
of the pushforward for the full range $0\le c<1+V$.

\smallskip\noindent\emph{Full-turn insertion of densities.}
The first identity in \eqref{eq:fullinsert} has a local form,
which also determines the distribution of the inserted point.
All total variation norms below are masses of variation measures,
without a factor of $1/2$.

\begin{proposition}[Full-turn insertion in total variation]
\label{prop:full-turn-tv}
Let $(g,N)$ be stable, $D=3g-3+N$, $t_i\ge0$ and
$V=2g-2+N-\sum_i t_i>0$. Let
$\pi\colon\Mb_{g,N+1}\to\Mb_{g,N}$ forget the last mark,
of angle $2\pi c$, with $V+1-c>0$. Extend the top densities
by zero from the smooth distinct-point locus. Then, as $c\to1$
from either side,
\[
 \left\|\frac{U_{D+1}(t,c)}{1-c}
       -\pi^*U_D(t)\wedge\frac{\dif A_{\mathrm{hyp},t}}{2\pi}
 \right\|_{\mathrm{TV}}\longrightarrow0.
\]
Here $\dif A_{\mathrm{hyp},t}$ is the area element on the old
hyperbolic surface, and only its vertical component is used.
The convergence is uniform for $t$ in every compact subset of
the positive-area domain, including walls, cusps and positive
integral old turns.
\end{proposition}

Equivalently, the limiting integral against a bounded Borel
function $F$ is
\[
 \int_{\M_{g,N}}U_D(t)\,
    \frac1{2\pi}\int_C
       F(C,x_1,\ldots,x_N,z)\,\dif A_{\mathrm{hyp},t}(z),
\]
uniformly over $|F|\le1$ and over the indicated compact angle
sets. If $\V_{g,N}(t)\ne0$, divide this constant-sign limiting
measure by its signed total mass $V\V_{g,N}(t)$ to obtain a
probability measure. Its conditional probability in the last
variable is $\dif A_{\mathrm{hyp},t}/(2\pi V)$.
Taking $F=1$ recovers the sign and factor in
\eqref{eq:fullinsert}.

We first record the local parameter control used in the proof.

\begin{lemma}[Joint continuity of the local cone pairing]
\label{lem:turn-joint-continuity}
Fix a relatively compact smooth family chart with disjoint
marked disks, and a sufficiently small angle neighbourhood
whose closure has positive area. Suppose that a chosen turn
$s$ is bounded below by $\delta>0$, while other turns may
tend to zero. After a uniform shrinking of its marked disk,
the centered developing map has the form
\[
 f(z)=z^s h(z),\qquad h(0)\ne0,\qquad H=sh+zh'\ne0.
\]
The center, $h$ and its Taylor coefficients depend real
analytically on positive angles, including positive integral
turns, and continuously on joint limits in which other angles
become cusps. For a quadratic differential $Q(z)\,\dif z^2$
in an angle-independent local cotangent frame, with at most simple poles,
write $zQ/(2H)=\sum_{j\ge0}a_jz^j$. The disk contribution
to the continued pairing is
\[
 \pi\sum_{j\ge0}|a_j|^2
       \frac{r^{2(j+1-s)}}{j+1-s}
 \quad\text{plus integrable terms}.
\]
After removing the finitely many polar terms, the series
converges locally uniformly on a smaller disk and the remaining
terms have the same parameter dependence. On a disk at an old
angle tending to zero, the ordinary pairing is continuous by an
integrable bound $C|z|^{-2\eta}$ for some $0<\eta<1$.
All the stated bounds are uniform on the fixed compact family
and a sufficiently small closed angle neighbourhood.
\end{lemma}

\begin{proof}
Fix a frame on a circle inside the chosen marked disk. The
frame equations and Section~\ref{sec:conereg} give real analytic
dependence of peripheral holonomy on positive angles. Locally
choose a lift $M$ to $\operatorname{SL}_2(\mathbb R)$, using a
fixed identification of the hyperbolic plane with the disk.
Its trace is $\pm2\cos(\pi s)$, with the sign fixed on this
neighbourhood. Put
\[
 B=M-\tfrac12\Tr(M)I.
\]
Cayley--Hamilton gives
\[
 B^2=-\sin^2(\pi s)I.
\]
At a positive integral turn $s=m$ the peripheral holonomy is
the identity in $\operatorname{PSL}_2(\mathbb R)$, so
$M=\pm I$ and $B=0$. Analytic division by $s-m$, and hence
by $\sin(\pi s)$, therefore gives an analytic extension
\[
 J=\frac{B}{\sin(\pi s)},\qquad J^2=-I.
\]
The unique fixed point of $J$ inside the disk supplies the
center, analytically also at $s=m$. Away from integral turns
it is the usual center of the peripheral rotation. The radial
limit below identifies it with the developing center also at
$s=m$. This
argument also applies when several positive turns are integral;
compare Lemma~\ref{lem:relative}.

For joint limits involving old cusps, work first on a fixed
circle of radius $r>0$. Section~\ref{sec:conereg} gives
convergence of the metric and the frame equations there.
Its uniform cone bound, with $s\ge\delta$, bounds the
remaining radial length by $Cr^\delta$. The developing
center is the radial limit. First keep $r$ fixed and take
the parameter limit; then let $r\downarrow0$. The same
bound on both the approximating and limiting surfaces proves
joint continuity of the centers. The constants are uniform
because the chart has compact closure, the angle neighbourhood
has a positive area margin and the chosen turn has the stated
positive lower bound.

Choose disk isometries carrying the centers to zero with the
same local parameter dependence. The local cone expression
then gives $f=z^sh$ with $h$ holomorphic and $h(0)\ne0$.
Cauchy's formula on a fixed circle gives the asserted
dependence of $h$ and all its Taylor coefficients. Since
$H(0)=sh(0)\ne0$, the disk can be shrunk uniformly so that
$H$ has no zeros. On it the hyperbolic density is
\[
 e^\phi=\frac{4|z|^{2s-2}|H|^2}
                    {(1-|z|^{2s}|h|^2)^2},
\]
and consequently
\[
 |Q|^2e^{-\phi}
 =|z|^{-2s}\left|\frac{zQ}{2H}\right|^2
                    (1-|z|^{2s}|h|^2)^2.
\]
The terms containing $|z|^{2s}$ in the last square are
integrable. Circular integration of the remaining term gives
the displayed series in the statement. Cauchy bounds on a
strictly larger circle give a uniform geometric bound on its
tail. Only finitely many denominators can vanish in the fixed
angle neighbourhood. After those terms have been removed,
the series and the other integrals are real analytic for
positive angles by locally uniform power bounds with a margin,
and continuous in the stated cusp limits.

Finally consider a disk at an old angle tending to zero.
Shrink the angle neighbourhood so that its coordinatewise
upper bounds can be increased to one fixed comparison list
which still has positive area. At the chosen old mark take
the comparison turn to be $\eta\in(0,1)$. Such a list exists
by the positive area margin. The comparison in
Section~\ref{sec:conereg}, on each curve of the fixed compact
family, gives
\[
 e^\phi\ge C^{-1}|z|^{2\eta-2},\qquad
 |Q|^2e^{-\phi}\le C|z|^{-2\eta}.
\]
The constants are uniform, since the comparison list is fixed
and the family is compact. The last function is integrable,
so dominated convergence proves continuity of the ordinary
pairing on this disk. This also controls these contributions
to the regular terms when other positive angles vary.
\end{proof}

\begin{proof}[Proof of Proposition~\ref{prop:full-turn-tv}]
\smallskip\noindent\emph{The vertical coefficient.}
First fix a smooth pointed curve with a final distinct point
and suppose that no old turn is a positive integer. In a
local product chart take a fiber coordinate $z$, centered
on the final point at the curve under consideration. At
$c=1$ the metric is unchanged by marking the point. The
representation factors through the filled surface, and its
relative cup pairing is the pullback of the old one. Thus the
$z$ direction is the kernel and the old block is nonsingular,
by Section~\ref{sec:signature}.

Write
\[
 \omega_{t,c}=\ii\sum_{a,b}A_{a\bar b}\,
                         \dif s_a\wedge\dif\bar s_b,
\]
with $z$ last. In the pairing $\int_C Q\mu\,\dA$ with
Beltrami differentials, covectors are quadratic differentials
with at most simple poles at the marks. For sufficiently
small positive angles, Section~\ref{sec:identify} identifies
the dual Hermitian norm of $A$ with
\[
 \int_C |Q|^2e^{-\phi}\,\dA,
 \qquad \dif s^2_{\mathrm{hyp}}=e^\phi|\dif z|^2.
\]
At larger angles we use the continued pairing, not a possibly
divergent integral. Polarize the disk expressions of
Lemma~\ref{lem:turn-joint-continuity}. By
Lemma~\ref{lem:relative} and Section~\ref{sec:identify}, the
matrix identity expressing duality continues over the connected
positive-angle simplex after clearing the finitely many polar
denominators. At old angles tending to zero, use the ordinary
disk integrals and the domination in
Lemma~\ref{lem:turn-joint-continuity}. At old positive
nonintegral limits their denominators stay away from zero.
Thus the same local continuation and bounds hold along these
joint cusp limits.

Take the covector $\dif z$ in the product chart. A velocity
$v$ of the last point pairs with $Q$ as
$-\pi v(zQ)(0)$, by integration against
$\bar\partial(\chi v)$, where $\chi=1$ near zero and is
supported in the disk. Hence $|(zQ)(0)|=1/\pi$ for this
covector. At the last mark only $a_0$ contributes a pole
near $c=1$, and the continued dual matrix satisfies
\[
 (A^{-1})_{z\bar z}
   =\frac{1}{4\pi|H(0)|^2(1-c)}+O(1).
\]
The remainder is locally uniform also along the old cusp
limits just described. At $c=1$ one has
$4|H(0)|^2=e^{\phi_t(0)}$. The reciprocal of this inverse
entry is the Schur complement of the old block. Dividing
that complement by $1-c$ therefore gives
$\pi e^{\phi_t(0)}$ in the limit. The old block tends to
the old matrix, also for moving $t$ with no positive integral
turn at its limit, by Section~\ref{sec:conereg} and the
identification in Section~\ref{sec:identify}. The determinant
formula for the normalized top power adds exactly the vertical
factor
\[
 \frac{\ii\pi e^{\phi_t(0)}}{4\pi^2}\,
                    \dif z\wedge\dif\bar z
       =\frac{\dif A_{\mathrm{hyp},t}}{2\pi}.
\]
There is no extra factorial, since the top power is divided
by $(D+1)!$. This proves pointwise convergence of the
densities at every smooth distinct-point configuration,
including along sequences whose old turns have no positive
integral limit. For $D=0$ the empty old determinant is one.

\smallskip\noindent\emph{No loss of mass.}
Set
\[
 \nu_{t,c}=\frac{U_{D+1}(t,c)}{1-c},\qquad
 \nu_t=\pi^*U_D(t)\wedge\frac{\dif A_{\mathrm{hyp},t}}{2\pi}.
\]
By \eqref{eq:sign} each top density has constant sign or
vanishes. Fiber integration on orbifold charts, using the
old hyperbolic area $2\pi V$, gives
\[
 \|\nu_t\|_{\mathrm{TV}}=V|\V_{g,N}(t)|,\qquad
 \|\nu_{t,c}\|_{\mathrm{TV}}
       =\left|\frac{\V_{g,N+1}(t,c)}{1-c}\right|.
\]
Take $t_j\to t$ and $c_j\to1$, with $c_j\ne1$. The volume
at $c=1$ is identically zero. The common first derivative
in \eqref{eq:fullinsert}, together with the locally Lipschitz
first derivatives of Theorem~\ref{thm:graph} and their cusp
traces, gives
\[
 \|\nu_{t_j,c_j}\|_{\mathrm{TV}}
      \longrightarrow V|\V_{g,N}(t)|.
\]
The same limit holds for $\|\nu_{t_j}\|_{\mathrm{TV}}$.

If an old turn at the limit is a positive integer, this limit
is zero, so the triangle inequality suffices. Otherwise, for
large $j$ both signed measures have the same sign as $\nu_t$:
crossing $c=1$ changes the sign of the numerator and of the
denominator together. After removing that sign, the densities
converge pointwise almost everywhere to the density of
$|\nu_t|$, by the first step for $\nu_{t_j,c_j}$ and by
continuity for $\nu_{t_j}$. Use a common smooth positive
reference density on the smooth orbifold and give the boundary
zero measure. For nonnegative densities, pointwise convergence
and convergence of their integrals imply $L^1$ convergence:
apply dominated convergence to the minimum with the limiting
density. Both measures therefore converge to $\nu_t$ in
total variation. This argument leaves no boundary mass
unaccounted for.

It follows that
\[
 \|\nu_{t_j,c_j}-\nu_{t_j}\|_{\mathrm{TV}}\longrightarrow0.
\]
Every sequence of old angle lists in a compact subset of the
positive-area domain has a convergent subsequence. Applying
the preceding argument to such a subsequence proves the
asserted compact uniformity.
\end{proof}


\subsection{Sharp boundary estimates on spheres and tori}\label{sec:sharprates}
We prove Theorem~\ref{thm:face}. For $g=0,1$ we first
determine the polynomial in the chamber $a>K-1$, where $a$ is
one distinguished angle. Every subset containing this mark has
sum in $(K-1,K)$ and every other subset has sum less than one.
The chamber is adjacent to $V=0$. Put $P_j(a)=\prod_{i=1}^j(a-i)$,
including $P_0=1$. The relatively prime factors $V^{K-1}$ and
$P_{K-1}(a)$ follow from Lemma~\ref{lem:commonturns} and the
specialization at the end of Section~\ref{sec:noncancel}.

For both calculations fix generic positive remaining angles of
total less than one. Increase $a$ from a point of total sum less
than one to the indicated chamber within $V>0$. Only subsets
containing $a$ cross walls. With distinct subset sums of the
remaining angles the crossings are simple. We add the jumps
\eqref{eq:cutwall}, continuing each polynomial to the final chamber
before differentiating. The initial polynomial and every outer
factor are even in each of their angles. Indeed, with small positive
flags the corresponding total is less than one, so only the
edgeless term of \eqref{eq:answer} occurs. Its continuation to
negative flags preserves this parity.

\smallskip\noindent\emph{Spheres.}
Write $d=n-3=K-1$. The degree bound $2d$ gives
$\V_{0,n}=C_dP_d(a)V^d$, with $C_0=1$. For $d\ge1$ differentiate
once in each of the first $d$ remaining angles and set
all $d+2$ remaining angles to zero. None of the differentiated marks can
occur at an outer vertex, by parity and independence of the
integration bound from the outer angles. All outer vertices are
rational leaves and need at least two marks each. Thus the only surviving cut has one leaf
carrying the two undifferentiated marks. Its center has complexity
$d$ and $a>d-1$ at the crossing. If $u$ is $d$ minus the sum
of the original central angles, the jump is
\[
 C_{d-1}P_{d-1}(a)\int_0^u s(u-s)^{d-1}\,\dif s
     =C_{d-1}P_{d-1}(a)\frac{u^{d+1}}{d(d+1)}.
\]
After differentiation and cancellation of $(-1)^d$ we obtain
$d!C_dP_d(a)=(d-1)!C_{d-1}P_{d-1}(a)(d-a)$. Hence
\[
 \V_{0,n}=\frac{(-1)^d}{d!}P_d(a)V^d\qquad(a>d).
\]
In particular $\V_{0,n}\sim(-1)^D V^D$ at $Ke_1$, in agreement
with \eqref{eq:flattrace}--\eqref{eq:zeroerase}.
For $t=(K-x,cx,0,\ldots,0)$, $0\le c<1$, the sinc product
is asymptotic to $(-1)^D x/K$. Therefore
\begin{equation}\label{eq:sphericalray}
 \lim_{x\downarrow0}\frac{\cR_{0,n}(t)}{V^{D-1}}=K(1-c).
\end{equation}
This proves sharpness for $n\ge4$ and gives different limits
at the same vertex for $n=4$. At $(1,1,0,0)$ the path
$(1-x,1-x,cx,cx)$ gives $\V_4=(1-c^2)x^2$ by
\eqref{eq:theta}, hence limit $1-c^2$ for the quotient.
For $n=3$ the reciprocal sinc product diverges at each vertex.

\smallskip\noindent\emph{Two marks in genus one.}
Write $t=(a,b)$. When $a=1+d\ge1$, Example~\ref{ex:torus} gives
\[
 \frac{\cR_{1,2}}{V}
 =\frac{(1+d)(1-d^2-b^2)}{48\,\sinc(d)\sinc(b)} .
\]
Setting $b=1-d$ gives the asserted trace for $0<d<1$.
Near $(1,1)$ set $x=1-a$, $y=1-b$ and put
$U=(1-x)(1-y)/(48\,\sinc(x)\sinc(y))$. Expansion of the same
polynomial formula gives
\begin{equation}\label{eq:twosectors}
 \frac{\cR_{1,2}}{V}=U
 \begin{cases}
  2-x-y+xy/(x+y),&x,y\ge0,\\
  2-y-x^2/y,&x<0,\ y>-x,\\
  2-x-y^2/x,&y<0,\ x>-y .
 \end{cases}
\end{equation}
The corrections to $2$ tend to zero with bounded derivatives on
their sectors. This gives $Q_2(1,1)=1/24$. The vertex calculation
below gives the value $1/12$ at both endpoints and proves local
Lipschitz continuity there. By Theorem~\ref{thm:turns} and
compactness this proves the claim for $Q_2$.

\smallskip\noindent\emph{The torus polynomial from four mixed derivatives.}
For $n=2$, \eqref{eq:lasttorus} is Example~\ref{ex:torus}.
Suppose $n\ge3$ and use $m,x,T$ from Theorem~\ref{thm:face}.
The two factors found above leave degree at most two by
Theorem~\ref{thm:graph}. Symmetry in $y=(y_1,\ldots,y_m)$ and
$\sum y_j=x-V$ give
\[
 \V_{1,n}=\frac{(-1)^m}{24m!}P_m(a)V^m H_n,\qquad
 H_n=A(x)+B(x)V+CV^2+GT ,
\]
where $\deg A\le2$, $\deg B\le1$, and $C,G$ here are scalars.
For the polynomial on this chamber put
\[
 \lambda=n(n+1)C,\qquad
 L_\beta=\frac{24(-1)^{m+|\beta|}}{P_m(a)}
             \left.\partial_y^\beta\V_{1,n}\right|_{y=0}.
\]
All entries of $\beta$ are one except as indicated. Differentiation
gives the middle column of the following table.
\begin{equation*}\tag{11.11a}\label{eq:fourderivatives}
\renewcommand{\arraystretch}{1.18}
\begin{array}{c|c|c}
 \text{exceptional entries}& L_\beta\text{ from }H_n
                             &L_\beta\text{ from the cuts}\\ \hline
 \text{none}& A+nxB+\lambda x^2/2&x-x^2/2\\
 2& nB+(\lambda+2G)x&-x\\
 3& \lambda+6G&-3\\
 2,2&\lambda+4G&-1
\end{array}
\end{equation*}
For instance, the coefficient of $G$ in the third row is
$2\binom32=6$.

To compute the last column let $J$ be the set of outer labels at
a crossing and $b=|J|$. By parity $\beta_i=2$ for every $i\in J$
in a surviving term. Moreover an outer vertex with
$\ell$ labels and $q$ flags has $q\le2$, since the total genus
is one. If rational, it has $\ell\ge1$ and degree at most
$2(\ell+q-3)<2\ell$. It cannot supply all $\ell$ squares.
Consequently only one elliptic outer vertex joined by one edge
can contribute, possibly with $b=0$. The center is rational and
the wall level is $h=m-b$.

For the edgeless outer term, differentiating twice in each of its
$b$ original angles and then setting them to zero gives, at flag $-s$,
\[
 E_b(s)=\frac{(-1)^b}{2}\int_{\Mb_{1,b+1}}
      (\kappa_1-s^2\psi_{b+1})\prod_{i=1}^b\psi_i
       =\frac{(-1)^b b!}{48}(b+1-s^2).
\]
Indeed, the dilaton equation gives $b!/24$ for the cotangent
integral. For $\kappa_1$ insert a new mark with $\psi_{\rm new}^2$.
The boundary corrections in the pullbacks of the old cotangent
classes vanish against this square on the three-pointed tail.
Removing the $b$ factors of degree one by dilaton, then using
the string equation, gives $(b+1)!/24$.

Write $48E_b(s)=c_b+f_b s^2$. Thus the pairs $(c_b,f_b)$ are
$(1,-1),(-2,1),(6,-2)$ for $b=0,1,2$. For $h\ge1$ we have
$a>h-1$ at the wall. With $u=h-a-\sum_{j\notin J} y_j$, the
sphere formula and \eqref{eq:cutwall} give the jump after the
outer derivatives as
\[
 \frac{(-1)^{h-1}P_{h-1}(a)}{48}
 \left(c_b\frac{u^{h+1}}{(h+1)!}
             +6f_b\frac{u^{h+3}}{(h+3)!}\right).
\]
This is the integral with weight $s\,\dif s$ of the two factors
on $0<s<u$, continued polynomially from $u>0$.

Put $k=|\beta|-m$, let $r$ count the entries two, and set
$d_j=j-x$, $p_b=1-k+b$. Taking the $m+k-2b$ central derivatives
and setting $y=0$ now yields
\[
 L_\beta=\sum_{b=0}^r\binom rb\,
 \frac{(-1)^k}{2\prod_{j=1}^{b+1}d_j}
 \left(c_b\frac{d_{b+1}^{p_b}}{p_b!}
         +6f_b\frac{d_{b+1}^{p_b+2}}{(p_b+2)!}\right),
\]
where terms with negative factorials are omitted. For $h\ge1$ we have
$P_m/P_{h-1}=\prod_{j=1}^{b+1}d_j$, $u=-d_{b+1}$ at $y=0$, and
each jump is taken towards larger sum. The signs from the sphere, the central
derivatives, the power of $u$ and the normalization combine to
$(-1)^{h-1+m+k-2b+p_b+k}=(-1)^k$.
The initial edgeless term vanishes by parity except in the last row for $n=3$. In this case
$b=2$ would give $h=0$. Its summand in the display is exactly
the initial contribution $24E_2(a)/P_2(a)=(3-a^2)/P_2(a)$.

For the four rows the sum reduces, respectively, to
\[
 \frac{1-d_1^2}{2},\quad
 \frac{3d_1^2-1+2-d_2^2}{2d_1},\quad
 -3,\quad -3+\frac{-2+3d_2^2+3-d_3^2}{d_1d_2}.
\]
This proves the last column of \eqref{eq:fourderivatives}.
Solving gives $G=-1$, $\lambda=3$, $B=-2x/n$ and $A=x$.
Thus \eqref{eq:lasttorus} holds, including zero angles by
continuity. Appendix~\ref{sec:fullturncheck} gives a second
derivation by specializing one angle to a full turn.

\smallskip\noindent\emph{Vertices and optimality.}
Near $ne_1$ we have $0\le V,y_j\le x$ and
$\sinc(a)=(-1)^mx\,\sinc(x)/(n-x)$. Consequently
\[
 Q_n=\frac{(n-x)P_m(n-x)}
 {24m!\,\sinc(x)\prod_j\sinc(y_j)}
 \left(1-\frac{T}{x}-\frac{2V}{n}
             +\frac{3V^2}{n(n+1)x}\right).
\]
The terms $T/x$ and $V^2/x$ are $O(x)$ with bounded first
derivatives on the cone for $x>0$. This gives the locally
Lipschitz extension and $Q_n=n/24+O(x)$. Along $y_1=cx$,
$y_j=0$ for $j>1$, $0<c<1$, the coefficient of $x$ in $Q_n$
has a nonzero quadratic term
$\frac n{24}(-1+3/[n(n+1)])c^2$. A relative differential at the
vertex would give an affine function of $c$.

Along $t(s)=(n-ns,s,\ldots,s)$ one has $V=s$. The bounded first
derivatives of $Q_n$ give
\[
 \cR_{1,n}(t(s))=\frac n{24}s^m+O(s^{m+1}),\qquad
 \frac{\dif}{\dif s}\cR_{1,n}(t(s))
       =\frac{nm}{24}s^{m-1}+O(s^m).
\]
Thus both exponents are optimal. We will use the additional
vanishing of the signed volume at the vertex. Its Taylor order
there is $m+1$, by \eqref{eq:lasttorus}.

\smallskip\noindent\emph{Uniform order on the face.}
At any $p$ with $V(p)=0$ write $S,b_*,d_i,D_S$ as in
Section~\ref{sec:zerolimit}. We prove by induction on $n$ that
every incident volume polynomial $P$ satisfies
\[
                  \operatorname{ord}_p P\ge m+b_* .
\]
For $n=1$ use $\V_{1,1}=(1-a^2)/48$. If some angle is
nonintegral, Lemma~\ref{lem:commonturns} already gives the
bound. At integral data with $b_*=1$ use the vertex calculation.
For the remaining case we need the following jump count, valid
also at nonintegral data.

Let a cut have $M$ outer vertices and $R$ edges. At $p$ all
vertices have zero area with the new flags set to zero. Indeed,
the outer areas are nonnegative and sum to zero. As in the proof
of Lemma~\ref{lem:commonturns}, approach $p$ along the open facet
and choose the outer polynomials using sufficiently small positive
flags at each step. The center is approached from $u>0$. These
polynomials are incident at the limiting vertex data. Substituting
the flags $\pm uz$ in them is linear in the increments at fixed
$z$ and cannot lower the Taylor order.

The vertex complexities $K_v>0$ sum to $n$, and the counts $b_v$
of positive integral angles sum to $b_*$. Every elliptic vertex has
$K_v<n$ marks, so its order is at least $K_v-1+b_v$ by induction.
For a rational vertex Lemma~\ref{lem:commonturns} gives the same
bound with a loss of at most one if all its angles are integral.
Let $L$ count these latter rational vertices. The factors
$y_e\,\dif y_e$ in \eqref{eq:cutwall} show that each summand has
order at least
\[
 2R+\sum_v(K_v-1+b_v)-L=m+b_*+2R-M-L.
\]
For a tree $R=M$ and $L\le M$, since exactly one vertex is
elliptic. Otherwise $R=M+1$, all vertices are rational and
$L\le M+1$, giving at least one extra order.

Now suppose all angles are integral and $b_*\ge2$. Crossing one
facet at a time in a small convex neighbourhood shows that all
terms through degree $m+b_*-1$ are common to the incident chambers.
Decrease one positive angle $i$ and increase the others by a
slightly smaller total amount. The initial chamber of
Lemma~\ref{lem:commonturns} has the factor
$V^m\prod_{j\in S\setminus\{i\}}d_j$. Choosing two different $i$
gives nonproportional products of degree $m+b_*-1$, so the common
truncation vanishes. This completes the induction. Applying
\eqref{eq:divideface} with exponent $m$ and using compactness gives
the uniform value and gradient bounds. Integration on segments
as in Section~\ref{sec:division} gives the Lipschitz extension
of $\cR_{1,n}$ by zero.

\smallskip\noindent\emph{Division outside the exceptional set.}
We prove at once the extension and derivative estimates of
Theorem~\ref{thm:gradtail} for $n\ge3$. This also treats the
positive part of the face in Theorem~\ref{thm:face}.
A jump of degree $m+b_*$ requires a tree in which all rational
vertices have integral angles. Such a tree has a rational leaf,
possibly the centre. Its old markings $I$ satisfy
$\sum_{i\in I}p_i=|I|-1>0$. Consequently for each $j\in I$
with $p_j>0$,
\[
 \#\{i\in I:p_i=0\}=1+\sum_{i\in I,\ p_i>0}(p_i-1)\ge p_j .
\]
A positive integer with at least that many zeros is at most $n-2$
since the total is $n$. Thus a change at this order requires
$p\in\mathcal E_n$.

Off $\mathcal E_n$ the degree-$m+b_*$ term is common and is a
multiple of $D_0=V^m D_S$. For a nonintegral positive entry
decrease that entry in the initial chamber construction of
Lemma~\ref{lem:commonturns}. At integral data with at least two
positive entries take the least common multiple of the factors
for two choices of the decreasing entry. At the vertices use
\eqref{eq:lasttorus} directly.

Fix $D_0$ now at \emph{any} point $p$ of the face and exclude
other positive integral coordinate hyperplanes. At each nearby
point $q$ of a closed chamber put $r=\operatorname{ord}_qD_0$.
For every incident polynomial $P$ we have
$\operatorname{ord}_qP\ge r$. Off $\mathcal E_n$ a scalar $c_q$
common to all chambers satisfies
$\operatorname{ord}_q(P-c_qD_0)\ge r+1$. For $V(q)>0$ both
facts follow from Lemma~\ref{lem:commonturns}, absorbing the
nonvanishing factors. It follows that
\[
 N_i=D_0\partial_i P-P\partial_iD_0,\quad
 \operatorname{ord}_qN_i\ge 2r-1,\qquad
 \operatorname{ord}_qN_i\ge 2r\ \ (q\notin\mathcal E_n).
\]
Subdivide into simplicial cones fixing the signs of the factors
of $D_0$ and the affine branch of $\delta_n$. The latter vanishes
at every point of $\mathcal E_n$ in the cone. Thus
$\delta_n N_i$ has order at least $2r$ at every $q$.
Lemma~\ref{lem:conediv} with denominator $D_0^2$ gives
$|\delta_n N_i|\le C D_0^2$. Multiplying the bounded quotient
$P/D_0$ by the smooth unit $D_S/\prod_i\sinc(t_i)$ gives
$|\nabla Q_n|\le C_n/\delta_n$ by compactness, using
Theorem~\ref{thm:turns} on the interior walls.

If $p\notin\mathcal E_n$, the same lemma applied to $P-c_pD_0$
with $|D_0|$ gives $|P/D_0-c_p|\le C\|t-p\|$.
The resulting extension is locally Lipschitz by integration on
segments in a small ball disjoint from $\mathcal E_n$, approximating
boundary segments from the interior.

\smallskip\noindent\emph{An exceptional boundary point in every dimension.}
For $n\ge3$ choose $p=p_n=(m,1,0,\ldots,0)$ and write $t=p+h$ with
\[
 h=(X,-W,z_1,\ldots,z_{n-2}),\qquad Z=\sum_j z_j,\qquad
 V=W-X-Z>0.
\]
Use the functions $F_V$ and $G$ from \eqref{eq:profilekernel}.
We claim that uniformly for $z_j\ge0$, $V>0$, as $h\to0$,
\begin{equation*}\tag{11.11b}\label{eq:alltorusprofile}
 24 Q_n(p+h)=1+\sum_{j=1}^{n-2}
       \frac{z_j+V/n-F_V(W-z_j)}{W}+O(\|h\|).
\end{equation*}
At $W=0$ each summand is interpreted as one.

We derive this formula in Section~\ref{sec:moving} as part of a
single calculation for all integral angles with enough zeros.
Indeed, take $d=(m)$ in Theorem~\ref{thm:moving}. The lower
vertex value $B=m/24$ proved above gives \eqref{eq:alltorusprofile}
by \eqref{eq:frozen}, and \eqref{eq:generalcluster} gives
\eqref{eq:toruscluster}. Taking $k=1$ in \eqref{eq:familyB}
gives the last assertion of Theorem~\ref{thm:face} for every
$0<\eta<1$. The argument in Section~\ref{sec:moving} uses only
the order bounds and regular traces already proved in this section
and does not use the three-marked analysis below.

\smallskip\noindent\emph{Three marks.}
With $n=3$ and $y=(b,c)$ we have $V=x-b-c$ and
\[
 12H_3=12x-5x^2+2x(b+c)-9(b+c)^2+24bc .
\]
Expanding \eqref{eq:lasttorus} gives \eqref{eq:toruschamber}.
In particular,
\begin{equation}\label{eq:torusaxis}
 \V_{1,3}(t,0,0)
       =\frac{(3-t)^3(t-1)(t-2)(5t-3)}{576}
       \qquad(2<t<3).
\end{equation}

At $(2,1,0)$ take $(a,b,c)=(2+\lambda s,1-s,\mu s)$ with
$\lambda,\mu>0$ and $\lambda+\mu<1$. Then $V=(1-\lambda-\mu)s$
and $R=(16-4\lambda+8\mu)s+O(s^2)$. Since
$\sinc(a)\sim\lambda s/2$ and $\sinc(b)\sim s$, we obtain
\begin{equation}\label{eq:torusrays}
 \lim_{s\downarrow0}\frac{\cR_{1,3}(2+\lambda s,1-s,\mu s)}{V^2}
                =\frac{16-4\lambda+8\mu}{288}.
\end{equation}
As $(\lambda,\mu)$ ranges over the open triangle, these limits
fill $(1/24,1/12)$. We next analyse the regularity of this
coefficient on the rest of the face and the remainder at the six
exceptional points.

\subsection{The boundary coefficient on the three-marked torus}\label{sec:torustrace}
Put $\mathcal F=\mathcal D\cap\{V=0\}$ and
$\sigma(t)=\sinc(a)\sinc(b)\sinc(c)$. We first compute the trace
on the open patches of $\mathcal F$. We then divide at intersections
of walls and treat the six points of $\mathcal E$ separately.
All boundary regularity statements are relative to $\mathcal D$.

\begin{proposition}[Trace polynomials]\label{prop:toruspatches}
In each chamber adjacent to $\mathcal F$ put
$T=(24\V_{1,3}/V^2)|_{\mathcal F}$, dividing its polynomial
before restriction. Up to permutation the open patches have
the following traces, with $(u,v,w)=(a-1,b-1,c)$ in type B.
\begin{equation}\label{eq:toruspatches}
\begin{aligned}
 T_A&=(a-1)(a-2)\big((3-a)(a-2)/2+bc\big)
               && (a>2),\\
 T_C&=-(a-1)(2-a)(1-b)(1-c)
               && (1<a<2,\ b,c<1),\\
 T_B&=uv(uv+uw+vw) && (a,b>1).
\end{aligned}
\end{equation}
In particular $Q=T/(24\sigma)$ is strictly positive there.
\end{proposition}

\begin{proof}
Divisibility follows from Lemma~\ref{lem:commonturns}. On
$\mathcal F$ a pair sum is integral exactly when the remaining
angle is integral. The three cases therefore give all nine
labelled patches. Formula~\eqref{eq:toruschamber} gives $T_A$.
We compare polynomial continuations by pairing the cuts on
complementary walls as in \eqref{eq:pairedcuts}.

At a generic point of $a=2$ put $d=2-a$, $e=1-b-c$, so $d+e=V$.
The cut joins a twice-marked elliptic vertex to a trivalent
rational vertex by one edge. The elliptic factor near $(2,0)$
is, by Example~\ref{ex:torus},
\[
 E(a,Y)=\frac{(1-a)(d-Y)\big(1-(a-1)^2-Y^2\big)}{48}.
\]
The singleton has crossed its wall in A and the pair has crossed
its wall in C. Thus the A volume minus the C volume is
$\int_{-e}^d Y E(a,Y)\,\dif Y$. Put $Y=d-Vs$.
The factor $d-Y$ and the differential supply $V^2$.
After multiplication by $24$ and restriction to the face this gives
\[
 T_A-T_C=\frac{(1-a)d}{4}\big(1-(a-1)^2-d^2\big)
         =-\tfrac12(a-1)^2(2-a)^2 .
\]
Using $b+c=3-a$ yields $T_C$.

For the passage from C to B at $b=1$ put $d=1-b$, $e=2-a-c$.
There are two rational vertices and two parallel edges.
The four-pointed factor on the pair side is $(1-a)(e+Y)$
by \eqref{eq:theta}, since $a>1$ and the two new flag arguments
sum to $-Y$. The weight $-1/2$ and the integral
$\int_0^1s(1-s)\,\dif s=1/6$ give the B volume minus the C volume as
\[
                  -\frac{1-a}{12}\int_{-e}^{d}Y^3(e+Y)\,\dif Y .
\]
Now $Y=d-Vs$ gives $e+Y=V(1-s)$, hence
$T_B-T_C=-(a-1)(b-1)^3$. Use $u+v+w=1$ to obtain $T_B$.
These identities hold on the whole plane of $\mathcal F$ by
polynomial continuation. In each open patch the sign of $T$
agrees with that of $\sigma$.
\end{proof}

\begin{lemma}[Ordinary boundary points]\label{lem:ordinarytrace}
The function $Q$ extends uniquely as a positive locally Lipschitz
function to $\mathcal D\setminus\mathcal E$. At the centre of
$\mathcal F$ its value is $1/24$. For $0<d<1$ put
$B(d)=(\pi d(1-d)/\sin(\pi d))^2$. Then
\begin{equation}\label{eq:torusedges}
 Q(2,d,1-d)=\frac{B(d)}{12},\qquad
 Q(1,1+d,1-d)=\frac{1+d}{24}B(d).
\end{equation}
Near the second edge the extension is locally $C^{1,1}$.
\end{lemma}

\begin{proof}
Theorem~\ref{thm:turns} treats $V>0$. On the face,
Theorem~\ref{thm:face} gives local Lipschitz continuity at
positive angles and at the three vertices. Points with one zero
and two positive nonintegral coordinates meet only one chamber,
since the sum of the two positive coordinates is three.
Thus \eqref{eq:toruspatches} gives an analytic positive extension
there. The only other boundary points with a zero belong to
$\mathcal E$.

The trace on the interior of each patch is $T/(24\sigma)$.
At $(1,1,1)$, use $T_C$ and cancel the three simple zeros of
sinc to get $1/24$. On the two edges, approaching from the A
and B patches respectively and cancelling the single zero
gives \eqref{eq:torusedges}. This proves positivity everywhere
on the stated domain.

We need one extra order near $p=(1,1+d,1-d)$, $0<d<1$.
There are just two complementary walls through $p$.
Each cut has two parallel edges as in the passage from C to B.
The four-pointed factor vanishes at $(1+d,1-d,0,0)$ by
\eqref{eq:theta}, so the jumps start in degree at least five.
Thus the incident polynomials agree through degree four.
Their common truncation is divisible by $V^2$ by adjacency
of one chamber, and by the increment in the integral coordinate
by vanishing along inward rays in its coordinate wall.
These are relatively prime factors. In the notation of
Lemma~\ref{lem:commonturns}, the truncation is therefore
$D=V^2D_S$ times an affine function.

At any nearby point $q$ of a closed chamber cone, let
$\ell=\operatorname{ord}_q D$. For an incident polynomial $P$,
\[
                 P=D L_q+O(|t-q|^{\ell+2})
\]
with $L_q$ affine and common to all incident chambers at $q$.
On the face this follows from the same truncation along the
edge and ordinary division off the edge. For $V>0$ it follows
from Lemma~\ref{lem:commonturns}, since all angles are positive.
In either case absorb nonzero factors by Taylor expansion.
For $N_i=D\partial_iP-P\partial_iD$ we have
\[
 \operatorname{ord}_q(N_i-D^2\partial_i L_q)\ge2\ell+1,\qquad
 \operatorname{ord}_q(D\partial_j N_i-2N_i\partial_jD)\ge3\ell .
\]
Apply Lemma~\ref{lem:conediv} on subdivided sign cones to
$N_i-D^2\partial_i L_p$, which has one extra order at $p$,
with denominator $D^2$, and to the second derivative numerator
with denominator $D^3$. This gives a common limiting gradient
and bounded Hessians. Removing the smooth unit $\sigma/D_S$
and integrating along segments proves the local $C^{1,1}$ assertion.
\end{proof}

\begin{corollary}[Differentiability on the face]\label{cor:faceregularity}
On $\mathcal F$ the trace is analytic away from the positive
integral turns. Up to permutation it fails to be differentiable
at $(2,d,1-d)$ for $0<d<1$, at $(1,1,1)$ and at $(3,0,0)$.
At $(1,1+d,1-d)$ it fails to be twice differentiable.
\end{corollary}
\begin{proof}
For $f(s)=Q(2+s,d,1-d-s)$ and $g(s)=Q(1+s,1+d,1-d-s)$,
the two trace differences in Proposition~\ref{prop:toruspatches}
and $\sinc'(2)=1/2$, $\sinc'(1)=-1$ give
\[
\begin{aligned}
 f'(0+)-f'(0-)&=-1/(24\sinc(d)\sinc(1-d)),\\
 g''(0+)-g''(0-)&=d/(12\sinc(1+d)\sinc(1-d)).
\end{aligned}
\]
By \eqref{eq:torusedges}, $24Q(1,1+s,1-s)=1-|s|+O(s^2)$.
Near $(3,0,0)$ on the face put $x=b+c$. Using $\sinc(3-x)=
x\sinc(x)/(3-x)$, the trace $T_A$ gives a smooth term plus
$(1/4+O(x))bc/x$. The directional derivative along $(1,1)$ in
the $(b,c)$ plane exceeds the sum of the axial derivatives by $1/8$.
\end{proof}

\smallskip\noindent\emph{The exceptional directions.}
Take $p=(2,1,0)$, $h=(X,Y,Z)=(a-2,b-1,c)$ and $\rho=\|h\|_1$.
Write
\[
 \tau=-Y-Z,\qquad W=-Y,\qquad v(h)=\tau-X=V(p+h).
\]
In the next formulas $V=v(h)$ and $W$ is a scalar.
For $h\ne0$ in the cone $Z,V\ge0$ define
\begin{equation}\label{eq:angularprofile}
 72Q_0(h)=6-
 \begin{cases}
 0,&\tau\le0,\\[2pt]
 \dfrac{\tau^2(2\tau-3X)}{W(\tau-X)^2},&\tau>0,\ X\le0,\\[6pt]
 \dfrac{2\tau+X}{W},&0<X\le\tau .
 \end{cases}
\end{equation}
Here $W=\tau+Z\ge\tau$ in the last two cases.

\begin{lemma}[Lipschitz remainder]\label{lem:torusremainder}
The difference $Q(p+h)-Q_0(h)$ extends by zero to a Lipschitz
function near $h=0$ on the closed cone. Moreover $Q_0$ is
Lipschitz on the section $\rho=1$.
\end{lemma}
\begin{proof}
We specialize \eqref{eq:alltorusprofile} and then strengthen its
uniform error estimate. Here $W-Z=\tau$ and $V-\tau=-X$.
The leading expression for $72Q$ is $6$ if $\tau\le0$.
For $0<\tau\le V$ the correction subtracted from $6$ is
\[
 \frac{3\tau-V+(V-\tau)^3/V^2}{W}
   =\frac{\tau^2(2\tau-3X)}{WV^2}.
\]
For $\tau>V$ it is $(2\tau+X)/W$. These are precisely the
three sectors of \eqref{eq:angularprofile}.

On each incident chamber put $P=1152\V_{1,3}(p+h)$.
By Section~\ref{sec:sharprates} this starts in degree at least
four. Since $P=(16\sigma V^2)(72Q)$ and $\sigma=-XY/2+O(\rho^3)$,
the quartic part is $-8XYV^2(72Q_0)$, or equivalently
\begin{equation}\label{eq:torusquartic}
       P_4=-48XYV^2-16X\tau_+^3+24X^2\tau_+^2-8X_+^4 .
\end{equation}
Put $\Delta(h)=XYv(h)^2$ and $M(h)=XY/(1152\sigma(p+h))$.
The latter extends to a smooth unit with $M(0)=-1/576$.
Off $\Delta=0$ we have $Q=M P/\Delta$ and
$Q_0=M(0)P_4/\Delta$, the last identity following from
$2\tau^3-3X\tau^2+X^3=(\tau-X)^2(2\tau+X)$.
Formula~\eqref{eq:angularprofile} is continuous across the
interfaces away from the origin. At $\tau=W=0$ with $h\ne0$ one has $X<0$,
and the middle correction tends to zero since $\tau/W\le1$
on its domain.

To control division uniformly, let
$K_1=\{e:\|e\|_1=1,\ Z(e)\ge0,\ v(e)\ge0\}$.
Each chamber polynomial has degree at most six by
Theorem~\ref{thm:graph}. Write $P=P_4+P_5+P_6$ in homogeneous
parts. Choose three distinct positive radii $r_i$ so small that
the ball about $p$ containing the three sections meets no other
exceptional point and no wall missing $p$. Along a ray shared
by two closed chambers the two volume polynomials agree on a
whole interval of radii. Their homogeneous terms therefore agree
separately on that ray. For $\Delta(e)\ne0$ put
$A_j(e)=P_j(e)/\Delta(e)$. Then
\begin{equation}\label{eq:torusradii}
 A_4(e)+r_i A_5(e)+r_i^2 A_6(e)
                  =Q(p+r_i e)/M(r_i e),\qquad i=1,2,3 .
\end{equation}
By Lemma~\ref{lem:ordinarytrace} and compactness the right sides
are Lipschitz on all of $K_1$. Inverting the fixed Vandermonde
matrix gives a single Lipschitz extension of each $A_j$ to $K_1$.
In particular $Q_0(e)=M(0)A_4(e)$ there by density.

For $h=\rho e$ with $0<\rho\le r_*$ sufficiently small, it follows
by continuity, including where $\Delta=0$, that
\[
\begin{aligned}
 Q(p+h)-Q_0(h)&=\rho B(\rho,e),\\
 B(\rho,e)&=A_4(e)\int_0^1\nabla M(s\rho e)\cdot e\,\dif s
       +M(\rho e)\big(A_5(e)+\rho A_6(e)\big).
\end{aligned}
\]
The function $B$ is jointly Lipschitz on $[0,r_*]\times K_1$.
Since $|\rho-\rho'|\le\|h-h'\|_1$ and
$\min(\rho,\rho')\|e-e'\|_1\le2\|h-h'\|_1$, the remainder is
Lipschitz through the origin. No lower bound on $V/\rho$ or
$|XY|/\rho^2$ was used.
\end{proof}

\begin{proof}[Proof of Theorem~\ref{thm:torustrace}]
Lemmas~\ref{lem:ordinarytrace} and~\ref{lem:torusremainder}
give the extension and the decomposition.
Theorem~\ref{thm:face} gives the full cluster interval.
More precisely, each value is attainable in the same chamber
$a>2$. For interior values use \eqref{eq:torusrays}.
For the endpoints take $W=s$, $\tau=rs$, $Z=(1-r)s$,
$X=\lambda\tau$ with $s\downarrow0$. Then $V=(1-\lambda)rs$
and $72Q_0=6-(2+\lambda)r$. Taking $r=\lambda=1-s$ gives
the lower endpoint and taking $r=s$, $\lambda=1/2$ gives the
upper one. Both paths stay in $a>2$ with $b,c>0$.
The mean representation in \eqref{eq:alltorusprofile} gives
$1/24\le Q_0\le1/12$. Thus the Lipschitz remainder bounds $Q$
above and away from zero near $\mathcal E$. Positivity and compactness give both bounds on the
complement of these neighbourhoods.

By homogeneity and the Lipschitz estimates in
Lemma~\ref{lem:torusremainder}, the gradient
is $O(1/\rho)$ in open chambers near $p=(2,1,0)$. On the whole sector
$0<X<\tau$, $Z>0$, Lemma~\ref{lem:torusremainder} gives
\begin{equation}\label{eq:torusderivative}
                   \partial_a Q=-\frac{1}{72W}+O(1).
\end{equation}
Indeed $W,\tau$ are fixed under this derivative, and the remainder
has bounded derivatives in the open chamber. Here $W\le\rho<2W$,
so the order is sharp.

Since $Q$ is locally Lipschitz in the interior, the chamber
derivatives represent its weak gradient. The upper bound confines
$\{|\nabla Q|>L\}$, up to a null set, to six balls of radius
$C/L$ for large $L$. Conversely, at each sufficiently small
$W>0$, the triangle $X,Z>0$, $X+Z<W$ has area $W^2/2$ and
$|\partial_a Q|\ge1/(144W)$ throughout. Integrating these
sections for $0<W<1/(144L)$ gives
\[
 c L^{-3}\le
 \big|\{t\in\mathcal D^\circ:|\nabla Q(t)|>L\}\big|
 \le C' L^{-3}
\]
for positive constants $c,C'$ and all large $L$. This proves
the weak $L^3$ bound and divergence of the cubic integral.
Integration of the distribution function and boundedness of $Q$
give the stated Sobolev range.
\end{proof}

\subsection{Optimal bounds on the three-marked torus}\label{sec:optimal}
Theorem~\ref{thm:torustrace} gives uniform bounds without computing
any global extrema. To determine the constants we remove the
trigonometric factors on each unit cube. The resulting rational
function admits two polynomial comparisons, the same on every
chamber. Appendix~\ref{sec:certify} gives the finite coefficient
calculation for these comparisons.

\smallskip\noindent\emph{The sine factors.}
Write $t_i=n_i+u_i$ with $n_i\in\ZZ_{\ge0}$ and $0\le u_i\le1$,
and put
\[
 v(u)=u(1-u),\qquad S(u)=\frac{\sin(\pi u)}{\pi v(u)}
 \quad(0<u<1),\qquad S(0)=S(1)=1 .
\]
The endpoint convention makes $\prod_i S(u_i)$ independent of
the choice of closed cube. We claim that
\begin{equation}\label{eq:sinbounds}
 1+\sum_i v(u_i)\ \le\ \prod_i S(u_i)\
 \le\ \frac{\prod_i(1+u_i)}{1+\frac12\sum_i u_i^2}.
\end{equation}
Both inequalities are strict if any $t_i$ is nonintegral.
Indeed, pairing $1+u/j$ with $1-u/(j+1)$ in Euler's sine
product gives
\[
 S(u)=\prod_{j\ge1}\left(1+\frac{v(u)}{j(j+1)}\right).
\]
For $u<1$ the product through $j=N$ is the truncated product
for $\sinc(u)$ times $(1-u/(N+1))/(1-u)$. The linear terms
sum to $v(u)$, and a quadratic term is positive for $0<u<1$.
For the other direction remove the first factor from the
usual product to obtain
\[
 \frac{1+u}{S(u)}
   =\prod_{j\ge2}(1-u^2/j^2)^{-1}
   \ge 1+u^2\sum_{j\ge2}j^{-2}\ge 1+\tfrac12 u^2.
\]
The last inequality is strict for $u>0$ by comparison with
$\sum_{j\ge2}1/(j(j+1))$. Multiplication gives
\eqref{eq:sinbounds}, including the endpoints by continuity.

\begin{lemma}[Rational bounds]\label{lem:rationalbounds}
Put $\mu=7/2592$, $s=\sum_i t_i$, $p_2=\sum_i t_i^2$ and
$R_*=Q\prod_i S(u_i)$. On the closure of each chamber outside
$\mathcal E$ one has
\begin{equation}\label{eq:rationalbounds}
 \mu(1+2s/3)\frac{\prod_i(1+u_i)}{1+\frac12\sum_i u_i^2}
 \ \le\ R_*\ \le\
 \frac{3+p_2}{96}\left(1+\sum_i v(u_i)\right).
\end{equation}
\end{lemma}

\begin{proof}
In the open chamber let $P$ be the polynomial for $\V_{1,3}$,
$m=\sum_i n_i$ and $J=\{i:n_i>0\}$. The identities
$\sinc(u)=(1-u)S(u)$ and
$(-1)^n\sinc(n+u)=v(u)S(u)/(n+u)$ for $n>0$ give
\begin{equation}\label{eq:rationalform}
 R_*=\frac{(-1)^m P(t)\prod_{i\in J}t_i}
              {V^2\prod_i(1-u_i)\prod_{i\in J}u_i}.
\end{equation}
All factors of the denominator are positive.
After clearing denominators the two differences in
\eqref{eq:rationalbounds} have nonnegative coefficients in
homogeneous barycentric coordinates, as proved in
Appendix~\ref{sec:certify}. This proves the inequalities
in the open chamber. Pass \eqref{eq:rationalbounds} to its closure
by Theorem~\ref{thm:torustrace}, using the coordinates of this cube
even when $u_i=1$. No division by a vanishing factor on a wall is needed.
\end{proof}

\begin{proof}[Proof of Corollary~\ref{cor:optimal}]
Combining \eqref{eq:sinbounds} and \eqref{eq:rationalbounds} gives
\eqref{eq:optimal}, strictly on both sides if any coordinate
is nonintegral. At the remaining points the following table
lists the first term of $\V_{1,3}$ and the limit of $Q$, up to
permutation. Subtract $r>0$ from each positive coordinate
and let $r\downarrow0$. At the origin use $(r,r,r)$.
\[
\renewcommand{\arraystretch}{1.18}
\begin{array}{c|cccccc}
t &(0,0,0)&(1,0,0)&(2,0,0)&(1,1,0)&(1,1,1)&(3,0,0)\\ \hline
\V_{1,3}\ \text{(leading)}
 &7/288&r/32&-7r/576&r^2/48&3r^5/8&r^3/24\\
Q(t)&7/2592&1/128&7/288&1/48&1/24&1/8
\end{array}
\]
The first two entries follow from the edgeless term of
Appendix~\ref{sec:alltorusgraphs}. At $(2,0,0)$ compute the
common first derivative from above using \eqref{eq:torusaxis}.
At $(1,1,0)$ only the edgeless term and the two-marked tail
with threshold $1-2r$ contribute. Substitution in
Appendix~\ref{sec:alltorusgraphs} gives $r^2/48+O(r^3)$.
The final two columns follow from Theorem~\ref{thm:torustrace}
and the leading terms of $V^2\prod_i\sinc(t_i)$. The table
proves the equality claims.

Near the origin the edgeless term gives
$\V_{1,3}=7/288+O(s^2)$ and $\prod_i\sinc(t_i)=1+O(s^2)$.
Thus $Q=\frac7{2592}(1+2s/3)+O(s^2)$, proving optimality of the lower
slope even along the positive diagonal. For the upper bound
take the path to $(2,1,0)$ from the proof of
Theorem~\ref{thm:torustrace} along which $Q\to1/12$.
Since $p_2\to5$, any upper bound $1/8-\beta(9-p_2)$ forces
\[
       \beta\le\frac{1/8-1/12}{9-5}=\frac1{96}.
\]
Finally $p_2\le s^2<9$ for $V>0$. The paths $(r,r,r)$ and
$(3-3r,r,r)$ tend to the two absolute extrema. Continuity and
connectedness give the asserted ranges.
\end{proof}

\subsection{Integral angles on the zero-area face of the torus}\label{sec:moving}
We first compute the homogeneous term that determines the directional
limits. We then vary its coefficients to obtain a Lipschitz remainder
even near intersections of the exceptional loci.

\begin{proof}[Proof of Theorems~\ref{thm:eligible} and~\ref{thm:moving}]
Use the notation of Theorem~\ref{thm:eligible}. Both lists defining
$C(t)$ and $B_S(t)$ have area parameter $V$. We have $N\ge2$, and
at $(d,0^{\ell-b+1})$ every positive integer exceeds the number of
zeros. Thus the lower trace $B$ exists and is nonnegative, and the
$B_S$ extend locally Lipschitz continuously by
Section~\ref{sec:sharprates}, including the two-mark case.

\smallskip\noindent\emph{The contributing cuts.}
Let $D'$ be the product of the increments at the $k$ integral
entries of $d$. Write $\sigma_*$ for the value at $d$ of
$\sinc(a)\prod_j\sinc(x_j)/D'$ after cancellation. The signed volume
has order at least $n+k$ by Section~\ref{sec:sharprates}. A jump
at that order requires a tree with one elliptic vertex $E$ and
integral data on every rational vertex. Let $I$ index the old
marks on the rational vertices. At each vertex the old angles
sum to its positive complexity. Summing over the rational vertices,
whose total graph degree is twice their number minus $\deg E$, gives
\[
 \#\{i\in I:q_i=0\}=\deg E+\sum_{i\in I,\,q_i>0}(q_i-1).
\]
An entry of $d$ on the rational side would have to be an integer
greater than $\ell$. Since $\deg E\ge1$, the right side would then
exceed the total number of zeros. Thus $b$ is the only possible
positive mark on a rational vertex. As each vertex needs a positive
mark, there is precisely one rational leaf,
carrying $b$ and the $b$ zeros of some $S$. The elliptic vertex
has $N$ marks including its flag. For each $S$ the graph has
weight one.

\smallskip\noindent\emph{The two orientations.}
Put $v=W-Z_S$, $u=V-v$. With flag $y$ on $E$ and $-y$ on
the leaf, the leading vertex terms are
\[
 \sigma_*D'B(u-y)^{N-1},\qquad (-1)^{b-1}(v+y)^{b-1}.
\]
The first follows from the common leading term at the lower trace
and the second from the sphere polynomial of
Section~\ref{sec:sharprates} at its vertex. The terms are polynomial
identities, so they also apply with the flags reversed.

Start in a chamber adjacent to $V=0$ with $W>V+\sum_j z_j$.
To find one, first choose generic nearby face data with
$W>\sum_j z_j$, adjusting $a$, and then move slightly inwards.
Initially $u<0<v$ for every $S$. Crossing to $u>0$ subtracts
the cut with elliptic center, and crossing to $v<0$ adds the
cut with rational center. By \eqref{eq:cutwall}, their sum is
$(-1)^{b-1}\sigma_*D'B$ times the following expression
\[
\begin{aligned}
 &-\mathbf1_{u>0}\int_0^u y(u-y)^{N-1}(v+y)^{b-1}\,\dif y\\
 &\quad+\mathbf1_{v<0}\int_0^v y(u+y)^{N-1}(v-y)^{b-1}\,\dif y\\
 &=-\int_0^V (u-r)_+ r^{N-1}(V-r)^{b-1}\,\dif r
  =-\beta V^{n-1}F_S,\qquad F_S=\EE(Z_S+VY-W)_+ .
\end{aligned}
\]
Indeed, for $v<0$ the second integral cancels the portion $V<r<u$
of the first in the elliptic area variable $r$. The substitution
$r=V(1-y)$ gives the expectation. A generic segment from the
initial chamber adds these changes one facet at a time.

\smallskip\noindent\emph{Determining the linear form.}
The initial degree-$(n+k)$ term is divisible by $V^{n-1}$ by
Lemma~\ref{lem:commonturns}. It is also divisible by $D'$.
On each hyperplane where one of its factors vanishes, all the
changes just computed vanish and the full signed term vanishes
by Theorem~\ref{thm:turns}. This tests the initial polynomial
on a relatively open set of that hyperplane. The factors are
relatively prime, so the initial term has the form
$(-1)^{b-1}\sigma_*D' V^{n-1}L(t-q)/b$ with $L$ linear.
The full term vanishes also at $W=0$, where
$F_S=Z_S+bV/n$. Hence for a scalar $A$,
\[
 L(t-q)=A W+b\beta B\sum_{|S|=b}(Z_S+bV/n).
\]
The leading denominator is $(-1)^{b-1}\sigma_*D'WV^{n-1}/b$.
Since $WG_S=Z_S+bV/n-F_S$ and $b\beta=\binom{n-1}{b}^{-1}$,
division gives the angular expression $A+b\beta B\sum_S G_S$.

This division gives a uniform error even on approaches tangent
to the walls. On each piece multiply the difference of $Q_n$
and the angular expression by $D=D'WV^{n-1}$. The numerator
is analytic across the closure locally, since $V^{n-1}F_S$ is
piecewise polynomial by the integral formula. Both expressions
are bounded, so at every point $p$ of the closed piece testing on
an open cone gives numerator order at least $\operatorname{ord}_p D$.
At $q$ the preceding computation gives one extra order. Applying
Lemma~\ref{lem:conediv} on simplicial sign cones, and using
continuity at $V>0$, gives
\[
 Q_n(t)=A+b\beta B\sum_S G_S+O_q(\|t-q\|).
\]
All $G_S$ equal one on $W=0$, so this gives a trace $C(q)$ there
and $A=C(q)-\binom{\ell}{b}b\beta B$. The bounds $0\le G_S\le1$
give the asserted interval as an upper bound on the cluster set.
For $0\le\theta\le1$ take $W=r$, $V=r^2$ and
$z_j=\theta r/b+r^2$ for every $j$, holding $x$ fixed and
adjusting $a$. As $r\downarrow0$ all $G_S$ tend to $\theta$,
which realizes the whole interval.

\smallskip\noindent\emph{Lipschitz control on the slice and in the simplex.}
We use the following consequence of Lemma~\ref{lem:conediv} in
either affine space. Work locally on a convex polyhedron with a
finite polyhedral subdivision, relative to its affine hull.
Suppose $f$ is continuous and on each full-dimensional cell is
$P/D$, where $P$ is analytic across its closure locally and $D$
is a product of affine forms nonzero in the relative interior.
If $f(t)-f(p)=O_p(\|t-p\|)$ at every point $p$, then $f$ is
locally Lipschitz. Indeed, at each point of a closed cell of
full dimension put $r=\operatorname{ord}_p D$. Testing on an
open cone of directions into this cell gives
\[
 \operatorname{ord}_p(P-f(p)D)\ge r+1,\qquad
 \operatorname{ord}_p(D\partial_iP-P\partial_iD)\ge2r .
\]
Apply the lemma with denominator $D^2$ as in
Section~\ref{sec:division} and integrate along generic segments.

Near $q$, membership in $\mathcal E_n$ requires $V=W=0$
and at least $b$ vanishing entries of $z$. At each such $p$
regroup the now positive entries with $(a,x)$. The hypotheses
still hold since any nearby integral entry of this enlarged
list exceeds the remaining number of zeros. The preceding
calculation at $p$ gives a trace with pointwise linear error
on the slice $W=0$. Away from $\mathcal E_n$ this follows from
Section~\ref{sec:sharprates}. These estimates hold on the closed
slice by approximation from $V>0$. To represent the trace on each
piece of the slice use the adjoining chamber with $b-W>b$,
cancel the factor $W$ by Section~\ref{sec:noncancel}, then
restrict. The remaining denominator is a product of affine
forms up to a smooth analytic unit. The preceding argument gives
a Lipschitz trace. Composing with the projection
$(a,b-W)\mapsto(a-W,b)$ gives the claimed extension of $C$.

At a point $p\in\mathcal E_n$ as above, any $S$ containing a
now positive entry has $G_S=1$ nearby. For every remaining $S$,
$B_S(p)$ is the same lower trace for the regrouped data. The
angular expression at $p$ therefore gives $R_q(t)=O_p(\|t-p\|)$
by the Lipschitz bounds on $C$ and $B_S$. Set $R_q(p)=0$.
Elsewhere each $G_S$ extends locally Lipschitz continuously,
by the expectation formula for $W\ne0$ and local constancy for
$W=0$, $Z_S>0$. When $V>0$ and $W=Z_S=0$ use
\[
 1-G_S=\EE(W-Z_S-VY)_+/W\qquad(W>0).
\]
The right side is $O(W^b)$ locally and has bounded first
derivatives, since the active interval has probability $O(W^b)$.
Thus $R_q$ has a continuous extension with pointwise linear error
everywhere, again by approximation from $V>0$. Refine by the
pieces of all the projected quotients and of $V^{n-1}F_S$.
The same argument with affine denominators now gives the Lipschitz
bound for $R_q$. On $W=0$ it vanishes. The projection defining $C$
moves $t$ by $\sqrt2|W|$ at fixed $V$, proving the claimed estimate
on a smaller neighbourhood.

Finally take $b=1$. Then $N=m$, $\beta=1/m$ and
$F_{\{j\}}=F_V(W-z_j)$ by integration, hence
$G_{\{j\}}=G(V,W,z_j)$. By \eqref{eq:fullinsert} all the
coefficients $C(t)$ and $B_{\{j\}}(t)$ equal $Q_m(\widehat t)$.
This proves \eqref{eq:moving} and \eqref{eq:generalcluster}, with
\begin{equation}\label{eq:frozen}
             Q_n(t)=\frac{B}{m}H(t)+O_q(\|t-q\|).
\end{equation}
\end{proof}

\smallskip\noindent\emph{Why the coefficient must vary.}
For $d=(m-s,y_1,\ldots,y_k)$ as in \eqref{eq:familyB},
substitute $a=m-s$ and $V=0$ into the lower quotient in
\eqref{eq:lasttorus} after cancelling the area power.
Using $\sinc(m-s)=(-1)^{m-1}s\sinc(s)/(m-s)$ gives
\eqref{eq:familyB}. In particular $B>0$ since $T<s$.
We claim $B/m<1/24$. By \eqref{eq:sinbounds} or its product
proof, $\sinc(u)>1-u$ for $0<u<1$. Also
\[
 \frac{1-T/s}{\prod_i(1-y_i)}\le(1-s/k)^{1-k}.
\]
Indeed at fixed sum $s$, hold all but two entries fixed and let
$r,p$ be the sum and product of the pair. Writing $T'$ for the
other squares summed, the ratio is a positive constant times
$(s-T'-r^2+2p)/(1-r+p)$. Its derivative in $p$ has the sign of
$(1-r)^2+1-s+T'>0$. On the compact simplex a maximum therefore
occurs at equal entries. The assertion for $k=1$ is immediate.
Now $\prod_{j=2}^m(1-s/j)\le(1-s/k)^{k-1}$ proves the claim.

In \eqref{eq:alltorusprofile} subtract the leading term from
$Q_n$, retaining the constant coefficient $1/24$ at $p_n$.
Near $q=(m-s,1,y_1,\ldots,y_k,0^\ell)$, the $k$ positive small
entries contribute one each to the angular sum. By
\eqref{eq:frozen} this difference has a cluster interval of width
$\ell(1/24-B/m)>0$ at $q$. Taking $k=1$ and $s\downarrow0$
proves failure of continuous extension in every relative
neighbourhood of $p_n$ for $n\ge4$.

\subsection{The distribution of the gradient}\label{sec:gradtail}
\begin{proof}[Proof of Theorem~\ref{thm:gradtail}]
The local extension and the derivative estimate were proved in
Section~\ref{sec:sharprates}. For a fixed branch in the minimum
defining $\delta_n$, the region where that branch is less than
$\rho$ has volume $O_n(\rho^{b+2})$. Indeed, $V,t_i$ and the $b$
entries indexed by $J$ are independent affine coordinates since
at least one further entry remains. Consequently the dimension
of the exceptional set is at most $n-3$. For $n\ge4$ take
$k=n-3$ in \eqref{eq:familyB}. The resulting $q$ vary in an open
subset of an $(n-3)$-plane and have nondegenerate cluster intervals.
For $n=3$ use \eqref{eq:toruscluster}. This proves equality of
dimensions.

Up to a null set the superlevel set in \eqref{eq:gradtail}
lies in the union of the tubes where one branch is less than
$C_n/L$. The branches $b\ge2$ cost $O_n(L^{-4})$ in volume.
Two distinct tubes with $b=1$ also have overlap $O_n(L^{-4})$.
Incompatible prescriptions are disjoint for large $L$.
Otherwise at least three entries are prescribed within $O_n(1/L)$,
in addition to $V$. If all entries are prescribed their sum is
too small. In every other case at least four constraints are
independent.

For one ordered pair write $t=(a,x,1-W,z)$ and put
\[
 a=m-\sum_i x_i+W-V-z,\qquad
 (V,W,z)=e/L,\quad e=(v,w,u),\quad v,u>0 .
\]
The Jacobian has absolute value $L^{-3}$. In the limit the
tangential domain and the lower coefficient are
\[
 X=\{x\in\mathbb R^{n-3}_{>0}:\textstyle\sum_i x_i<m\},\qquad
 B(x)=Q_m(m-\textstyle\sum_i x_i,x,0).
\]
Use this trace for almost every $x$, omitting the null set
where a positive entry is integral. For $n=3$ take $X$ to be
one point of mass one and $B=2/24$.

Define $J(e)$ by the partial derivatives of $G$ at $(v,w,u)$,
with arguments ordered as $(V,W,z)$.
\begin{equation}\label{eq:angularnorm}
 J(e)^2=(n-2)G_V^2+(G_V+G_W)^2+(G_V-G_z)^2 .
\end{equation}
This is the squared norm in the original $t$ coordinates by the
chain rule. Fix a generic $x$ and let $q=(m-\sum_i x_i,x,1,0)$.
Here $\ell=1$, so $H=m-1+G$. By Theorem~\ref{thm:moving},
\[
 \nabla_t Q_n(t)=\frac{Q_m(\widehat t)}{m}\nabla_tG(V,W,z)+O_q(1).
\]
Indeed $H$ is bounded and both the projected coefficient and the
remainder are locally Lipschitz. The functions are differentiable
in the interior by Theorem~\ref{thm:turns} and the formula for $G$.
Since $\widehat t=(m-\sum_i x_i-V-z,x,z)$, homogeneity gives
\[
             L^{-1}|\nabla_t Q_n(t)|\longrightarrow (B(x)/m)J(e).
\]

The scaled tube lies in $v+|w|+u<C_n$ and $x$ lies in a fixed box.
For fixed generic $x$ and fixed $e$, only this branch vanishes at
$q$, so $L\delta_n(t)=v+|w|+u$ for all sufficiently large $L$.
Thus the limiting superlevel set is contained in the same scaled
tube up to its boundary. The threshold has measure zero since
$J$ is homogeneous of degree $-1$ and each ray meets a positive
level at most once. Extend the scaled indicator by zero outside
its domain. For almost every $x$ outside $X$ it is eventually
zero. Dominated convergence and symmetry among
the $n(n-1)$ ordered pairs give the limit
\[
 K_n=n(n-1)\int_X\!\int_{\{v,u>0\}}
       \mathbf{1}_{\{B(x)J(e)>m\}}\,\dif e\,\dif x .
\]
The tube bound gives finiteness. Positivity follows from \eqref{eq:familyB}
on an open set with $\ell=1$ (or $B=2/24$ for $n=3$), and
$G=(u+v/n)/w$ on $w>u+v$. Finally $Q_n$ is bounded and locally
Lipschitz on $\Omega_n$, so its classical gradient represents
the weak gradient there. Integration of the distribution function
proves the assertions about $L^{3,\infty}$ and $W^{1,p}$.
\end{proof}

\subsection{Erasing a cusp on the torus}\label{sec:erase}
\begin{proof}[Proof of Theorem~\ref{thm:erase}]
The signed trace $T_n$ is continuous on the closed face. Indeed,
$Q_n$ is bounded and extends continuously off $\mathcal E_n$ by
Theorems~\ref{thm:face} and~\ref{thm:gradtail}, and
$\prod_i\sinc(t_i)$ vanishes on $\mathcal E_n$. For $n=2$ use
Theorem~\ref{thm:face} alone. Write $W_r$ for the factorially
normalized spherical trace in \eqref{eq:flattrace}. We use its
erasure rule \eqref{eq:zeroerase}, which follows directly from the
rooted tree formula on the sphere.

\smallskip\noindent\emph{The change of a trace polynomial.}
Consider first a torus with $r$ positive marks. At a general wall
$t(I)=h$ of its zero-area face, set $u=h-t(I)$. Take the polynomial
on the $u<0$ side minus the one on the $u>0$ side. In
\eqref{eq:pairedcuts} the two vertices have complexities $h,r-h$.
Write $A,B$ for their normalized traces, using $F$ on a torus and
$W$ on a sphere. Substitute $Y=-v+Vw$, where $v=V-u$. The vertex
area factors are $V(1-w)$ and $Vw$. Their exponents are $h-1$
and $r-h-1$, respectively, and
\[
 \frac{(r-1)!\,\mathrm B(h,r-h)}{(h-1)!(r-h-1)!}=1 .
\]
Thus for $F_r$ a single edge gives $u A(t_I,u)B(t_{I^c},-u)$.
Two edges require two rational vertices and give
\[
 -\frac{u^3}{2}\int_0^1 z(1-z)
 A(t_I,uz,u(1-z))B(t_{I^c},-uz,-u(1-z))\,\dif z .
\]
These exhaust the possibilities in genus one. Every flag evaluation
uses the polynomial determined by small positive flags at that vertex.

\smallskip\noindent\emph{The two placements of a cusp.}
Prove \eqref{eq:torerase} by induction on $n$, first with $x_i>0$.
In the chamber $x_1>n-1$ the formula follows from
\eqref{eq:lasttorus} and $P_{n-1}(x_1)=(x_1-1)P_{n-2}(x_1-1)$.
All changes on either side lie on walls of the arrangement of
integral subsums of $x$. Consider a general point of $x(I)=h$
where the only proper nonempty integral sums are those on $I$
and its complement in the list $x$. Replace the cusp by an angle
$\epsilon>0$ and reduce $x_j$ by $\epsilon$ for a fixed $j$.
Along a short transverse segment we meet just two walls, with
normal parameters
\[
 u+\epsilon\mathbf1_{j\in I},\qquad
 u+\epsilon\mathbf1_{j\in I}-\epsilon,\qquad u=h-x(I).
\]
They are crossed in the same direction. Adding their polynomial
changes and specializing at $\epsilon=0$ gives the change on the
cusp face by continuity. The two terms put the cusp on opposite
sides of the cut.

At the vertex carrying the cusp apply \eqref{eq:zeroerase} if
rational and induction if elliptic, leaving aside a three-pointed
sphere. An elliptic vertex here has a cusp, a positive old label
and a flag, hence at least three and fewer than $n$ markings.
In particular no elliptic induction is needed for $n=3$.
First apply erasure on the relative open set of small positive
flags on that vertex face. A proper nonempty subset of its old
positive labels has nonintegral sum at the wall. Sums of the
small flags and the extra label alone, or their complements,
cannot meet an internal wall. Thus the vertex trace specializes
from one chamber, and the resulting polynomial identity continues
to the reversed flags. No small flag can be selected for erasure.

For clarity, put $p=|I|$ and let $\eta$ be one if the cusp lies
on this side, zero otherwise. Its possible complexities are
$p+\eta-1,p+\eta,p+\eta+1$ for a rational vertex with one flag,
a rational vertex with two flags and an elliptic vertex with one
flag, respectively. A selected $x_i>1$ lies on a side of integral
complexity at least two. Erasing the cusp and reducing $x_i$ by
one preserves stability, and
\[
 h'=h-\mathbf1_{i\in I},\qquad h'-(x-e_i)(I)=u .
\]
Hence the flag integral and the symmetry factor are unchanged.
Conversely every such cut for $x-e_i$ lifts uniquely by placing
the cusp on the side containing $i$. This accounts for the
changes of all terms already present in \eqref{eq:torerase}.

The excluded three-pointed sphere carries the cusp, a single
positive label $i$ and one flag. Orient the wall by $u=1-x_i$.
Since $W_3=1$, its contribution is
$u F_{n-1}(x_{\widehat i},-u)$, precisely the term that enters
the sum as $x_i$ increases past one. For instance, at
$x=(1-u,2+u)$ the change computed from \eqref{eq:toruspatches} is
\[
 \frac{u^2(1+u)^2}{12}-\frac{u^2(1-u^2)}{24}
 =\frac{u^2(1+u)^2}{24}+\frac{u^3(1+u)}{12}.
\]
The terms on the right are the three-pointed sphere contribution
and the double-edge contribution, respectively. Chamber adjacency
now gives \eqref{eq:torerase} for positive $x$. Continuity gives
the boundary since the entering coefficient vanishes at $x_i=1$.

\smallskip\noindent\emph{Iteration and the simplex formula.}
For a positive list $x$ of length $k\ge2$ and $\ell=n-k$,
group the ordered erasures by their multiplicities $r_i$. This gives
\[
 F_n(x,0^\ell)=(-1)^\ell\ell!
 \sum_{\substack{|r|=\ell\\0\le r_i<x_i}}
 \left(\prod_i\binom{x_i-1}{r_i}\right)F_k(x-r).
\]
For nonintegral entries divide by the sinc factors, using
$\sinc(x_i-r_i)/\sinc(x_i)=(-1)^{r_i}x_i/(x_i-r_i)$, to obtain
\eqref{eq:erasedQ}. If every integral entry exceeds $\ell$, the
index set is locally constant, the final lists are positive, and
both sides extend by continuity.

For \eqref{eq:uppertrace} first let $\ell=0$. The ceilings
are $(2,1,\ldots,1)$ up to permutation. For $k=2$ use
\eqref{eq:lasttorus}. For $k\ge3$ the positive deficits $u_i-x_i$
sum to one, so no proper nonempty subsum is integral. The trace
on this open simplex is a single polynomial of degree at most
$k+1$, by Theorem~\ref{thm:graph} and Lemma~\ref{lem:commonturns}.
The lower factor $x_1-1$ comes from Section~\ref{sec:noncancel}.
Each upper facet supplies $x_i-u_i$ by boundedness of $Q_k$.
These $k+1$ distinct factors on the face determine the polynomial
up to a constant. Let a coordinate of ceiling one increase to one
at a general point of its facet. By Theorem~\ref{thm:fullinsert}
and continuity on the positive face the limiting quotient is
$Q_{k-1}$ on the remaining list. Since $(x_i-1)/\sinc(x_i)\to-1$,
the constant is $(-1)^{k-1}/24$ by induction.

For $\ell>0$ each erasure preserves the fractional parts. The
final ceiling two can occur at any $j$ with $u_j\ge2$, in which
case $r_i=u_i-1-\mathbf1_{i=j}$. Every order of these shifts
is admissible and produces the same product of linear factors
after multiplication by the final trace. The number of orders
summed over $j$ is $\ell!\sum_j(u_j-1)/\prod_i(u_i-1)!$.
Since $\sum_j(u_j-1)=\ell+1$, restoring the factorials gives
\eqref{eq:uppertrace}.
\end{proof}

\begin{corollary}[Endpoints from traces without cusps]
Under the hypotheses\label{cor:allendpoints} of Theorem~\ref{thm:eligible} let $k$ be the
length of $d$, so $n=k+1+\ell$. The cluster interval at
$(d,b,0^\ell)$ is $[L,L+D]$, where
\[
 \begin{aligned}
 L&=\binom{n-1}{\ell}^{-1}\sum_{j=0}^{b-1}\binom bj
 \sum_{\substack{|r|=\ell-j\\0\le r_i<d_i}}
 \left(\prod_i\binom{d_i}{r_i}\right)Q_{k+1}(d-r,b-j),\\
 D&=\frac{\binom{\ell}b}{\binom{n-1}b}B,\qquad
 B=Q_N(d,0^{N-k}),\qquad N=n-b .
 \end{aligned}
\]
If all $d_i$ are nonintegral and $\sum_i\lceil d_i\rceil=N+1$,
then $B>0$ and
\[
 L=\frac{k\binom{\ell+1}{b-1}}{\binom{n-1}b}B .
\]
\end{corollary}
\begin{proof}
Take $t=(d+(\epsilon-V)e_1,b-\epsilon,0^\ell)$ with
$0<V<\epsilon$ small. In Theorem~\ref{thm:eligible} all profiles
equal $bV/(n\epsilon)$. Taking $V\downarrow0$ first and then
$\epsilon\downarrow0$ gives the lower endpoint. In the first
limit use \eqref{eq:erasedQ} at the regular face point.
The coordinate $b-\epsilon$ can lose at most $b-1$ units.
The remaining index conditions are locally fixed since every
integral entry of $d$ exceeds $\ell$. All final lists stay
positive, giving $L$ by passage to the limit. This also covers $k=1$,
where the final quotient is $Q_2$.

For the opposite limit first approach the regular face point $(d-\epsilon e_1,b+\epsilon,0^\ell)$.
The profiles tend to one. The terms with $j<b$ again tend to $L$ as $\epsilon\downarrow0$. Put $p=\ell-b$.
Apply \eqref{eq:erasedQ} to
$Q_N(d-\epsilon e_1,\epsilon,0^p)$. The entry $\epsilon<1$
cannot be shifted. Thus the additional terms with $j=b$ sum to
\[
 \binom{b+\epsilon}{b}\,
 \frac{\binom{N-1}{p}}{\binom{n-1}{\ell}}\,
 Q_N(d-\epsilon e_1,\epsilon,0^p).
\]
As $\epsilon\downarrow0$ the last quotient tends to $B$, since
every integral entry of $d$ exceeds $\ell\ge p+1$. The binomial
ratio equals $\binom{\ell}b/\binom{n-1}b$, recovering the width.
For $k\ge2$ apply \eqref{eq:erasedQ} once more to $B$ to express
both endpoints by traces without cusps. For $k=1$ use $B=N/24$.

Under the ceiling condition each $P_{\lceil d_i\rceil}(d_i)$ is
negative. Thus \eqref{eq:uppertrace} has the same sign as the
sinc product, giving $B>0$. Apply that formula to $d$ and to
$(d+\epsilon e_1,b-\epsilon)$, whose
ceilings are $(\lceil d_i\rceil)_i$ followed by $b$. Using
$P_b(b-\epsilon)/\sinc(b-\epsilon)\to(-1)^b b!$ gives
\[
 \frac LB=\frac{kb(\ell+1)!(N-1)!}{(N-k+1)!(n-1)!}
         =\frac{k\binom{\ell+1}{b-1}}{\binom{n-1}b}.
 \qedhere
\]
\end{proof}

For integers $N\ge3$, $b\ge2$ and $0<s<1$, put $n=N+b$ and
$d=(N-s,s)$. With $B=Q_N(N-s,s,0^{N-2})>0$, the interval at
$(N-s,b,s,0^{n-3})$ is
\[
 \left[\frac{2b}{n-1}B,\,
 \left(1+\frac{b(b-1)}{(n-1)(n-2)}\right)B\right].
\]
For $N=3$, $b=2$, $s=1/2$, formula~\eqref{eq:familyB} yields
$[5\pi^2/1024,35\pi^2/6144]$, independently checked in
Appendix~\ref{sec:checksD}. With six marks,
$d=(8/3,2/3,2/3)$ and $b=2$ give $[9B/10,B]$.

\subsection{Two integral angles and the role of the cusps}\label{sec:twoangles}

\begin{proof}[Proof of Theorem~\ref{thm:twoangles}]
We first compute the changes of the leading term. The trace
\eqref{eq:uppertrace} will then determine its constant part.

\smallskip\noindent\emph{The leading term.}
Write $h=t-q$ and let $P$ be the homogeneous term of degree $m+1$
of $\V_{1,m}$ on each cone at $q$. All lower terms vanish by
Section~\ref{sec:sharprates}. Put
\[
 D=\frac{(-1)^m}{ab}\,W_1W_2V^{m-1}.
\]
For generic directions with $V>0$ we have
$Q_m=P/D+O(\|h\|)$ uniformly. Indeed the exact denominator is
$D$ times an analytic unit of value one at $q$. In a ball meeting
only walls through $q$, the quotient $\V_{1,m}/D$ along each such
ray is a polynomial in the radius of degree at most $m-1$.
Theorem~\ref{thm:face} bounds its values at $m$ fixed small positive
radii, so interpolation bounds all coefficients independently of
the ray, even as its direction approaches $D=0$.

By the order count in Section~\ref{sec:sharprates}, a cut affecting
$P$ must be a tree with one elliptic vertex. Since each vertex has
zero area at $q$ and positive complexity, each carries a positive
old mark. Thus there is a single edge. The rational leaf carrying
label $i$ of angle $p=q_i$ needs exactly $p$ zero labels, forming
a set $S$. The elliptic vertex has $d=m-p$ marks including the flag.
Each choice has weight one, with distinct labels even for $a=b$.

Set $v=W_i-Z_S$ and $u=V-v$. For flag $y$ on the elliptic vertex
and $-y$ on the leaf, the leading signed factors are
\[
 \frac{(-1)^{d+1}W_{3-i}}{24}(u-y)^{d-1},
 \qquad (-1)^{p-1}(v+y)^{p-1}
\]
by \eqref{eq:lasttorus} and the sphere formula of
Section~\ref{sec:sharprates}. As in Section~\ref{sec:moving}, we
continue the polynomials from small positive flags when reversing
the signs. Up to a polynomial, the two orientations contribute
$(-1)^mW_{3-i}/24$ times
\[
 -\int_0^V (u-r)_+r^{d-1}(V-r)^{p-1}\,\dif r
 =-\mathrm B(p,d)V^{m-1}F_{i,S},\qquad
 F_{i,S}=\EE(Z_S+VY_i-W_i)_+ .
\]
Indeed the elliptic center gives the negative integral up to $u$
for $u>0$. When $v<0$ the opposite orientation cancels the part
$V<r<u$. This computes jumps separately for each leaf, so the two
labels need no common initial chamber.

Since $W_iG_{i,S}=Z_S+pV/m-F_{i,S}$, these are exactly the jumps
of $D\gamma G_{i,S}$, where
\[
 \gamma=\frac{ab}{24}\mathrm B(p,d)=\frac{a!b!}{24(m-1)!},
 \qquad \gamma\binom{m-2}{p}=\frac{d(d-1)}{24(m-1)} .
\]
Hence $P-D\Psi$ is a single homogeneous polynomial by adjacency.
It is bounded by a constant times $|D|$ on the whole cone, by the
uniform estimate and $0\le G_{i,S}\le1$. Testing transversely on
a relatively open patch of $V=0$ where $W_1W_2\ne0$ gives the
factor $V^{m-1}$. Testing on each $W_i=0$ with $V>0$ gives the two
other factors. These exhaust the degree. Thus
$Q_m=C+\Psi+O(\|h\|)$ for a constant $C$, also on positive-area
walls by continuity.

At $(a+s,b-s,0^{m-2})$, $0<s<1$, formula \eqref{eq:uppertrace}
gives the regular face value
\[
 Q_m=\frac{(-1)^{m-1}P_{a+1}(a+s)P_b(b-s)}
 {24a!(b-1)!\,\sinc(a+s)\sinc(b-s)}
 \longrightarrow \frac b{24}\quad(s\downarrow0).
\]
Taking $V\downarrow0$ first at fixed $s$ gives
$(\overline G_1,\overline G_2)=(1,0)$ in the limit. Consequently
$C=ab/[24(m-1)]$, proving \eqref{eq:twoexp}. Interchanging the
labels gives $a/24$ on the other side of the line. In particular
the difference of the two normalized limits is $(b-a)/24$.

\smallskip\noindent\emph{Coupling and attainment.}
Choose the first $a$ and the last $b$ labels of a uniform permutation
of the $m-2$ zero labels. Both subsets are uniform. They cover the
labels and share two. Independently take $Y_1$ with the beta law of
parameters $(a,b)$ and set $Y_2=1-Y_1$. The numerators sum to at least
$Z+V=W_1+W_2$, so one truncated ratio equals one. In fact, setting
$E=\overline G_1+\overline G_2-1$, we have
\[
 \frac{2Z/(m-2)+bV/m}{M}\le E\le\frac HM .
\]
For $M>H$ the other denominator is negative, so that
$E=p(Z/(m-2)+V/m)/M$ for the label of denominator $M$.
For $M=H$ the upper bound is immediate. With $W_1,W_2$ fixed,
$E$ is concave in $(z,V)$ on the simplex of mass $H$, so it
suffices to verify the lower bound at the vertices. With all mass on
one zero label the two subsets both contain it with probability
$2/(m-2)$. At $V=H$ put $\theta=W_1/H$ and realize $Y_1$ as the
$a$th order statistic of $m-1$ independent uniform samples on $(0,1)$.
Conditional on $k$ samples below $\theta$, the smaller truncated
ratio has mean $a/(k+1)$ for $k\ge a$ and $b/(m-k)$ otherwise,
by rescaling on the two subintervals. Both are at least $b/m$.
The same bound follows directly for $\theta=0,1$.

The excess over the lower endpoint satisfies
\[
 24(m-1)(Q_m-b/24)
 =b(b-1)E+[a(a-1)-b(b-1)]\overline G_2+O(\|h\|).
\]
This gives the lower bound and the criterion for $a=b$.
For $a>b$, convergence to the lower endpoint forces
$\overline G_2\to0$, hence $W_2>0$ eventually. By concavity on
$[0,H]$ of $x\mapsto\min(1,x/W_2)$ and the mean of the numerator,
$\overline G_2\ge(b/m)\min(1,H/W_2)$. Conversely $W_2/H\to+\infty$
gives $\overline G_1=1$ eventually and $\overline G_2\to0$.
Equivalently, for $a>b$ the unit secant $(t-q)/\|t-q\|$ must
converge to $(e_1-e_2)/\sqrt2$. For $a=b$ its distance to the
pair of opposite directions must tend to zero. Indeed
$\sum_jz_j\le H$, $W_1+W_2=H$ and $V>0$, so the stated ratios
diverge precisely in these cases. The upper bound follows by
setting both averages equal to one.

\smallskip\noindent\emph{The upper endpoint.}
For each $i$ we have the quantitative bounds
\[
 \binom{m-2}{p_i}^{-1}\rho_i^{p_i+1}
 \ \le\ 1-\overline G_i\ \le\
 \left(1+\frac{m-1}{p_i}\right)\rho_i .
\]
For $W_i\le0$ both $1-\overline G_i$ and $\rho_i$ vanish.
Otherwise put $W=W_i$, $p=p_i$, $\Delta=(W-s_p(z))_+$.
The largest subset loss is $D_*=\EE(\Delta-VY_i)_+/W$, attained
at a subset of sum $s_p(z)$. The average loss lies between
$D_*/\binom{m-2}p$ and $D_*$. On $Y_i\le\rho_i$ the integrand
after division by $W$ is at least $\rho_i$. Realize $Y_i$ as
the $p$th order statistic of $m-1$ independent uniform samples
on $(0,1)$. The first $p$ samples are all at most $\rho_i$
with probability $\rho_i^p$,
which gives the lower bound. For the upper bound, $WD_*\le\Delta$
and
\[
 VD_*\le V\PP(Y_i\le\Delta/V)\le (m-1)\Delta/p
\]
by counting the expected number of samples below $\Delta/V$.
Adding the inequalities gives the upper bound. Now
$U-Q_m(t)=\sum_i c_i(1-\overline G_i)+O_q(\|t-q\|)$ by
\eqref{eq:twoexp}. Both weights are positive, proving the criterion.
On a fixed ray both $\rho_i$ are constant, so the upper endpoint
is attained precisely when $W_i\le s_{p_i}(z)$ for each $i$.

On a fixed ray entering $V>0$ the ratio $M/H$ stays bounded.
Take $V=z_j=r$, $W_2=\lambda r$, $W_1=(m-1-\lambda)r$ for
fixed $\lambda\ge b$. Then $\overline G_1=1$ and
$\overline G_2=\EE\min(1,(b+Y_2)/\lambda)$ runs continuously from
one towards zero as $\lambda$ increases. Thus the rays give every
value except $b/24$. Taking $V=z_j=r^2$, $W_1=-r$ and
$W_2=r+(m-1)r^2$ attains this last value as $r\downarrow0$.

\smallskip\noindent\emph{Local coefficients.}
Put $E_{i,S}=\{V=W_i=Z_S=0\}$. Their union agrees locally with
$\mathcal E_m$. The functions
\[
 B_{i,S}=Q_d(d-H,z_{S^c},Z_S),\qquad d=m-q_i ,
\]
have Lipschitz extensions by Theorem~\ref{thm:face}, since their
arguments have area parameter $V$ and are close to the vertex
$de_1$. We claim that
\[
 Q_m-\sum_{i=1}^2\binom{m-1}{q_i}^{-1}
                     \sum_{|S|=q_i} B_{i,S}G_{i,S}
\]
extends locally Lipschitz continuously with value $C$ at $q$.
Indeed $B_{i,S}(q)=d/24$, so \eqref{eq:twoexp} gives a linear
error there. At any other nearby point of $\mathcal E_m$, only one
index $i$ can qualify, since $V=W_1=W_2=0$ forces $z=0$. Regroup
the positive entries of $z$ with the other positive mark. For $S$
consisting of remaining zeros, the projected coefficients are exactly
those of Theorem~\ref{thm:eligible}, projecting along the other mark.
All other profiles are locally Lipschitz by Section~\ref{sec:moving}.
This gives a locally Lipschitz extension away from $q$, using also
Theorem~\ref{thm:gradtail}. The linear bound at $q$ persists by
continuity. On a finite polyhedral subdivision a common denominator
up to analytic units is $HW_1W_2V^{m-1}$, by \eqref{eq:lasttorus}
for $B_{i,S}$ and the paired integral for $W_iV^{m-1}G_{i,S}$.
The division argument of Section~\ref{sec:moving} proves the claim.

\smallskip\noindent\emph{A common multiplier.}
The quotient $T/H$ in Theorem~\ref{thm:twoangles} tends to zero
at $H=0$. Its derivatives are bounded for $H>0$ since
$0\le T\le Z^2\le H^2$, so $A_*$ is Lipschitz. On $E_{i,S}$,
\eqref{eq:lasttorus} gives $B_{i,S}=d\Phi R_d(H)/24=dA_*/24$,
as $W_1$ is zero for $i=1$ and equals $H$ for $i=2$.

In fact any Lipschitz multiplier $A$ agreeing with $A_*$ on the union
of the $E_{i,S}$ works. Put $L=B_{i,S}-dA/24$ and
$\delta=V+|W_i|+Z_S$. Setting $W_i$ and $z_S$ to zero and changing
$W_{3-i}$ to $Z-Z_S$ moves the point by $O(\delta)$ to $E_{i,S}$.
Hence $L=O(\delta)$. Where $0\le Z_S<W_i$ and $V>0$, the beta
density is bounded, so differentiating the expectation gives
\[
 |\nabla G_{i,S}|\le C'\min(1,W_i/V)/W_i=O(1/\delta).
\]
Indeed the derivative is supported on $Z_S+VY_i<W_i$ and bounded
there by a constant times $1/W_i$. Elsewhere the profile is constant
on the open pieces. Thus $LG_{i,S}$ has bounded gradient almost
everywhere and is locally Lipschitz for $V>0$. Integrating along
generic segments and passing to the closure gives a Lipschitz
extension, zero on $E_{i,S}$. Summing proves the assertion for
$Q_m-A\Psi$, since $d\binom{m-2}{p}/\binom{m-1}{p}=d(d-1)/(m-1)$.

Conversely, if $A$ is continuous and $Q_m-A\Psi$ extends continuously,
then $(A-A_*)\Psi$ does too. At $q$ the ray limits of $\Psi$ vary.
At any other point of the union, keep $z$ fixed and take $W_i=0$
or $W_i=\sqrt V$ for the qualifying index, adjusting $W_{3-i}$.
All its subsets of zero mass give different limits on the two paths,
one and zero respectively. All other terms have the same limits.
Hence $A=A_*$ on the union.

For $a=2$ the union consists of $q$, so take $A=1$. For $a=3$
at most one $z_j$ is positive on this union. Replacing $\Phi$ by
$(1-H)/\sinc(H)^2$ gives an analytic multiplier. For $a\ge3$ set
$V=W_2=0$, $W_1=H$, $z=Hw$ with $w$ nonnegative of sum one
and supported in the complement of a fixed $b$-subset. Then
\[
 A_*=1-H\left(\sum_{\nu=1}^a\frac1\nu+\sum_j w_j^2\right)+O(H^2).
\]
This excludes a constant. More precisely at $(a-s,b,s,0^{m-3})$
for small $s>0$, the cluster width of $Q_m-\Psi$ is
\[
 \frac{\binom{m-3}{b}}{\binom{m-1}{b}}
 \left(\frac a{24}-Q_a(a-s,s,0^{a-2})\right)>0 ,
\]
by Theorem~\ref{thm:eligible} and the preceding expansion.
For $a\ge4$ the complement has at least two labels. Evaluating
the directional derivative at their coordinate vectors and their
midpoint contradicts affinity in $w$, excluding even relative
differentiability at $q$.
\end{proof}

For $(a,b)=(2,2),(3,2),(3,3)$ the intervals are $[1/12,1/9]$,
$[1/12,7/48]$ and $[1/8,7/40]$, respectively. The first illustrates
the restriction on \eqref{eq:erasedQ}. Substituting $(2,2,0,0)$
would leave only the shift $(1,1)$, giving $4Q_2(1,1)/3=1/18$,
outside the cluster interval. If $b=1$, the same interval formula
follows from \eqref{eq:toruscluster} for $m\ge3$ and
Theorem~\ref{thm:face} for $m=2$.

\subsection{Conditional limits at a fixed area fraction}\label{sec:raymax}
\begin{proof}[Proof of Theorem~\ref{thm:raymax}]
We first maximize the profile for $0<\tau\le1$. We then construct
paths realizing the interval and compute the critical expansion.
Write $S_i$ for a uniform $p_i$-subset of the $n_0=m-2$ small
labels and $\zeta_S=\sum_{j\in S}\zeta_j$. By \eqref{eq:twoexp},
\begin{equation*}\tag{11.24a}\label{eq:profileloss}
 \begin{aligned}
 U-\mathcal L_\tau(w,\zeta)
    &=\sum_i c_i\,\EE_{S_i} L_i(w_i,\zeta_{S_i}),\\
 L_i(w,s)&=\begin{cases}
  \phi_i(w-s)/w &w>0,\\
  0&w\le0 ,
 \end{cases}
 \qquad\phi_i(y)=\EE(y-\tau Y_i)_+ .
 \end{aligned}
\end{equation*}
The subset sums have mean $u_i$. The profile is continuous
for $\tau>0$ even at $w_i=0$ since
$L_i(w,s)\le\PP(Y_i<w/\tau)$ for $s\ge0$ and $w>0$.

\smallskip\noindent\emph{Threshold and equality.}
Since $\phi_i(y)>0$ exactly for $y>0$, \eqref{eq:profileloss}
gives zero deficit precisely for
\[
                 1-s_b(\zeta)\le w_1\le s_a(\zeta).
\]
Since $s_{p_i}(\zeta)\le u_i$, this requires $\delta\le0$.
Conversely, equal small coordinates realize both means, giving
attainment throughout this range. At $\delta=0$ the inequalities
force $w_i=s_{p_i}(\zeta)=u_i=p_i/m$. Each family of subset sums
is then constant. For $m>4$ we have $b<m-2$, so exchanging a
single label in a $b$-subset shows that all $\zeta_j$ are equal.
For $m=4$ each subset contains both small labels.

Suppose henceforth that $\delta>0$. Convexity of $L_i(w,s)$ in
$s$ and Jensen's inequality reduce the minimization to the equal
vector $\zeta_j=(1-\tau)/(m-2)$. As a function of $w$,
$L_i(w,u_i)$ vanishes up to $u_i$ and is strictly increasing
thereafter. Indeed for $X_i=u_i+\tau Y_i$ its derivative is
\[
 D_i(w)=w^{-2}\EE\bigl[X_i\mathbf1_{X_i<w}\bigr]\qquad(w>0).
\]
If one $w_i$ lies below $u_i$, raising it to $u_i$ at the expense
of the other strictly decreases the sum. This gives
\eqref{eq:raymin} with $x_i=w_i-u_i$. The minimum exists by
compactness and is positive. The right derivative at $u_i$ is
zero, also when $u_i=0$ since $\PP(Y_i<w)=O(w^{p_i})$.
As $D_i(u_i+\delta)>0$, neither endpoint minimizes.

At any minimum $0<x_i<\delta\le\tau$. With $h_i$ the density of
$Y_i$, we have
\[
 \partial_s^2 L_i(w_i,u_i)=\frac{h_i(x_i/\tau)}{w_i\tau}>0 .
\]
The supporting line at the mean can therefore meet the graph
only there. Equality in Jensen's inequality again forces constant
subset sums, giving the same conclusion as at the threshold.

\smallskip\noindent\emph{Uniqueness up to and including $\tau=1$.}
For $2/m<\tau\le1$ let $g_i$ denote the density of $X_i$,
extended by zero off its support. Then
\[
 D_i(w)=\int_0^1 v g_i(vw)\,\dif v .
\]
On the interior of the support the logarithmic slope
\[
 y(\log g_i)'(y)=(p_i-1)\frac{y}{y-u_i}
              -(d_i-1)\frac{y}{u_i+\tau-y}
\]
is strictly decreasing since $d_i\ge2$. For $u_i<w<u_i+\tau$
and $u_i/w<v<1$, the ratio $g_i(vw)/g_i(w)$ therefore has
positive derivative in $w$. Integrating against $v\,\dif v$ gives
$(D_i/g_i)'>0$, with zero boundary term at $v=u_i/w$.
Put $h=\tau-\delta\ge0$. Along $x_2=\delta-x_1$ the
complementary beta parameters give
\[
 \frac{g_1(w_1)}{g_2(w_2)}
 =\left(\frac{x_1}{x_1+h}\right)^{a-1}
  \left(\frac{x_2+h}{x_2}\right)^{b-1}.
\]
This is nondecreasing in $x_1$, including when $h=0$.
Combining the three ratios shows that
\[
                      \mathcal D=\frac{c_1D_1(w_1)}{c_2D_2(w_2)}
\]
has positive derivative and increases from zero to infinity.
The derivative in \eqref{eq:raymin} is $c_2D_2(w_2)(\mathcal D-1)$.
Thus the only stationary point is a nondegenerate minimum.

At $\tau=1$ and $0<w<1$,
\[
 w^2D_i(w)=\int_0^w y h_i(y)\,\dif y
   =\frac{p_i}{m}\PP({\rm Bin}(m,w)\ge p_i+1).
\]
The identity follows by differentiation and the common value
zero at the origin. Substitute this identity at $w_1,w_2$
into $c_1D_1(w_1)=c_2D_2(w_2)$ and multiply by
$w_1^2/w_2^m$. With $z=w_1/w_2$
this gives \eqref{eq:odds}. The positive root is simple by the
preceding derivative test.
Integration of the polynomial densities shows that the losses
are rational in the split and $\tau$ near each interior optimum.
This proves algebraicity of the value at one. The implicit
function theorem gives real analyticity for $2/m<\tau\le1$,
including continuation through one since $0<x_i<\tau$ there.

\smallskip\noindent\emph{Location and variation.}
Symmetry gives the midpoint if $a=b$. For $a>b$ test the
proportional split $w_i=p_i/m$, which has $x_i=p_i\delta/m$.
Then $\tau g_i(vw_i)=h_i(p_i s)$ with
$s=(v-1+\delta)/(m\tau)$. For $s\le0$ both densities vanish.
For $0<s<1/m$,
\[
 \frac{\dif}{\dif s}\log\frac{h_1(as)}{h_2(bs)}
 =\frac{(a-b)(1-(m-1)s)}{s(1-as)(1-bs)}>0 .
\]
The density ratio equals one at $s=1/m$, whereas
$s<\delta/(m\tau)\le1/m$ for $v<1$. Thus $D_1(a/m)<D_2(b/m)$.
Since $c_1<c_2$, the derivative of the total loss at this split
is negative, giving $w_1>a/m$.

At the minimum the terms involving $w_i'(\tau)$ cancel by
stationarity. Differentiating the losses at fixed $w_i$ gives,
with $r_i=x_i/\tau$,
\[
 -U_{a,b}'(\tau)=\sum_i\frac{c_i}{w_i}\PP(Y_i<r_i)
 \left(\frac{p_i}{m-2}-\EE[Y_i\mid Y_i<r_i]\right)>0 .
\]
Indeed the conditional mean is at most $\EE Y_i=p_i/m$.

\smallskip\noindent\emph{Conditional intervals and path degrees.}
The maximum is continuous on $[0,1]$. At $2/m$ this follows
already by testing the critical split with equal small coordinates.
The uniform error in \eqref{eq:twoexp} gives the upper bound in
\eqref{eq:condclust} even for unbounded splits. The lower bound
and exclusion of $b/24$ for bounded splits follow from
Theorem~\ref{thm:twoangles}.

For $h\downarrow0$ take $\tau=h,\tau_0,1-h$ according as
$\tau_0=0$, $0<\tau_0<1$ or $\tau_0=1$. Use
$\zeta_j=(1-\tau)/n_0$. To realize $\ell>b/24$ take $H=h$
and a fixed split. If $\tau_0>0$, the limiting profile as a
function of the split is continuous. Move $w_1$ from an optimum
towards $-\infty$. The profile tends to $U-c_2=b/24$.
For $\tau_0=0$ choose
\[
 w_2=\frac{c_2 b}{n_0(\ell-b/24)}\ge b/n_0 .
\]
Then $w_1<a/n_0$ and the limit is $b/24+c_2 b/(n_0w_2)=\ell$.
For $\ell=b/24$ take $H=h^2$, $W_2=h$, $W_1=h^2-h$.
The lower endpoint criterion applies. All these paths lie in
$\Omega_m$ for small $h>0$ and have the asserted degrees.

Conversely, on a polynomial path through $q$ both $W_i$ vanish
at zero. For $\ell=b/24$ the split must diverge, so $H$ must
vanish to order at least two. Otherwise its order is at least
one. At $\tau_0=0$ or $1$, respectively, $V$ or $H-V$ is a
positive polynomial along the path and is $o(H)$. Its order
adds at least one to the degree bound.

\smallskip\noindent\emph{The critical exponent.}
Write $\Delta_{a,b}=U-U_{a,b}(\tau)$ and recall that
$u_i=p_i(1-\delta)/m$ and $\tau=(2+(m-2)\delta)/m$.
For $0<x\le\delta<1$, substitute $Y_i=xv/\tau$ in the integral
for $f_i$ and extend to $x=0$ by continuity. With $(p,d)=(p_i,d_i)$
this gives
\[
 f_i(x,\delta)=x^{p+1}k_i(x,\delta),\qquad
 k_i(x,\delta)=\frac{c_i\int_0^1 (1-v)v^{p-1}
                    (1-xv/\tau)^{d-1}\,\dif v}
                  {(u_i+x)\tau^p\mathrm B(p,d)} .
\]
The factor $k_i$ is analytic near $(0,0)$ with
$k_i(0,0)=\kappa_{p,d}$. Thus for $0<x\le\delta$ and $j=0,1,2$,
uniformly as $\delta\downarrow0$,
\[
 \partial_x^j f_i(x,\delta)=
 \frac{(p+1)!}{(p+1-j)!}\,\kappa_{p,d}x^{p+1-j}(1+O_m(\delta)).
\]
In particular the objective is strictly convex near the threshold.
If $a=b$, substitution of
$x_i=\delta/2$ gives an analytic right branch of the deficit
with leading term $2^{-a}\kappa_{a,a}\delta^{a+1}$.

For $a>b$ a second scale enters the stationarity equation. Put
$\nu=(a-b)/b$ and write
\[
 \partial_x f_i(x,\delta)=x^{p_i}J_i(x,\delta),\qquad
 J_i=(p_i+1)k_i+x\partial_x k_i .
\]
Substitute $x_2=\delta\eta T$, $x_1=\delta(1-\eta T)$ with
$\eta=\delta^\nu$. Cancelling $\delta^a$ using
$\eta^b=\delta^{a-b}$ gives
\[
 T^bJ_2(\delta\eta T,\delta)=
 (1-\eta T)^aJ_1(\delta(1-\eta T),\delta).
\]
Now regard $\delta,\eta$ as independent. At $(0,0)$ the positive
root $T=\lambda$ is simple. The analytic implicit function theorem
gives $T=T(\delta,\eta)$. For small $\delta>0$ its restriction
to $\eta=\delta^\nu$ gives an interior split, hence the unique
minimizer. In particular $x_2\sim\lambda\delta^{a/b}$. We obtain
\[
 \begin{aligned}
 \Delta_{a,b}&=\delta^{a+1} A(\delta,\delta^\nu),\\
 A(\delta,\eta)&=(1-\eta T)^{a+1}k_1(\delta(1-\eta T),\delta)
        +\eta T^{b+1}k_2(\delta\eta T,\delta).
 \end{aligned}
\]
Here $A$ is analytic and $A(0,0)=\kappa_{a,b}$, proving
\eqref{eq:raysonset}. In both cases the right branch has a
convergent series in $\delta^{1/b}$ starting at $\delta^{a+1}$
with nonzero coefficient. Thus the first $a$ derivatives match
the constant branch. The derivative of order $a+1$ on the right
is bounded with a nonzero limit, which gives exactly the claimed
regularity since $\delta$ is affine in $\tau$.
\end{proof}

\begin{corollary}[First correction from optimizing the split]\label{cor:raygain}
For $a>b$ and $\nu=(a-b)/b$, as $\delta\downarrow0$,
\[
 f_1(\delta,\delta)-\bigl(U-U_{a,b}(\tau)\bigr)
 =\frac{b(a+1)}{b+1}\kappa_{a,b}\lambda\,
    \delta^{a+a/b}\bigl(1+O_m(\delta+\delta^\nu)\bigr).
\]
If $b\nmid a$, the first nonintegral power in the deficit is
$\delta^{a+a/b}$. If $b\mid a$, the right branch is analytic
at the threshold.
\end{corollary}
\begin{proof}
Allocating all of $\delta$ to the first label gives
$f_1(\delta,\delta)=\delta^{a+1}A(\delta,0)$. From the preceding
formula,
\[
 \partial_\eta A(0,0)=
 -(a+1)\kappa_{a,b}\lambda+\kappa_{b,a}\lambda^{b+1}
 =-\frac{b(a+1)}{b+1}\kappa_{a,b}\lambda .
\]
Taylor expansion in $\eta$ gives the result, since the one-label
allocation is analytic in $\delta$.
\end{proof}

For example, $(a,b)=(3,2)$ gives
$\kappa_{3,2}=625/1152$, $\kappa_{2,3}=125/64$ and
$\lambda=\sqrt{10/27}$. Thus the deficit starts with
\[
 U-U_{3,2}(\tau)
   =\frac{625}{1152}\delta^4
       \left(1-\frac83\sqrt{\frac{10}{27}}\,\delta^{1/2}
                     +O(\delta)\right).
\]
At the other end, $\tau=1$, equation~\eqref{eq:odds} reduces
for this pair to $z^3-15z^2-10z-2=0$. Substitution of the two
rational endpoints gives
$0.939930048446<w_1^*(1)<0.939930048447$.

\smallskip\noindent\emph{Equal angles and four marks.}
For $a=b=p$ and $1/p<\tau\le1$, evaluation at the midpoint gives
\[
 U-U_{p,p}(\tau)=
 \frac{p(p-1)}{6(2p-1)}\,\EE(x-\tau Y)_+,\qquad
 x=\frac12-\frac{p(1-\tau)}{2p-2},\qquad
 Y\sim{\rm Beta}(p,p).
\]
At $\tau=1$, integrating the derivative of $[y(1-y)]^p$ from
zero to $1/2$ gives $U-U_{p,p}(1)=c_1\binom{2p}p/4^p$.
For $p=2$ the density is $6y(1-y)$, so for $0<x<\tau$ the
expectation is $x^3/\tau^2-x^4/(2\tau^3)$. Using $x=\tau-1/2$
and the constant branch we get
\[
 U_{2,2}(\tau)=\frac19-
 \frac{(2\tau-1)_+^3(2\tau+1)}{288\,\tau^3}
 \qquad (0<\tau\le1).
\]
Thus $U_{2,2}(1)=29/288$. The coefficient of
$(2\tau-1)^3$ in the deficit from the right at $1/2$ is
$1/18=\kappa_{2,2}/4$, in agreement with \eqref{eq:raysonset}.

\subsection{Stability of optimal rays}\label{sec:raystable}
We first locate the full maximizing set for all fractions.
We then estimate the loss below the threshold by a truncated
beta moment and above it by subtracting the tangent terms
at the optimal split.

\smallskip\noindent\emph{Distance to the maximizing set.}
Use $R,E_i,\alpha_i$ from Theorem~\ref{thm:raystable}.
Put $E=E_1+E_2$, $D_i=u_i-s_{p_i}(\zeta)\ge0$,
$D'=D_1+D_2$ and $l=(-\delta)_+$. Then
\[
 \sum_i(s_{p_i}(\zeta)+\alpha_i)=1+l-D',
 \qquad (D'-l)_+\le E.
\]
The maximizing set is exactly $E=0$. For $\delta\le0$ this
is the equality condition in \eqref{eq:profileloss}. For
$\delta>0$ the two inequalities $E_i=0$ force $D'=0$ and
$w=w^*$. All the subset sums in each group then equal their
means. These are precisely the optimizers in
Section~\ref{sec:raymax}.

Let $\xi_j=\zeta_j-(1-\tau)/n_0$. If $n_0>b$ put
$C=(n_0-1)/\min(b,n_0-b)$, and otherwise take $C=0$. We claim
\[
 \frac E{\sqrt{a+1}+\sqrt{b+1}}
       \le R\le\sqrt{2(1+C^2)}\,E .
\]
Each subset constraint has Lipschitz constant $\sqrt{p_i+1}$,
which gives the lower bound. For $n_0>b$ we have
$\|\xi\|_2\le\sqrt2 C D_2$. Indeed if $q>0$ entries of
$\xi$ are negative with total magnitude $P$, the $b$ smallest
capture at least $bP/q$ for $q\ge b$. For $q<b$ the $n_0-b$
largest capture at least $(n_0-b)P/(n_0-q)$. In either case
$P\le C D_2$, and $\|\xi\|_2^2\le2P^2$.

Move $\zeta$ a fraction $(D'-l)_+/D'$ toward its mean vector,
taking zero if $D'=0$, as always happens when $m=4$. The order
of the coordinates is preserved, so each smallest sum increases
by this fraction times $D_i$. The displacement is at most
$\sqrt2 C(D'-l)_+\le\sqrt2 C E$. For the resulting $\zeta'$
the interval
\[
 [1-s_b(\zeta')-\alpha_2,\ s_a(\zeta')+\alpha_1]
\]
is nonempty. Project $w_1$ onto it and adjust $w_2$. The
cost in the split coordinates is at most $\sqrt2\max_i E_i$.
The resulting direction maximizes the profile. This proves
both bounds.

\smallskip\noindent\emph{Loss at and below the threshold.}
For $Y\sim{\rm Beta}(p,d)$ with $p,d\ge2$ and $x>0$, put
$K_p(x)=x^{p+1}/(\tau+x)^p$. Then
\[
 \frac{2^{-p-d}}{p\,\mathrm B(p,d)}K_p(x)
 \le\EE(x-\tau Y)_+
 \le\frac{2^p}{p\,\mathrm B(p,d)}K_p(x).
\]
For the lower bound restrict to $Y\le x/(2(x+\tau))$.
For the upper bound use $x\PP(Y<x/\tau)$ and
$\min(1,x/\tau)\le2x/(x+\tau)$.
If $\delta\le0$, then $G=U-\mathcal L_\tau$. For $w_i>0$
the largest subset loss is attained at $s_{p_i}(\zeta)$ and its
average is at least that loss divided by $\binom{n_0}{p_i}$.
For $w_i\le0$ it vanishes. This proves \eqref{eq:allfractions}
in this range since its sum is at most two.

\smallskip\noindent\emph{The centered expansion.}
Suppose now $\delta\ge0$. Use $s,\xi,r,T_b$ as in the introduction
and put
\[
 s_1=s,\quad s_2=-s,\quad e_i=s_i-\xi_{S_i},\qquad \theta=a/b .
\]
For $x\ge0$ and real $v$ put
\[
 B_p(x,v)=(x+v)_+^{p+1}-x^{p+1}-(p+1)x^pv .
\]
This is the remainder after subtracting the tangent line to
$y\mapsto y_+^{p+1}$ at $x$. In particular it is nonnegative.

\begin{lemma}[Relative error at the threshold]\label{lem:rayrelative}
For $\delta\ge0$ and $\delta+r$ sufficiently small,
\[
 |G-L|\le C_m(\delta+r)L,\qquad
 L=\sum_i\kappa_{p_i,d_i}\EE_{S_i} B_{p_i}(\alpha_i,e_i).
\]
\end{lemma}
\begin{proof}
Here $w_i,w_i^*$ stay bounded away from zero. With $\phi_i$
from \eqref{eq:profileloss} write
\[
 D_i^*=\frac{\phi_i'(\alpha_i)}{w_i^*}
             -\frac{\phi_i(\alpha_i)}{(w_i^*)^2},\qquad
 C_i(v)=\phi_i(\alpha_i+v)-\phi_i(\alpha_i)-\phi_i'(\alpha_i)v .
\]
Since $\EE e_i=s_i$ and $w_i=w_i^*+s_i$, direct subtraction gives
\[
 \frac{\EE\phi_i(\alpha_i+e_i)}{w_i}
 -\frac{\phi_i(\alpha_i)}{w_i^*}-D_i^*s_i
 =\frac{\EE C_i(e_i)-D_i^*s_i^2}{w_i}.
\]
Stationarity gives $c_1D_1^*=c_2D_2^*$, also at the threshold
where both vanish. Thus
\[
 G=\sum_i\frac{c_i}{w_i}\bigl(\EE C_i(e_i)-D_i^*s_i^2\bigr).
\]

Take $p=p_i$, $d=d_i$, $x=\alpha_i$, $v=e_i$ and
$h=\max(x,x+v)<\tau$. Along the segment from $x$ to $x+v$,
\[
 \phi_i''(y)=\frac{(y_+)^{p-1}(1-y/\tau)^{d-1}}
                   {\tau^p\mathrm B(p,d)} .
\]
Both integral remainders use the nonnegative kernel $v^2(1-t)$
at $x+tv$, $0\le t\le1$, even when $v<0$. Hence
\[
 (1-h/\tau)^{d-1} B_p(x,v)
 \le p(p+1)\tau^p\mathrm B(p,d)\, C_i(v)
 \le B_p(x,v).
\]
As $|v|\le C_mr$, $w_i=p/m+O_m(\delta+r)$ and
$\tau=2/m+O_m(\delta)$, the first sum
$\sum_i(c_i/w_i)\EE C_i(e_i)$ differs from $L$ by at most
$C_m(\delta+r)L$.

To control the subtraction observe that
\begin{equation*}\tag{11.24b}\label{eq:rayremainder}
 B_p(x,v)\asymp_m (v_+)^{p+1}+\frac{x^p v^2}{x+|v|},
 \qquad 0/0=0 .
\end{equation*}
For $x>0$ divide by $x^{p+1}$ and consider $v/x$. Both sides
are quadratic near zero, grow linearly at $-\infty$ and have
degree $p+1$ at $+\infty$. Continuity and strict positivity
away from zero give the intervening bounds. At $x=0$ the
formula is exact. Since $D_i^*=O_m(x^p)$ and
$\EE e_i^2\ge s_i^2$, \eqref{eq:rayremainder} gives
\[
 |D_i^*|s_i^2\le C_m(x+r)\EE B_p(x,e_i).
\]
This proves the relative estimate, including its zero set.
\end{proof}

\begin{proof}[Proof of Theorem~\ref{thm:raystable}]
First take $\delta+r$ small. Sampling without replacement gives
\[
 \EE e_i^2=s^2+
       \frac{p_i(n_0-p_i)}{n_0(n_0-1)}\|\xi\|_2^2 .
\]
In particular $\EE e_2^2\asymp_m r^2$ since $b<n_0$ for $m>4$
and we use $r=|s|$ otherwise. Each value of $e_2$ is at most
$T_b$ and their mean is $-s$. Thus $|s|$ and every $|e_2|$ are
bounded by $\binom{n_0}b(s_++T_b)$, giving $r\asymp_m s_++T_b$.
By Jensen's inequality $\EE(e_1)_+^{a+1}\ge s_+^{a+1}$, while
$\EE(e_2)_+^{b+1}\asymp_m T_b^{b+1}$. Consequently
\[
 \EE(e_1)_+^{a+1}+\EE(e_2)_+^{b+1}
       \asymp_m r^{a+1}+T_b^{b+1}.
\]

By Theorem~\ref{thm:raymax}, $\alpha_1\asymp_m\delta$ and
$\alpha_2\asymp_m\delta^\theta$ for small $\delta>0$.
For the two fractions in \eqref{eq:rayremainder} use
$|e_i|\le C_mr$ and monotonicity of $y^2/(x+y)$ in $y\ge0$.
Their expectations are bounded above by constant multiples of
$\delta^a r^2/(\delta+r)$ and $\delta^a r^2/(\delta^\theta+r)$,
respectively. The second bound dominates the first and is attained
up to a constant in the second term since $\EE e_2^2\asymp_m r^2$.
At $\delta=0$ both fractions vanish. Lemma~\ref{lem:rayrelative}
proves \eqref{eq:raystability} in this neighborhood.

Next fix $\epsilon>0$ and take $2/m+\epsilon\le\tau\le1$.
At the optimum all the arguments $\alpha_i$ lie strictly between
zero and $\tau$, uniformly on this compact interval. The loss
therefore extends smoothly to a neighborhood in the affine space
of fixed sums, also at $\tau=1$. The second derivative in the
split is positive by Section~\ref{sec:raymax}. Mixed terms with
$\xi$ vanish because $\EE\xi_{S_i}=0$. In the small coordinates
the second group alone contributes
\[
 \frac{c_2\phi_2''(\alpha_2)}{w_2^*}\EE\xi_{S_2}^2
\]
to the Hessian, uniformly positive definite on the zero-sum space
when $m>4$. For $m=4$ omit that space. Thus $G\asymp_{m,\epsilon}r^2$
near the optimum on this interval. Choose $\epsilon$ in terms of the first neighborhood.

It remains to exclude other directions with arbitrarily small loss.
For $w_i\ge1$ the other split coordinate is nonpositive and
$\zeta_{S_i}+\tau Y_i\le1$. Hence
\[
 \mathcal L_\tau=U-c_i+c_i(u_i+\tau p_i/m)/w_i .
\]
The two tails tend uniformly to $a/24$ or $b/24$, whereas
$U_{a,b}(\tau)\ge U_{a,b}(1)\ge U-c_1 b/m>a/24$ by testing
$(1,0)$ at one. On the remaining compact set use continuity
and the equality cases in Section~\ref{sec:raymax}, which hold
also for nonnegative small coordinates. This proves the global
estimate. At the threshold the choices $\xi=0$ and $s=\pm r$
give the two sharp orders.

To finish \eqref{eq:allfractions} for $\delta>0$ observe that
$R^2=2s^2+\|\xi\|_2^2$ for $m>4$ and $R^2=2s^2$ for $m=4$.
Hence $R\asymp_m r$. Also $E_2=T_b$.
The optimal weights stay uniformly positive by continuity,
including their values $p_i/m$ at the threshold.
Near the optimum the sum in \eqref{eq:allfractions} is therefore
comparable to $E_1^{a+1}+E_2^{b+1}$ since $\tau\ge2/m$.
Since $R\asymp_m E_1+E_2$ and $a\ge b$, this is comparable to
$r^{a+1}+T_b^{b+1}$. Replacing $r$ by $R$ in the middle term
of \eqref{eq:raystability} costs only a constant. Away from
the optimum some $E_i$ is bounded below, and
$E_i\le w_i\le E_i+1$ for that index since
$0\le s_{p_i}(\zeta)+\alpha_i\le w_i^*$. Both truncated
expressions are then bounded above and below by positive
constants, even for unbounded splits. This proves the asserted
equivalence.

As $\delta\downarrow0$ from above, if $G\to0$, then $r\to0$
by \eqref{eq:raystability}.
The first equivalence in \eqref{eq:rayscales} follows by bounding
the middle term by $\delta^a r$. For the second, divide this term
in its original form by $\delta^{a+\theta}$ to get
$y^2/(1+y)$ with $y=r/\delta^\theta$. When $y\to0$ the other
terms are negligible since $T_b=O_m(r)$.
\end{proof}

\begin{corollary}[The first improvement scale]\label{cor:rayprofile}
Suppose $a>b$, $\delta\downarrow0$ and $r\le C\delta^\theta$.
Then, uniformly in these directions,
\begin{equation*}\tag{11.24c}\label{eq:gainprofile}
 \frac{G}{\delta^{a+\theta}}
 =\kappa_{b,a}\EE_{S_2} B_b\left(
       \lambda,\frac{w_2-\zeta_{S_2}}{\delta^\theta}-\lambda\right)
       +O_{m,C}(\delta+\delta^{\theta-1}).
\end{equation*}
Both tests in \eqref{eq:rayscales} can be made without computing
the optimal split. For arbitrary directions as $\delta\downarrow0$,
\[
 \begin{aligned}
 G=o(\delta^{a+1})\quad &\iff\quad
 \begin{cases}
 (u_2-w_2)_+=o(\delta),\\
 (w_2-s_b(\zeta))_+=o(\delta^{(a+1)/(b+1)}),
 \end{cases}\\
 G=o(\delta^{a+\theta})\quad &\iff\quad
 \max_{|S|=b}\left|
 \frac{w_2-\zeta_S}{\delta^\theta}-\lambda\right|\longrightarrow0 .
 \end{aligned}
\]
\end{corollary}
\begin{proof}
The analytic expansion of the split in Section~\ref{sec:raymax}
gives $\alpha_2/\delta^\theta=\lambda+O_m(\delta+\delta^{\theta-1})$.
When $r\le C\delta^\theta$, $B_a(\alpha_1,e_1)=
O_{m,C}(\delta^{a-1+2\theta})$ by Taylor's formula.
Apply Lemma~\ref{lem:rayrelative}, using
$\alpha_2+e_2=w_2-\zeta_{S_2}$, the homogeneity of $B_b$
and its Lipschitz continuity on bounded sets. This gives
\eqref{eq:gainprofile}. At $w_2=u_2$, $\xi=0$, the leading
coefficient is $b\kappa_{b,a}\lambda^{b+1}$, as in
Corollary~\ref{cor:raygain}.

For the first test use $r\asymp_m s_++T_b$. Replacing
$s_+=(w_2^*-w_2)_+$ by $(u_2-w_2)_+$ and $T_b$ by
$(w_2-s_b(\zeta))_+$ costs at most $\alpha_2$ in each case.
Both errors are negligible in the first test since
$\theta-(a+1)/(b+1)=(a-b)/(b(b+1))>0$.
For the second test use $\max|e_2|\asymp_m r$ by the second
moment formula above and $\alpha_2/\delta^\theta\to\lambda$.
\end{proof}

\smallskip\noindent\emph{Loss as the area fraction tends to zero.}
For $\delta\le0$ write $\rho_i=E_i/(\tau+(w_i)_+)$ as in
Theorem~\ref{thm:twoangles}. For $w_i>0$ we have
\[
 \rho_i^{p_i+1}\le\frac{E_i^{p_i+1}}{w_i(\tau+E_i)^{p_i}}\le\rho_i .
\]
Indeed $0\le E_i\le w_i$ and $E_i/(\tau+E_i)\le w_i/(\tau+w_i)$.
All terms are taken as zero for nonpositive $w_i$. Thus
$G\to0$ exactly when both $\rho_i\to0$. This agrees with the
criterion for $Q_m(t)\to U$ by \eqref{eq:twoexp}.
In particular $R=o(\tau)$ suffices as $\tau\downarrow0$.

\begin{proof}[Proof of Corollary~\ref{cor:zeroloss}]
Eventually $\delta<0$. By the distance estimate, $E_i\to0$,
so the split is bounded and every limiting direction satisfies
the stated inequalities. For $b\ge3$,
$w_i\ge1-p_{3-i}/n_0-O_m(R)$ stays bounded away from zero.
For $m=4$ a contributing weight is greater than $1-\tau$.
Thus $G=O_m(R)$ in both cases by \eqref{eq:allfractions}.

Suppose $a>2$ and $b=2$. The first subset contains all $a$
small labels. Its contribution is again $O_m(R)$ since it
requires $w_1>1-\tau$. A positive limiting loss forces
$w_2\to0$ from above, by \eqref{eq:allfractions}.
Pass to a subsequence with limiting direction $(w^0,\zeta^0)$.
Every pair meeting a positive limiting coordinate eventually
gives zero. Each remaining normalized loss is at most one and
has coefficient $c_2/\binom a2=1/[12(a+1)]$.
This proves the asserted upper bound at that direction.

Any prescribed direction in the statement admits a path of
zero limiting loss. Keep $w=w^0$ and take
$\zeta=(1-\tau)((1-\tau)\zeta^0+\tau\mathbf1/n_0)$.
Then $E\to0$ and each fixed positive weight has vanishing loss.
To fill the interval for $w_2^0=0$ and $r_0\ge2$, take
$\tau=h^2$, $w_2=h$ and give each vanishing coordinate the value
$ch+h^2$ with $0\le c\le1/2$. Scale the remaining entries of
$\zeta^0$ proportionally to make the total $1-\tau$.
All coordinates of $\zeta$ are positive and $E\to0$.
Each surviving pair has normalized loss
$\EE(1-2c-2h-hY_2)_+\to1-2c$.
The maximum possible $r_0$ is $a-1$, giving \eqref{eq:zerointerval}.
\end{proof}

\smallskip\noindent\emph{The upper endpoint.}
For $a>2$, $b=2$, let $\zeta_{(a)}$ be the largest small
coordinate and $S$ the sum of the others.
As $\tau\downarrow0$ and $R\to0$,
\begin{equation*}\tag{11.24d}\label{eq:exactzero}
 G\longrightarrow M_a
 \quad\Longleftrightarrow\quad
 w_2\to0^+\quad\text{and}\quad \tau+S=o(w_2).
\end{equation*}
Indeed if $G\to M_a$, then $w_2\to0^+$ and pairs containing
the largest coordinate eventually have zero loss.
All remaining pairs must have normalized losses tending
uniformly to one. Since $\PP(Y_2>1/2)>0$, this forces $\tau$
and each of their coordinate sums to be $o(w_2)$. Every
coordinate in $S$ occurs in such a pair, giving the necessity.
Conversely, under the conditions on the right we eventually
have $w_2>0$ and $\tau+S\le w_2\le\zeta_{(a)}$. Under these
explicit conditions, the first group
contributes zero and the positive parts for the remaining
pairs can be removed. Averaging the pair sums and $Y_2$ gives
the exact identity
\[
 M_a-G=\frac{M_a}{w_2}
        \left(\frac{2S}{a-1}+\frac{2\tau}{a+2}\right).
\]
In the example after Corollary~\ref{cor:zeroloss}, the only
surviving pair instead contributes $\EE(1-2\tau-Y_2)_+/48$.
Thus $G\to(1-2/5)/48=1/80$ although $R=O(\tau)$.

\smallskip\noindent\emph{Loss at prescribed ratios.}
In \eqref{eq:profileloss} take $a>2$, $b=2$, $\tau\downarrow0$, $R\to0$, and fix
a feasible limiting direction with $w_2^0=0$. Here $R$ is distance
at fixed $\tau$ to the maximizing set. Put $I=\{j:\zeta_j^0=0\}$,
$r_0=|I|$, $M=\binom{r_0}2$, $w=w_2$, $e=E_2=(w-s_2(\zeta))_+$,
where $s_2$ is the smallest pair sum. Write
\[
 G=U_{a,2}(\tau)-\mathcal L_\tau,\quad c=\frac1{12(a+1)},\qquad
 F_a(x)=\EE(1-Y/x)_+,\quad Y\sim\mathrm{Beta}(2,a).
\]
The survival function of $Y$ is $(1-y)^a(1+ay)$ on $[0,1]$. Integrating gives
\[
 F_a(x)=1-\frac{2-(2+ax)(1-x)_+^{a+1}}{(a+2)x}\quad (0<x<\infty),
 \qquad F_a(0)=0,\quad F_a(\infty)=1.
\]

\begin{proposition}\label{prop:prescribedratios}
With $w>0$ and $w/\tau\to\lambda\in[0,\infty]$, the cluster set of
$G$ is $[0,cM F_a(\lambda)]$. For $r_0\ge2$ the same interval results
if one prescribes $e/\tau\to\lambda$ instead.

More precisely, for $r_0\ge2$, $w>0$, $e/\tau\to\mu\in[0,\infty]$
and $e/w\to\rho\in[0,1]$ jointly, the cluster set is
\begin{equation}\label{eq:jointlossratios}
 [c\rho F_a(\mu),\,cM\rho F_a(\mu)] .
\end{equation}
All values are realized with positive small coordinates.
\end{proposition}
\begin{proof}
As in Corollary~\ref{cor:zeroloss}, $G_1=O_m(R)$ and pairs meeting a positive
limiting coordinate eventually give zero. If $w\le0$, then $G=G_1$.
For $w>0$ set $x_{jl}=(w-\zeta_j-\zeta_l)_+$. Then
\[
 G-G_1=\frac c w\sum_{\{j,l\}\subset I} x_{jl} F_a(x_{jl}/\tau).
\]
Each $x_{jl}\le w$, proving the first upper bound. If $M>0$, their
maximum is $e$. Since $x F_a(x/\tau)$ is increasing, at least one
term realizes the maximum, giving both bounds in \eqref{eq:jointlossratios}.

Choose $h=\mu\tau$ for $0<\mu<\infty$, $h=\tau^2$ for $\mu=0$,
and $h=\sqrt\tau$ for $\mu=\infty$. Put $w=h/\rho+h^2$ for $\rho>0$
and $w=\sqrt h$ otherwise. Give two entries in $I$ the value
$x=(w-h)/2$ and all the others in $I$ the value $x+th$, $0\le t\le1$.
Scale the positive limiting entries proportionally to make the total
$1-\tau$. Then $e=h$, and $x_{jl}/h$ equals $1,1-t$ or $(1-2t)_+$.
The limit varies continuously from the upper to the lower endpoint,
also when $\mu=\infty$, since a zero prefactor kills its term.
Varying $\rho$ gives the full interval for $e/\tau$ alone.

For $w/\tau$ alone choose $w$ by the rule for $h$ with parameter
$\lambda$, and use $tw/2+w^2$ on $I$, scaling the other entries as
above. Again the limit varies continuously between the endpoints.
In both constructions $E_1=(\tau-w)_+$ and $E_2$ tend to zero,
so $R\to0$.
\end{proof}
For $a=3$ and $r_0=2$, requiring both $w/\tau\to1$ and $e/\tau\to1$
gives only $1/80$. Either condition alone gives $[0,1/80]$.

\subsection{The exceptional set on the four-marked torus}\label{sec:fourlimits}
\begin{proof}[Proof of Theorem~\ref{thm:fourlimits}]
The definition of $\mathcal E_4$ gives either a full turn and
a zero or a double turn and two zeros. These are precisely the
four rows in the statement. Theorem~\ref{thm:gradtail} gives
a unique limit elsewhere. For nonintegral $a$ in the first row,
Theorem~\ref{thm:torustrace} gives $B>0$, and \eqref{eq:generalcluster}
with $m=3$, $\ell=1$ gives the interval. The second row follows
from \eqref{eq:toruscluster}.

The third row is Theorem~\ref{thm:twoangles} with $a=b=2$.
The formula for $U_{2,2}$ at the end of Section~\ref{sec:raymax}
gives the upper endpoint at each prescribed area fraction.

\smallskip\noindent\emph{Two simultaneous full turns.}
At $q=(2,1,1,0)$ write
\[
 t=(a,b,c,z)=(2-A,1-B,1-C,z),\qquad S=B+C-z,\quad V=A+S>0 .
\]
Let $P$ be the piecewise homogeneous term of degree six in
$\V_{1,4}$ at $q$. All lower terms vanish by
Section~\ref{sec:sharprates}. The leading denominator is
$D=-ABCV^3/2$. Interpolating at three fixed radii as in
Section~\ref{sec:twoangles} gives $Q_4=P/D+O(\|t-q\|)$
uniformly in generic directions, since the degree in the radius
after division is at most two. Bounds pass to positive-area
walls by continuity. The cluster set is an interval since
$\Omega_4$ meets each small ball in a convex set.
A cut contributing to $P$ must be a tree with one elliptic
vertex and integral data on every rational vertex by the order
count in Section~\ref{sec:sharprates}. We call such a contributing
cut critical and take the chamber with small positive flags before
reversing the outer flags. We shall bound
\[
             F=-\frac{72P}{ABCV^3},\qquad
             36Q_4(t)=F+O(\|t-q\|).
\]
Summing the zero-area equations on the rational vertices shows
that their number of old zero marks is the degree of the elliptic
vertex plus $\sum(q_i-1)$ over their positive marks. There is
only one zero. Hence the elliptic vertex is a leaf carrying $a$,
and the zero lies on the rational side. Each vertex needs a
positive mark, so the list of possible critical cuts is short.
\begin{itemize}
\item A rational leaf carries $b,z$ or $c,z$. For $b,z$ the two
margins are $B-z$ and $A+C$, with $B,C$ exchanged for $c,z$.
\item A rational leaf carries $b,c,z$. The margins are $S$ and $A$.
\item A rational middle vertex carries $b$ alone on $B=0$ or $c$
alone on $C=0$. By \eqref{eq:quotientdata} the first cut requires
$A>0$, $C-z>0$, and the second requires $A>0$, $B-z>0$.
\end{itemize}
The labels distinguish all vertices. For a flag $y$ on the elliptic
side the leading terms of $\V_{1,2}(a,y)$ and $\V_{1,3}(a,c,y)$
are, respectively,
\[
 -\frac{A(A-y)}{24},\qquad
 -\frac{ACr^2}{48}\big(1+G(r,C,y)\big),\quad r=A+C-y,
\]
by \eqref{eq:lasttorus} and \eqref{eq:alltorusprofile}. Here $G$
is \eqref{eq:profilekernel} for $n=3$. Thus $G=1$ when $C<0$,
and $CG=y+r/3$ when $C-y\ge r$. In the intermediate branch
$Cr^2$ clears both denominators in $G$. Each critical jump has a factor
$A$ by these formulas. The chamber polynomial contains $A$ when
$A<0$ by Section~\ref{sec:noncancel}, hence $A$ divides $P$
in every chamber by adjacency. For the four-pointed sphere
we use \eqref{eq:theta} in the form
\[
      2\V_{0,4}(x)=1-\sum_i x_i^2+\sum_{i<j}(x_i+x_j-1)_+^2 .
\]

\smallskip\noindent\emph{The initial region.}
Assume $B,C>z+V$. With $c,z,V$ fixed, increase $b$ from a
small positive value with $a>3$. The only active crossings
are $a+z=3$ and $b+c=1$. Indeed $a=3$ and $b+c+z=1$ are
inactive by Theorem~\ref{thm:activeall}, while $b+z<1$ and
$a+c>3$ throughout. Write $l=3-a-z$ and let $L_j$ denote the
polynomial of \eqref{eq:lasttorus} for $j$ marks. Since $a>2$
on the elliptic three-point factor, the two cuts in
\eqref{eq:cutwall} give the polynomial
\[
 L_4(a,b,c,z)-\int_0^V (l-r)L_3(a,z,l-r)\,\dif r .
\]
Indeed we subtract the flag integral from $0$ to $l$ and add it
back from $0$ to $l-V$, as in \eqref{eq:pairedcuts}.

Put $N=2BC(F-1)$ and give $r$ density $3r^2/V^3$ on $[0,V]$.
Extracting degree six from this polynomial and dividing by
$AV^3/144$ gives
\[
\begin{aligned}
 -2BCF={}& B^2+C^2+z^2+AV/2-3V^2/20\\
   &+\EE\left[-4z^2-\tfrac{16}3zr-\tfrac{25}{12}r^2
                   +3Az+\tfrac73Ar-A^2\right].
\end{aligned}
\]
Substituting $A=V+z-B-C$ and setting $Y=z+V-r$ yields
\[
 \begin{aligned}
 N&=(B+C)(z+V/4)+z^2+3zV/4+3V^2/20\\
  &=\EE\big[Y(B+C)+Y^2+Yr/3\big].
 \end{aligned}
\]

\smallskip\noindent\emph{The pair walls in $B,C>0$, $A<0$.}
In this convex region only the two types of pair walls can contribute.
For the leaf $b,z$ put $u=A+C$, $v=B-z$. As $u$ becomes positive
we subtract the integral with elliptic center. As $v$ becomes negative
we add the one with rational center. In the elliptic flag $y=u-r$
we have $C-y-r=-A>0$. Thus the change in $P$ is
\[
 \frac A{48}\int_0^V(Y-B)_+r^2(C+Y-B+r/3)\,\dif r.
\]
For $v<0$ the reversed integral cancels the portion $V<r<u$, and
for $u<0$ both changes vanish. Hence we subtract
$\EE[(Y-B)_+(C+Y-B+r/3)]$ from $N$, and also the term obtained
by interchanging $B,C$.

\smallskip\noindent\emph{A rectangle integral for $B,C>0$.}
For $d\le B+C$ put
\[
 \begin{aligned}
 p(d)&=\tfrac12\big[d_+^2-(d-B)_+^2-(d-C)_+^2\big],\\
 j(d)&=B(d-B)_++C(d-C)_+ .
 \end{aligned}
\]
The area cut out of $[0,B]\times[0,C]$ by $x+y\le d$ is $p(d)$.
Thus $0\le p\le BC$, $p'\ge0$, and direct differentiation gives
$2p=dp'+j$. We claim that for $d=r-A=B+C-Y$,
\[
 2BC V^3(3-F)=A_+^3p(S)
       +\int_0^V\!\left[3r^2\big(2p(d)+j(d)\big)-r^3p'(d)\right]\,\dif r .
\]

First take $A<0$, so $d>0$. Substituting $Y-B=C-d$ and
$Y-C=B-d$ in the three expectations gives
$N=\EE[4BC-2p(d)-j(d)+rp'(d)/3]$, as required.
For $S>0$ increase $V$ through $S$ with $B,C,z$ fixed. Near
$A=0$ and beyond, $A+B,A+C>0$, so the pair signs remain fixed.
The breakpoints $r=A+B,A+C$ retain their order and their positions
relative to the upper endpoint. Thus the polynomial continuation
of the expectation uses the piece $4BC-d^2+rd/3$ from
$0<d<\min(B,C)$ also for $d<0$. Its excess over $4BC$ on $0<r<A$
contributes to $V^3N$ the term
\[
             \int_0^A3r^2(-d^2+rd/3)\,\dif r=-3A^5/20 .
\]
At the crossing $A=0$ the elliptic center has leading term
$-A(A-y)/24$. The outer sphere has leading term $p(S)-y^2/2$,
since the pairs in its positive flag chamber give
\[
 BC-z^2/2+\big((z-B)_+^2+(z-C)_+^2\big)/2=p(S)
\]
before the flag term. Subtracting this cut changes $V^3N$ by
\[
 -6\int_0^A y(A-y)(p(S)-y^2/2)\,\dif y=-A^3p(S)+3A^5/20.
\]
The terms of degree five in $A$ cancel, proving the claim for $S>0$.

For $S<0$ there are no critical walls within $B,C>0$. The common
$P$ is divisible by $V^3$ by taking a chamber adjacent to the face
and applying Lemma~\ref{lem:commonturns}. We have already obtained
the factor $A$. Both $B=0$ and $C=0$ meet the closure in relatively
open patches, so vanishing at integral turns supplies $BC$. Thus
$F$ is constant. At $B=0$ insertion and \eqref{eq:alltorusprofile}
with $C<z$ give $F=3$ by continuity. The rectangle integral and
$p(S)$ vanish since $d\le S<0$.

For $S>0$ the right side of the claimed identity is at most
$4BCV^3$, since $j\le2p\le2BC$ and the integrand vanishes
for $r<A_+$. For the lower bound use
$p(S)=\int_{A_+}^V p'(r-A)\,\dif r$ when $A\ge0$ and note
that $A_+^3=0$ otherwise. By $2p=dp'+j$ the right side becomes
\[
 \int_{A_+}^V
 \left[(A_+^3+3r^2d-r^3)p'(d)+6r^2 j(d)\right]\,\dif r .
\]
The coefficient of $p'$ is $d^2(2r+A)$ for $A\ge0$ and
$r^2(2r-3A)$ for $A<0$. Hence $1\le F\le3$ throughout this quadrant.

\smallskip\noindent\emph{The other quadrants.}
If $B<0$ and $C<z$, start in $B,C>0$ with $B+C<z$, decrease
$B$ through zero and then vary $C$ within $C<z$ at fixed $V,z$.
The middle-vertex cut at $B=0$ is excluded by $C-z<0$ and at
$C=0$ by $B-z<0$. All other critical margins retain their signs,
so $F=3$, including when $B,C<0$.

Fix $B<0$ and increase $C$ past $z$. Put $D_1=C-z>0$, so that
$S=B+D_1<D_1$. We claim
\[
          2C(3-F)=2\EE(D_1-VU)_++\EE(S-VT)_+ ,
\]
where $U,T$ have densities $3(1-u)^2$ and $6u(1-u)$, respectively,
on $(0,1)$. Indeed $2C(3-F)$ is the change in $P$ from the
polynomial for $F=3$, multiplied by $144/(ABV^3)$.
The pair $c,z$ has margins $D_1,V-D_1$. Its elliptic factor has
leading term $-ABr^2/24$ since $B<0$. Subtract the integral
with rational center at $D_1=0$ and add the reversed one at $D_1=V$.
Writing $y$ for the rational area gives the net change in $P$
\[
           \frac{AB}{24}\int_0^V (D_1-y)_+(V-y)^2\,\dif y .
\]
The triple $b,c,z$ has margins $S,V-S$. With flag $w$ on the
rational side its leading factor is $B(S-w)$, since the contributing
pairs in the positive flag chamber are $b,c$, $b,z$ and $b,w$.
The elliptic factor is $-A(A+w)/24$. Pairing the crossings at
$S=0,V$ in the same order gives
\[
           \frac{AB}{24}\int_0^V (S-y)_+y(V-y)\,\dif y .
\]
These two changes prove the expectation formula. Its right side
lies in $[0,2D_1+S_+]\subseteq[0,3C]$, so $3/2\le F\le3$.
Interchanging $B,C$ covers the last case.

\smallskip\noindent\emph{Attainment.}
The uniform leading-term estimate gives the bounds on all cluster
values by continuity. Set $B=C=s$. For $z=V=s^2$ the initial
formula gives $N=O(s^3)$ and $F\to1$. For $z=3s$, $V=s$ we have
$S<0$ and $F=3$. Both paths have positive angles. This gives the
last interval and completes the proof.
\end{proof}

\subsection{Full turns, cusps and the Hessian}\label{sec:hess}
\begin{proof}[Proof of Theorem~\ref{thm:hess}]
Set $s_i=1-t_i$, $f_{ij}=(s_i-t_j)^2/(2s_i)$ if $0\le t_j<s_i$,
and $f_{ij}=0$ otherwise. Write $w_{ij}=(t_j/s_i)e_i+e_j$ on the
active region. The chain rule, including $\partial_{t_i}s_i=-1$, gives
$D^2f_{ij}=w_{ij}w_{ij}^{\top}/s_i$ there. We claim that a.e. on
$A_\eta$, for every fixed $0<\eta<K$,
\begin{equation}\label{eq:hessprincipal}
 -D^2R=\frac R V\sum_{0<t_j<s_i,\ i\ne j}
             \frac{w_{ij}w_{ij}^{\top}}{s_i}+O_\eta(1).
\end{equation}
Theorem~\ref{thm:turns} gives local $C^{1,1}$ on the open domain. Thus the a.e.
Hessian is the weak Hessian there, including across interior walls. We suppress dependence on $(g,n)$ in the estimates.

\smallskip\noindent\emph{The first two signed terms.}
Fix $p$ with $p_i\ge0$, $V(p)>0$. Put $h=t-p$,
$S=\{i:p_i\in\ZZ_{>0}\}$, $b=|S|$ and $D_S=\prod_{i\in S}h_i$.
In each incident polynomial $P$ for the signed volume the common
degree-$b$ term is $cD_S$, with lower terms zero by Lemma~\ref{lem:commonturns}.
In the chamber with all $h_i>0$ small, $D_S$ divides $P$ by Section~\ref{sec:noncancel},
so the next term is $D_S\ell(h)$ with $\ell$ linear.

A cut with $e$ edges changes terms only from degree $b+e$ onwards.
Indeed the edge measure gives $2e$ powers and at most $e$ vertices
can each lose one order at zero area, as in Lemma~\ref{lem:commonturns}.
For $e=1$ the outer vertex has positive area. A loss of an order at
the center requires genus zero and integral data by the first bound
in Lemma~\ref{lem:commonturns}. Its second bound, $h_{\rm c}+b_{\rm c}-2$ for complexity
$h_{\rm c}$ and $b_{\rm c}$ positive integral marks, forces $h_{\rm c}=1$.
Thus exactly two marks, with values $1,0$, occur there. By~\eqref{eq:cutwall} the
jump towards $h_i+h_j>0$ at degree $b+1$ is
$c'_{ij}(h_i+h_j)^2D_S/(2h_i)$. Here $c'_{ij}$ is the common leading signed coefficient on the outer vertex, with the mark $i$ deleted and $j$ replaced by the flag. Thus
$c=-V(p)c'_{ij}$ by~\eqref{eq:fullinsert} and $\sinc'(1)=-1$.
Subtracting these jumps and dividing by the sinc product gives for
generic directions $v$ and $\rho\downarrow0$
\[
 R(p+\rho v)=R(p)+\rho\left[\lambda(v)-
 \frac{R(p)}{V(p)}\!\sum_{p_i=1,\,p_j=0} \frac{(-v_i-v_j)_+^2}{2(-v_i)_+}\right]+O_v(\rho^2)
\]
with $\lambda$ linear and $0/0=0$. Indeed, the measure for this single
edge is $y\,\dif y$ with weight one, and the lower leading term is
independent of the new flag to this order. The other factors of the
sinc product, after extracting $D_S$, give a smooth unit.

\smallskip\noindent\emph{Uniformity.}
Within a small open ball of generic $v$ in a fixed piece, the expansion
is analytic in $(\rho,v)$ after cancelling $\rho^b$. Differentiate twice
in $v$ and divide by $\rho^2$. The $1/\rho$ terms cancel in the difference
in~\eqref{eq:hessprincipal}, because $R/V=R(p)/V(p)+O_v(\rho)$. Thus the difference is
bounded along each generic ray. To obtain
a uniform bound, write $R=U/D_S$ separately on each local piece, absorbing nonvanishing factors into $U$, which is analytic across its closure.
Multiplication of that difference by $VD_S^4$ gives an analytic numerator,
since the factors $s_i$ that can vanish occur in $D_S$ and
$D^2 f_{ij}$ has denominator at most $s_i^3$.
Repeat the ray argument at each point of the closed piece where $m$
factors of $D_S$ vanish. Testing on an open cone gives numerator order
at least $4m$. Subdivide by coordinate signs and simplicial cones.
Lemma~\ref{lem:conediv}, with repetitions, bounds the quotient even on tangential
approaches. Compactness proves~\eqref{eq:hessprincipal}.

\smallskip\noindent\emph{The multiplicative correction.}
On $A_\eta$ the functions $f_{ij}$ have bounded first
derivatives and are locally $C^{1,1}$. At $t_j=s_i>0$ their two
first derivatives from the active side vanish. On $0<t_j<s_i$,
$f_{ij}=O(s_i)$. Thus, almost everywhere,
\[
 D^2\log(1+T_{ij})=V^{-1}D^2f_{ij}+O_\eta(1).
\]
The function $R$ is positive and bounded away from zero on the compact
closure by Theorem~\ref{thm:turns}. Its gradient is bounded there in
the interior. Formula~\eqref{eq:hessprincipal} now gives a bounded
weak Hessian for
$\log R+\sum_{i\ne j}\log(1+T_{ij})$. The domain is convex, so the
gradient is Lipschitz and extends to the closed domain. Exponentiation
proves the claimed regularity of the product.

Away from simultaneous values $1,0$ every factor $1+T_{ij}$ has a
locally $C^{1,1}$ reciprocal. Conversely, if $t_i=1$ and $z>0$ other
marks are cusps, the list obtained by forgetting $i$ is stable since
$K-1>\sum_{j\ne i}t_j$. By Theorem~\ref{thm:fullinsert} the difference
of the right and left derivatives in $t_i$ is
$-z\cR_{g,n-1}(t_{\widehat i})/2<0$. This proves necessity, including
points with several full turns. Since every positive-area point lies
in the closure of some $A_\eta$, the assertion holds on the
whole positive-area domain.

\smallskip\noindent\emph{Two full turns and a shared cusp.}
Assume now $n\ge2$, $K>1$ and $0<\eta<K-1$.
By~\eqref{eq:hessprincipal}, the superlevel set is covered up to a null set by the finitely
many tubes
\[
       0<t_j<s_i<C/L,\qquad i\ne j,
\]
for fixed large $C$. Two different tubes either conflict or constrain
at least three coordinates to intervals of length $C/L$. Their overlaps
therefore cost $O_\eta(L^{-3})$. In the tube of a fixed ordered pair put
\[
 t_i=1-u/L,\qquad t_j=ru/L,\qquad
 0<u<C,\quad 0<r<1 .
\]
Write $x$ for the other coordinates. The volume element is
$L^{-2}u\,\dif u\,\dif r\,\dif x$. Since
$V=K-1-\sum x_k+(1-r)u/L$, replacing the domain in $x$ by $X$
costs $O_\eta(L^{-3})$. For $n=2$ no replacement is necessary.

Take a second constant $M>C$ sufficiently large after $C$ is fixed.
Delete the $x$ for which $x_k<M/L$ or $|1-x_k|<M/L$ for some $k$.
This also costs $O_\eta(L^{-3})$. On the remaining set $X_L$, put
\[
 d=1+r^2,\quad w=r e_i+e_j,\quad \Pi=ww^{\top}/d,\quad
 \delta_k=1-x_k,
\]
\[
 \sigma=\sum_{k:\,\delta_k\ge M/L}\frac1{L\delta_k},\qquad
 E=L^{-1}+\sum_{k:\,\delta_k\ge M/L}\frac1{L^2\delta_k^2}.
\]
By Theorem~\ref{thm:turns} and~\eqref{eq:fullinsert}, $R/V=a(x)+O_\eta(u/L)$, with $a$ Lipschitz
and bounded above and away from zero on $\overline X$. Hence
\[
 -D^2R/L=(A/u)\Pi+P,\qquad A=a(x)d,\qquad
 \|P\|=O_\eta(L^{-1}+\sigma).
\]
There are no other active terms starting at $i$. Any term starting
at $j$ has bounded unscaled size. A term ending at $i$ would require a
starting coordinate $<u/L$, so it is either absent or starts at $j$.
Terms with both indices among the free coordinates have zero projection
onto $\Pi$. Each $k$ with $\delta_k\ge M/L$ gives an active pair $(k,j)$
and $w^\top w_{kj}=1$. Thus
\[
 \operatorname{tr}(\Pi P)=B+O_\eta(L^{-1}),\qquad B=a(x)\sigma/d .
\]
For either norm the first variation at $\alpha\Pi$, $\alpha>0$, is
$\operatorname{tr}(\Pi P)$. For the Frobenius norm expand its square.
For the operator norm use the isolated top eigenvalue, with gap $\alpha$.
For $\|P\|\le\alpha/4$ the error is $O(\|P\|^2/\alpha)$, as follows
by taking the Schur complement on the orthogonal complement of $w$.
Here $\alpha=A/u$ has a fixed positive lower bound. Increasing $M$ makes
the expansion uniform, since $\sigma\le(n-2)/M$. We conclude that
\begin{equation}\label{eq:hessperturb}
             \|D^2R\|/L=A/u+B+O_\eta(E).
\end{equation}

\smallskip\noindent\emph{Integration in the normal directions.}
Choose $C>4\sup A$ also large enough for the tube covering, then choose
$M$ as above so that $|B|+cE<1/2$ for all large $L$, with $c$ bounding
the error in~\eqref{eq:hessperturb}. By Fubini, for almost every retained $(x,r)$ the superlevel set in $u$
contains the interval up to $A/(1-B+cE)$ and is contained in the interval
up to $A/(1-B-cE)$, modulo null sets. Neither endpoint exceeds $C$.
This uses no monotonicity of the actual Hessian. Since $B^2=O_\eta(E)$,
\[
 \int_0^C u\,\mathbf1_{\{\|D^2R\|>L\}}\,\dif u
       =\frac{A^2}{2}+A^2B+O_\eta(E).
\]
The integral of $E$ over $X_L$ is $O_\eta(L^{-1})$, by integrating
$L^{-2}\delta^{-2}$ from $M/L$ to $1$. Integrating in $r$ gives
\[
 \int_0^1 A^2/2\,\dif r=\frac{14}{15}a(x)^2,\qquad
 \int_0^1 A^2 B\,\dif r=\frac43 a(x)^3\sigma .
\]
The two displayed main terms are bounded on all of $X$ when $\sigma$
is defined by the same truncated sum. We can restore the deleted
coordinates at a cost of $O_\eta(L^{-1})$ in the scaled integral.

For $n\ge3$ consider one summand in the resulting integral of
$a(x)^3\sigma$. Set $x_k=1-\delta$, $z=(x_\ell)_{\ell\ne k}$. It equals
\[
 \frac1L\int_{M/L}^1 \frac{J(\delta)}{\delta}\,\dif\delta,\qquad
 J(\delta)=\int_{\substack{z>0\\\sum z_i<K-2-\eta+\delta}}
                   a(1-\delta,z)^3\,\dif z .
\]
For $n>3$ the changing simplex differs from its limiting simplex by
volume $O_\eta(\delta)$, including when the latter has zero volume.
Lipschitz continuity on their common part then gives
$J(\delta)=J(0+)+O_\eta(\delta)$. For $n=3$ the empty tuple belongs
to the moving domain for all small positive $\delta$ precisely when
$K-2-\eta\ge0$. This explains the weak inequality in $Y$. In every case
\[
 J(0+)=\int_Y a(1,z)^3\,\dif z,\qquad
 \frac1L\int_{M/L}^1 J(\delta)\frac{\dif\delta}{\delta}
       =J(0+)\frac{\log L}{L}+O_\eta(L^{-1}).
\]
Multiplying by $L^{-2}$ and summing over the $n-2$ free coordinates
and the $n(n-1)$ ordered pairs proves~\eqref{eq:hesstail}. For $n=2$ the
secondary sum vanishes. The leading constant is positive and finite.
The distribution formula for moments, together with boundedness of $R$
and its first derivatives, proves the Sobolev assertion.

\smallskip\noindent\emph{The endpoint.}
Let $\eta=K-1$, so $\sum t_i<1$. Write
$\Delta=\{r\in(0,\infty)^{n-1}:\sum r_j<1\}$ and
$a_0=\cR_{g,n-1}(0,\ldots,0)$. Define the symmetric matrix
\[
 M(r)=\sum_{j=2}^n(r_j e_1+e_j)(r_j e_1+e_j)^{\top},
 \qquad r=(r_2,\ldots,r_n).
\]
Formula~\eqref{eq:hessprincipal} localizes all sufficiently large values to disjoint
neighbourhoods of the $n$ coordinate vertices. At the first vertex put
$t_1=1-s$, $t_j=sr_j$ for $j\ge2$. Then $r\in\Delta$, and all $n-1$
terms starting at the first mark are active. The others are bounded.
By~\eqref{eq:fullinsert} and Lipschitz continuity, $R/V=a_0+O(s)$, so
\[
       -D^2R=a_0 M(r)/s+O(1),\qquad \dif t=s^{n-1}\dif s\,\dif r .
\]
Bound the radial interval using the thresholds $a_0\|M\|/(L\pm c)$.
Integrating gives $1/n$ per vertex, cancelled by the $n$ choices.
The nonzero eigenvalues of $M$ are those of $I+rr^\top$, giving
\[
 \|M\|_{\rm op}=1+|r|^2,\qquad
 \|M\|_{\rm F}=\sqrt{(1+|r|^2)^2+n-2}.
\]
This proves~\eqref{eq:hessend}. The two constants differ for $n>2$. For either norm the
Hessian lies in weak $L^n$ but not in $L^n$, and the Sobolev threshold
is $p=n$. If $K-1<\eta<K$, then $1-t_i$ is bounded below throughout
the domain. Formula~\eqref{eq:hessprincipal} gives an essentially bounded Hessian.
\end{proof}

\section{The finite-order recursion in genus zero}\label{sec:walls}
The preceding formulas concern limiting classes. We now keep
$k$ fixed and work in Chow groups. We first prove polynomiality
at every lattice point and then factor the full discrete jump.
In particular the lower-order terms, which disappear in
\eqref{eq:classcut}, are retained.

Consider \eqref{eq:class} in genus zero. Write $\sC_{n,d}$
for this class and $\sC_n=\sum_d\sC_{n,d}$. In the algebraic
calculation allow $k\ge1$, $m_i\ge0$ and $N=k(n-2)-\sum_i m_i\ge0$.
The rank on smooth curves is $N+1$ throughout. The ambient
$\mathcal H_k$ is locally free even for $k=1$ by normalization
on a rational tree. Cut the simplex
$t_i\ge0$, $\sum t_i\le n-2$ into chambers by
\begin{equation}\label{eq:arrangement}
 t(I)=h,\qquad \emptyset\ne I\subseteq[n],\quad
              1\le h<n-2,\quad h\in\ZZ .
\end{equation}
\begin{proposition}[Polynomiality at finite order]\label{thm:walls}
In each closed chamber $\sC_{n,d}$ agrees at every allowed lattice
point with a polynomial $P_{n,d}(\wt,k)$ of degree at most $2d$.
\end{proposition}
\subsection{Raising one order}
Fix $i$. A star $\Gamma$ consists of a central set $A\ni i$ and
a partition $\mathcal J$ of its complement into $r\ge1$ leaves,
with $|A|+r\ge3$ and $|J|\ge2$. Write $\zeta_\Gamma$ for gluing
the associated boundary product and put
\begin{equation}\label{eq:orders}
 S=\wt(A)-k(|A|+r-2),\qquad B_J=k(|J|-1)-\wt(J),\qquad
 0<\ell_J\le B_J,\quad\sum_J\ell_J=S .
\end{equation}
Here $r$ counts leaves. Use $\ell_J$ as the last order on the
leaf $J$ and write $\sC_{J,d_J}$ for its class. Set
$\sC_{n,-1}=0$. For $N\ge1$, $\Delta_i f=f(\wt+e_i)-f(\wt)$ satisfies
\begin{equation}\label{eq:diff}
 \Delta_i\sC_{n,d}=m_i\psi_i\sC_{n,d-1}
 -\sum_{\Gamma,\ell}\Big(\prod_J\ell_J\Big)
 \zeta_{\Gamma*}\left(1\otimes
 \sum_{\sum d_J=d-r}\mathop{\otimes}_{J}\sC_{J,d_J}\right).
\end{equation}
For $N=0$ the same identity holds with the raised class set
to zero and $d\ge1$. In degree zero and $N=0$ the left side
is $-1$ and the displayed right side vanishes.
All orders and degrees in the sum are integral and $d_J\ge0$.
In particular one must retain $N_J=B_J-\ell_J=0$.

\begin{proof}[Justification of \eqref{eq:diff}]
The leading coefficient at $i$ has class $\xi+m_i\psi_i$ by
log residue. This is the divisor used in \cite[Theorem 2.6]{Flat}
and \cite[Proposition 3.2]{Sau}. We compute it on the original
$n$-pointed curve, allowing also log order zero, beyond the
finite-area setting of \cite[Theorem 1.1]{NguIC}.

Over the smooth base the divisor is the projectivized kernel of
evaluation in $L_k$ at $x_i$. Since $H^1(L_k(-x_i))=0$ on the
sphere for $N\ge0$, it is the reduced order increase for $N>0$
and empty for $N=0$. We determine its boundary terms directly.

\smallskip\noindent\emph{Which strata can contribute.}
On the reduced closure $\xC_{0,n}$ the lower jets vanish by
density, so local representatives factor through $L_k$ in families.
On a tree with $e>0$ edges
let $p$ components carry nonzero restrictions, $l=e+1-p$ carry
zero, and let $a$ nodes have nonzero value. On each nonzero
component let $u_v$ count zeros of the section of $L_k$ off the
nodes, including any at the markings. Then
\[
 b=N-\sum_v u_v\ge0,
\]
strictly if any node joining two nonzero components has value
zero. Indeed approximate by sections on smooth curves. By the
argument principle disjoint disks around the off-node zeros retain
their total multiplicity. At such a node trivialize $L_k$ in
$xy=z$. The two boundary circles of the nearby annulus, oriented
counterclockwise in $x$ and $y$ respectively, have winding numbers
equal to the two positive branch orders. These are the boundary
orientations of the annulus, so their sum counts additional zeros.

Fix the orders on the nonzero branches at nodes, of which there
are finitely many choices. On each nonzero rational component the
remaining zeros determine the section up to scale. Only the $a$
nodes with nonzero value impose matching conditions on the scales.
Their edges form a forest, so each tree retains one free scale.
After projectivizing, the dimension is at most
\[
 D-e+\sum_v u_v+p-1-a=D+N-l-a-b .
\]
On the divisor subtract one more if $i$ lies on a nonzero component,
since a zero there is prescribed. As $l+a+b\ge1$, dimension
$D+N-1$ requires $i$ on the unique zero component and $a=b=0$.
No two nonzero components can then meet. This gives a star with
all $N$ zeros off the nodes on its leaves, generically distinct
and away from the markings by the same dimension count. On leaf
$J$ the node order is $\ell_J=B_J-N_J>0$, where $N_J$ counts
these zeros. Summing gives \eqref{eq:orders}.

\smallskip\noindent\emph{Realization and multiplicity.}
Conversely fix such a star with general nonzero leaf sections
of the indicated orders. Work in the local analytic deformation
of the original pointed curve. Adjoin the positions $Y_h$ of the
$N$ simple zeros in disjoint disks on the leaves. Let $z_J$ smooth
the node of leaf $J$, and $E_J$ be the leaf side over $z_J=0$.
The bundle
\[
 L_k\big(-\textstyle\sum_h Y_h+\sum_J\ell_J E_J\big)
\]
has multidegree zero on the central fiber, since $E_J$ has degree
$-1$ on the leaf and $1$ on the center. It is trivial there and
has vanishing $H^1$, so base change gives a nowhere vanishing local
generator $\sigma$. View it as a meromorphic section of $L_k$.

Introduce a central scale $c$ and nonzero scales $w_J$ with
$w_{J_0}=1$. Impose
\[
                  z_J^{\ell_J}=c/w_J\qquad (J\in\mathcal J).
\]
Weierstrass division in the independent $z_J$ gives a finite
free algebra over the remaining parameters, including $c$ and
the relative scales, with basis $\prod_J z_J^{a_J}$,
$0\le a_J<\ell_J$. Thus $c$ is a nonzero divisor and $c\ne0$
is schematically dense. The model is smooth there, hence reduced
everywhere. The universal curve remains flat after
base change, so $c$ is still a nonzero divisor. At $xy=z_J$
the relation $(xy)^{\ell_J}=c/w_J$ makes $x$ a nonzero divisor
as well. Hence $c\sigma$ extends regularly. With $E_J=(x=0)$
its coefficient is $c x^{-\ell_J}=w_J y^{\ell_J}$
times a unit. On the leaf away from the node it is
$w_J(z_J^{\ell_J}\sigma)$. Thus all nonzero relative scales occur,
and the model maps to $\xC_{0,n}$ by density.

To recover the parameters, follow the simple zeros $Y_h$
holomorphically and evaluate at one auxiliary section on each
component away from the nodes, markings and zeros. Divide these
values by those of $\sigma$ on the center and $z_J^{\ell_J}\sigma$
on the leaves, then normalize at $J_0$. This gives $c,w_J$.
On smooth curves the $N$ zeros exhaust the degree, so the section
is proportional to $\sigma$ and these operations are inverse.
This locus is dense in every local branch on both sides. Indeed
it is $c\ne0$ in the model, and the reduced closure $\xC_{0,n}$
of the projective bundle is pure of dimension $D+N$ with boundary
of smaller dimension. The equations and inverse identities extend
by reducedness, proving the local isomorphism.

The leading coefficient at $i$ is $c$ times a unit. Modulo $c$
the same monomial basis gives length $\prod_J\ell_J$ at the
generic point of the reduced star, counting all branches. For example,
with orders $2,4$ and scales fixed at one, the slice
$z_1^2=c=z_2^4$ has two branches, each contributing four.

\smallskip\noindent\emph{Pushforward.}
The projective sum of the leaf tautological lines over the product
of their closures and the central factor maps birationally onto
this stratum closure. Vanishing at each attaching point persists
by closedness, so the lines extend by zero to independent summands.
Restriction recovers each nonzero summand, the original labels
distinguish the leaves, and the exact node orders distinguish the
order lists. The pullback of $\xi$ is the hyperplane class of this
projective sum. For $N+d\ge1$ multiply the divisor by $\xi^{N+d-1}$.
The projective bundle formula \cite[\S3.1]{Fulton} gives the complete
homogeneous polynomial of degree $N+d-r$ in the leaf hyperplane
classes, zero in negative degree. Only powers $N_J+d_J$ with
$d_J\ge0$ survive projection. Since $\sum N_J=N$, this proves
\eqref{eq:diff}. For $N=d=0$ use the degree-zero convention.
\end{proof}
\subsection{A finite product on rooted trees}\label{sec:product}
Root a stable labelled tree $T$ at the vertex $o$ carrying $i$.
At $v$ let $\psi_v$ be the cotangent class of its incoming flag
(the mark $i$ at $o$). Write $T_v$ for its subtree, $J_v$ for
the original labels there other than $i$, and put
\[
 B_v=k(|J_v|-1)-\wt(J_v),\qquad
 H_v(b,u)=\prod_{\ell=b}^u(1+\ell\psi_v)^{-1}.
\]
Distribute $N$ among the vertices as nonnegative integers $y_v$.
Set $X_v=\sum_{w\in T_v}y_w$ and $b_v=B_v-X_v$, so $b_o=m_i$.
Retain only distributions with $b_v>0$ for $v\ne o$. Then
\begin{equation*}\tag{12.3a}\label{eq:tree}
 \sC_n=\sum_{T,y}\Big(\prod_{v\ne o} b_v\Big)
   \zeta_{T*}\bigotimes_{v\in T} H_v(b_v,b_v+y_v).
\end{equation*}
Indeed multiply by $1+m_i\psi_i$. Terms with $y_o>0$ become
exactly the sum for $m_i+1$ by decreasing $y_o$ by one.
When $y_o=0$ the root factor cancels. The branches then give
the star terms of \eqref{eq:diff}, since their totals are
$B_J-b_J$ and sum to $N$. The isolated root contributes $1$
when $N=0$ in this step. For $n=3$ the sole tree has one vertex
and $\psi_i=0$, giving $1$ for every $N$. This proves the formula
by induction in lexicographic order on $(n,N)$. Labelled stable
trees have no automorphisms.

Group by the branches at the root. Write $a=m_i$, $U=B_o$,
$T_\Gamma=k(|A|+r-2)-\wt(A\setminus\{i\})$ and
$u=T_\Gamma+\sum_J b_J=a+y_o$. In the star notation this gives
\begin{equation*}\tag{12.3b}\label{eq:product}
 \sC_n(a)=H_i(a,U)+\sum_\Gamma\zeta_{\Gamma*}
 \sum_{\substack{1\le b_J\le B_J\\u\ge a}}
 H_i(a,u)\otimes\bigotimes_J b_J\sC_J(\wt_J,b_J).
\end{equation*}
Here $H_i$ denotes the root product, taken on the center inside
the sum. In particular its last factor is included. The coefficient
of $\psi_i^j$ in $H_i(a,u)$ is polynomial of degree at most $2j$
with leading part $(-(u^2-a^2)/2)^j/j!$. Indeed its logarithmic
generating series is $\sum_{\ell\ge1}(-1)^\ell\psi_i^\ell
\sum_{v=a}^u v^\ell/\ell$, and only $\ell=1$ attains degree $2\ell$.

\begin{proof}[Proof of Proposition~\ref{thm:walls}]
For a fixed tree let $P_v(x)$ be the sum on $T_v$ with $X_v=x\ge0$,
omitting the condition $b_v>0$ and the factor $b_v$ at its top.
Thus $b_v=B_v-x$ can be arbitrary. An antichain $A$ is a set of
vertices, no one below another. Write $B_A=\sum_{w\in A}B_w$.
We expand
\begin{equation}\label{eq:knot}
 P_v(x)=\sum_A\mathbf1_{x\ge B_A}P_{v,A}(x)
\end{equation}
over antichains of proper descendants, including the empty one.
Once the comparisons below are fixed, the coefficients are
polynomials in $x,\wt,k$ with values in the Chow ring of the
vertex product. For a terminal vertex use $H_v(B_v-x,B_v)$.

For a child $w$ of $v$, its contribution at total $q\ge0$ is
exactly
\begin{equation}\label{eq:cut}
 (B_w-q)\!\sum_{A:\,B_A<B_w}
  \big(\mathbf1_{q\ge B_A}-\mathbf1_{q\ge B_w}\big)P_{w,A}(q).
\end{equation}
All retained thresholds are nonnegative by construction. The
first indicator keeps $A$ and the second replaces it by $\{w\}$.
Take the union over children. Translate each child total by its
chosen threshold. The resulting nonnegative variables $z_j$ sum
to at most $x-B_A$ for the union $A$, and the unused amount is
$y_v$. Multiply by $H_v(B_v-x,B_v-x+y_v)$ and sum by
\[
 \sum_{\sum z_j\le l,\ z_j\ge0}\prod_{j=1}^r\binom{z_j}{p_j}
 =\binom{l+r}{r+\sum p_j}\qquad(l\ge0).
\]
This proves \eqref{eq:knot}. Each edge adds one linear factor
and one summation, hence at most two degrees. A power $\psi_v^j$
adds at most $2j$. Gluing adds one codimension per edge, giving
the bound $2d$.

The only comparisons are $B_w-B_A$ at internal steps and
$N-B_A$ at the root. With $L=J_w\setminus\bigcup_{a\in A}J_a$
and $I=[n]\setminus\bigcup_{a\in A}J_a$, respectively, these are
\[
 k(|L|+|A|-1)-\wt(L),\qquad k(|I|+|A|-2)-\wt(I).
\]
Hence only \eqref{eq:arrangement} can cut the interior.
An internal equality cancels the two indicators in \eqref{eq:cut}
identically. For nonempty $A$ we have $P_{v,A}(B_A)=0$ by
induction. All slacks are zero there, and a child carrying a
cut contributes either a zero edge factor or a zero threshold
value from below. Thus at $N=B_A$ a nonempty root cut contributes
zero. The empty cut includes $N=0$ throughout. Either adjacent
choice therefore computes the actual sum even at simultaneous
equalities.
\end{proof}

\smallskip\noindent\emph{A factor at zero remaining degree.}
On each chamber meeting $N=0$ in a facet we have
$\binom{N+d}{d}\mid P_{n,d}$. Indeed near a general point of the
facet each nonroot $B_v$ is either negative or greater than $N$.
Thus each contributing tree uses the entire allocation simplex.
The coefficient of $\psi_v^j$ in $H_v(b,b+y)$ is divisible by
$\binom{y+j}{j}$. At $y=-1,\ldots,-j$ the polynomial continuation
of the product is $\prod_{\ell=b+y+1}^{b-1}(1+\ell\psi_v)$, of
degree less than $j$, by the product recurrence.
Expand the tree weight in products of
$\binom{y_v+j_v}{j_v+h_v}$, $h_v\ge0$, which form a basis for
multiples of these factors. Since $\sum_v j_v+|E(T)|=d$,
summing over $\sum y_v=N$ gives $\binom{N+d}{d+\sum h_v}$
by the binomial series, proving divisibility.

In comparison with Nguyen's fully prescribed case
\cite{NguIC,NguVol}, the free zeros here are distributed over
the vertices.

\section{The discrete star formula on the sphere}\label{sec:volume}
Write $P_n$ for the total chamber polynomial of $\sC_n$ and
$[P_n]_W=\jump P_n$ with the same order of subtraction as in
Section~\ref{sec:formula}. Fix a generic interior facet $W$ of
\eqref{eq:arrangement} and set
\[
 R=h-|I|+2,\qquad s=hk-\wt(I).
\]
Use unordered partitions $\mathcal P$ of $I^c$ into $R$ blocks
$J$ with $|J|\ge2$ and $t(J)<|J|-1$. If $R<1$ the list is empty.
The center has labels $I$ and one flag per block, hence $h+2$
special points. Write $\zeta_{\mathcal P}$ for gluing this star.
Let $P_J^0$ be the polynomial on the leaf with labels $J$ and
a small positive last angle. Use its polynomial extension to
evaluate at negative last orders. For the center take $P_C$
near $(t_I,0)$ with positive flag angles and total below $h$.
This chamber is unique. At a generic point only the full set $I$
among its nonempty subsets has integral sum, and all sums
containing $I$ stay below $h$ on this approach.

\begin{theorem}[The star formula]\label{thm:star}
With $k$ implicit, the complete correction is
\begin{equation}\label{eq:star}
 [P_n]_W=-\sum_{\mathcal P}\zeta_{\mathcal P*}
 \sum_{\substack{z_J\ge1\\ \sum z_J\le s}}
 P_C(\wt_I,z)\otimes
 \mathop{\otimes}_{J\in\mathcal P}z_J P_J^0(\wt_J,-z_J).
\end{equation}
The inner sum denotes polynomial summation from $s\ge0$.
In codimension $d$ put $e=\max(0,d-D+h-1)$. Each component is
divisible by $\binom{s+R+e}{2R+e}$ if $R\ge1$.
For a nonempty list the first nonzero codimension is $R$, with
correction $-\binom{s+R}{2R}\sum_{\mathcal P}\zeta_{\mathcal P*}1$.
\end{theorem}

On the side $s\ge0$ the remaining degree at the center is
$s-\sum z_J$. Its zero face is included in the summation.

\begin{proof}
Root at $i\in I$. Internal comparisons in \eqref{eq:cut} do not
involve $m_i$, so none changes at the generic wall. By the root
comparison in the preceding proof the terms that disappear as
$m_i$ increases are exactly the antichains with $N-B_A=s$.
Their subtrees partition $I^c$ into $R$ blocks $J_w$ with
$B_w>0$ and $|J_w|\ge2$. This explains the outer minus sign.

At each cut vertex $w$ write $q=B_w+z_w$ in the second indicator
of \eqref{eq:cut}. Its signed edge factor is $z_w$. The remaining
sum $\sum_{A':B_{A'}<B_w}P_{w,A'}(B_w+z_w)$ is the continuation
of $P_w(q)$ from just below $B_w$, hence the contribution of that
subtree at incoming order $-z_w$. Indeed at a generic wall all
these internal thresholds stay separated from $B_w$ after
division by $k$. The uncut vertex allocations and the $z_w$
are nonnegative and sum to $s$.

Replace the cut subtrees by flags of orders $z_w$. For any
remaining nonroot vertex $v$, let $A_v$ be the cuts below it.
Its new capacity and new subtree total are respectively
\[
 B'_v=B_v-B_{A_v}-\sum_{w\in A_v}z_w,\qquad
 X'_v=X_v-B_{A_v}-\sum_{w\in A_v}z_w .
\]
Thus its order and its local product are unchanged. For small
$s/k$ the condition $B'_v>X'_v$ is equivalent to the selected
comparison $B_v>B_{A_v}$, since $X'_v+\sum_{w\in A_v}z_w\le s$
and the normalized difference stays away from zero. If no
original labels remain below $v$, stability gives at least two
flags and the difference is at least $k$. The root order is
still $m_i$. Consequently the remaining sum is precisely
\eqref{eq:tree} on the center with total $s-\sum z_w$, including
zero. Conversely gluing the chosen subtrees to the marked flags
recovers the unique tree with its antichain. Summing over trees
gives \eqref{eq:star} by the closed-chamber formula, first on
lattice points in an open rational cone and then polynomially.

The center has dimension $h-1$, so the leaves have total dimension
$D-R-(h-1)$. For leaf codimensions $d_J$ the central codimension
is therefore $c=d-R-\sum_Jd_J\ge\max(0,d-D+h-1)=e$.
By genericity the central chamber meets its zero-area face in a
facet. In the central polynomial with remaining degree $x$ we
can thus divide out $\binom{x+e}{e}$ by the divisibility proved
in Section~\ref{sec:product}. Substitute $x=s-\sum_J z_J$ and,
holding $s$ fixed, expand the remaining summand in the basis
$\prod_J\binom{z_J}{b_J}$. Each $b_J\ge1$ because the leaf factors
still contain $\prod_J z_J$. Summing with weight $\binom{x+e}{e}$
gives $\binom{s+R+e}{R+e+\sum_J b_J}$ by the binomial series.
This proves the divisibility. In codimension $R$ we have $e=0$
and all $b_J=1$. A nonempty sum of these strata
pairs positively with an ample power.
\end{proof}

\smallskip\noindent\emph{Integer factors at finite order.}
Fix an open chamber and put $p_i=\lfloor t_i\rfloor$ at any
interior point. Its polynomial $(-1)^D\int P_{n,D}$ is divisible by
\[
 \prod_i\prod_{j=1}^{p_i}(m_i-jk).
\]
Keep the $p_i$ fixed when evaluating on the closure. The example
after Corollary~\ref{cor:endpoint} shows why this matters.

For $1\le j\le p_i$ decrease $t_i$ to $j$ along the path of
Section~\ref{sec:cutwalls}. On a relatively open part of the
terminal facet with positive angles, each rational point gives
vanishing on all sufficiently large integral multiples by
\eqref{eq:testclass} and the rank bound following \eqref{eq:sign}.
Polynomiality along rays and density give the factor $m_i-jk$
on the last chamber. On the return path every contributing star
has $i$ on a smaller center, with $t_i>j$ at the crossing. In top
degree \eqref{eq:star} uses only top degrees at the vertices.
By induction on $n$ the central factor is divisible by $m_i-jk$,
independently of the summation variables. Polynomial summation
preserves this factor. The case $n=3$ is vacuous, and the distinct
linear factors are relatively prime.

For instance in the setting of Example~\ref{ex:contact} on the
sphere, if $|I^c|=2$, the leaf contributes $1$ and the center
has only the isolated root when rooted at the flag. With $\psi$
its cotangent class and $H$ the corresponding product,
\[
 [P_n]_W=\zeta_*\frac{H(1,s)-1}{\psi}.
\]
Divide the formal series before truncation. Indeed
$-z\psi H(z,s)=H(z,s)-H(z+1,s)$ telescopes. In top degree the
integral is $(-1)^h\left\{\begin{smallmatrix}s+h\\s\end{smallmatrix}\right\}$
for integral $s\ge0$, since the complete homogeneous function
of degree $h$ on $1,\ldots,s$ is this Stirling number of the
second kind by the defining recurrence.
\subsection{Recovering the limiting jump}\label{sec:compute}
Let $s_{n,d}(t)$ denote the degree $2d$ part of $P_{n,d}$
at $(t,1)$, $s_n=\sum_d s_{n,d}$. On a common rational face
the chamber formulas agree on every positive integral multiple
of each lattice point. Comparing powers of the multiplier and
using density gives common traces for each homogeneous part.
Finiteness of the chambers gives
$k^{-2d}\sC_{n,d}=s_{n,d}(\wt/k)+O_n(k^{-1})$ uniformly on the
closed simplex, in any norm on the finite dimensional Chow group
\cite{Keel}. We have
\begin{equation}\label{eq:volume}
 \V_n(t)=(-1)^D\int_{\Mb_{0,n}}s_{n,D}(t)
\end{equation}
by Theorem~\ref{thm:comparison} and \eqref{eq:testclass}. In particular the right side uses
continuous traces at cusps.

In \eqref{eq:tree} set $k=1$, $\wt=t$, put $y_v=Vz_v$ and
$b_v=B_v-V\sum_{w\in T_v}z_w$. On the fixed simplex
$\Delta_T=\{z_v\ge0:\sum_v z_v=1\}$ use nonroot coordinates,
with unit mass for the isolated root. Then for $V>0$
\[
 \frac{s_{n,d}}{V^d}=\sum_T\zeta_{T*}\int_{\Delta_T}
 \prod_{v\ne o}(b_v)_+
 \left[\bigotimes_v\exp\!\big(-z_v(b_v+Vz_v/2)\psi_v\big)
 \right]_{d-|E(T)|}\dif z ,
\]
where the subscript selects codimension, with negative parts zero.
Indeed each edge supplies a linear factor and a Riemann sum,
and the leading vertex products give the exponentials. The positive
parts impose all incoming constraints with zero weight at equality.
The integrands are uniformly Lipschitz in the parameters and simplex
coordinates, so the quotient extends Lipschitz continuously to $V=0$.
In particular $s_{n,d}=O(V^d)$ and the chamber polynomial is divisible
by $V^d$ on each chamber meeting that face in a facet.
Corollary~\ref{cor:endpoint} identifies the value of the quotient
at every rational point of this face.

We check that the leading part of Theorem~\ref{thm:star}
recovers Proposition~\ref{prop:cutwall}. For $g=0$ the genus
identity in \eqref{eq:quotientdata} forces all genera to vanish
and $r_j=1$ for every $j$. Thus $R=r_W$, and the quotient
graphs are exactly the stars indexed by $\mathcal P$, with
trivial automorphism groups. In \eqref{eq:star}, dividing by
$k^{2d}$ in codimension $d$ leaves $k^{-2R}$ after taking the
leading terms at the vertices. One power of $k^{-1}$ per edge
changes $z_J$ to $y_J=z_J/k$ and one gives the Riemann sum
measure. The negative arguments on the leaves are evaluations
of fixed polynomials, so this passage to leading terms holds
there as well. Passing from $s_{n,d}$ to $[U_d]$ contributes
$(-1)^d$, whereas the vertex signs multiply to $(-1)^{d-R}$.
The resulting sign including the minus in \eqref{eq:star} is
$(-1)^{R+1}$. For a nonempty list we thus obtain in top degree
\begin{equation}\label{eq:scalarjump}
 \jump\V_n=(-1)^{R+1}\sum_{\mathcal P}
 \int_{\substack{y_J>0\\\sum y_J<u}}
 \V_{h+2}(t_I,y)\prod_{J\in\mathcal P}
       y_J\V_J^0(t_J,-y_J)\prod_J\dif y_J .
\end{equation}
This is \eqref{eq:cutwall}, including its noncancellation
criterion. The leading term of $\binom{s+R}{2R}$ also agrees
with the coefficient in \eqref{eq:lowestjump}. In top degree
the central dimension is $h-1$. Its volume is
$O((u-\sum y_J)^{h-1})$ by the preceding estimate, so the
sphere volume jump is divisible by $u^{2R+h-1}$. We determine
when this bound is sharp in Section~\ref{sec:rationalcontact}.

Start in a chamber near the origin with $s_n=e^{-\Theta}$ by
\eqref{eq:small}, and cross the facets of a generic path to the
target. Both center and leaves have fewer labels than the parent.
The integrals of monomials are given by
$\int_{\sum y\le u}\prod y_J^{a_J}\dif y
=u^{R+\sum a_J}\prod a_J!/(R+\sum a_J)!$ on the positive orthant.
This proves termination over the rationals.
\subsection{Evaluation along one coordinate}
Fix all angles except $a=t_i$. In the notation of
Section~\ref{sec:product} replace $k$ by one and the orders by
angles, so $U=n-2-t([n]\setminus\{i\})$ and $u=T_\Gamma+\sum b_J$.
Group the tree integral by the branches at the root. Each branch
has total allocation $|J|-1-t(J)-b_J$ and the root has $u-a$.
These variables give a triangular change of absolute determinant
one in the original $y$ coordinates. Thus
\[
 s_n(a)=e^{-(U^2-a^2)\psi_i/2}+\sum_\Gamma\zeta_{\Gamma*}
 \int_{\substack{0<b_J\le |J|-1-t(J)\\u\ge a}}
 e^{-(u^2-a^2)\psi_i/2}\otimes
 \bigotimes_J b_J s_{|J|+1}(t_J,b_J)\prod_J\dif b_J .
\]
This is also the leading part of \eqref{eq:product}.
At $a=U$ every integration region has volume zero, giving
$s_n(U)=1$ as a polynomial trace at zero area. Slicing in $u$
and differentiating for $0<a<U$ yields
\begin{equation}\label{eq:ode}
 \partial_{t_i}s_n=t_i\psi_i s_n-
 \sum_{\Gamma}\int_{\mathcal D_\Gamma}
 \Big(\prod_J b_J\Big)\zeta_{\Gamma*}
 \left(1\otimes\mathop{\otimes}_J s_{|J|+1}(t_J,b_J)\right)\dif b'.
\end{equation}
Here $\mathcal D_\Gamma$ means $0<b_J\le |J|-1-t(J)$ and
$\sum b_J=t(A)-(|A|+r-2)$. Use any $r-1$ coordinates, with unit
mass for a feasible point when $r=1$. The slicing coordinate $u$
has Jacobian one. The slice integral is continuous even on walls.
Indeed, for $r\ge2$ its moving box boundaries have measure zero in
the slice, so bounded convergence applies, also when a box collapses.
For $r=1$ the factor $b_J$ kills the lower endpoint, and the upper
endpoint would force $a=U$. This proves \eqref{eq:ode} also along
paths contained in walls and extends \cite[(13)]{Sau} on the sphere.

Set $j_\Gamma=|A|+r-3$ and let $F_\Gamma$ be the convolution of
$b\V_{|J|+1}(t_J,b)$ over the leaves, extended by zero outside
$0<b<|J|-1-t(J)$. Write
$A_j=(-1)^{D-j}\int\psi_i^j s_{n,D-j}$, so $A_j(U)={\bf1}_{j=D}$.
For $\V_n=A_0$ only the power $j_\Gamma$ of the central cotangent
class contributes in the integral formula, with integral one.
Since $D=j_\Gamma+r+\sum_J(|J|-2)$ we obtain
\begin{equation}\label{eq:backward}
 \V_n(a)=\frac{((U^2-a^2)/2)^D}{D!}
 +\sum_\Gamma(-1)^r\int_a^U
   \frac{((u^2-a^2)/2)^{j_\Gamma}}{j_\Gamma!}
      F_\Gamma(u-T_\Gamma)\,\dif u .
\end{equation}
This recursion uses only volumes with fewer marks and the
initial value $\V_3=1$. At a cusp use the common traces.
No data from unknown chambers of $\V_n$ are needed.
\subsection{Exact volume contact for a rational center}\label{sec:rationalcontact}
At a generic point $t^*$ of an active facet as in
Theorem~\ref{thm:activeall} put
\[
 a=|I|,\quad R=r_W=h-a+2,\quad d=h-1,\quad
 p_i=\lfloor t_i^*\rfloor,\quad q=\sum_{i\in I}p_i .
\]
By \eqref{eq:quotientdata}, $g_0\le g$ and $r_W-2g_0\ge1$.
Thus if $g=0$ or $R\le2$, each center is rational with $R$
incident edges. Collect the outer volumes in
\[
 S_W=\sum_Q\frac{1}{|\Aut Q|}
       \prod_j\V_{g_j,|J_j|+r_j}(t^*_{J_j},0^{r_j}).
\]
The summands have the same strict sign by \eqref{eq:sign}.
For $g=0$ the indexing graphs are the stars associated with
the partitions in \eqref{eq:scalarjump}.

\begin{theorem}[Order of the signed volume jump]\label{thm:rationalcontact}
Assume $g=0$ or $r_W\in\{1,2\}$. Along any transverse line
through $t^*$ parametrized by $u=h-t(I)$, the first nonzero
power in $\jump\V_{g,n}$ has exponent
{\upshape
\[
 L=2R+d+\kappa,\qquad
 \kappa=\begin{cases}
 a-2 & a\ge2,\ q=R-1,\\
 0 & \textup{otherwise}.
 \end{cases}
\]}
Thus $L>2R+d$ precisely when
$a\ge3$ and $\sum_{i\in I}\{t_i^*\}=a-1$.
\end{theorem}

\begin{proof}
\emph{The trace.} On the zero-area face $\sum t_i^*=n-2$ of a
sphere, write $D=n-3$. Root at a marking $i$ on vertex $o$. With
$d_v=n_v-3$ (here $n_v$ counts markings and node branches),
$0^0=1$, and $B_v=|J_v|-1-t^*(J_v)$ for the labels $J_v$
below $v\ne o$, we have
\begin{equation}\label{eq:flattrace}
 W_n(t^*)=D!\lim_{V\downarrow0,\ t\to t^*} V^{-D}\V_n(t)
 =\sum_T(-1)^{|E(T)|}(t_i^*)^{d_o}
                      \prod_{v\ne o}(B_v)_+^{d_v+1}.
\end{equation}
Indeed set $V=0$ in the fixed-simplex formula of
Section~\ref{sec:compute}. Each local top cotangent integral is
one. Since $\sum_v d_v+|E(T)|=D$, the simplex integral of
$\prod_v z_v^{d_v}/d_v!$ is $1/D!$.
This gives continuity and independence of the root. For $n>3$,
suppose one angle is zero and root the tree at that marking.
Only a trivalent root can contribute. Two outgoing branches would
have capacities summing to $-1$. Hence the root carries one
other mark $j$ and one branch of capacity $t_j-1>0$. Deleting
the root turns the incoming flag of this branch into a mark of
angle $t_j-1$, leaving a factor $-(t_j-1)$. Thus
\begin{equation}\label{eq:zeroerase}
 W_n(0,t)=-\sum_{t_j>1}(t_j-1) W_{n-1}(t_{\widehat j},t_j-1),
 \qquad W_3=1.
\end{equation}

\emph{Strict sign.} For positive nonintegral limiting angles,
$W_n$ has strict sign $(-1)^{\sum\lfloor t_i^*\rfloor}$.
On a fixed smooth sphere take
the round probability $\sigma$ and use chordal distance $[x,x_i]$.
Put $R_t=\sigma\prod_i[x,x_i]^{2(t_i-1)}$. Off the marks
$\dc\log R_t=V\sigma$ in density coordinates. Writing
$\rho_t\dA=e^wR_t$ gives
\[
 \dc w=V(e^wR_t-\sigma),\qquad \int e^wR_t=1 .
\]
Put $\mu_t=e^wR_t$ and $c=\int w\sigma$. Jensen gives
$c\le-\int\log(R_t/\sigma)\sigma=O(1)$. The mean-zero Green
kernel of $\sigma$ is bounded above, so $w-c=V\int G_C(\cdot,y)
\dif\mu_t(y)\le CV$. Thus $\mu_t$ is bounded in $L^p$ for some
$1<p<2$ since all limiting angles are positive. The same Green
formula now gives $\|w-c\|_\infty=O(V)$ by H\"older. Normalizing,
we obtain $\mu_t\to\rho_*\,\dA=R_{t^*}/\int R_{t^*}$ in $L^p$
and smoothly off the marks by interior estimates.

For a fixed representative $b$ off the marks write $f=f_b$,
$\eta=\eta_b$ as in \eqref{eq:kerneltest}. On the whole sphere
\[
 \partial_z\eta=\rho_t f,\qquad
 \bar\partial f=A_b+\pi V\eta,\qquad \int f\dif\mu_t=0
\]
by logarithmic cutoffs and optimality against constants. At
fixed $t$ the cutoff error in the first equation is bounded by
$C\|\eta\|_2\|\dif\chi\|_2\to0$.
Choose $2<r<2p/(2-p)$. There are no antiholomorphic one-forms,
so $\|\eta\|_r\le C\|\eta\|_{W^{1,p}}\le C'\|f\|_\infty$.
The second equation, modulo constants, bounds the oscillation
of $f$ by $C_b+CV\|\eta\|_r$. The mean condition gives the
same bound for $\|f\|_\infty$. Absorb the last term for small $V$.
Since $A_b$ is uniformly bounded on its fixed compact support,
the second equation now bounds $f$ in $W^{1,r}$. Compact embedding
gives $f\to f_*$ uniformly and $\eta\to\eta_*$ in $L^r$, since
the limiting equations determine first $f_*$ and then $\eta_*$
uniquely. For every smooth Beltrami tensor $c$ compactly supported
off the marks, $A_{c,t}$ converges smoothly on the support of $c$. Thus
\eqref{eq:kerneltest} passes to the limit for every such $c$.
If $b$ lies in the kernel of the limiting form, this gives
$\bar\partial(\eta_*/\rho_*)=b$ distributionally off the marks.
The argument of Section~\ref{sec:signature} then gives trivial
kernel since no $t_i^*$ is integral.
Now use $\Omega=V\ff(G)/(2\pi)$, the fixed
sign in \eqref{eq:sign} and Fatou's lemma on one compact coordinate
ball to obtain the strict sign of the trace.

\emph{The ordinary terms.} In \eqref{eq:cutwall} denote the
flag angles by $z_v$ and set $s=u-\sum z_v$. When $a=1$,
\eqref{eq:zeroerase} gives $W_{h+2}(h,0^R)=(-1)^d d!$.
For $a\ge2$ the fractional parts sum to an integer in $[1,a-1]$,
so $q\ge R-1$. If $q\ge R$, remove the $R$ zero flags by
\eqref{eq:zeroerase}. At each step some angle exceeds one.
Lowering it by one preserves positivity and nonintegrality,
and the floor sum drops by one. The terminal lists have $a\ge3$ positive
nonintegral entries and all terms have the same strict sign.
In both cases the center starts with $s^d W_{a+R}(t_I^*,0^R)/d!$.
Integration gives
\[
 [u^{2R+d}]\jump\V_{g,n}
 =(-1)^{R+1}S_W W_{a+R}(t_I^*,0^R)/(2R+d)! .
\]

\emph{The exceptional terms.} Let $a\ge2$, $q=R-1$, $m=a-2$.
Then $\delta_i^*=1+p_i-t_i^*>0$ and $\sum_i\delta_i^*=1$, so
the whole small simplex in \eqref{eq:cutwall} lies in the region
of Appendix~\ref{app:contact}. We use the independently proved
formula \eqref{eq:positiveproduct}. Its area factor $\mathcal P_{m,R}(s,Y)$,
where $Y=\sum z_v$, is homogeneous of degree $d+m$ in $s,Y$.
After freezing the remaining factors at the wall we need
\[
 J_m(u)=\int_{Y<u}\mathcal P_{m,R}(u-Y,Y)\prod_{v=1}^R(z_v\,\dif z_v)
 \qquad(z_v>0).
\]
The simplex integral and the recursion in the appendix give
\begin{equation}\label{eq:jointcount}
 J_0(u)=\frac{u^{3R-1}}{(3R-1)!},\qquad
 J_{m+1}(u)=\int_0^u v J_m(v)\,\dif v .
\end{equation}
Indeed set $v=x+Y$ in the inner integral and use Fubini.
Thus $J_m$ is a positive multiple of $u^{3R+2m-1}=u^L$.
The remaining coefficient is nonzero since $S_W\ne0$ and all
binomial factors are positive. Varying those factors or the outer
volumes changes only higher orders.
\end{proof}

\ifdim\dimexpr\pagegoal-\pagetotal\relax<5\baselineskip\newpage\fi
\begin{proposition}[Exceptional coefficient]\label{prop:exceptional}
Under the hypotheses of Theorem~\ref{thm:rationalcontact},
if $a\ge2$ and $q=R-1$, the coefficient of $u^L$ is
\begin{equation}\label{eq:contactprod}
 \frac{S_W q!}{L!}\prod_{j=0}^{a-3}(3R+2j)
 \prod_{i\in I}\binom{t_i^*-1}{p_i}.
\end{equation}
\end{proposition}
\begin{proof}
The signs $(-1)^q$ and $(-1)^{R+1}$ cancel. By
\eqref{eq:jointcount}, the coefficient of $u^{3R+2m-1}$ in $J_m$,
multiplied by $(3R+2m-1)!$, starts at one and is multiplied by
$3R+2m$ on passing from $m$ to $m+1$.
\end{proof}
For example, on the eight-pointed sphere take four outer angles equal to
$1/101$ and $a=h=4$. All three pairings contribute, so $S_W=3$.
The same hyperplane gives different orders.
\[
 \begin{array}{c|c|c}
 t_I^*& q & \text{leading term of the jump}\\ \hline
 (13,6,5,4)/7&1&u^9/2940\\
 (9,10,3,6)/7&2&-u^7/48020
 \end{array}
\]
The first coefficient is $3(6/7)(6\cdot8)/9!$.
In the second row, \eqref{eq:zeroerase} and \eqref{eq:flattrace} give
\[
 W_6=2(2/7)(3/7)W_4((2,3,3,6)/7)=12/343,\qquad
 -\frac{3W_6}{7!}=-\frac{1}{48020}.
\]

\subsection{Examples and a truncation issue}
\begin{example}[A partially active hyperplane]\label{ex:partial}
For $n=5$ at $t_1=1$ one has $R=D=2$. Each admissible partition gives
a point, hence a correction $-\binom{m_1-k+1}{4}$ to $\int\sC_{5,2}$
and $-(t_1-1)^4/24$ to $\V_5$.
For the remaining angles $(12,13,14,15)/100$ all three pairings
work. For $(81,45,36,25)/100$ the first entry cannot be paired with
any other, so the hyperplane is inactive there. Both tuples avoid
all other integer subset walls. At $t_1=2$ the required three pairs
cannot be formed.
\end{example}

\begin{example}[A center with five special points]\label{ex:six}
On the six-pointed sphere set $t=(9/20,9/20,9/20,9/100,9/100,u)$ with
$0<u<2$. Write $e=\exp(-\kappa_1/2+\sum_i t_i^2\psi_i/2)$.
The divisor formula alone determines the pairing for every $u$. We obtain
\[
 P(u)=\int_{\Mb_{0,6}}\psi_6^2(s_6-e)
      =-\tfrac12(u-33/20)_+^2 .
\]
Indeed only the divisor correction in \eqref{eq:theta} contributes,
with a minus sign by Proposition~\ref{prop:classes}. The component
carrying $6$ must have dimension at least two, so stability forces
four labels against two. No opposite pair has sum exceeding one.
Among triples of fixed angles only the first three have sum greater
than one. Thus only the deficient subset $\{1,2,3,6\}$ survives
this pairing, with deficit $u-33/20$; other deficient subsets can
occur but pair to zero with $\psi_6^2$.
Here $\int_{\Mb_{0,5}}\psi_6^2=1$. In particular
$P(39/20)=-9/200$. This point is in an open chamber. Every
nonempty fixed subsum is $9m/100$ with $1\le m\le17$, and
neither $9m$ nor $195+9m$ is divisible by $100$. For $k=100r$
and $\wt=kt$, pairing the correction to the first three terms of
\eqref{eq:divexact} with $\psi_6^2$ gives exactly
$-\binom{30r}{2}$. This is a numerical pairing, not the full
divisor correction before pairing.

In \eqref{eq:ode} the ordinary term cancels in $P'$ since
$s_6-e$ has zero constant term. A center supporting $\psi_6^2$
needs at least five special points, leaving room for just one
leaf. The center $\{1,2,3,6\}$ and leaf $\{4,5\}$ give
$P'(u)=-(u-33/20)_+$. Both formulas persist if the two $9/100$
entries are replaced by $1/10$, by the same calculation on the
resulting walls.

Here $t_i<1/2$ for $i<6$, $u<2$ and $V>0$, as required in
\cite[\S2.3]{Sau}. Restricting the center to at most four special
points in the passage from (13) to (14) there would give $P'=0$ and
(14) would give $P=0$. The discrepancy concerns that simplification
of the class recursion and is independent of the comparison of
currents.
\end{example}

\subsection{Finite-order classes on the zero-area face}
At $N=0$ the finite sum and the limiting integral have the same
tree weights up to a single factor depending on the codimension.
This statement concerns Chow classes and requires no hyperbolic
metric on the zero-area face.

\begin{corollary}\label{cor:endpoint}
Let $g=0$, $n\ge3$ and $D=n-3$. Take integers $k\ge1$ and
$m_i\ge0$ with $\sum_i m_i=k(n-2)$ and put $t^*=\wt/k$.
For $0\le d\le D$ we have in $A^d(\Mb_{0,n})_{\mathbb R}$
\begin{equation}\label{eq:endpoint}
 k^{-d}\sC_{n,d}(\wt,k)
 =d!\lim_{\substack{t\to t^*,\ t_i\ge0\\ V>0}}
           \frac{s_{n,d}(t)}{V^d}.
\end{equation}
In particular, simultaneous multiplication of the orders and $k$
by a positive integer $a$ multiplies the class by $a^d$.
The identity includes zero entries and intersections of walls.
\end{corollary}

\begin{proof}
Use the same root marking $i$ in \eqref{eq:tree} and in the
fixed-simplex formula of Section~\ref{sec:compute}. Put
\[
 b_o^*=t_i^*,\qquad
 b_v^*=|J_v|-1-t^*(J_v)\quad(v\ne o).
\]
Since $N=0$, every $y_v$ is zero and the incoming orders in
\eqref{eq:tree} are $kb_v^*$. If a nonroot $b_v^*\le0$, the
tree is absent from the finite sum and its limiting weight is
zero. Otherwise each edge contributes $kb_v^*$ at its child
and each vertex contributes $(1+kb_v^*\psi_v)^{-1}$.

Choose powers $j_v\ge0$ with $|E(T)|+\sum_v j_v=d$. After division
by $k^d$ the contribution before gluing is
\[
 \left(\prod_{v\ne o} b_v^*\right)
 \bigotimes_v(-b_v^*\psi_v)^{j_v}.
\]
In the limit of the fixed-simplex formula each $b_v$ tends to
$b_v^*$ uniformly in $z$. Expanding the exponentials gives the
same tensor multiplied by
\[
 \int_{\Delta_T}\prod_v\frac{z_v^{j_v}}{j_v!}\,\dif z
 =\frac{1}{(|E(T)|+\sum_v j_v)!}=\frac1{d!}.
\]
Here we use Lebesgue measure in the nonroot coordinates and unit
mass for a singleton. Continuity on the compact simplex justifies
passage to the limit even when some $b_v^*$ vanish. Gluing and
summing prove \eqref{eq:endpoint}.
\end{proof}

Taking the top integral in \eqref{eq:endpoint} and using
\eqref{eq:volume} and \eqref{eq:flattrace} gives
\[
 (-1)^D\int_{\Mb_{0,n}}\sC_{n,D}(\wt,k)=k^D W_n(t^*).
\]
At $t^*=(n-2,0,\ldots,0)$, repeated use of \eqref{eq:zeroerase}
gives $W_n(t^*)=(-1)^D D!$. In particular the signed integral
for $n=4$, $k=1$ and $\wt=(2,0,0,0)$ is $-1$. Recomputing
the floors at this endpoint would introduce a spurious factor
$m_1-2k$ and incorrectly give zero.

\appendix
\section{Moments by concentration of zeros}\label{app:moments}
\begin{proof}[Proof of Lemma~\ref{lem:moments}]
Work on a relatively compact smooth family chart, with a smooth
fiber distance and a smooth probability form $\sigma$.
Give $\logcan$ and $\cO(x_i)$ smooth metrics with vertical
curvatures $K\sigma$ and $\sigma$ by the fiberwise Poisson
equation. The resulting metric $h_{0,k}$ on $L_k$ has curvature
$N\sigma$ on each fiber. Write $A(q)=\int_C|q|^{2/k}$ and use
the $\sigma$-mean-zero Green kernel $G_C$ of \eqref{eq:green} to put
\[
 |q|_{h_{0,k}}^{2/k}=a_*(q)\exp\!\left(k^{-1}
                    \sum_{\ell=1}^N G_C(\,\cdot\,,Y_\ell)\right)
\]
for nonzero $q\in E=H^0(C,L_k)$, with $a_*(0)=0$. All constants are uniform on
the chart, with $N/k$ bounded above and away from zero.
Off the marked disks the area density is comparable to the left
side, and in a marked disk there is the additional factor
$|z|^{2(m_i/k-1)}$. On a fixed unmarked disk every Green kernel
has average bounded below uniformly in its pole. Jensen gives
$A(q)\ge c a_*(q)$. The kernel upper bound then gives $\rho_q\le C$
off the disks and $\rho_q\le C|z|^{-2}$ in them. If $q$ vanishes
in $L_k$ to order at least $\epsilon k$ at every mark, the
corresponding kernels supply an extra $|z|^{2\epsilon}$ there,
so $A(q)\le C_\epsilon a_*(q)$.

\smallskip\noindent\emph{A projective estimate.}
Suppose $E=U\oplus W$ is a complex linear splitting with
$0<j=\dim W\le m$. For $q=u+w\ne0$ set
\[
  a=k\log A(q),\quad a_0=k\log\max\{A(u),A(w)\},\quad x=A(w)/A(u)\ \ (x=+\infty\text{ if }u=0).
\]
Subadditivity for $k\ge2$ gives $|A(q)-A(u)|\le A(w)$.
For $0<t<1/8$ we claim
\begin{equation}\label{eq:tube}
  \Pr_{\alpha_k^m}(x\le t)\le \binom mj (8t)^j .
\end{equation}
Put $p=8t$ and take plurisubharmonic weights
\[
 B=k\log\max\{A(w),tA(u)\},\qquad
 b=(1-p)a_0+pB-pk\log(2t).
\]
For $x\le t$ and $x=4t$, respectively, $b-a_0$ is $-pk\log 2$
and $pk\log 2$. Since $k\log(1-x)\le a-a_0\le k\log(1+x)$
there, $a>b$ on the inner set and $a<b$ on the outer boundary.
On $x<4t$ replace $b$ by $\max(a,b)$. The total top mass
there is unchanged, since the difference of powers is $\dc$ of
a compactly supported current by telescoping \cite{BT}.
Consequently the left side of \eqref{eq:tube} is bounded by
$\int_{x<4t}(\dc b)^m$. On the tube $a_0$ comes from
$\PP U$ of dimension $m-j$, so only terms with at least $j$
factors $\dc B$ survive. Each mixed mass is at most one since
$a_0$ and $B$ are globally continuous weights in the hyperplane
class.
Thus the probability is bounded by $\Pr(H\ge j)$ for
$H\sim{\rm Bin}(m,p)$, hence by $\EE\binom Hj=\binom mj p^j$.

\smallskip\noindent\emph{Many zeros in a disk.}
In the rest of this proof $r$ denotes a disk radius. Put $P=\lceil N/(2K)\rceil$ and $h=\lfloor P/2\rfloor$.
Let $Q_{y,r}$ be the Hermitian form averaging $|q|_{h_{0,k}}^2$
on the radius-$r$ disk at $y$ against normalized $\sigma$. If $P$
zeros lie within $2r$ of $y$, the Green formula gives
$Q_{y,r}(q)\le C^k a_*(q)^k r^{2P}$ by the logarithmic singularity.

Choose $z$ uniformly separated from $y$. The subspace
$H^0(C,L_k(-(N-h)z))$ has dimension at least $h+1-g$ by
Riemann--Roch. For every nonzero section there, $N-h$ zeros give bounded
kernel terms on the disk. The disk average of each remaining
kernel is at least $2\log r-C$, by rescaling and local integrability
of the logarithm uniformly in its pole. Jensen gives
$Q_{y,r}(q)\ge C^{-k}a_*(q)^k r^{2h}$. In this subspace impose
vanishing in $L_k$ to order at least $\lfloor h/(2n)\rfloor$
at each mark (no conditions if $n=0$). The resulting $W$ has
dimension $j\ge h/2+1-g$ and satisfies $A(w)\le C a_*(w)$ for
large $k$. It is proper since $L_k$ is generated at $z$.
Take $U$ to be its orthogonal complement for $Q_{y,r}$,
positive definite by unique continuation. For a section with
the indicated cluster, $Q_{y,r}(w)\le Q_{y,r}(q)$ gives
$A(w)\le C r^{2(P-h)/k}A(q)$. Thus for all sufficiently small $r$,
$A(u)\ge A(q)/2$ and $x\le C' r^{2(P-h)/k}$.
Apply \eqref{eq:tube} at this threshold and cover the curve
by $O(r^{-2})$ disks of radius $r$.
Any radius-$r$ disk is contained in a doubled disk of the cover.
If $N/k\ge v_0>0$, then $P-h\ge N/(4K)$ and $j\ge N/(16K)$
for large $k$. After the covering loss the exponent satisfies
\[
 \frac{2(P-h)j}{k}-2\ge\frac{v_0N}{32K^2}-2
 \ge c_1N,\qquad c_1=\frac{v_0}{64K^2},
\]
once $v_0N\ge128K^2$. Absorbing the binomial coefficient and
fixed factors gives
\[
 \Pr(\text{some radius-}r\text{ disk contains at least }P
       \text{ free zeros})\le C^N r^{c_1N}.
\]

\smallskip\noindent\emph{A lift off the exceptional event.}
Suppose $g>0$. For each holomorphic one-form $\eta$ of unit
$L^2$ norm, $|\eta(z)|^2\ge c r^{4g-4}$ at distance at least $r$
from its $2g-2$ zeros counted with multiplicity. Indeed, write
$\log|\eta|^2$ as a sum of Green kernels at the zeros, a uniformly
bounded smooth term and a constant. The constant is bounded below
by normalization, since the kernels are bounded above, and each
kernel is at least $2\log r-O(1)$ there. Outside the event above,
$K(P-1)<N/2$, so more than half the $Y_j$ avoid the $K$ disks about these zeros and
the markings. Choose $0\le\chi_r\le1$ zero within $r/2$ of the
marks and one beyond $r$, with $C^2$ norm $O(r^{-2})$. Thus
\[
 \frac1N\sum_j\chi_r(Y_j)|\eta(Y_j)|^2\ge c' r^{4g-4}.
\]
Use smooth bounded Beltrami representatives $b$ supported off the
marks for unit base directions. The differentiated Green formula
with smooth background bounds $a_q$ in local $L^s$, $1<s<2$,
including the marked logarithmic derivatives. Thus the obstruction
pairings in \eqref{eq:remainder} are bounded. Take $u$ to be a
combination of $\chi_r\eta_a^\sharp$ for an orthonormal basis
of forms, with conjugate metric duals. The matrix of the correction
in \eqref{eq:remainder} is $\pi N/k$ times the Gram matrix above.
Thus $\|u\|_{C^2}\le C r^{-(4g-2)}$ suffices to make
$\bar\partial R=A^q_{b-\bar\partial u}$ solvable. The mean-zero
solution satisfies $\|R\|_{W^{1,s}}\le C(1+\|u\|_{C^2})$.
It is holomorphic within $r/2$ of the marks, hence bounded by
$C r^{-1}\|R\|_2$ within $r/4$. Elsewhere $\rho_q\le Cr^{-2}$,
so $\int |R|^2\dif\nu_q\le C r^{-2}\|R\|_2^2$.
Use this solution with all point sources zero in
\eqref{eq:finitevar} for the representative $b-\bar\partial u$.
The lower bound $G_q(v,v)\ge-\|R\|_{\nu_q}^2$ and the
Teichm\"uller upper bound give
$\|G_q\|\le C r^{-(8g-2)}$. For $g=0$ take $u=0$ and fixed $r$
in the remainder estimate, with no exceptional event.
For $g>0$ we obtain $\Pr(\|G_q\|>T)\le C_2^N T^{-c_2N}$ for large
$T$, with $c_2=c_1/(8g-2)$. Choose $T_0$ with $C_2T_0^{-c_2/2}<1$.
The constants $C_2,T_0$ may depend on the chart, whereas
$c_2N/2>2D$ holds for all charts once $k$ is sufficiently large.
For fixed $s>0$ and $c_2N/2>s$ integration gives
\[
 \EE_k\|G_q\|^s
   \le T_0^s+\frac{sT_0^{s-c_2N/2}}{c_2N/2-s}.
\]
\end{proof}

\section{A Hermitian comparison near the boundary}\label{app:metric}

We give the sphere estimate used in Section~\ref{sec:tail} and
then prove Lemma~\ref{lem:model}.

\subsection{A sphere estimate}
Let $F=k^{-1}\dc\log\|q\|^2+\lambda H$ be semipositive for a smooth
Hermitian norm on $\mathcal E_k$. A holomorphic frame normal at
a given base point splits $F$ there into the vertical Fubini--Study
form divided by $k$ and a horizontal form $B_z$, where $z$ is a
unit vector in $\CC^r$ representing the line. For a tangent vector
$v$ we have $B_z(v,v)=z^*H_vz$ with $H_v\ge0$. The normalized
Fubini--Study measure is the image of uniform probability on the
unit sphere. Thus
\[
 M_j(F)=k^{-j}\binom{m+j}{j}\EE_z B_z^j,\qquad
 S(v,v)=\Tr(H_v)/k,\quad S=M_1(F).
\]
Write $(r)_j=r(r+1)\cdots(r+j-1)$ and $(r)_0=1$.
For semipositive matrices $H_1,\ldots,H_j$, spectral decomposition,
H\"older's inequality and $\EE_z|z_1|^{2j}=j!/(r)_j$ give
\[
 \EE_z\prod_{i=1}^j(z^*H_i z)
       \le \frac{j!}{(r)_j}\prod_{i=1}^j\Tr H_i .
\]
On any complex $j$-plane $L$ in the base tangent space choose
a basis diagonalizing $S|_L$. Apply Hadamard's inequality to
$B_z|_L$ and use the moment bound on the diagonal entries.
Since $\binom{m+j}{j}=(r)_j/j!$, we obtain
\begin{equation}\label{eq:tracecontrol}
 M_j(F)|_L\le S^j|_L .
\end{equation}
Thus the inequality holds both after wedging with strongly
positive test forms and after restriction to $j$-dimensional
subvarieties on their regular loci.

\subsection{The thick-part norm}
\begin{proof}[Proof of Lemma~\ref{lem:model}]
Work on the ambient bundle $\mathcal H_k$ over finitely
many charts of $\Bbar$. Choose holomorphic relative coordinate
disks away from the marks and nodes, with smaller disks covering
the thick part, including the rims of the marked disks and the
node collars. Allow slightly larger disks for estimates. Such
choices persist after shrinking the base by compactness of the
thick part of the central fiber. On the intermediate disks sum
the squared $L^2$ norms of the coefficients of $q$ in the
coordinate frames. This is a norm squared since every component
meets a disk. Its $k$th root is uniformly comparable to
$M(q)=\sup |q|_{\log}^{2/k}$ for a fixed smooth metric on
$\logcan$. Indeed, submean bounds the coefficients on the
smaller disks, and the maximum principle in the frames
$dx/x=-dy/y$ and $dz/z$ controls the remaining annuli and disks.
Frame changes on the fixed compact pieces cost at most $C^k$
before taking roots.

Glue these local log squared norms divided by $k$ using
\eqref{eq:glue} with $M=k$. The local weights are plurisubharmonic
by holomorphic evaluation in fixed Hilbert spaces. The sum inside
the logarithm is a sum of quadratic forms, so the result $b_0$
is again the log of a Hermitian squared norm divided by $k$. After
restriction to $\mathcal E_k$, $F=\dc b_0+\lambda H$ is semipositive for
large $\lambda$ and $e^{b_0}$ is comparable to $M(q)$. Submean for
$|q|^{2/k}$ on enlarged disks gives $\int|q|^{2/k}\ge c'e^{b_0}$.

Take $\epsilon$ as in \eqref{eq:thickgrowth}. In the
logarithmic frame $q=f(z)(\dif z/z)^k$ on a marked disk of radius
$R$, $f$ vanishes to order at least $m_i$. On normalizing
$e^{b_0}=1$, the maximum principle applied to $f/z^{m_i}$ gives
\[
 |f(z)|^{2/k}\le C (|z|/R)^{2\epsilon}.
\]
Thus the disk costs at most $C'/\epsilon$ in area. Each collar
costs at most $C'(1+l_e)$ in its logarithmic frame. Hence
$u=\log\int|q|^{2/k}-b_0-c\lambda\tau$ satisfies
$|u|\le C'(1+\tau+\log(1/\epsilon))$.
\end{proof}

\smallskip\noindent\emph{Fiber integration used in Section~\ref{sec:entropy}.}
For continuous $f$ over $p^{-1}B$, $p_*(f A^iF^{m-i})$ is the
continuous function obtained by integration on each fiber.
Indeed, smooth the local continuous plurisubharmonic potentials
on smaller product charts. Uniform convergence on compact sets
implies Bedford--Taylor convergence both on the total space and
on each fiber. Nested cutoffs in the vertical variables give
uniform local mass bounds by moving $\dc$ to one cutoff at a
time. Thus Fubini passes to the limit by dominated convergence,
and the same argument for potentials restricted to varying fibers
gives continuity. All vertical mixed masses equal $k^{-m}$
by Stokes. This also justifies the fiber integration used in
\eqref{eq:hilbert}.

\raggedbottom
\section{Exact calculations and checks}\label{app:checks}
The companion programs (available at https://zenodo.org/records/25689941) 
use exact arithmetic and the Python
standard library. The coefficient calculation in
Section~\ref{sec:certify} is part of the proof of
Corollary~\ref{cor:optimal}. The enclosures in \eqref{eq:Kthree}
and~\eqref{eq:Ksharp} use exact arithmetic.
Theorems~\ref{thm:comparison}--\ref{thm:torustrace},
\ref{thm:fullinsert}--\ref{thm:raystable},
Corollary~\ref{cor:zeroloss} and Theorem~\ref{thm:quartic}
are independent of the programs. The main suite contains
$67$ mathematical programs. Its driver \textnormal{run\_all.py}
compares $68$ outputs with reference files, including two modes
of \textnormal{sharp\_torus.py}. The extended run adds the seven-marked
calculation in Section~\ref{sec:fullturncheck}.
Three further independent programs test the mixed intersections
and the stability estimates. The combined driver
\textnormal{run\_v6h.py} compares $71$ outputs in the standard
run and $72$ in the extended run.
The companion driver \textnormal{run\_v7.py} also runs \textnormal{Independent\_v6h.py} and
\textnormal{Review\_exact.py}. These check the resistance constants,
the admissible affine recovery, formal exterior-power identities,
minimum-rank cancellations and conditional loss formulas by exact
finite arithmetic. Their scope and current run results are recorded
in the accompanying verification report. They do not prove the
general geometric or analytic assertions of
Theorems~\ref{thm:uniformclosed}, \ref{thm:minrank} and
\ref{thm:absolutemass}.

The program \textnormal{verify\_jets\_v3y.py} checks the zero-cone
case of \eqref{eq:laplace} on two-dimensional subdivisions, the
normalization in Lemma~\ref{lem:jetmass} and Example~\ref{ex:six}.
In \textnormal{verify\_faces\_v3z.py} we check every cone for
$N=\{x\ge0:\sum x_i\ge1\}$ in dimensions three and four, starting
with its normal fan and making twenty successive star subdivisions.
Fixed point contributions agree with simplex integrals in
$126\,060$ coefficient comparisons, including $72\,292$ with a
drop in face dimension. The program \textnormal{verify\_intervals\_v3z.py}
compares \eqref{eq:interval} with maximum flow and checks the
open-chamber path in Example~\ref{ex:six}.

For Proposition~\ref{prop:weight},
\textnormal{verify\_necks\_v4a.py} compares the primal cost with the
energy of the piecewise linear function for $276$ profiles, including
loops, parallel edges and unequal lengths. It also checks $12\,048$
linear ramps on cuts. For Corollary~\ref{cor:midflux},
\textnormal{verify\_flux\_v4d.py} minimizes the primal quadratic
on the faces of $312$ oriented two-edge problems and checks the
outward signs on every cut. It tests the midpoint identity on
monomials of degrees zero through twenty and verifies the trace
cancellation on matrix bases and $4\,225$ pairs of rational rotations.
The program \textnormal{verify\_geometry\_v4e.py} solves $180$
instances of the two graph problems of Theorem~\ref{thm:three}
by enumerating active constraints. It checks $2\,520$ oriented
cuts, $3\,564$ coefficients of squared traces of matrix exponentials,
$35$ rational enclosures for the sharpness example for
\eqref{eq:parrim} in Appendix~\ref{app:midflux} and $9\,801$ identities for supporting lines of a
two-edge capacity set. The program \textnormal{verify\_audit\_v4e.py}
also tests the cancellation of odd trace terms on a matrix basis,
the level estimates of Appendix~\ref{app:orders} and the
root independence and zero-angle recursion in
\eqref{eq:flattrace}--\eqref{eq:zeroerase} for up to six marks.
These are checks of finite identities only.

For Section~\ref{sec:walls}, \textnormal{verify\_nodes\_v4a.py}
computes $144$ lengths at isolated nodal zeros by matrix rank.
It also constructs $720$ rational smoothings by clustering points
in coordinates $x=a_J+z_J y$. Direct substitution in a product
of linear factors times $(\dif x)^k$ checks the central order and
$5\,400$ leaf evaluations, including cases with $N=0$, $m_i=0$
or $\ell_J>k$. Independently,
\textnormal{verify\_star\_v4.py} counts monomials in the special
fiber for $1\,554$ ordered tuples with one to four entries in
$\{1,\ldots,6\}$. It compares the length with the product of the
order along the primitive ray and the index obtained from maximal
minors of the relative scale characters. It also checks $329$
distributions of numbers of labelled zeros.

\subsection{Finite orders}
In \textnormal{verify\_wp.py}, for $n=4,5$ let $D=n-3$ and
$F_n(\wt,k)=\int_{\Mb_{0,n}}\sC_{n,D}(\wt,k)$.
The program integrates \eqref{eq:diff} from the origin along a
coordinate path. The value at the origin is obtained by summing
the differences along a coordinate axis through the last step
from $N=0$ to the zero class. For example, with
$C(b)=\binom{b_+}{2}$, the four-point result is checked against
\[
 F_4=-C(k)+\sum_i C(m_i)-\sum_{i<j} C(m_i+m_j-k).
\]
For $n=5$ the term involving $\psi_i\sC_{5,1}$ is computed by
the single twist calculation. Its coefficients use
$\int\psi_i\kappa_1=3$, $\int\psi_i^2=1$ and
$\int\psi_i\psi_j=2$ for $j\ne i$. Only splits with $i$ on the
three-label side contribute to this pairing.

For $1\le k\le6$ we test all nonnegative labelled orders with
$N\ge0$, commuting pairs of steps for $N\ge2$ and the final
difference $-F_n$ in every direction at $N=0$. The counts are
\[
\begin{array}{c|r|r|r}
 n & \text{order vectors} & \text{commuting squares}
   & \text{endpoints}\\ \hline
 4 & 3\,611 & 10\,752 & 1\,035\\
 5 & 57\,861 & 328\,440 & 13\,971
\end{array}
\]

\subsection{Independent graph calculation}
For a split with one side of degree $d$ let
$b(d)=\max(0,-d,d-V)$ be the minimum transfer radius. For four
marks the three unordered splits give
$\V_4=(1-\sum_i t_i^2+\sum_{j=2}^4 b(1-t_1-t_j)^2)/2$. In the
five-point case put $H_2=\sum_i t_i^2$ and $H_4=\sum_i t_i^4$.
The graph without edges contributes
$(5-6H_2+2H_2^2-H_4)/8$. Each pair $\{i,j\}$ gives a one-edge
term $b^2(1-H_2+t_i^2+t_j^2)/4-b^4/8$, with
$b=b(1-t_i-t_j)$. The remaining fifteen trees each have two
edges. For a central marking $i$ use the rectangle and triangle
calculation in Example~\ref{ex:path} with $b=1-t_i$ and with the
two end degrees given by the corresponding pairs.

The $2D$th forward differences of $F_n(j\wt,jk)$ at $j=1,2$,
times $(-1)^D/((2D)!\,k^{2D})$, give the volume at $\wt/k$
by Proposition~\ref{thm:walls} and \eqref{eq:volume}. We test all
positive-area inputs above up to permutation ($257$ for $n=4$,
$1\,185$ for $n=5$) and $150$ further labelled five-point inputs.
We also check Examples~\ref{ex:partial} and \ref{ex:six}, and
compare a two-row spline with the integral over
$\sqrt{2x_1}+\sqrt{2x_2}<b$ in Example~\ref{ex:parallel} for all
ten monomials of degree at most three at six degree vectors.

\subsection{Wall tests and orders of contact}
The program \textnormal{verify\_walls.py} compares the block
criterion with a search in \eqref{eq:quotientdata}. For each
central genus, an outer vertex of genus $a$ with $b$ incident
edges uses $a+b-1$ units of genus and $b$ edges. Try every
remaining label subset, including the empty set. Independently
form partitions by choosing the block of the first unused label.
Take $0\le g\le4$, $1\le |I|\le4$, $0\le |I^c|\le6$ and all
sorted outer lists from $\{1,4,7,11,19\}/17$ without nonempty
integral subsums, for $1\le h<K$ with positive area. Of $35\,362$
inputs, $28\,521$ are active, all with minimum \eqref{eq:firstcodim}.

The same code tests Example~\ref{ex:path} on $328$ triples.
For $(g,n)=(0,4),(0,5),(1,2)$ it compares extrapolation of
adjacent graph polynomials with the simplex in \eqref{eq:cutwall}
at $216$, $900$, $180$ arguments, respectively. It slices path
integrals by quadrature exact on cubics and interpolates the
outer four-point polynomial at $-y$ from $0,y,2y$. It also
checks the pairing counts in Example~\ref{ex:activeone} and the
five-point jump in Example~\ref{ex:contact}.

Two further programs test Theorem~\ref{thm:rationalcontact}
and Proposition~\ref{prop:exceptional} in genus zero.
For $55$ wall points with up to ten markings,
\textnormal{verify\_contact\_v3w.py} compares the first nonzero
power and its coefficient in the full volume jump with those
predicted by the central recursion. It also checks the product
against the recursion on $90$ distinct central profiles.
Using the backward moment equations,
\textnormal{verify\_sphere\_audit.py} makes $26$ transverse
comparisons at $14$ wall points, including unequal outer angles
and partially active hyperplanes. It computes the full trace
polynomial in \eqref{eq:flattrace} for $40$ linear motions on
the zero-area face, comparing two choices of root and checking
the first term of \eqref{eq:contactaux}. The test sets overlap.

For the full identity \eqref{eq:contactaux},
\textnormal{verify\_flat\_v4.py} sums \eqref{eq:flattrace} directly
over labelled subsets with no floor information. It verifies fixed
capacity signs at both ends of each of $100$ segments, then compares
all Newton coefficients using $D+1$ samples. For $96$ floor profiles
with up to $13$ marks this gives $658$ sample positions, each tested
with an original mark and a flag as root.

For \eqref{eq:positiveproduct},
\textnormal{verify\_chamber\_v4a.py} evaluates the positive-area
tree integral of Section~\ref{sec:compute} by summing forests
over labelled subsets, with two choices of root. On $45$ segments
with up to $12$ marks it checks at both endpoints that each stable
capacity stays negative or above the total area parameter, then
compares $2D+1$ values per segment with the product integral and
the inverse Laplace coefficients. This gives $431$ rational sample
positions and $862$ rooted tree sums.

For \eqref{eq:discreteproduct}, \textnormal{verify\_finite\_v4b.py}
computes the finite sum \eqref{eq:tree} from both an original mark
and a flag. It checks $777$ inputs in $63$ floor profiles through
$11$ marks, including $336$ redistribution pairs, $182$ inputs
with $N=0$ and $221$ with every $p_i>0$. It also checks $168$
instances of vanishing at integral turns without imposing the
product region. Independently, \textnormal{verify\_factors\_v4b.py}
uses Newton identities and finite differences to check the
binomial factors on $288$ tree weights and $3\,227$ decorated
wall sums. It compares the integral recursion in
Appendix~\ref{app:contact} with $192$ rational convolutions.

\subsection{Two cuts on the same wall}
The independent program \textnormal{verify\_cuts.py} treats a
single stable graph of type $(2,1)$. A rational vertex bearing
the mark joins two unmarked elliptic vertices. The degrees along
the path are $(1,1-t,1)$. In radius coordinates $x,y$ the
alternating indicator vanishes off $[0,1]^2$ and on that square is
\[
 {\bf1}_{x<t-2}+{\bf1}_{y<t-2}-{\bf1}_{x+y<t-1}.
\]
Indeed each end can supply at most one. Integrate directly on
the square with weights $x^{2a+1}y^{2b+1}$, $a+b\le3$, by slicing
the last region at $x=t-2$ when it meets the square. The degree
bound $2a+2b+4$ follows by integrating the powers with affine
limits. Interpolation of both chambers gives ten polynomial
identities at each of $t=1,2$ to compare with
\eqref{eq:kerneljump}.

At $t=1$ only the middle vertex gives a vanishing cut, with stabilizer
of order two. At $t=2$ either end together with the middle gives
a cut. These form one orbit with trivial stabilizer. On integrating
over the gluing source, the two elliptic vertices supply the
weights $(1-x^2)/48$ and $(1-y^2)/48$ in addition to $xy$.
After graph symmetry the first terms of this graph's jumps are
$-u^4/110592$ and $u^2/18432$, respectively, with $u=h-t$.
The full polynomials for this graph agree in both computations.
At $t=2$ its quadratic term cancels on summing the refinements,
as Corollary~\ref{cor:twoturns} requires.

The program \textnormal{verify\_g2\_v4f.py} enumerates all seven
loopless stable graphs for $(g,n)=(2,1)$ and compares their sum
with direct integration of the two cut formulas. Both calculations
use the same edgeless term. On each of three chambers, nine rational
interior values determine the polynomial of degree at most eight.
Two further interior values and the two endpoints of each chamber
bring the total to $39$ comparisons. The two fourth-order
coefficients and the fifth-order coefficient at $t=2$ agree with
the calculation following Corollary~\ref{cor:twoturns}.

\subsection{Backward integration}
The program \textnormal{verify\_backward.py} computes $A_j$
backwards from $U$ by convolving $x_+^{p-1}/(p-1)!$. It compares
\eqref{eq:backward} with graph integration at $224$ four-point
and $1\,050$ five-point inputs. Through $n=7$ it checks $56$
small-angle descendant integrals, $72$ changes of coordinate
and $56$ terminal values.

Separately sum \eqref{eq:diff} backwards from $N=0$ against
$\psi_i^j$, using top intersections on the leaves. Normalized
leading differences agree with $A_j$ in $136$ comparisons on
$19$ rays, including $28$ comparisons at $N=0$ ($20$ in positive
codimension). We check four whole polynomial jumps and
Example~\ref{ex:six}. With all fixed angles $1/10$ the jumps
at $(n,t_1)=(6,1),(7,2)$ in $u=h-t_1$ are
$-97u^4/480+u^6/24$ and $-(1-u)u^7/336$. The latter comes from
fifteen pairings with central volume $-(1-u)(u-\sum y_J)$.

\subsection{Finite products}
The stand-alone program \textnormal{verify\_product\_v3t.py}
expands \eqref{eq:product} directly, using labelled partitions
and the genus-zero cotangent integrals. It checks the four-point
formula $1\,380$ times. For $4\le n\le7$, $1\le k\le3$ and
$N=0,1,2$ it takes respectively $311,236,181$ representatives
up to permutation and makes $3\,182$ comparisons by changing
the distinguished label. The tests also include mixed cotangent
powers and $28$ jump polynomials at $k=120,150$, with $112$
additional evaluations on and off the wall.

For instance take seven points with the six fixed orders $k/10$
and $s=2k-m_i$. On the four-point center the integral of its
codimension-one class is $(k-s)(s+1-\sum z_J)$. The fifteen
pairings in \eqref{eq:star} give
$-15(k-s)\binom{s+4}{7}$ for the jump of $\int\sC_{7,4}$
and $-15\binom{s+3}{6}$ for that of $\int\psi_i\sC_{7,3}$.
The first recovers $-(1-u)u^7/336$ in leading degree.

\subsection{Two independent checks of the divisor and chain formulas}
The program \textnormal{verify\_twist\_v3u.py} specializes each
side of a separating node to a rational curve with $h$ self-nodes
in genus $h$. On its normalization it computes the rank of the
$k$-residue matching equations over $\QQ$. It checks the gluing
rank, the kernel on a twisted side and the sum of the successive
$H^1$ dimensions against \eqref{eq:divexact}. For $0\le g\le5$,
$2\le k\le4$ (also $k=1$ in genus zero), at most two original
marks per side and orders sorted on each side, it tests $577\,517$
splits in the stated degree range. There are $396$ additional tests
through genus $22$. For instance take $g=3$, $n=1$, $k=8$,
$m_1=32$. The genus-two side carrying the mark has degree zero.
Its shift is two and its correction to $\sC_{3,1,1}$ is
$-\delta_{2,\{1\}}$, even though its quadratic deficit vanishes.

The extended \textnormal{verify\_twist\_v3v.py} includes $640$
further positive-genus splits at $k=1$. In $280$ of the unshifted
tests exactly one evaluation vanishes. As a control outside our
range, take $g=2$, $k=1$, $\wt=(1)$ on two elliptic components
joined at one node. Then $N=2g-2$, both evaluations vanish and
$h^0=2$ while the Euler characteristic is one.

For an independent evaluation of \eqref{eq:capacity}, assume
nonnegative total and put $f(C)=d(C)+\sum_{e\in\partial C} y_e$.
The alternating indicator is
\[
 \sum_{\mathcal C}(-1)^{|E|+|\mathcal C|}
            \prod_{C\in\mathcal C}{\bf1}_{f(C)<0},
\]
over strict chains of nonempty proper sets whose cuts cover $E$.
Indeed, for fixed $S$ sum $(-1)^{|\mathcal C|}$ over chains of
deficient sets with $\partial C\subseteq S$, including the empty
chain. If any allowed deficient set exists, choose an allowed minimizer
$M$ of $f$. Submodularity gives $f(A\cup M)\le f(A)$ for allowed
$A$. After the last member $A$ not containing $M$ (initially
$\emptyset$), toggle $A\cup M$ to cancel opposite signs. The sum
is therefore $H_S$, and alternating over $S$ gives the formula. Here $f$ is submodular since the defect
$f(A)+f(M)-f(A\cup M)-f(A\cap M)$ is twice the total radius
between $A\setminus M$ and $M\setminus A$.

For the density calculation treat each connected component separately.
For a covering chain on a connected graph form a matrix $A$ with one row per cut,
the identity columns for slacks and $p_e$ copies of each edge's
cut incidence column. At $b_C=-d(C)$ the density $T_A(b)$ of
the image of orthant measure, multiplied by $\prod c_e$, gives
the weighted integral by grouping variables of equal edge.
Take chamber limits at walls, since each cut has a crossing edge.
Integration by parts gives $\partial_{A_j}T_A=T_{A\setminus j}$.
Writing $b$ in any column basis and applying Euler's identity
therefore reduces to basis densities off proper column spans.
The program \textnormal{verify\_chains\_v3v.py} compares the chain
sum with flow feasibility on $52\,960$ inputs, including tests
outside the positive-total range. It compares the Euler recursion
with a basis expansion using distinct generic costs and with
direct polytope integration by triangulation on $150$ coefficient
tests on eleven connected graphs. Of these, $91$ lie on a subset
wall. The tests include loops, parallel edges and cycles.

\subsection{Rooted trees}
At $N=0$, \textnormal{verify\_endpoint\_v4f.py} tests
Corollary~\ref{cor:endpoint} on $98$ labelled inputs with
$4\le n\le8$. It checks $2\,188$ pairings after a change of root,
$396$ instances of the scaling law, $98$ comparisons with
\eqref{eq:divexact} and $89$ top integrals by \eqref{eq:zeroerase}.

For the same $396$ pairings the program also approaches the
face from positive area. Choose $i$ with $m_i>0$ and put
$t(x)=(\wt-x\mathbf e_i)/k$ for $0<x<1$. In
Section~\ref{sec:compute} change variables from $z_v$ to
$xz_v$, of total mass $x$. In order units every nonroot capacity
is integral before subtracting the mass of its subtree, so its
sign after subtraction is fixed on this interval. Integrate
successively by polynomial convolution to obtain the pairing with
$k^{2d}s_{n,d}(t(x))$. As $V=x/k$, the coefficient of $x^d$
multiplied by $d!$ must equal the finite pairing. This computation
uses neither the value of the integral at the endpoint nor the
simplex factorial formula.

The program \textnormal{verify\_trees\_v3v.py} enumerates trees by
compatible splits and computes their products by finite differences.
It compares \eqref{eq:tree} with \eqref{eq:diff} on $663$ inputs
with $4\le n\le7$. Of $60\,180$ cotangent integrals, $20\,980$
have positive class codimension and $14\,234$ have $N=0$.
For eleven individual trees through $n=9$ it also checks $360$
jump values at $36$ thresholds, comparing extrapolation of the
uncut convolution with cutting the prescribed subtrees.
These tests concern the algebra after the geometric divisor
identity.

\subsection{Determinant orders}
The program \textnormal{verify\_boundary\_v4b.py}
compares the real and integral maxima of Appendix~\ref{app:orders}
with the half-integral flow minimum on $384$ inputs. The rounding loss reaches $L_*/8$ in
$75$ cases. The program also uses component additions on $128$
rational trees. The independent program
\textnormal{verify\_contractions\_v4c.py}
computes minimal monomial generators on $320$ rational trees,
including $64$ of total degree zero. It compares $2\,400$
projections with the corresponding contractions and $4\,800$
orders with direct component additions.

The program \textnormal{verify\_order\_v4c.py} tests
\eqref{eq:orderdiam} at the level of the graph inequalities.
On $2\,880$ graphs it explores $19\,186$ states using the necessary
degree condition on the support of a dual section. It also checks
nine elliptic paths, $11\,868$ shifted coefficient identities
and \eqref{eq:fivecorrection} for $k=4,8,\ldots,160$ by the star
recursion. The program \textnormal{verify\_five\_v4c.py} checks
the second difference on the same inputs using the general
recursion of \textnormal{verify\_wp.py}. These finite checks
do not address the existence of sections or analytic estimates.

\subsection{Integral turns and the square of the first moment}
For Lemma~\ref{lem:commonturns}, \textnormal{verify\_turns\_v4g.py}
uses the four-point formula and Example~\ref{ex:torus}.
It enumerates nondecreasing zero-area data with common denominator
at most eight. Rational interpolation along $28\,379$ inward vectors
at $159$ points for $(g,n)=(0,4)$ and $223$ vectors at
$23$ points for $(g,n)=(1,2)$ tests both the order and the form
of \eqref{eq:leadingturns}. It checks $49$ pairs of one-sided
polynomials in the cusp example and $144$ near-tangent approaches.

The program \textnormal{verify\_square\_v4g.py} checks $98\,955$
shifted coefficient identities in \eqref{eq:firstremainder} and
$50$ four-point examples. For \eqref{eq:squaredefect} it compares
component additions on unit subdivisions with minimization over
the Newton exponents in $1\,260$ cases. It also compares the area
by trapezoids, by determinants and by the closed formula for
$1\le q\le150$, and checks the limiting discrepancy on the torus.

\subsection{Cuts and mixed intersections}\label{sec:verifyface}
The program \textnormal{verify\_pairing\_v4h.py} tests
$500$ homogeneous instances of \eqref{eq:pairedcuts} by
$6\,000$ rational evaluations. It retains $26\,522$ checks of the
former corner-order inequality with $e=K-\max(g,1)$ as regression tests.
The strengthened propagation inequality with $e=K-1$ in
Lemma~\ref{lem:commonturns}, with the lower bound $2(R-m)$ for the margin,
is checked separately by \textnormal{Review\_exact.py} on
$1\,440$ randomly generated tuples. These finite arithmetic checks
do not prove the general statement of the lemma.
The former program also compares \eqref{eq:mixeddefect} with ordinary point blowups
of the two monomial ideals for all $0\le q,r\le50$.
These computations start with the ideals, independently of
the edge summation in \eqref{eq:edgepair}.

The program \textnormal{verify\_torus\_v4h.py} checks the sector
identities \eqref{eq:twosectors}. For $(g,n)=(1,3)$ it starts
with the small-angle intersection numbers and uses the individual
jumps \eqref{eq:cutwall} to recover all $43$ chamber polynomials.
It checks $68$ facets and $26$ independent cycles. All nine
chambers adjacent to the zero-area face have exact $V$-order
two. The program checks the orders at $36$ edge and $55$ vertex
incidences, and verifies the jumps along the first axis and
\eqref{eq:torusaxis}. It also tests both orientations of the
two-node cycle in $4\,096$ cases and compares
\eqref{eq:edgepair} with polarization of areas of Minkowski sums
for the same $2\,601$ ordered pairs.

\subsection{The chamber with one angle above two turns}\label{sec:toruscheck}
For \eqref{eq:toruschamber}, \textnormal{verify\_graphs\_v5.py}
evaluates \eqref{eq:capacity}--\eqref{eq:answer} directly.
With loops omitted there are $15$ graphs with labelled legs.
There is one edgeless graph, four one-edge graphs, three
two-edge paths, three graphs with two parallel edges, three
with two parallel edges and a tail, and one triangle. The program
uses the string and dilaton equations at the elliptic vertices.
It compares the sum with \eqref{eq:toruschamber} at the $84$ points
\[
 (a,b,c)=(2,0,0)+(i+1,j+1,l+1)/10,\qquad
 i,j,l\ge0,\quad i+j+l\le6,\quad i,j,l\in\ZZ .
\]
These points determine a polynomial of degree at most six, since
the products $\binom{i}{p}\binom{j}{q}\binom{l}{r}$ give a unit
triangular evaluation matrix in total-degree order.
The calculation uses neither wall jumps nor prescribed zeros.

The program \textnormal{verify\_limits\_v5.py} independently
checks the odd part in one small angle and compares all three
permutations of \eqref{eq:toruschamber} coefficient by coefficient
with the reconstruction of Section~\ref{sec:verifyface}.
It verifies the first terms at the vertex and in
\eqref{eq:torusrays}, keeping the two slopes as indeterminates.

\subsection{A direct graph calculation on all chambers of the three-marked torus}\label{sec:alltorusgraphs}
We give a second computation of the polynomials used in
Section~\ref{sec:torustrace}. It starts with
\eqref{eq:capacity}--\eqref{eq:answer} and uses no wall jumps.
Write $r_e=\sqrt{2x_e}$, so each edge has measure $r_e\,\dif r_e$
and contributes a flag of angle $r_e$ at each endpoint.
Complementary cuts with degrees $d,V-d$ impose the single lower
bound $\beta(d)=\max(0,-d,d-V)$ on the sum of their radii.
Loops cancel in the alternating sum. The vertex complexities
are positive and sum to three, leaving the fifteen labelled
graphs of Section~\ref{sec:toruscheck}.

\smallskip\noindent\emph{The edgeless graph and the tail with three marks.}
Put $W=(1-V)_+$, $U=1-a^2-b^2-c^2$ and
let $e_i$ be the elementary symmetric polynomials in $a^2,b^2,c^2$.
On $\Mb_{1,3}$ the integrals of
\[
 \kappa_1^3,\quad \kappa_1^2\psi_i,\quad
 \kappa_1\psi_i^2,\quad \kappa_1\psi_i\psi_j,\quad
 \psi_i^3,\quad \psi_i^2\psi_j,\quad \psi_1\psi_2\psi_3
 \qquad(i\ne j)
\]
multiplied by $24$ are respectively $28,13,4,6,1,2,2$, by
log kappa pushforward and the string and dilaton equations.
The edgeless contribution $B$ and the contribution $E$ of the
rational tail with all three markings are therefore
\[
\begin{aligned}
 1152B&=28-39e_1+12e_1^2+12e_2-e_1^3-3e_1e_2+3e_3,\\
 96E&=\int_0^W (1-r^2)(U-r^2)r\,\dif r
       =UW^2/2-(U+1)W^4/4+W^6/6 .
\end{aligned}
\]

\smallskip\noindent\emph{Four graphs for each singleton.}
Choose a singleton $s$ and denote the other two angles by $p,q$.
Put $A=1-s^2$ and
\[
\begin{aligned}
 h&=\beta(1-p-q)=(p+q-1)_++(s-2)_+,\\
 H_s&=\beta(1-s)=(s-1)_++(p+q-2)_+,\qquad
 z=(s-1-h-W)_+ .
\end{aligned}
\]
For the path write
\[
 D_j=\frac{h^2W^{j+1}}{2(j+1)}
      -\int_{\substack{X,Y\ge0\\X+Y<z}}(h+X)(W+Y)^j\,\dif X\,\dif Y .
\]
The two-marked tail, the path, the parallel pair and the
parallel pair with a tail contribute, respectively,
\[
\begin{aligned}
 &\frac{A(A+2)h^2/2-(2A+2)h^4/4+h^6/6}{192},
 &&\frac{D_1-D_3}{48},\\
 &-\frac14\left((1-p^2-q^2)\frac{H_s^4}{24}
                  -\frac{H_s^6}{60}\right),
 &&-\frac{H_s^4 h^2}{96}.
\end{aligned}
\]
For the first graph integrate $(A-r^2)(A+2-r^2)r/192$ from
$0$ to $h$. For the path the degrees are $1-p-q,1-s,1$.
The end thresholds are $h,W$. Of the two middle demands,
$p+q-2\le h$ is redundant and the other is $s-1$. This gives
the rectangle minus the translated triangle in Example~\ref{ex:path}.
Both parallel graphs have symmetry factor $1/2$.
Over $x,y\ge0$, $x+y<H_s$, the integrals of $xy$ and
$xy(x^2+y^2)$ are $H_s^4/24$ and $H_s^6/60$.
In the graph with a tail the middle vertex has degree one.
Its demand $W$ is redundant because $H_s+h\ge W$, from
$H_s\ge s-1$ and $h\ge p+q-1$.

\smallskip\noindent\emph{The triangle.}
A largest threshold $L$ among $H_a,H_b,H_c$ can be chosen
throughout each chamber. Denote the other two by $R,S$ in
either order. We have $L\ge R+S$. If no angle exceeds one, all
three vanish. If only $a>1$, take $L=a-1$. It dominates each
of $(a+b-2)_+,(a+c-2)_+$, whose sum when both are positive
is $L-V$. If $a,b>1$, take $L=a+b-2=(a-1)+(b-1)$.

Let $A_L,A_R,A_S$ be the indicators of failure at the corresponding
cuts. The alternating sum in \eqref{eq:capacity} is
\[
          -A_LA_R-A_LA_S-A_RA_S+A_LA_RA_S .
\]
Failures at both smaller cuts force failure at the largest,
so the last two terms cancel. Integrating first in the two
unshared radii gives $-F(L,R)-F(L,S)$, where
\[
 F(L,R)=\frac14\int_0^R u(L-u)^2(R-u)^2\,\dif u
       =\frac{L^2R^4}{48}-\frac{LR^5}{60}+\frac{R^6}{240}.
\]
The two smaller thresholds may exchange order within a chamber
and enter symmetrically. The positive-part branches are fixed by
the integer subset walls. Indeed $z=V$ for $s>2$, and $z=0$ for
$s\le1$ or $p+q\ge1$. Otherwise $z=\min(s-1,1-p-q)$, with
the change at $s+p+q=2$.

\smallskip\noindent\emph{Exact comparisons.}
The program \textnormal{check\_faces\_v5.py} adds the fifteen
terms on each chamber, computes the nine traces and checks
the leading terms at all $55$ incidences of integral face points
with chamber closures. The program
\textnormal{compare\_chambers\_v5.py} compares every coefficient
with the calculation of Section~\ref{sec:verifyface}.
The program \textnormal{verify\_trace\_audit.py} checks the affine
threshold inequalities at the tetrahedron vertices. The two
smaller thresholds exchange order in $12$ chambers. It also
checks the common edge truncations and compares the four
integrated jumps through degree six with the full polynomials
at the $36$ incidences over $\mathcal E$.

Finally \textnormal{verify\_graph\_moments.py} enumerates the
stable graphs and integrates the cut inequalities directly
on a subdivision into simplices, without using these threshold
formulas. Write $t_i=n_i+x_i$ with
$n_i\in\ZZ_{\ge0}$ and $0<x_i<1$. In the unit cube the planes
$\sum x_i=1,2$ cut off two tetrahedra, leaving an octahedron
with opposite vertices $u_i$ and $\mathbf 1-u_i$, where
$u_i$ are the standard basis vectors. The three pair walls divide this octahedron into eight
tetrahedra with common apex at the centre. For $\sum n_i=0,1,2$
there remain $10,9,1$ tetrahedra per translate, respectively,
giving $10+3\cdot9+6=43$ chambers. In each, use the $84$ interior
nodes with barycentric coordinates $(i_j+1)/10$,
$i_j\in\ZZ_{\ge0}$, $\sum_{j=0}^3i_j=6$.
The interpolation argument of Section~\ref{sec:toruscheck}
applies after an affine change of variables. The direct integrals
agree at all $3\,612$ nodes, both for the sums and in the
$54\,180$ individual graph comparisons.

\subsection{A coefficient certificate for the optimal bounds}\label{sec:certify}
We prove the coefficient assertion used in
Lemma~\ref{lem:rationalbounds}. Use the $43$ tetrahedra just
described, with the notation of Section~\ref{sec:optimal}. For
vertices $w_0,\ldots,w_3$ in the original angle coordinates
and independent variables $\lambda_j$ set
\[
 T=2\sum_{j=0}^3\lambda_j,\qquad
 X_i=2\sum_{j=0}^3 w_{ji}\lambda_j,\qquad U_i=X_i-n_iT .
\]
The factor two clears the vertex denominators. For $T>0$ and
$\lambda_j\ge0$ we have $t_i=X_i/T$, $u_i=U_i/T$. Define
\[
 A=5760(-1)^m T^6P(X/T)\prod_{i\in J}X_i,\qquad
 B=(3T-\textstyle\sum_i X_i)^2\prod_i(T-U_i)\prod_{i\in J}U_i .
\]
Here $T^6P(X/T)$ denotes the polynomial homogenization, including
at the origin. The degree bound comes from Theorem~\ref{thm:graph}.
In the interior \eqref{eq:rationalform} gives $R_*=A/(5760BT)$.
Clearing the positive denominators in \eqref{eq:rationalbounds}
reduces the two inequalities to $L,H\ge0$, where
\begin{equation}\label{eq:certforms}
\begin{aligned}
 L&=27AT\big(2T^2+\textstyle\sum_i U_i^2\big)
      -280B\big(3T+2\textstyle\sum_i X_i\big)\prod_i(T+U_i),\\
 H&=60B\big(3T^2+\textstyle\sum_i X_i^2\big)
           \big(T^2+\textstyle\sum_i U_i(T-U_i)\big)-AT^3 .
\end{aligned}
\end{equation}

\smallskip\noindent\emph{The finite calculation.}
Both polynomials have degree $d=9+|J|$. For $F=L,H$ and
$|\alpha|=d$ we use the ordinary monomial coefficients
\begin{equation}\label{eq:certdiff}
 [\lambda^\alpha]F=\frac1{\alpha!}
 \sum_{0\le\beta\le\alpha}(-1)^{d-|\beta|}
       \binom{\alpha}{\beta} F(\beta).
\end{equation}
The factorial and binomial are products over four indices. The
forward differences annihilate every other monomial of degree $d$
and send $\lambda^\alpha$ to $\alpha!$.

For each tetrahedron evaluate the fifteen terms of
Appendix~\ref{sec:alltorusgraphs} at the integer vectors
$\beta\ge0$, $|\beta|\le d$, in the homogeneous variables above.
At $\beta=0$ use zero. Fix each affine branch by its weak signs
at the four vertices and choose one triangle threshold dominating
the sum of the other two there. In the translated triangle of
the path term use
\[
 \int_{\substack{x,y\ge0\\x+y<z}}x^i y^j\,\dif x\,\dif y
       =\frac{i!\,j!}{(i+j+2)!}\,z^{i+j+2}.
\]
The factor $5760$ clears the denominators of the fifteen
homogenized contributions. Substituting the resulting values
in \eqref{eq:certforms} and then \eqref{eq:certdiff} gives the
following counts. Each row sums over all cells of the indicated
type. There are $\binom{d+3}{3}$ coefficients per form and cell.
\begin{center}
\small
\renewcommand{\arraystretch}{1.13}
\begin{tabular}{@{}lrrrrr@{}}
\hline
Cell type & Cells & $d$ & Per form & Positive in $L$ & Positive in $H$\\ \hline
$m=0$, lower & 1 & 9 & 220 & 213 & 217\\
$m=0$, other & 9 & 9 & 1980 & 1576 & 1576\\
$m=1$ & 27 & 10 & 7722 & 5523 & 5379\\
$\max_i n_i=2$ & 3 & 10 & 858 & 351 & 336\\
Two $n_i=1$ & 3 & 11 & 1092 & 351 & 333\\ \hline
Total & 43 && 11872 & 8014 & 7841\\ \hline
\end{tabular}
\end{center}
All remaining coefficients vanish. This proves the required
nonnegativity. The standalone program
\textnormal{difference\_check.py} implements this calculation.
The program \textnormal{compare\_wall.py} obtains $P$ from the
wall recursion of Section~\ref{sec:verifyface}, expands
\eqref{eq:certforms} by polynomial multiplication and compares
all $23\,744$ coefficients, including the zeros.

The program \textnormal{packed43.py} checks these forms independently.
It evaluates each form at $(1,b,b^{12},b^{144})$ with $b=2^{112}$.
As the degree is at most eleven, each power of $b$ determines
the last three exponents, and homogeneity determines the first.
Before linear substitution, the triangle inequality gives bounds
$5121,288,6497415,730881$ for the absolute coefficient sums of
the scaled numerator, denominator and two difference forms,
respectively. Each substituted linear form has absolute coefficient
sum at most $24$. Hence every coefficient has modulus at most
$10^{10}24^{11}<b/2$. The first negative coefficient in ascending
order would produce a digit greater than $b/2$. The program
checks nonnegativity of the evaluated integers and tests every
digit. It recovers $15\,855$ positive coefficients and $7889$ zeros.

\smallskip\noindent\emph{An alternative check of the constant bounds.}
The polynomials $A$ and $BT$ have identical monomial supports
with positive coefficients. On each open tetrahedron $R_*$ is
therefore a weighted mean of the ratios of corresponding
coefficients of $A$ and $5760BT$. The program
\textnormal{sharp\_torus.py} computes these ratios by expanding
the graph terms directly. In the row order above their ranges,
from smallest to largest, are
\[
 \left[\frac7{2592},\frac{319}{23040}\right],\
 \left[\frac1{128},\frac1{24}\right],\
 \left[\frac1{128},\frac1{12}\right],\
 \left[\frac7{288},\frac{13}{96}\right],\
 \left[\frac1{48},\frac5{48}\right].
\]
Euler's product gives $1\le S(u)\le e^{v(u)}\le(1-v(u))^{-1}
\le4/3$. Outside the first row we get $Q\ge27/8192>7/2592$.
Outside the fourth we get $Q\le5/48<1/8$.
The following two estimates complete this check independently
of \eqref{eq:certforms}.

For $s\le1$ let $e,f,g$ denote the elementary symmetric
polynomials in $a^2,b^2,c^2$ and set $D_0=\prod_i(1-t_i^2)$.
Only the edgeless term contributes, so $E=1152\V_{1,3}$ satisfies
\[
 E-28D_0=-e(1-e)(11-e)-(16+3e)f+31g.
\]
Since $t_it_j\le s^2/4$ for $i\ne j$, we have
$f\le s^2(s^2-e)/8\le s^2(1-e)/8$. Using $D_0\ge1-e$,
$e\le s^2$ and $s\le1$ gives
\[
 9E-28(3-s)^2D_0\ge
 \left(140s-99s^2-\tfrac{171}8s^2\right)(1-e)\ge0 .
\]
Now $\prod_i\sinc(t_i)\le D_0$ by Euler's product. Thus
$Q\ge7/2592$ in the interior and by continuity on the closure.

For $a>2$ put $x=3-a$, $y=b+c$, $z=bc$. In positive area
$0\le y<x<1$ and $0\le z\le y^2/4$. By \eqref{eq:toruschamber},
\[
 R_*=\frac{(3-x)(2-x)}{576x}\,
           \frac{12x-5x^2+2xy-9y^2+24z}{1-y+z}.
\]
The last fraction increases with $z$ since
$24(1-y)-(12x-5x^2+2xy-9y^2)\ge(1-y)(17-9y)>0$.
At $z=y^2/4$ it becomes $(12x-5x^2+2xy-3y^2)/(1-y/2)^2$.
Its derivative in $y$ has the sign of
$14x-5x^2+(x-6)y\ge8x-4x^2>0$.
Evaluating at $y=x$ gives $Q\le R_*\le(3-x)/24<1/8$.

\subsection{Marked tori and specialization at one turn}\label{sec:fullturncheck}
Here is a second derivation of \eqref{eq:lasttorus} from the cut
formula. It also explains the coefficient $3/[n(n+1)]$ of $V^2$
in the quadratic. Use the factorization of Section~\ref{sec:sharprates},
writing $\V_{1,n}=\alpha_nP_{n-1}(a)V^{n-1}H_n(x;y)$, where
$\alpha_n=(-1)^{n-1}/(24(n-1)!)$ and $H_n$ is symmetric in $y$
of degree at most two. For $n=2,3$ use Example~\ref{ex:torus}
and the direct calculation in Appendix~\ref{sec:alltorusgraphs},
respectively. We proceed by induction for $n\ge4$.

Write $y=(c,z)$ with $z=(z_1,\ldots,z_{n-2})$ positive and with
distinct subset sums. Put $0<Z=\sum_j z_j<u<1/6$ and $v=u-Z$.
With $c=1-2u$ decrease $a$ from $n-1+u/2$ to $n-1-u$, then
increase $c$ to one. The area stays positive. The actual volume
at the endpoint is zero by Theorem~\ref{thm:turns}. The initial
polynomial evaluated there is therefore the sum of the first
stage jumps minus the sum of the second stage jumps, each
continued to the endpoint as in \eqref{eq:cutwall}.

Only subsets containing $a$ and omitting $c$ cross in the first
stage, at level $n-1$. The outer complexity is one and the outer
vertex carries $c$, so it is a three-pointed sphere. If it carries
only $c$, the two parallel edges have weight $-1/2$. By the
sphere formula in Section~\ref{sec:sharprates} this contributes
\[
 -\frac{(-1)^{n-2}P_{n-2}(a)}{2(n-2)!}
 \int_{\substack{s,s'>0\\s+s'<v}}
 ss'(v-s-s')^{n-2}\,\dif s\,\dif s'
 =\frac{(-1)^{n-1}P_{n-2}(a)v^{n+2}}{2(n+2)!}.
\]
Otherwise its marks are $c,z_j$ and it has one flag. Write
$B_j(s)=\V_{1,n-1}(a,z_{\widehat j},s)$ for the lower torus
polynomial with $z_j$ omitted. The jump contributes
$\int_0^{v+z_j}sB_j(s)\,\dif s$. Here $a>n-2$.

In the second stage only the pairs $\{c,z_j\}$ are active.
Larger crossing subsets have $r_W\le0$ and the singleton wall is
only reached at the endpoint. With the torus now on the outside,
its flag has negative argument. The jump at the endpoint is
\[
 \int_0^{-z_j}s B_j(-s)\,\dif s=\int_0^{z_j}s B_j(s)\,\dif s .
\]
The remaining integral thus runs from $z_j$ to $v+z_j$.
Put $s=z_j+Y$, $Y=vr$, $w=v-Y$ and take expectation with
density $(n-1)(1-r)^{n-2}$ on $(0,1)$. Since
$P_{n-1}(a)=-uP_{n-2}(a)$ and $\alpha_{n-1}=-(n-1)\alpha_n$,
division by $-\alpha_nP_{n-2}(a)v^{n-1}$ gives
\begin{equation}\label{eq:turnrec}
 uH_n(1+u;1,z)=
 \EE\sum_j(z_j+Y)H_{n-1}(u;z+Ye_j)
             -\frac{12v^3}{n(n+1)(n+2)} .
\end{equation}
With $T_z=\sum_j z_j^2$ and $A=Z+(n-2)Y$, the sum is
\[
 A\left(u-T_z-Y^2-\frac{2uw}{n-1}+\frac{3w^2}{(n-1)n}\right)
 -2YT_z-2Y^2Z.
\]
Using $\EE r^k=k!/[n(n+1)\cdots(n+k-1)]$ for $k=1,2,3$,
and writing $N=n(n+1)(n+2)$, gives
\[
\begin{aligned}
 \EE[A(u-T_z)-2YT_z]&=u(u-T_z)-2uv/n,\\
 -\EE[(A+2Z)Y^2]&=-6uv^2/[n(n+1)]+24v^3/N,\\
 -2u\EE[Aw]/(n-1)&=-2u^2v/n+6uv^2/[n(n+1)],\\
 3\EE[Aw^2]/[(n-1)n]&=3uv^2/[n(n+1)]-12v^3/N .
\end{aligned}
\]
The two cubic contributions leave $12v^3/N$, exactly cancelling
the double-edge term. Thus
\[
 H_n(1+u;1,z)=u-T_z-\frac{2(1+u)v}{n}+\frac{3v^2}{n(n+1)} .
\]
This agrees with the proposed quadratic on a relatively open
subset of $c=1$. By symmetry their difference is divisible by
$\prod_{j=1}^{n-1}(y_j-1)$ and hence vanishes since $n-1>2$.

\smallskip\noindent\emph{Exact checks.}
The program \textnormal{check\_large\_torus.py} checks the four
expectations and \eqref{eq:turnrec} at $224$ grid points. Clearing
$(n-1)n^2(n+1)(n+2)$ gives separate degree bounds $(6,3,3,1)$
in $(n,u,v,T_z)$. A second program, \textnormal{identities.py},
checks these identities and \eqref{eq:fourderivatives} by polynomial
arithmetic over the integers.

The program \textnormal{from\_small.py} starts at total sum below
one and adds all cuts. At a crossing of level $h$ the distinguished
angle exceeds $h-1$, so the center polynomial has already been
computed at smaller complexity. The reconstruction uses neither
the asserted factors nor the target polynomials for these centers. It computes
the edgeless terms by the string and dilaton equations and log
$\kappa$ pushforward. A monomial $\prod s_i^{j_i}$ integrated
with the edge weights over $\sum s_i<u$ contributes
\[
 \frac{\prod_i(j_i+1)!}{(2R+\sum_i j_i)!}\,u^{2R+\sum_i j_i}.
\]
The default comparison runs through six marks on the torus.
The extended run includes seven marks, with $206$ active walls,
$1752$ cuts and $\binom{21}{7}=116280$ coefficients through
degree fourteen, including zeros. The program
\textnormal{profile.py} checks the two oriented integrals used in
\eqref{eq:alltorusprofile} for $3\le n\le20$ and compares the
three sectors at $n=3$ with \eqref{eq:torusquartic}.

\subsection{Full-turn insertion and the gradient constant}\label{sec:gradconstant}
\smallskip\noindent\emph{A direct check of insertion.}
The program \textnormal{check\_turn.py} evaluates the fifteen graph
terms for three marks and checks \eqref{eq:fullinsert} against the
two-mark formula of Example~\ref{ex:torus}. Cut the old triangle
$a,b>0$, $a+b<2$ along $a=1$, $b=1$ and $a+b=1$. In each of the
four triangles use the $21$ barycentric triples
\[
        (i+1,j+1,6-i-j)/8,\qquad i,j\ge0,\quad i+j\le5 .
\]
At these nodes $a,b,a+b$ are at least $1/8$ from the integers.
Thus $c=1\pm k/64$, $0\le k\le6$, stays in a single closed chamber
on each side. Interpolation of degree at most six recovers both
one-sided derivatives. The resulting identities on the old triangles
have degree at most five. The translated triangular grid determines
such a polynomial, by successive restriction to parallel rows and
division by their linear equations. For the three positions of the
inserted mark this gives $24$ polynomial comparisons, $504$ derivative
tests and $3528$ signed evaluations.

For a separate test of the profile calculation,
\textnormal{moving\_profile.py} integrates the two oriented flag
monomials before combining them, for $3\le n\le24$. For $135$
choices of the data in \eqref{eq:familyB} with $4\le n\le12$
it also compares the polynomial continuation and the oriented
corrections along $V=W$, $z=0$, using $1665$ rational values.
These tests concern the polynomial algebra only.

\smallskip\noindent\emph{The two factors in the gradient constant.}
In the notation of Section~\ref{sec:gradtail} radial integration
on each normal fibre gives
\begin{equation}\label{eq:Kproduct}
 K_n=\frac{n(n-1)}{3m^3}
       \left(\int_X B(x)^3\,\dif x\right) I_n,\qquad
 I_n=\int_{S^2\cap\{v,u>0\}} J(\omega)^3\,\dif\omega ,
\end{equation}
where $\dif\omega$ is ordinary surface area. In particular the
tangential factor is a lower-dimensional trace integral. To evaluate
the angular factor, observe that $G=1$ for $w\le u$. For $w>u$ put
$r=(w-u)/w$ and $s=v/(w-u)$. Then
\[
 \begin{aligned}
 (v,w,u)&=(srw,w,(1-r)w), & |\mathrm{Jac}|&=rw^2,\\
 G&=1-rC(s), & C(s)&=1-\frac{s}{n}\big[1-(1-1/s)_+^n\big].
 \end{aligned}
\]
Write $A=-C'$ and $D=C+(1-s)C'$. Direct differentiation gives
$w(G_V,G_V+G_W,G_V-G_z)=(A,rC-D,-D)$. By \eqref{eq:angularnorm},
$w^3J^3=\Phi_r(A,D,C)$, where
\[
           \Phi_r(a,b,c)=\big((n-2)a^2+b^2+(b-rc)^2\big)^{3/2}.
\]
By homogeneity the volume of $\{v,u>0:J>1\}$ is $I_n/3$.
Integrate $rw^2$ first in $w$ and set $p=s$ for $s\le1$ and
$p=1/s$ otherwise. This gives
\begin{equation}\label{eq:angularsquare}
 I_n=\int_0^1\!\int_0^1
 r\big[\Phi_r(A_0,D_0,C_0)+p\Phi_r(A_1,D_1,C_1)\big]\,\dif r\,\dif p .
\end{equation}
Writing $h_j=[1-(1-p)^j]/p$, the triples are
\[
 \begin{aligned}
 (A_0,D_0,C_0)&=(1/n,m/n,1-p/n),\\
 (A_1,D_1,C_1)&=(h_m-mh_n/n,\ mh_n/n,\ (1-h_n/n)/p).
 \end{aligned}
\]
Indeed in the second region $(A,D,C)=p(A_1,D_1,C_1)$, and the
Jacobian in $s$ contributes $p^{-2}$. All entries are polynomials
after cancellation. This also proves angular integrability directly.

\smallskip\noindent\emph{A rational enclosure for three marks.}
For $n=3$ the first integral in \eqref{eq:Kproduct} equals $(2/24)^3$.
Thus $K_3=I_3/6912$. Put $x=4p$, $d=24-2x$, $a=6x-x^2$ and
$b=48-12x+x^2$. Then
\[
 \begin{aligned}
 H_0&=320+(16-rd)^2,\qquad H_1=a^2+b^2+(b-rd)^2,\\
 I_3&=\sum_{j=0}^1\frac{1}{4^{j+1}24^3}
          \int_0^4\!\int_0^1 r x^j H_j^{3/2}\,\dif r\,\dif x .
 \end{aligned}
\]
Take $L=21$ for $H_0$ and $L=56,43,33,25$ on the four consecutive
unit intervals for $H_1$. Using $0\le b-d\le b-rd\le b$ and the
extrema of $a,b,b-d$, one obtains the respective enclosures
\[
 [320,576],\quad [1594,4689],\quad [873,2819],\quad
 [514,1649],\quad [320,963].
\]
Hence $|u|=|1-H_j/L^2|\le3/5$. Expand $(1-u)^{3/2}$ at zero
through degree $72$. From degree two onwards the coefficients are
positive and sum to $1/2$ by taking $u\uparrow1$. The error for
$H_j^{3/2}$ is therefore at most $L^3(3/5)^{73}/2$.
On $[0,1]\times[\alpha,\beta]$ in $(r,x)$ the moment of $r^i x^k$
is $(\beta^{k+1}-\alpha^{k+1})/((i+1)(k+1))$. Applying this rule
also to the weight in the error bound, \textnormal{certify\_K3.py}
gives the rational enclosures
\begin{equation}\label{eq:Kthree}
 \begin{aligned}
 7701216108277523&<10^{16}I_3<7701216108277524,\\
 1114180571220706&<10^{19}K_3<1114180571220707 .
 \end{aligned}
\end{equation}

\smallskip\noindent\emph{A sharper enclosure.}
We give a second certificate with explicit quadrature error.
Put $S_i=A_i^2+B_i^2+(B_i-(3-p)r)^2$ with
\[
 (A_0,B_0)=(1,2),\qquad
 (A_1,B_1)=(3p-2p^2,6-6p+2p^2).
\]
These pairs are the first two entries of the triples in
\eqref{eq:angularsquare} multiplied by three. Thus
$27I_3=\sum_{i=0}^1\int_0^1\int_0^1 rp^iS_i^{3/2}\,\dif r\,\dif p$.
For $i=0$ use the unit square. For $i=1$ divide it into eight equal
$p$-intervals and two equal $r$-intervals. On each rectangle
\textnormal{gauss\_K3.py} bounds $0<a\le S_i\le b\le100$ with
$(b-a)/(b+a)\le1/3$. Expand $S_i^{3/2}$ about $(a+b)/2$ through
degree $104$. The absolute error is at most $1000/(2\cdot3^{105})$
by the same binomial estimate. With the weight $rp^i$ the polynomial
degrees in $p,r$ are at most $417,209$.

The product Gauss--Legendre rule with $210,106$ nodes in $p,r$ is
therefore exact on the approximating polynomial. Both the integral
and the positive rule give total mass $3/4$ to the two weights
together, so their combined error for $27I_3$ is at most $750/3^{105}$.
The program brackets all roots of the Legendre polynomial $P_d$ by
disjoint sign intervals and bounds the weight at a root $u$ on
$[-1,1]$, after transfer to $[0,1]$, by evaluating
$(1-u^2)/(dP_{d-1}(u))^2$ with outward rounding. Integer square
roots enclose all $378\,420$ evaluations. Including the error above gives
\begin{equation}\label{eq:Ksharp}
\begin{gathered}
 M<10^{48}K_3<M+1,\\
 M=111418057122070652318676686638298647951061664 .
\end{gathered}
\end{equation}
Independently, \textnormal{K3\_Chebyshev.py} writes
$S_i=C^2|1+\rho e^{\ii\theta}|^2$ on each of five rectangles,
using rational bounds $l^2\le S_i\le h^2$, $C=(h+l)/2$,
$\rho=(h-l)/(h+l)<1/3$. Truncating the two conjugate binomial
series at $88$ gives a polynomial in $\cos\theta$ with error
at most $3C^3\rho^{89}$ for $S_i^{3/2}$. Rational integration
encloses $10^{40}K_3$ between $\lfloor M/10^8\rfloor$ and the next
integer.

\subsection{Further exact checks}\label{sec:checksD}
We check the top-degree identities of Theorem~\ref{thm:fullinsert}
by two methods. The program \textnormal{Turn\_Jets\_and\_Four.py}
checks one-sided derivatives
on $240$ sphere and $600$ torus inputs. Independently,
\textnormal{jet\_mixed.py} takes derivatives of chamber polynomials
reconstructed from the large-angle chamber. Each old positive integral
coordinate is differentiated once to remove its simple zero. There are
$852$ one-sided tests, including $166$ with both a cusp and a positive
integral angle among the old marks. These tests concern the top degree.

For the last two rows of Theorem~\ref{thm:fourlimits} use the
pair $P,D$ from Section~\ref{sec:twoangles} at $(2,2,0,0)$ and
the pair from Section~\ref{sec:fourlimits} at $(2,1,1,0)$.
The program \textnormal{four\_graphs.py}
starts in the small-angle chamber, while
\textnormal{fan\_last\_chamber.py} starts with \eqref{eq:lasttorus}
and the sphere formula of Section~\ref{sec:sharprates}. Both cross
one facet at a time and apply \eqref{eq:cutwall} with the outer flags
reversed. For flag powers $f_i$ before the measure, the simplex integral
is $u^j\prod_i(f_i+1)!/j!$, where $j=2R+\sum_i f_i$.
The first program splits cones successively along the walls. The
second enumerates rank-three intersections of wall hyperplanes and
tests all sign choices. In each full-dimensional cone substitute
$h=\sum_\nu\lambda_\nu r_\nu$ using its primitive rays and
$\lambda_\nu\ge0$. The nonzero coefficients of $D$ have one sign
and their support contains that of $P$. Thus $36P/D$ is a weighted
mean of the corresponding coefficient ratios.
\[
\begin{array}{c|rr|cc}
 q&\text{cones}&\text{ratios}&\min&\max\\ \hline
 (2,2,0,0)&20&571&3&4\\
 (2,1,1,0)&75&3464&1&3
\end{array}
\]
The endpoint checks use direct polynomial substitution or seventeen
evaluations of the same continued polynomial of degree at most sixteen.
For $(2,1,1,0)$, \textnormal{rectangle.py} integrates the truncated
powers in the rectangle formula and compares the resulting signed
degree-six term with the second reconstruction. In each cone take
four independent rays and coefficients $\lambda_i=1+k_i$ with
nonnegative integers $k_i$ of sum six. The $84$ nodes determine the
restriction to $\sum_i\lambda_i=10$ by simplex interpolation, hence
the homogeneous polynomial. This gives $6\,300$ comparisons.

For Theorem~\ref{thm:eligible}, \textnormal{beta\_leaves.py}
first checks the paired integrals for all $406$ pairs
$3\le n\le30$, $1\le b\le n-2$. At $V=1$ and $0<v<1$ it expands
the first flag integral, taken with positive sign, in the form
\[
 \frac{\beta}{n}\sum_{j=0}^{b-1}(b-j)\binom nj v^j(1-v)^{n-j}.
\]
Its second derivative is $v^{b-1}(1-v)^{N-1}$ and its value and
first derivative at one vanish. Subtraction of the second integral
on $v<0$ gives $\beta(b/n-v)$. These identities check the coefficient
and both orientations.

For the five-mark example following Theorem~\ref{thm:eligible} use
\[
 t=(5/2+(1-\theta)h-3h^2,\,1/2,\,2-h,\,\theta h/2+h^2,\,\theta h/2+h^2).
\]
Then $V=h^2$, $W=h$ and $G_{\{1,2\}}\to\theta$ for $0\le\theta\le1$.
At $\theta=0,1/3,1/2,1$ the program compares the entire chamber
polynomials obtained from the two initial chambers used above.
At the two endpoints, the first nonzero signed coefficients are
$-1/512$ and $-7/3072$ at degree nine in $h$. The first coefficient
of $V^4\prod_i\sinc(t_i)$ is $-2/(5\pi^2)$ at the same degree.
This independently recovers the interval of Corollary~\ref{cor:allendpoints},
\[
                  \left[\frac{5\pi^2}{1024},\frac{35\pi^2}{6144}\right].
\]
The two interior values give the corresponding affine combinations.

Finally \textnormal{WP\_Hessian\_Check.py} checks the rank-one matrix
in \eqref{eq:hessprincipal}, both first variations in
\eqref{eq:hessperturb}, the angular integrals and low-dimensional
specializations. On the twice-marked torus put $s=1-t_1$ and
$y=t_2$ near $(1,0)$. Example~\ref{ex:torus} gives
\[
 192\cR_{1,2}=\frac{1-s}{\sinc(s)\sinc(y)}
 \left[4(1+s-y)(1-s^2-y^2)+4s_+^3
       -\frac{2(s-y)_+^2}{s}+\frac{(s-y)_+^4}{s}\right],
\]
with the fractions set to zero when $s\le0$. Only the quadratic
positive part divided by $s$ has unbounded Hessian. The two corners
give $2(14/15)/48^2=7/8640$. On the three-marked torus put
$t=(1-s,1-z,y)$ with $0<y<\min(s,z)$ and $s,z$ small. The edgeless
graph and the rational tail carrying the first two marks give the
signed Taylor polynomial through degree three
\[
 \frac{2sz+(s+z)(3sz-y^2)}{96}.
\]
After division the two singular terms in the first-order expansion
are $-y^2/(96s)$ and $-y^2/(96z)$. They display the interaction of
the two turns with the same cusp in \eqref{eq:hesstail}.

\subsection{Cusp erasure, two integral angles and the pushed divisor}\label{sec:checksE}
The program \textnormal{Face\_Check.py} reconstructs eight entire
face polynomials from the large-angle chamber, including the case
with ceilings $(3,2,1,1)$. It compares their coefficients with
\eqref{eq:uppertrace} and checks $576$ endpoint factors.
The program \textnormal{Three\_Checks.py} compares the beta integral
coefficient by coefficient for $196$ pairs, checks $380$ identities
for the common multiplier and makes $3344$ factorial and endpoint
comparisons. It enumerates wall incidences by size for $3\le n\le40$,
including the change at $x_i=1$. For three marks it tests the
two contributions to that change separately.

The program \textnormal{Quartic\_Check.py} checks all five
coefficients on $862$ one-sided chambers over $\Mb_{0,4}$ and
$48$ over $\Mb_{1,1}$. It also checks $14468$ separating
contributions, including $2384$ with both a cusp and a wall.
The formal polynomial comparison in \textnormal{Three\_Checks.py}
relates the wall calculation to Appendix~\ref{app:quarticgraph}
and checks both pieces in the example on $\Mb_{0,5}$.
These finite checks are separate from the proofs for arbitrary
angles and numbers of marks.

\subsection{Ray limits, stability and mixed powers}\label{sec:checksF}
To check Theorem~\ref{thm:raymax} and Corollary~\ref{cor:raygain},
put $x=w-s$ and $r=x/\tau$ in a single loss of \eqref{eq:profileloss}.
For $0\le x\le\tau$ and $Y\sim{\rm Beta}(p,m-p)$,
\[
 \EE(x-\tau Y)_+=\frac{\tau}{m}
   \sum_{j=p+1}^m (j-p)\binom mj r^j(1-r)^{m-j}.
\]
Differentiating in $x$ gives the probability that at least $p$
of $m-1$ uniform samples are below $r$. Both sides vanish at
zero. For $x\ge\tau$ the expectation is $x-p\tau/m$.

The program \textnormal{Upper\_Endpoint.py} compares this expression
and its derivative with the truncated moments obtained by expanding
the beta density. It checks the bounds in Section~\ref{sec:twoangles}
as part of $6300$ comparisons, tests $3870$ pairs of subset averages
and recovers the leading constants by $110$ exact interpolations.
For $2\le b\le a\le11$ it tests the marginal ratio at $8250$
interior points and its sign relative to one at $550$ proportional
splits. It checks the four-mark formula at $\tau=j/128$,
$1\le j\le127$. The rational enclosures of selected optima use
the unique crossing proved in Section~\ref{sec:raymax}.

The program \textnormal{Split\_Series.py} uses the same binomial
sums to solve the stationary equation as a formal series.
Set $\delta=t^b$ and work in
$\QQ[L,t]/(L^b-\lambda^b,t^{N+1})$, where $\lambda^b$ is rational.
After clearing denominators write $x_2=Lt^aB(t)$ with $B(0)=1$.
Determine the required coefficients of $B$ recursively from the
stationary equation, dividing only by nonzero rational numbers.
For $2\le b<a\le8$ the program
takes $N=b(a+1)+a-b+\min(b,a-b)+2$. It checks the initial
deficit, the first gain and the allowed exponents for all $21$
pairs, including $16$ with a fractional correction. In total it
determines $141$ coefficients beyond the initial terms.

For an independent check, \textnormal{Ray\_Independent.py} integrates by polynomial
interpolation with rational nodes. It makes $2048$ comparisons of
the two flag integrals and endpoint bounds, $256$ checks of sharp
powers and $360$ checks of the ratio equation at $\tau=1$. It also
encloses five optima and checks $1008$ instances of the centered
loss, subset variance and integral remainder.

The program \textnormal{Mixed\_Ray\_Check.py} integrates the expanded
beta density. For $2\le b\le a\le20$ it compares all coefficients
in the endpoint stationarity equation with \eqref{eq:odds},
written as a Laurent polynomial after division by $z^{a+1}$.
It evaluates the profile at $288$ points on lower-endpoint paths
and checks $1890$ centered identities.
The checks retain the linear term for centers that need not be
stationary. For \eqref{eq:jointbound} the program expands mixed
minors, including noncommuting blocks, in $1504$ coefficient
comparisons. It checks ten factorizations with two independent
groups and the two sampling laws in the example following
Proposition~\ref{prop:mixed} for $2\le N\le100$. These finite
tests check the algebra. Tightness and the general estimates are
proved in Sections~\ref{sec:mixed} and~\ref{sec:raystable}.

\smallskip\noindent\emph{Mixed first moments and the full range of fractions.}
The program \textnormal{Graph\_Variation.py} compares the graph
variational inequality with the grounded representation on
$49$ graphs, including contractions. It computes $1210$
mixed first-moment examples on the twice-marked torus, including
$180$ pairs with excesses at different marks.
The program \textnormal{Independent\_v6g.py} checks the logarithmic
slope calculation, the boundary equation and subcritical losses
by truncated beta integration. It also compares mixed exterior
coefficients with the vertical factors from fiber integration.

The program \textnormal{Check\_Three.py} verifies the weighted
contraction identity in $104583$ cases and tests
\eqref{eq:costderivative} and the Lipschitz estimate, including
changes in the zero set of the optimizer. It evaluates both
differences in \eqref{eq:mixedorders} at $899$ pairs of levels.
Of $2100$ projection tests, $840$ are below the threshold,
$420$ at it and $840$ above. For asymmetric splits above the
threshold these test only the projection with prescribed offsets.
The code also checks $780$ instances of the construction in
Corollary~\ref{cor:zeroloss} and $72$ exact upper endpoint
defects following \eqref{eq:exactzero}.
\flushbottom
\section{A finite-order product in the exceptional region}\label{app:contact}
We derive the central volume and its trace from a formula for the
entire finite-order top intersection. For the finite and positive-area identities we use only results
through Section~\ref{sec:compute}.

Fix $a\ge2$ originals, $R\ge1$ flags and integers $p_i\ge0$ with
$\sum_i p_i=q=R-1$. Put $m=a-2$ and $d=a+R-3$. Write
$t_i=1+p_i-\delta_i$ for the original angles and $z_v$ for
the flags. Set
\[
 Y=\sum_v z_v,\quad s=a+R-2-\sum_i t_i-Y,\qquad
 F(t)=\prod_i\binom{t_i-1}{p_i}.
\]
Consider the region $s>0$, $z_v>0$, $\delta_i>s+Y$ for all $i$.
Since $\sum_i\delta_i=1+s+Y$, every nonempty proper original
subset has deficit sum strictly between $s+Y$ and one. Thus
the region is convex and lies in a single chamber, with $\lfloor t_i\rfloor=p_i$.

\begin{lemma}\label{lem:flatchamber}
On the zero-area face of this region the trace is
\begin{equation}\label{eq:contactaux}
 W_{a+R}(t,z)=(-1)^q q!\,F(t)Y^m .
\end{equation}
Throughout the region,
\begin{equation}\label{eq:positiveproduct}
 \V_{a+R}(t,z)=(-1)^q q!\,F(t)\mathcal P_{m,R}(s,Y),
\end{equation}
where
\[
 \mathcal P_{0,R}(s,Y)=\frac{s^{R-1}}{(R-1)!},\qquad
 \mathcal P_{j+1,R}(s,Y)=\int_0^s(Y+x)\mathcal P_{j,R}(x,Y)\,\dif x .
\]
More precisely, take integral orders $\wt=kt$ and $Z=kz$, and
write $N=ks$, $B=\sum Z_v$. On the closed region,
\begin{equation}\label{eq:discreteproduct}
 (-1)^d\int_{\Mb_{0,a+R}}\sC_{a+R,d}(\wt,Z;k)
   =(-1)^q q!\, k^q F(t)\,Q_{m,R}(N,B),
\end{equation}
where
\[
 Q_{0,R}(N,B)=\binom{N+R-1}{R-1},\qquad
 Q_{j+1,R}(N,B)=\sum_{x=0}^N(B+x)Q_{j,R}(x,B).
\]
In particular, redistribution of the flags at fixed sum preserves
even the finite-order intersection within this region.
\end{lemma}

\begin{proof}
Call the left side of \eqref{eq:discreteproduct} $A_k$.
By the integer factors proved after Theorem~\ref{thm:star},
$A_k/(k^q F(t))$ is polynomial, since
$k^q F(t)=\prod_i\prod_{j=1}^{p_i}(m_i-jk)/\prod_i p_i!$.
We take the quotient in the polynomial ring before evaluating
on the closure, where factors may vanish. We prove the finite
formula by induction on $R$.

\smallskip\noindent\emph{A single flag.}
Let $h_j(Z,\ldots,Z+y)$ be the complete homogeneous polynomial.
It is the signed top contribution of a root of dimension $j$ with
incoming order $Z$ and allocation $y$ in \eqref{eq:tree}. Separating
monomials by their last index gives $h_j(Z,\ldots,Z+y)=Q_{j,1}(y,Z)$.
For $R=1$ a tree rooted at the flag has no positive-capacity
branch, giving the assertion.

\smallskip\noindent\emph{Reduction to a leading coefficient.}
Fix positive integers $N,Z_v$ and let $k\to\infty$ with
$\delta_i\to\beta_i>0$, $\sum\beta_i=1$. All such limits are
attainable by rounding all but one original order. Root at flag $o$
and expand \eqref{eq:product}. A branch with original set $A$
and $l$ flags has capacity divided by $k$ tending to
$l-1-p(A)+\beta(A)$, with sums denoted by parentheses.
A branch containing all originals has $l\le R-2$ by stability
at the root, so its limiting capacity is negative. For a nonempty proper $A$, the branch occurs precisely
when $h=l-1-p(A)\ge0$. With branch allocation $x\le N$, its
incoming order divided by $k$ tends to $h+\beta(A)$.
Thus this branch, treating the incoming mark as an original,
lies in the smaller closed region with $l<R$ flags, floor sum
$l-1$, and remaining degree $x$. Indeed its new deficit tends to
$1-\beta(A)>0$. The incoming positivity conditions at the root are thus
automatic for the retained branches at large $k$.

By induction this mixed branch, including its edge, costs
$O(k^l)$. A branch with only $l$ flags has $l\ge2$ and costs
$O(k^{l-1})$ including its edge. In fact for fixed allocation each
vertex of dimension $j$ costs $O(k^j)$ in \eqref{eq:tree}, and the
dimension of this branch is $l-2$. The root costs $O(1)$.
With $b$ additional flags at the root and $e$ pure flag branches
we get $O(k^{q-b-e})$, as there are only finitely many allocations.

As $F(t)$ has a nonzero limit, the polynomial quotient is bounded.
Eliminate the last original order using the total. The positive
multiples of $(1,1+p_1-\beta_1,\ldots,1+p_{a-1}-\beta_{a-1})$
fill an open cone. A leading homogeneous part of positive degree
in $k,m_1,\ldots,m_{a-1}$ would vanish there by boundedness,
a contradiction. Since $N,Z_v$ range over all positive integers,
the polynomial quotient depends only on $N,Z$. We may therefore
compute it along any of the above sequences.

\smallskip\noindent\emph{Only one branch is needed.}
For $R>1$ only $b=e=0$ survives in the limit. Let $C$ be the
originals at the root. In each mixed branch the factors for its
originals cancel against the denominator. The dependence of each
remaining term on $\beta$ is therefore
\[
 \frac{\prod_A E_{h_A}(\beta(A))}
      {\prod_{i\in C}\binom{p_i-\beta_i}{p_i}},\qquad
 E_h(v)=(h+v)\binom{h+v-1}{h}
       =\frac{v(v+1)\cdots(v+h)}{h!}.
\]
Here the first factor $h+v$ comes from the edge and the binomial
from the new original. We have taken $k\to\infty$ for each
fixed interior $\beta$. In the resulting expression choose $i$
with $p_i>0$ and let $\beta_i=1-(a-1)\epsilon$,
$\beta_j=\epsilon$ for $j\ne i$, with $\epsilon\downarrow0$.
Every branch missing $i$ contributes
$O(\epsilon)$. The denominator is bounded away from zero unless
$i\in C$, when it is asymptotic to $(a-1)\epsilon/p_i$.
With $r$ branches each such term is $O(\epsilon^{r-1})$ in either
case, since all $r$ branches miss $i$ if $i\in C$, and $r-1$
miss it otherwise. Hence only a single branch can survive.

For this branch $A=C^c$, $h=p(C)-1$. For $|C|=j+1$ the displayed
ratio tends to $p(C)$ if $i\notin C$ and to $p_i|A|/(a-1)$
otherwise. Missing terms with $p(C)=0$ have weight zero.
Summing the two cases gives
\[
 (q-p_i)\binom{a-2}j+
 \frac{p_i(a-1-j)}{a-1}\binom{a-1}j=q\binom mj.
\]
Since $d$ is the sum of the vertex dimensions and the edge
count, each edge supplies a minus sign. The child contributes
$(-1)^{q-1}(q-1)!$ times its remaining factor. The desired quotient
is thus $(-1)^q q!$ times
\[
 \sum_{j=0}^m\binom mj\sum_{x=0}^N
 Q_{j,1}(N-x,Z_o) Q_{m-j,R-1}(x,B-Z_o).
\]
The double sum is $Q_{m,R}(N,B)$.
Indeed for $\mathcal D=\frac{w}{1-w}\frac{d}{dw}$ the recursion gives
\[
 \sum_{N\ge0}Q_{m,R}(N,B)w^{B+N}
 =\mathcal D^m\!\left(\frac{w^B}{(1-w)^R}\right).
\]
Apply Leibniz's rule, separating $w^{Z_o}/(1-w)$.
Polynomiality and Proposition~\ref{thm:walls} give the closed faces.

Finally the top homogeneous part of $Q_{m,R}$ has degree
$R-1+2m$ and is $\mathcal P_{m,R}$ by summation of powers. Since
$q+R-1+2m=2d$, \eqref{eq:volume} gives \eqref{eq:positiveproduct}.
The coefficient of $s^d$ in $\mathcal P_{m,R}$ is $Y^m/d!$, giving
\eqref{eq:contactaux} by \eqref{eq:flattrace}.
\end{proof}

\section{Determinant orders on a nodal family}\label{app:orders}
We complete the proof of Proposition~\ref{prop:ideal} in the
notation of Section~\ref{sec:ord}. The diameter $d_G$ of the
unit subdivision $G$ is at most $L_*$. We prove the finer bounds
\begin{equation}\label{eq:orderdiam}
 0\le\nu_k-M_{\ZZ}\le g(2g-1)d_G,\qquad
 \nu_k-P\le c_g d_G .
\end{equation}

\subsection{Bounding the length by a vertical twist}
Identify integral vectors with vertical divisors. Start at zero
and add $C_v$ whenever $(\mathbf D+Ay)_v<0$. This changes $\Phi$
by the nonnegative integer
\[
 g_v-1+\#\{\text{loops at }v\}-(\mathbf D+Ay)_v.
\]
The superlevel sets of $\Phi$ in the orthant are compact.
Indeed adding a positive constant costs $N+1-g>0$ per unit.
On $\min y=0$ the energy controls the square of the oscillation
by the path inequality. Thus the process stops at a divisor $X$.
Each restriction space at an addition vanishes by negative degree.
Putting $F=L_k(-X)$ and $\mathbf D^0=\mathbf D+AX\ge0$ gives
\[
 H^0(F)=H^0(L_k),\qquad
 \nu_k=\Phi(X)+\operatorname{length}H^1(F).
\]
On the reduced special fiber $F$ has $h^1\le g$.
In fact $h^0\le N+1$ by visiting the normalizations in spanning
tree order. After the first component a value at one branch is
prescribed, leaving at most the component degree in free parameters.
Apply Riemann--Roch. Top cohomology commutes with reduction, so
Nakayama proves $\nu_k=M_{\ZZ}$ for $g=0$.

Suppose $g\ge1$. Choose a nonnegative integral vector $h$ of
maximal coordinate sum subject to
\[
 (\mathbf D^0+Ah)_v\le\rho_v\qquad(h_v>0).
\]
To see that a maximum exists, note that zero is feasible and every
feasible $h$ has minimum zero since $N>2g-2$. Write $H_0=\max h$,
$\delta_e=|\Delta_e h|$ and $U_j=\{h\ge j\}$. Summing the
constraint over $U_j$, for $1\le j\le H_0$, gives
\[
 D^0(U_j)+\sum_{e\in\partial U_j}(\delta_e-1)
 =\sum_{v\in U_j}(\mathbf D^0+Ah)_v-|\partial U_j|
 \le 2g-2 .
\]
Indeed $\sum_{v\in U_j}\rho_v-|\partial U_j|$ is the sum of
$2g(C)-2$ over the connected components $C$ of $U_j$, and their
arithmetic genera sum to at most $g$. All terms on the left are nonnegative. Thus
$\delta_e\le2g-1$ and $H_0\le(2g-1)d_G$. Each edge crosses
$\delta_e$ levels, so summation gives
\[
 \mathbf D^0\cdot h+\sum_e\delta_e(\delta_e-1)\le(2g-2)H_0 .
\]

If $F(-h)$ had nonzero $H^1$ on the special fiber, take a nonzero
Serre dual section and let $S$ consist of the components on which
it is nonzero. At an outgoing node the section is zero on the
other component, so its value in the common fiber of this line
bundle vanishes. Thus at $v\in S$ the degree
$(\mathbf D^0+Ah)_v$ is at most $\rho_v$ minus the number of
branches leaving $S$ there. Adding $\mathbf1_S$ to $h$ restores
at most this deficit and only decreases degrees outside $S$,
contradicting maximality. Hence $H^1(F(-h))=0$ by Nakayama.
Multiplication by $s^{H_0}$ factors through $F(-h)$ and so kills
$H^1(F)$. Since the reduction modulo $s$ has dimension at most
$g$, at most $g$ generators suffice, each killed by $s^{H_0}$.
Thus $\operatorname{length}H^1(F)\le gH_0$ and
$\nu_k\le\Phi(X)+gH_0$, proving the first part of \eqref{eq:orderdiam}.

Put $Q=h^tAh=\sum_e\delta_e^2$. The constraint gives
$(\rho-\mathbf D^0)\cdot h\ge Q$, whence
\[
 P\ge\Phi(X+h/2)\ge\Phi(X)+Q/8-\mathbf D^0\cdot h/4 .
\]
On a shortest path $\gamma$ from a minimum to a maximum we have
$H_0\le\sum_{\gamma}\delta_e$. Using the level sum above gives
\begin{align*}
 \nu_k-P&\le (3g-1)H_0/2-\tfrac18\sum_e(3\delta_e^2-2\delta_e)\\
 &\le\sum_{e\in\gamma}
 \left(\tfrac{6g-1}{4}\delta_e-\tfrac38\delta_e^2\right)
 \le c_g d_G .
\end{align*}
Here $3t^2-2t\ge0$ for nonnegative integers, and the last
quadratic increases on $[0,2g-1]$. Its value at the right
endpoint is $(2g-1)(6g+1)/8=c_g$. This proves
Proposition~\ref{prop:ideal}.

\subsection{Sharp constants in genus one}
Take a smooth elliptic component $E$ carrying $x$ and a rational
component carrying the other two marks. Write $p$ for the attaching
point and $s$ for the smoothing parameter. For orders $(2k,1,1)$,
$k\ge3$, we have
\[
 N=k-2,\quad \mathbf D=(0,N),\quad \rho=(1,-1),\quad
 P=\ell/8,\quad \ell=\nu(s).
\]
Work on a smooth local chart. Denote also by $E$ the elliptic
side over $s=0$. The degrees of $L_k(-E)$ are $(1,N-1)$, so
$H^1$ vanishes by normalization and evaluation on the rational
side. The restriction sequence identifies $R^1\pi_*L_k$ with the
pushforward from $s=0$ of the first higher direct image of
$M=\cO_E(k(p-x))$, up to a base twist. Use
$0\to M\to M(p)\to M(p)|_p\to0$. The evaluation between lines
has simple zeros along $k(x-p)=0$, since the unique zero
$p+k(p-x)$ of a section of $M(p)$ meets $p$ transversely as
$x$ varies. Choose $x-p$ of exact order $k$ and lift this local
equation to $z$. Thus
\[
 R^1\pi_*L_k\simeq\cO/(s,z),\qquad
 \nu_k=\min\{\nu(s),\nu(z)\}
\]
by base change for the last cokernel of a two-term complex.
At the generic point of the codimension-two locus the independent
parameters $s,z$ give divisorial monomial valuations of weights
$(\ell,1)$ and $(\ell,\ell+1)$. For $\ell>8$ the orders $1$ and
$\ell$ lie on opposite sides of $P$ for the same weighted graph.
The latter attains $7\ell/8$ above $P$. At the generic point of
$s=0$, $z$ is a unit and $\ell=1$, giving equality in the lower
bound $P-L_*/8$.

\subsection{Half-integral flows and the ideal in genus zero}
On the original graph orient the edges and write $C=D_\Gamma$
for inflow minus outflow. Put $q_v=D_v+1-g_v-\operatorname{outdeg}(v)$
and $c(a)=a(a+1)/2$. In every genus we have
\begin{equation}\label{eq:integerflow}
 M_{\ZZ}=\min_{\substack{a\in\ZZ^{E(\Gamma)}\\q+Ca\ge0}}
                  \sum_e\ell_e c(a_e).
\end{equation}
Equivalently the flows $b_e=a_e+1/2$ act on $\mathbf D-\rho/2$
and cost $\ell_e(b_e^2/2-1/8)$.

First work on the unit subdivision, orienting every chain
consistently and redefining $C,q$ there. Then
$q=\mathbf D-\rho/2+C(\mathbf1/2)$. Feasible integral flows
exist by transport along a spanning tree since $\sum q_v=N+1-g>0$.
For $y\ge0$ integral put $j_e=y_{\rm head}-y_{\rm tail}$. We have
\[
 \sum_e c(a_e)-\Phi(y)=(q+Ca)\cdot y+
        \tfrac12\sum_e(j_e-a_e)(j_e-a_e-1)\ge0 .
\]
Choose a minimizing $a$, which exists by coercivity. Give the
forward and reverse arcs lengths $a_e+1$ and $-a_e$. Add zero
arcs from every vertex to a source and from the source to every
vertex with positive remaining mass. Sending one unit along a
negative simple cycle would lower the cost. A cycle through the
source moves one available unit along its portion outside the
source. The two opposite arcs of the same edge have total length
one. Thus shortest distances $y$ from the source are finite and
integral. They are nonnegative, vanish where mass remains and
satisfy $a_e\le j_e\le a_e+1$, giving equality.

At inserted vertices $q_v=0$, so flows on a chain are nonincreasing.
Replace them by a common integer minimizing $c$ between the two
extreme values. Neither endpoint loses mass and the cost cannot
increase. This proves \eqref{eq:integerflow}.

On a split boundary chart in genus zero let
\[
 J=\left(\prod_e s_e^{c(a_e)}\ \middle|\
                a\in\ZZ^{E(\Gamma)},\ q+Ca\ge0\right).
\]
Then $\overline{\mathcal I_k}=\overline J$ locally, with bars
denoting integral closure. Indeed all divisorial orders agree by
\eqref{eq:orderdiam} and \eqref{eq:integerflow}. A zero-length
contraction adds the $q_v$, and any integral flow on the contracted
graph lifts by integral transport within the contracted trees.
On a common principalization the two ideals therefore coincide.
The valuative criterion for integral dependence gives the assertion.

\section{Flux and holonomy on a plumbing cylinder}\label{app:midflux}
\subsection{Flux and the developed frame}

\begin{proof}[Proof of Corollary~\ref{cor:midflux}]
\emph{From mean values to flux.}
Set $E_v=a_v(w)+z_v$. By Proposition~\ref{prop:weight} and its proof,
\[
 \mathcal D(w-h_0)\le C,\qquad a_v(w)\le C,\qquad
 \sum_v m'_v a_v(w)\ge-C .
\]
On each thick piece enlarged by unit strips, Poincar\'e gives
$\|w-a_v(w)\|_2\le C$ in a smooth metric, since $h_0$ has bounded
slopes. The inequality $\dc w\ge-\theta_0$ holds across the marks.
At a positive angle the regular weight is continuous, and at a cusp
the fixed-fiber cutoff in the proof of Proposition~\ref{prop:weight}
leaves no atom. The submean inequality gives $w\le a_v(w)+C$ on
the thick piece. On the rims $w=a_v(w)+O(1)$ by interior Poisson
estimates, since Schwarz comparison bounds the density on slightly
larger charts.

Write $T=T_e$ and $x=\min(s,T-s)$. The background density $r$
in $f=e^w r$ is constant here. Thus
$W_e(T)-W_e(0)=a_{v'}(w)-a_v(w)+O(1)$. Averaging
$\Delta\log f=2f$ gives $0\le W_e''=2\operatorname{av}_\theta f
\le C(1+x)^{-2}$. Integrating by parts on the two halves and
using $2Tb_e=z_{v'}-z_v$ gives
\begin{equation}\label{eq:midpoint}
 2TF_e=E_{v'}-E_v+O(1)
 +\int_0^{T/2}sW_e''(s)\dif s-\int_{T/2}^T(T-s)W_e''(s)\dif s .
\end{equation}
Both integrals are $O(1+\log T)$. For a cut oriented outwards,
Stokes and $\dc w=(4\pi)^{-1}\Delta w\,\dif s\,\dif\theta$ give
\[
 \int_{C_I}\vartheta
 =\sum_{v\in I}d_v+\tfrac12\sum_{e\in\partial I}W'_e(T_e/2)
 =\sum_{v\in I}m'_v+\sum_{e\in\partial I} F_e .
\]

\smallskip\noindent\emph{Bounding the endpoint differences.}
Take any positive gap $G$ between consecutive ordered values of
$E_v$ and let $I$ be the vertices below this gap. Put
$T_*=\min_{e\in\partial I}T_e$. Every crossing difference is at
least $G$ and one crossing width equals $T_*$. Since the graph is
fixed, summing \eqref{eq:midpoint} after division by $2T_e$ gives
\[
 \int_{C_I}\vartheta-\sum_{v\in I}m'_v
 \ge \frac{G}{2T_*}-C\frac{1+\log T_*}{T_*}.
\]
A nonpositive left side already bounds $G$. If it is positive,
the complement of $I$ has positive predicted mass by equality
of the totals, hence contains a vertex with
$m'_v>0$, $z_v=0$ and $E_v=a_v(w)\le C$. Thus $E_v\le C-G$
on $I$. The thick-piece bounds and the linear upper barrier for
$w$ on each neck give $w\le C-G/2$ throughout $C_I$, including
the outgoing halves. By the exponential bound in the proof of
Proposition~\ref{prop:weight},
\[
 \int_{C_I}\vartheta\le C e^{-G/8}\int e^{w_-/4}\vartheta
 \le C'e^{-G/8}.
\]
If $G>8\log T_*$ this is $O(1/T_*)$. In either case
$G=O(1+\log T_*)$. Along any edge $e$ the intervening gaps have $T_*\le T_e$.
Summing them gives $|E_{v'}-E_v|\le C(1+\log T_e)$, also true for a loop.
This proves the flux and area estimates.

\smallskip\noindent\emph{The developed frame.}
Put $u=\tfrac12\log f$ and orient $\theta$ so that
$e^{-u}(\partial_s,\partial_\theta)$ is a positive frame.
In a plumbing coordinate $x$ with $s=-\log|x|+\mathrm{const}$,
take $\theta=-\arg x$. Reversing the edge replaces
$(s,\theta)$ by $(T_e-s,-\theta)$ up to an angular translation.
Develop this frame along the middle circle into the upper
half-plane. Normalize the initial frame at $\ii$ with first
vector pointing right, and let $B(\theta)$ be the lift to
$\mathrm{SL}_2(\mathbb R)$ starting at $I_2$. The frame on the
cylinder is periodic, so $B(2\pi)$ projects to a conjugate of $H_e$.
The speed is $e^u$ and
$\nabla_{\partial_\theta}(e^{-u}\partial_s)=u_s e^{-u}\partial_\theta$.
Thus
\[
 B^{-1}B_\theta=e^u P+u_s K,\qquad
 P=\tfrac12\begin{pmatrix}1&0\\0&-1\end{pmatrix},\quad
 K=\tfrac12\begin{pmatrix}0&1\\-1&0\end{pmatrix}.
\]
Indeed $P$ generates unit vertical motion with parallel frame
and $K$ generates unit rotation at $\ii$. Put $R(a)=\exp(aK)$,
$\alpha(\theta)=\int_0^\theta u_s(T/2,\phi)\dif\phi$ and
$Y=B R(-\alpha)$. Then
\[
 A:=Y^{-1}Y_\theta=e^u R(\alpha)P R(-\alpha)
\]
is symmetric and traceless. Put $R_*=R(\alpha(2\pi))$ and let
$\ell=\int_0^{2\pi}e^u\dif\theta$ be the middle circumference.
Conjugation by $2K$ negates $A$ and fixes $R_*$. Thus in the
iterated integral expansion of $\Tr(Y(2\pi)R_*)$ every odd term
vanishes. Since $\|A\|_{\rm op}=e^u/2$, the term of degree $j$
is bounded by $2(\ell/2)^j/j!$. Hence
$|\Tr B(2\pi)-\Tr R_*|\le2(\cosh(\ell/2)-1)$.
The sum of the two traces has absolute value at most
$2(\cosh(\ell/2)+1)$. Since $\alpha(2\pi)=\pi W'_e(T/2)$ and
Schwarz comparison with the complete strip gives $\ell\le2\pi^2/T$,
we obtain
\begin{equation}\label{eq:midtrace}
 \left|\Tr^2 H_e-4\cos^2\!\big(\pi W'_e(T/2)/2\big)\right|
 \le4\sinh^2(\ell/2)\le4\sinh^2(\pi^2/T).
\end{equation}
Taylor expansion at $-b_e$ now gives the stated trace estimate.
\end{proof}

\subsection{Reading the holonomy from the rims}\label{sec:cylproof}
\begin{proof}[Proof of Proposition~\ref{prop:cyltest}]
\emph{The rescaled cylinder.}
Assume $\liminf N^2m_N>0$. On the covering strip put
$U_N(x,y)=\log N+u(Nx,Ny)$, $0<x<1$. Then $\Delta U_N=e^{2U_N}$
and the period in $y$ is $2\pi/N$. Given $0<c<\liminf N^2m_N$,
choose $0<k<\pi$ with $k^2\sec^2(k/2)=c$. For all large $N$,
\[
 k^2\sec^2(k(x-1/2))\le e^{2U_N(x,y)}
 \le\pi^2\csc^2(\pi x).
\]
Indeed the half logarithms of both comparison densities solve
the same curvature equation. The lower density equals $c$ on the
rims and the upper one diverges there. Apply the maximum principle
on the periodic cylinder.

Interior estimates on fixed disks in the covering strip give
smooth subsequential convergence on compact sets. The shrinking
period and local gradient bound force every limit to depend only
on $x$. It satisfies $U''=e^{2U}$. Hence
$\lambda=e^{2U}-(U')^2$ is constant and $r=e^{-U}$ satisfies
\[
 r''=-\lambda r,\qquad (r')^2+\lambda r^2=1 .
\]
The linear equation extends $r$ to $[0,1]$, with both endpoint
values in $[0,1/\sqrt c]$ by comparison. If $c>1$, then
$\lambda\le0$ would give a monotone $r$ with $|r'|\ge1$,
inconsistent with these endpoint values. Thus $\lambda>0$.
If $N^2m_N\to\infty$, let $k\uparrow\pi$ in the comparison.
Then $e^U=\pi\csc(\pi x)$, so $\lambda=\pi^2$ and $U'(1/2)=0$.

Along the chosen subsequence, both $Ne^u$ and $Nu_s$ converge
uniformly on the middle circle to $e^{U(1/2)}$ and $U'(1/2)$,
respectively. In the preceding frame equation this gives
\[
 B(2\pi)=I_2+\frac{2\pi}{N}A_0+o(N^{-1}),\qquad
 A_0=e^{U(1/2)}P+U'(1/2)K.
\]
The diagonal difference of $A_0$ is positive, so $B(2\pi)\ne\pm I_2$
eventually, even if $\lambda=0$. Since $\det A_0=-\lambda/4$
and $\det(B-I_2)=2-\Tr B$, we get
\[
 N^2(\Tr^2H-4)\longrightarrow 4\pi^2\lambda .
\]
Every sequence has such a subsequence. This proves the first
two assertions, including the estimate for $W'(N/2)$.
For fixed $a>0$, the density $(s+a)^{-2}$ has developing map
$\ii(s+\ii\theta+a)$ and nontrivial parabolic holonomy, with
$N^2m_N\to1$. Thus the strict threshold is sharp.

\smallskip\noindent\emph{The parabolic case.}
Suppose $f\asymp N^{-2}$ on the rims and $\Tr^2H=4$.
The lower comparison and subharmonicity of $u$ give
$f\asymp N^{-2}$ throughout. The holonomy is nonidentity
for large $N$. In $\zeta=s+\ii\theta$ normalize a holomorphic
developing map $D$ to the upper half-plane by
\[
 D(\zeta+2\pi\ii)=D(\zeta)+2\pi\sigma,\qquad \sigma\in\{1,-1\}.
\]
Write $Y=\Im D$ and denote angular means by brackets. Then
\[
 \langle D'\rangle=-\ii\sigma,\qquad
 \langle Y\rangle'=-\sigma,\qquad
 |\nabla\log Y|=|D'|/Y=\sqrt f=O(N^{-1}).
\]
On the middle circle we also have $|\nabla u|=O(N^{-1})$
by the interior estimates above. Since $\log|D'|=u+\log Y$,
the winding number $\langle\partial_s\log|D'|\rangle$ of
$D'$ is an integer of size $O(N^{-1})$ there. It is zero on
every circle since $D'$ is periodic and never vanishes.
Consequently $\langle\log|D'|\rangle$ is constant in $s$.

On the middle circle a branch of $\log D'$ has oscillation
$O(N^{-1})$ by the Cauchy--Riemann equations. Thus the ratios
of any two values of $D'$ are $1+O(N^{-1})$ and the known mean
gives $D'=-\ii\sigma+O(N^{-1})$. In the Taylor expansion of
$\log|D'|$ about this mean the linear term averages to zero.
This gives $\langle\log|D'|\rangle=O(N^{-2})$ on the middle
circle and hence on every circle by constancy of the mean.
The oscillation bound for $\log Y$ on each circle gives
$\log\langle Y\rangle-\langle\log Y\rangle=O(N^{-2})$.
Using $W/2=\langle\log|D'|\rangle-\langle\log Y\rangle$ and
$e^{-W/2}\asymp N$, we conclude that
\[
 e^{-W(s)/2}=\langle Y\rangle(s)+O(N^{-1}).
\]
Letting $s$ tend to the two rims and using continuity of $W$
gives \eqref{eq:parrim}.

\smallskip\noindent\emph{Sharpness of the parabolic remainder.}
For $N>1$ and $0<q<1$ fixed take
$D(\zeta)=\ii(2N-\zeta+q e^{\zeta-N})$.
The period increment is $2\pi$, $1-q\le|D'|\le1+q$ and
$Y=2N-s+q e^{s-N}\cos\theta\asymp N$. Thus the induced metric
meets the hypotheses. The mean value property gives
$\langle\log|D'|\rangle=0$. Put $A=2N-s$, $b=q e^{s-N}$ and
$L=(A+\sqrt{A^2-b^2})/2$. Since
$Y=L|1+(b/(2L))e^{\ii\theta}|^2$, the same property gives
$e^{-W(s)/2}=L$. The following expansion proves sharpness.
\[
 e^{-W(0)/2}-e^{-W(N)/2}=N+\frac{q^2}{4N}+O_q(N^{-3}).\qedhere
\]
\end{proof}

\subsection{Sharpness of the graph estimates}
In the examples below we fix the component data and plumbing
phases and prescribe the widths independently by
$|s_e|=r_0^2\exp(-T_e)$.

\smallskip\noindent\emph{Equal widths, including zero flow.}
Take a rational chain with vertices $0,\ldots,r+1$ for $r=1,2$.
The end parameters are $(3/8,3/8)$ on the left and $(1/8,1/8)$
on the right. Each interior component carries one parameter
$1+1/(2r)$. Orient $e_i=(i-1,i)$ to the right, all widths $T$.
The degrees are $1/4,-1/(2r),\ldots,-1/(2r),3/4$. Direct substitution gives
\[
 z_i=\frac{Ti(r+1-i)}{2r},\qquad
 b_{e_i}=\frac14-\frac{i-1}{2r},\qquad
 m'=(0,\ldots,0,1/2).
\]
Thus $E_{r+1}=O(1)$ and all $E_i=O(\log T)$ by the gap bound.
Write $X=-E_0$ and $\mu_i=\int_{C_{\{i\}}}\vartheta$.
Every interior rim has $w\le-T/2+O(\log T)$. From either end $J$
the linear upper barrier gives $f\le C\exp(E_J-s/3)$ with $s$
measured inwards. Between interior vertices the entire neck is
exponentially small. Since all parameters are positive, the thick
pieces have bounded background area. Thus $\sum_{i=1}^r\mu_i=O(e^{-cT})$
for some $c>0$ and $\mu_0\asymp e^{-X}$, using Jensen on the
averaging disk for the lower bound.

Both integrals in \eqref{eq:midpoint} are bounded. The cut before
vertex $i$ gives $F_{e_i}=\sum_{j<i}\mu_j=\mu_0+O(e^{-cT})$.
Summing \eqref{eq:midpoint} along the chain telescopes to
$2(r+1)T\mu_0=X+O(1)$. Hence $X\to\infty$ and
$X+\log X=\log T+O(1)$. With $D_T=\log T-\log\log T$ we obtain
\begin{equation}\label{eq:equalnecks}
 F_{e_i}=\frac{D_T+O(1)}{2(r+1)T},\qquad
 \Tr^2 H_{e_1}=2+\frac{2\pi D_T+O(1)}{(r+1)T}.
\end{equation}
Indeed the comparison term in \eqref{eq:midtrace} for the first
edge is $2+2\sin(2\pi F_{e_1})$. For $r=2$ the middle edge has
$b_{e_2}=0$ exactly. Its middle circumference is exponentially
small by the two interior rim bounds, so the first inequality
in \eqref{eq:midtrace} gives, for some $c'>0$,
\[
 4-\Tr^2H_{e_2}=4\sin^2(\pi F_{e_2})+O(e^{-c'T})
 \sim\frac{\pi^2}{9}\frac{(\log T)^2}{T^2}.
\]
Thus this holonomy is eventually elliptic and the quadratic
error in Corollary~\ref{cor:midflux} is attained even at zero flow.

\smallskip\noindent\emph{Separating and nonseparating circles.}
Take a rational component $M$ with parameter $3/2$ and two necks
of widths $T$ and $S$, both directed towards $M$, where
\[
 S=\log T\qquad\text{or}\qquad S=2\log T-\sqrt{\log T}.
\]
Attach their other ends either to one rational component with
parameter $1/4$, as in Example~\ref{ex:torus}, or to two distinct
rational components each with parameters $(1/8,1/8)$. The first
surface is a twice-marked torus and the second a five-pointed sphere.
In both cases $d_M=-1/2$, each outer degree is $3/4$, and
\[
 z_M=TS/(T+S)=S+o(1),\qquad m'_M=0 .
\]
At every outer vertex $z_v=0$ and $m'_v\ge1/4$. Thus $E_v=O(1)$
there, and the shorter neck gives $E_M=O(\log\log T)$. On the
$M$ rim of the longer neck $e$ we have
$\log(T^2f)=2\log T-S+O(\log\log T)$. Hence $T^2f\to\infty$
uniformly on both rims.

By Proposition~\ref{prop:cyltest},
$W'_e(T/2)=o(T^{-1})$ and $\Tr^2H_e=4+4\pi^4/T^2+o(T^{-2})$.
In particular the holonomy is eventually hyperbolic and the
leading constant in the last bound of \eqref{eq:midtrace}
is attained. The same conclusion holds for four parameters
$1/4$ on a sphere split into two pairs. In this case $b_e=0$
and both predicted masses are $1/2$, so the weighted estimate
and the rim bounds give $f\ge c>0$ on both rims.

Returning to the two unequal-width families, $b_e=z_M/(2T)$, hence
\begin{equation}\label{eq:torusneck}
 F_e=\frac{S}{2T}+o(T^{-1}),\qquad
 \Tr^2 H_e-4\cos^2(\pi b_e)\sim\frac{\pi^2 S^2}{T^2}.
\end{equation}
On the sphere $F_e$ is the area error at the outer vertex of $e$,
with leading coefficient $1/2$ or $1$ in units of $(\log T)/T$.
On the torus the same flux occurs on a nonseparating circle.
The trace error has order $L_e^2$ as $b_e$ approaches zero through
nonzero values.

\subsection{Changing the type at fixed flow}\label{sec:threeproof}
\begin{proof}[Proof of Theorem~\ref{thm:three}]
In either graph the degrees and total mass are
\[
 d=(1/4+\varepsilon,-1/4,-1/4,3/4),\qquad V=1/2+\varepsilon .
\]
Write $b_i=b_{e_i}$ and $F_i=F_{e_i}$. Direct substitution gives
\[
 z=(0,T/2,T/2,0),\quad (b_1,b_2,b_3)=(1/4,0,-1/4),\quad
 m'=(\varepsilon,0,0,1/2).
\]
The extra edge in the cycle has flow zero. Indeed
$2T_e b_e=z_{\rm head}-z_{\rm tail}$, $m'=d+D_\Gamma b\ge0$
and $m'\cdot z=0$, proving optimality for all $S$.
Let $\mu_j=\int_{C_{\{j\}}}\vartheta$ and $W=W_{e_2}$.

\smallskip\noindent\emph{The outer cylinders.}
For $0\le\varepsilon\le1/8$ the two sets of angle data stay
in compact subsets of the positive-angle domain, with $V\ge1/2$.
Thus the bounds of Proposition~\ref{prop:weight} and
Corollary~\ref{cor:midflux} are uniform. In what follows all
estimates are uniform in $S\ge T$. An unsubscripted $O(1)$
is independent of $0<\varepsilon\le1/8$, although the threshold
for $T$ may depend on $\varepsilon$.

As in the proof of Corollary~\ref{cor:midflux}, put $E_j=a_j(w)+z_j$.
We have $E_0,E_3\le C$ and $\varepsilon E_0+E_3/2\ge-C$.
Hence $E_3\ge-C'$ and $E_0\ge-C'/\varepsilon$.
The difference bound on $e_1,e_3$ alone gives
$E_1,E_2=O_\varepsilon(1+\log T)$. On the rims at vertices $1,2$
we therefore have $w\le-T/2+O_\varepsilon(1+\log T)$.

On $e_1$ and $e_3$, measure $s$ inwards from vertices $0$ and $3$,
respectively. The linear upper barrier gives $f\le C e^{-s/3}$.
The two integrals in \eqref{eq:midpoint} are uniformly bounded,
since both weights are at most the distance from this outer end.
On the halves adjacent to vertices $1,2$, on their thick pieces
and on the entire central cylinder, $w\le-cT$ for some fixed
$c>0$. The exponential moment in the proof of
Proposition~\ref{prop:weight} gives
\[
 \mu_1+\mu_2\le C e^{-cT/4}.
\]
In particular this estimate incurs no factor of $S$.
The cuts at $1,2$ give
$\mu_1=F_2-F_1$ and $\mu_2=F_3-F_2$ in both graphs.
Applying \eqref{eq:midpoint} to the two outer cylinders therefore gives
\begin{equation}\label{eq:outerflux}
 E_1=E_0+2TF_2+O(1),\qquad E_2=E_3-2TF_2+O(1).
\end{equation}

\smallskip\noindent\emph{The central cylinder.}
Since $z_1=z_2$, the rim estimates and \eqref{eq:outerflux} yield
\[
 A:=W(S)-W(0)+4TF_2=E_3-E_0+O(1).
\]
We fix the sign of $A$ before varying $S$. By the cut at $0$,
$\mu_0=\varepsilon+O((1+\log T)/T)$, since the extra edge in
the cycle also has width $T$. Jensen's inequality on the disk
defining $E_0$ gives $E_0\le\log\mu_0+C\le\log(2\varepsilon)+C$
for large $T$. As $E_3\ge-C'$, we may fix $\varepsilon>0$
sufficiently small that $1\le A\le C_\varepsilon$ for all large $T$.

Now $2F_2=W'(S/2)$. Comparing this with the mean slope gives
\begin{equation}\label{eq:oscflux}
 \left|2(S+2T)F_2-A\right|
 \le S\operatorname{osc}W',\qquad
 \operatorname{osc}W'=\int_0^S W''(s)\dif s\le2(\mu_1+\mu_2).
\end{equation}
Divide first by $2(S+2T)$. It follows that
$F_2=O_\varepsilon(1/S)+O(e^{-cT/4})$ and $TF_2=O_\varepsilon(1)$.
Thus $E_1,E_2=O_\varepsilon(1)$ by \eqref{eq:outerflux}.
Using the pointwise rim estimates once more and subharmonicity
on the cylinder, we obtain
\begin{equation}\label{eq:rimscale}
 f\asymp_\varepsilon e^{-T/2}\ \text{on both central rims},
 \qquad f\le B_\varepsilon e^{-T/2}\ \text{throughout}.
\end{equation}

\smallskip\noindent\emph{The three types.}
If $T\le S\le c_\varepsilon e^{T/4}$, use
$W''=2\operatorname{av}_\theta f$ in \eqref{eq:oscflux} to bound
the error there by $2B_\varepsilon S^2e^{-T/2}\le
2B_\varepsilon c_\varepsilon^2$. Choose $c_\varepsilon$ small
enough that this is at most $1/2$. Then
$1/(12S)\le F_2\le C'_\varepsilon/S$.
The middle circumference satisfies $\ell^2\le4\pi^2 B_\varepsilon e^{-T/2}$.
Since $b_2=0$, the first bound in \eqref{eq:midtrace} gives
\[
 4-\Tr^2 H\ge4\sin^2(\pi F_2)-4\sinh^2(\ell/2)
 \ge 16 F_2^2-C''_\varepsilon c_\varepsilon^2/S^2 .
\]
Here $F_2\le1/2$ for large $T$. Decreasing $c_\varepsilon$ once
more makes $C''_\varepsilon c_\varepsilon^2<1/18$. Thus
$4-\Tr^2 H\ge1/(18S^2)$, proving ellipticity.
The matching upper bound follows from \eqref{eq:midtrace}
and $F_2=O_\varepsilon(1/S)$.

For $S\ge C_\varepsilon e^{T/4}$ choose $C_\varepsilon$ so large
that $S^2\min_{\rm rims}f\ge2$ by \eqref{eq:rimscale}.
Proposition~\ref{prop:cyltest} gives hyperbolicity uniformly in
this range, since it applies along every sequence with $T\to\infty$.
If $S e^{-T/4}\to\infty$, then $S^2\min_{\rm rims}f\to\infty$,
so the same proposition gives the stated trace limit.

For fixed large $T$ the squared trace is continuous in $S$.
Indeed at every finite $S$ the fiber is smooth, and the smooth
dependence off the marks in Section~\ref{sec:geometry} applies
to the developed frame equation along the moving middle circle.
Hence some intermediate $S$ has $\Tr^2H=4$. At every such width,
$S\asymp_\varepsilon e^{T/4}$, so \eqref{eq:rimscale} gives
$f\asymp_\varepsilon S^{-2}$ on both rims.
Proposition~\ref{prop:cyltest} excludes the identity and gives
\eqref{eq:parrim}. Here $TF_2=o(1)$ by \eqref{eq:oscflux} and
the exponential area bound. Thus $W(S)-W(0)=A-4TF_2>0$,
which gives the sign in \eqref{eq:partransition}.
\end{proof}
The cylinder example proving sharpness in \eqref{eq:parrim}
does not determine the optimal remainder in either plumbing family.

\section{The pushed divisor at an arbitrary angle}\label{app:quarticgraph}
We compute $\pi_*[U_2(t,c)]$ from \eqref{eq:answer}, without
crossing walls. Use the notation of Theorem~\ref{thm:quartic} and
write $\Delta_{\rm irr}$ for the reduced nonseparating divisor,
taken to be zero in genus zero. For $-1\le\varepsilon=c-1<V$ set
\[
 \rho=\varepsilon+\varepsilon^2/2,\qquad
 p_i=(t_i+\varepsilon)_+,\qquad a_i=(p_i^2-t_i^2)/2,\qquad
 f(k,I)=-k\rho+\sum_{i\in I}a_i .
\]
Put $\delta=(\kappa_1-\sum_i t_i^2\psi_i)/2$ on the target.
The full formula is
\[
 \pi_*[U_2(t,c)]
 =f(K,[N])\delta+\frac{\rho^2}{2}\kappa_1
  -\frac12\sum_i a_i^2\psi_i
  -\frac{\varepsilon_+^4}{24}\Delta_{\rm irr}
  +\sum_D B_D D ,
\]
where the sum counts each separating divisor once. We derive
the coefficients $B_D$ below.

\smallskip\noindent\emph{Graphs over the smooth locus.}
For the edgeless graph push forward
$(\pi^*\delta-\rho\psi_c-\sum_i t_i^2D_i/2)^2/2$, with $D_i$
the disjoint sections of $\pi$. Using the forgetful identities
in the proof of Theorem~\ref{thm:fullinsert} gives the first
three terms with $a_i$ temporarily replaced by $-t_i^2/2$.
The contracted tail carrying $i,c$ has opposite degree $V+t_i>0$
and contributes, by Example~\ref{ex:parallel},
\[
 \frac{p_i^2}{2}\left(\delta+\frac{t_i^2}{2}\psi_i\right)
                  -\frac{p_i^4}{8}\psi_i .
\]
Adding these terms restores $a_i$.

\smallskip\noindent\emph{Two-edge kernels.}
There are at most two edges. With two edges all decorations
are constant, so the pushforward vanishes unless a trivalent
rational vertex contracts. A loop gives zero. For parallel edges
the contracted vertex carries only $c$ and has degree $-\varepsilon$,
while the other vertex has degree $V$. Example~\ref{ex:parallel}
gives $-\varepsilon_+^4/24$ times $\Delta_{\rm irr}$ after
accounting for the two flag labellings.

For a path of three vertices with degrees $L,M,R$ in order, set
\[
 l=\max(0,-L,-M-R),\qquad r=\max(0,-R,-L-M),\qquad
 w=(-M-l-r)_+ .
\]
The cut inequalities after \eqref{eq:capacity} are $y_1\ge l$,
$y_2\ge r$ and $y_1+y_2\ge-M$. Inclusion-exclusion leaves the
rectangle $[0,l]\times[0,r]$ minus the triangle based at $(l,r)$
with legs $w$ in the positive directions. Integrating $y_1y_2$
gives the constant kernel
\[
 \frac{l^2r^2}{4}-\Phi(l,r,w),\qquad
 \Phi(l,r,w)=\frac{lrw^2}{2}+\frac{(l+r)w^3}{6}+\frac{w^4}{24}.
\]

\smallskip\noindent\emph{A separating divisor.}
Let $H=(h,I)$ and $H'=(j,J)$ be the two sides of $D$. Write
$s=s_H$, $s'=s_{H'}$ and set
\[
 \mu=\max(0,s+\varepsilon,s'),\qquad
 \nu=\max(0,s,s'+\varepsilon).
\]
First place the moving mark on $H$. The one-edge graph contributes
\[
 \frac{\mu^2}{2}\left(-k_H\rho-\frac12\sum_{i\in I}t_i^2\right)
             -\frac{\mu^4}{8}.
\]
Indeed the cotangent class of the flag on the moving side pushes
forward to one, while classes pulled back from the opposite side
push forward to zero. A tail carrying $i,c$ on $H$ gives a path
with degrees $-t_i-\varepsilon,t_i-s,-s'$. Thus
$(l,r)=(p_i,\mu)$ and $w_i=(s-t_i-p_i-\mu)_+$. Including these
tails gives
\[
 B_H=\frac{\mu^2}{2}f(k_H,I)-\frac{\mu^4}{8}
                -\sum_{i\in I}\Phi(p_i,\mu,w_i).
\]
For $B_{H'}$ interchange the sides and interchange $\mu,\nu$.
The remaining possibility is a bridge carrying $c$ with path
degrees $-s,-\varepsilon,-s'$. Consequently
\[
 B_D=B_H+B_{H'}+\frac{\mu^2\nu^2}{4}
             -\Phi(\nu,\mu,(\varepsilon-\nu-\mu)_+).
\]
When $N=0$ and $h=j$, the bridge has the same exchange symmetry
as the old node. Marking either component breaks that symmetry,
giving the sum over both placements relative to $D$.
This completes the computation for all admissible $c$.

\smallskip\noindent\emph{Expansion at one.}
Take $|\varepsilon|$ less than $1$, $V$, every positive $t_i$
and every nonzero $|s_H|$. Then
$f(k_H,I)=s\varepsilon+(1-2h-|I\cap Z_\pm|)\varepsilon^2/2$.
If $s>0$, we have $(\mu,\nu)=(s+\varepsilon,s)$ and the only
nonzero triangles occur for $i\in I\cap Z_-$ on the left.
Each contributes
$-\Phi(0,s+\varepsilon,-\varepsilon)
=s\varepsilon^3/6+\varepsilon^4/8$. Combining the two fourth powers
and the bridge rectangle gives $-(\mu^2-\nu^2)^2/8$, whence
\begin{align*}
 B_D={}&\tfrac12s^2[-V\varepsilon+(2-g-z_\pm/2)\varepsilon^2]\\
 &+s\left(\frac{1-2h}{2}-\frac{|I\cap Z_\pm|}{3}\right)\varepsilon^3
   +\frac{1-4h-|I\cap Z_\pm|}{8}\varepsilon^4 .
\end{align*}
For $s=0$ we have $(\mu,\nu)=(\varepsilon_+,0)$ and
$B_D=(1-4h)\varepsilon_+^4/8$. If both excesses are negative
only the bridge triangle remains, giving $B_D=-\varepsilon_+^4/24$.
Together with the terms outside the separating sum this
recovers Theorem~\ref{thm:quartic}, including intersections.

For example, the four old angles $(1/2,1/2,1/2,0)$ on the sphere
meet three separating walls simultaneously. Here $V=1/2$, and
on each divisor the side of excess zero has genus zero.
Integrating over $\Mb_{0,4}$, with $\kappa_1$, each $\psi_i$ and
each boundary point of degree one, gives for small $|\varepsilon|$
\[
 \V_{0,5}(1/2,1/2,1/2,0,1+\varepsilon)
 =-\frac{\varepsilon}{16}+\frac{3\varepsilon^2}{16}
   -\frac{\varepsilon^3}{4}-\frac{\varepsilon^4}{4}
   +\frac{\varepsilon_+^2}{16}+\frac{\varepsilon_+^4}{4}.
\]
Thus the left and right quartic coefficients are $-1/4$ and zero.

For comparison, take one old mark on a torus, $0\le t_1<1$.
Integrating the quartic coefficients over $\Mb_{1,1}$ gives
$-1/48$ on the right and $\mathbf1_{\{t_1=0\}}/192$ on the left.
Indeed $\kappa_1$ and $\psi_1$ both have degree $1/24$ and the
reduced nonseparating boundary has degree $1/2$. These are also
the coefficients obtained directly from Example~\ref{ex:torus}.

\section{A full-bundle regularization at cusps}\label{app:cusp-regularization}
The domain in \cite[version 1, (1) and \S1.2]{Sau} includes $t_i=0$ and permits a
pole of order $k$ there. When its leading coefficient is nonzero the flat area
diverges logarithmically. Requiring log order at least one gives finite area but
removes one section direction per cusp at high levels. The statement below keeps
those directions. The cutoff is applied to the area \emph{before} taking the
logarithm and curvature.

Let $B=\mathcal M_{g,n}$, $X=\overline{\mathcal M}_{g,n}$, $K=2g-2+n>0$, $D=3g-3+n$,
$t_i\ge0$ and $V=K-\sum_i t_i>0$. Write $\pi$ for the universal curve and $x_i$ for
its sections. For $m_i=\lceil kt_i\rceil$ put

\[
 \begin{gathered}
 L_k=\logcan^k\Big(-\sum_i m_i x_i\Big),\qquad E=\pi_*L_k\big|_B,\\
 N=kK-\sum_i m_i,\qquad m=N-g.
 \end{gathered}
\]

Here $\omega_{\log}=\omega_\pi(\sum_i x_i)$ and $p:\PP E\to B$ parametrizes lines.
For all sufficiently large $k$, the projective fiber dimension is $m$. Let
$J=\{i:t_i=0\}$. On the stable universal curve choose smooth squared defining norms
$r_i^2$ for $i\in J$, equal to $|z|^2 e^{u_i}$ in local product coordinates at the
section, positive elsewhere, and one outside disjoint section neighborhoods. The
$u_i$ are smooth. Take positive numbers $R_{i,k}$, constant on the base, tending to
infinity independently, and set

\[
\begin{gathered}
 w_k=\prod_{i\in J}\frac{r_i^2}{r_i^2+e^{-2R_{i,k}}},\qquad
 \alpha_k^w=k\,\dc\log\int_C w_k|q|^{2/k},\\
 \dc=\frac{\ii}{2\pi}\partial\bar\partial.
\end{gathered}
\]

\begin{proposition}[Full-bundle cusp regularization]\label{prop:cusp-regularization} For $0\le d\le D$, with the full exponent $m+d$ and the original normalization,

\begin{equation}\label{eq:cut-comparison}
(-k^2)^{-d}p_*\big((\alpha_k^w)^{m+d}\big)\longrightarrow U_d(t)=\frac{1}{d!}\left(\frac{\omega_t}{4\pi^2}\right)^d.
\end{equation}

Here $\omega_t$ is the holonomy pullback in the length--twist convention, with
complex orientation. We integrate on the ordinary stratum, with orbifold
multiplicities. The coefficients converge in $L^1$ on relatively compact stable
charts after extension by zero, and locally in every finite $L^p$, $1\le p<\infty$,
on $B$. In particular no closedness condition is imposed on smooth complementary
tests. For fixed defining norms the stable-chart $L^1$ limit is uniform on compact
angle sets in $V>0$ as $k$ and the minimum depth tend to infinity. An empty product
is one and then there is no depth condition.
\end{proposition}

This is a regularized version of the comparison at a cusp, not a curvature assigned
to infinite uncut area. It asserts neither equality with the raised-order
construction at fixed $k$ nor independence under arbitrary base-dependent cutoffs.
It does not assert the mixed-sample statement \eqref{eq:jointwp} for cut metrics or
uniformity as $V\downarrow0$.

\begin{proof}[Proof of Proposition~\ref{prop:cusp-regularization}]

\emph{Inputs and conventions.} We use the finite-area comparison only for
positive log orders, including sequences with zero limiting ratios. The local inputs
are the end estimates and variational formula in Section~\ref{sec:geometry}, the
energy, sampling and first moment in Section~\ref{sec:entropy}, and the smooth Green
kernel bounds of Appendix~\ref{app:moments}. At the stable boundary we use the
shifted positive forms of Section~\ref{sec:mass}, the smooth comparison norm of
Appendix~\ref{app:metric}, and the \emph{algebraic} one-group case of
Theorem~\ref{thm:uniformclosed}. The latter is applied to the two incidence classes
on admissible grids, not to any curvature of an uncut order-$k$ pole.
Set $\Omega=\omega_t/(4\pi^2)$ by
Section~\ref{sec:identify}.

The proof allows any nonempty fixed subset $J$ of the cusp markings to carry zero
log orders, with positive integer orders elsewhere and $m_i/k\to t_i$. We use the
rational factors above. In the marked disks $l=\log(r_0/|z|)$, $\theta=\arg z$,
their estimates are as follows. At each fixed level the factors and their first two
base derivatives at fixed $z$ have an integrable majorant for $dl\,d\theta$, locally
uniformly up to the stable boundary. On compact subsets off the selected sections
they tend to one in $C^2$, including near nodes. For unit base vectors in product
disks,

\begin{equation}\label{eq:cut-weights}
0\le w_k\le1,\qquad \frac{|\partial_v w_k|^2}{w_k}+|\partial_v\partial_{\bar v} w_k|\le C w_k.
\end{equation}

The quotient is set to zero at the section. Indeed, at fixed $k$ each inner factor
decays as $O_k(e^{-2l})$. The first two derivatives of $x-\log(e^x+e^{-2R_{i,k}})$
with respect to $x=\log r_i^2$ are bounded uniformly in the depth, and the base
derivatives of $x$ at fixed $z$ are bounded. All constants in \eqref{eq:cut-weights}
can thus be taken independent of the relative growth of $k$ and the depths.

\subsection{Orders, factors and strategy}\label{sec:cut-orders}

Take $\varnothing\ne J\subseteq\{i:t_i=0\}$, $b=|J|$, $m_i=0$ on $J$ and $m_i\ge1$
off $J$, still with $m_i/k\to t_i$. Use $E=\pi_*L_k$, $N=kK-\sum_i m_i$ and $m=N-g$
for the full bundle over $B$. Raising the orders on $J$ to one gives the subbundle
$E_+\subset E$ with $N_+=N-b$ free zeros and projective dimension $m_+=m-b$. We work
at sufficiently large finite levels, so in particular $N_+\ge2g+1$, $m\ge2b$ and
$N\ge6(g+b)$ since $N/k\to V>0$. No lower bound away from zero on the other ratios
is assumed.

An ordinary section at $i\in J$ has the form $(\ell_i+O(z))(dz/z)^k$, $\ell_i\ne0$.
Its uncut area there has a divergent term $2\pi|\ell_i|^{2/k}\int dr/r$. For factors
as in \eqref{eq:cut-weights} put

\[
\begin{gathered}
 p_0=2/k,\qquad I(q)=\int_C w_k|q|^{p_0},\\
 \alpha=k\,\dc\log I,\qquad T_d=(-k^2)^{-d}p_*(\alpha^{m+d}).
\end{gathered}
\]

Write $p_+$ for the projection on the raised-order bundle of lines,
$\alpha_+=k\,dd^c\log\int_C|q_+|^{p_0}$ and
$T_d^+=(-k^2)^{-d}p_{+*}(\alpha_+^{m_++d})$. Only this last construction uses uncut
finite area. Let $d\nu=w_k|q|^{p_0}/I$, let $d\mu$ be hyperbolic area divided by
$2\pi V$, and let $Z_q=\sum_{j=1}^N Y_j$ be the free divisor. The fiber statements
below also apply when $D=0$.

On each smooth fiber the probability law is $\alpha^m$ on its projective space of
lines. The two auxiliary convergences, in probability for this law, are

\begin{equation}\label{eq:cut-concentration}
\nu\longrightarrow\mu\quad\text{in total variation},\qquad Z_q/N\longrightarrow\mu\quad\text{weakly}.
\end{equation}

The proof compares the cut and uncut energies one hyperplane at a time. To control
large moments independently of the cutoff depths, we retain one rank-one term for
the region beyond the deepest free zero at each selected cusp. At the stable
boundary we compare shifted total masses before taking limits.

\subsection{Differential formula and positivity}\label{sec:cut-variation}

Write $dA=|q|^{p_0}=\rho_0\,dx\,dy$ locally, $d\widehat\nu=dA/I$, which need not be
finite, and $w=w_k$. Use a lift $X=\partial_s+\xi\partial_z$ of a base disk tangent,
equal to $\partial_s$ in product disks about the marks, and denote by
$B_X=\partial_{\bar z}\xi$ its Beltrami representative. Write
$H_w(X)=(\partial\bar\partial w)(X,\bar X)$ in coefficient notation. Set

\[
P=Xw/w\quad(0\text{ where } w=0),\qquad
 L_w=\int_C\big(H_w(X)-|Xw|^2/w\big)d\widehat\nu.
\]

As in \eqref{eq:cut-weights} interpret $|Xw|^2/w$ as zero where $w=0$. Write the
horizontal block of $\alpha/k$ as $-\Phi(G_q)/(2\pi)$ in the notation
$\Phi(M)=\mathrm i\sum M_{a\bar b}ds_a\wedge d\bar s_b$, using the orthogonal
complement of the vertical tangent space. On ordinary sections,

\begin{equation}\label{eq:cut-variation}
G_q(v,v)=\int |B_X|^2d\nu-L_w-\min_F\int |F+P|^2d\nu .
\end{equation}

For a holomorphic lift represented by $q(s,z)(dz)^k$, the variation $F=k^{-1}X\log
q(s,z)+\partial_z\xi$ satisfies the unweighted equation \eqref{eq:source}:

\[
\begin{gathered}
 \bar\partial F=\partial_z B_X+a_q B_X+
 \frac{\pi}{k}\sum_{j=1}^N u_j\delta_{Y_j},\\
 a_q=\partial_z\log\rho_0,\qquad u_j=\xi(Y_j)-\partial_sY_j.
\end{gathered}
\]

Indeed the moving poles have coefficients $u_j/k$ and $F$ stays bounded near the
markings even at order $-k$. Here the deltas are relative to $dx\,dy$, and $a_q$ is
the logarithmic derivative of the \emph{uncut} density. Conversely, a solution with
point sources at the zeros differs from a given lift by a meromorphic function with
at most simple poles at the free zeros. Multiplying the difference by $kq$ gives an
allowed vertical variation. Thus the minimum in \eqref{eq:cut-variation} is over
solutions with variable tangent vectors $u_j$ subject to the $g$ solvability
pairings with holomorphic one-forms, and with a free additive constant.

The first derivative of $I$ integrates $wF+Xw$ against $dA$. Off the divisor $\bar X
F=(\partial_z+a_q)(\bar X\xi)-|B_X|^2$. In the second derivative, integration of the
divergence contributes $-(\bar X\xi)\partial_z w$ against $dA$, changing $\bar X Xw$
to $H_w(X)$. Thus the second derivative integrates

\[
w(|F|^2-|B_X|^2)+2\operatorname{Re}(\bar F Xw)+H_w(X).
\]

There is no flux at a marked center since $\xi=0$ on its disk. At a moving simple
zero the mixed derivative has the locally integrable $|z-Y|^{p_0-2}$ singularity of
\eqref{eq:variance}, with flux tending to zero. For an ordinary section shrink the
disks around the centers to avoid free zeros locally; fixed-level domination in
\eqref{eq:cut-weights} justifies differentiation there. Completing the square gives

\[
(\log I)_{s\bar s}=\operatorname{Var}_\nu(F+P)-\int |B_X|^2d\nu+L_w .
\]

Here $Xw=0$ at zeros of $w$, but $H_w(X)$ need not vanish there and is retained
against $d\widehat\nu$. The vertical Hessian of $k\log I$ is
$k^{-1}\operatorname{Var}_\nu(\dot q/q)$, positive modulo scaling since $w>0$ on a
thick open set. Minimizing first over constants and then over projective lifts takes
the horizontal block and proves \eqref{eq:cut-variation}.

In a disk in $J$, \eqref{eq:cut-weights} bounds the integrands of
$\|P\|_{L^2(\nu)}^2$ and $L_w$ by constants against the probability $\nu$. Thus for
any fixed smooth lift agreeing with the product lift on these disks (or lifts
uniformly bounded outside them with that same property), on a compact smooth family
and for any sequence with $\nu\to\mu$ in variation on a fixed fiber,

\begin{equation}\label{eq:cut-weight-errors}
\|P\|_{L^2(\nu)}^2+|L_w|\longrightarrow0.
\end{equation}

Indeed for unit base tangents the error on $l>L$ is bounded by

\[
C\nu\{l>L\} .
\]

This tends to zero in the iterated limit, first in $k$ and then in $L$. On the
complement the derivatives converge to zero and $w$ is bounded below. The uniform
bound itself requires no convergence assumption on $\nu$.

Globally take the lifts of \eqref{eq:cusp}, using product lifts in the small disks.
Both $\|B_X\|_\infty$ and the smooth total-space norm of $X$ outside the disks are
$O(\|v\|_\Lambda)$. For the latter assertion on $xy=s_e$, interpolate $\dot
x/x=(a/T)\dot s_e/s_e$, $\dot y/y=(1-a/T)\dot s_e/s_e$ with $a=\log(r_0/|x|)$,
$T=\log(r_0^2/|s_e|)$; $|x|a$ and $|y|(T-a)$ are bounded, and one may smooth at the
ends with the same bounds. Together with \eqref{eq:cut-weights} this gives
$G_q(v,v)\le C\|v\|_\Lambda^2$. Thus for a sufficiently large fixed $c_k=\lambda_0$
independent of $k$,

\begin{equation}\label{eq:cut-positive-shift}
A=\alpha/k+c_k\Lambda\ge0.
\end{equation}

This same shift works on $E_+$ with uncut area. For fixed $k$ the weights are
continuous on the entire projective bundle over $B$ by domination. After adding
local base potentials, positivity extends by removability. By the
continuous-potential product rules following Lemma~\ref{lem:finite} the products
have no mass on the exceptional analytic loci, and on each fiber $\alpha^m$ has mass
one. In particular pushforwards may be computed on the ordinary locus by taking full
vertical degree:

\begin{equation}\label{eq:cut-fiber-split}
T_d=\binom{m+d}{d}(2\pi k)^{-d}\,\EE[\Phi(G_q)^d] ,
\end{equation}

where expectation is under that fiber law. This also gives the degree-zero
assertion.

\subsection{A hyperplane energy estimate}\label{sec:cut-hyperplane}

On a projective fiber of dimension $M$, for continuous semipositive weights on
$\cO(1)$ written as logarithmically homogeneous functions on the cone, put

\[
\mathcal E_M(U,B)=\sum_{i=0}^M\int(U-B)(dd^cU)^i(dd^cB)^{M-i} .
\]

In this energy $B$ denotes a weight. By the integration by parts in
\eqref{eq:ordering} this energy is additive in successive changes and satisfies

\begin{equation}\label{eq:cut-energy-ordering}
\int(U-B)(dd^cU)^M\le \frac{\mathcal E_M(U,B)}{M+1}\le\int(U-B)(dd^cB)^M.
\end{equation}

In particular energy is monotone. We need an estimate whose cost per normal
coordinate is much smaller than $k^2$.

\begin{lemma}[One-hyperplane energy bound]\label{lem:cut-hyperplane} Write a point as $(x,y)$ with $y\in\CC$, let $H=\{y=0\}$, and suppose

\[
U=k\log\big(e^{U_H(x)/k}+L|y|^{2/k}\big),\qquad B\ge\log |y|^2-D_0.
\]

Here $L>0$, $U_H,B$ are continuous weights with positive curvature (semipositive
suffices), $M\ge1$, and $e^{U_H/k}$ is extended by zero at $x=0$. Then

\begin{equation}\label{eq:cut-hyperplane-energy}
\mathcal E_M(U,B)\le \mathcal E_{M-1}(U_H,B|_H)+D_0+k\left(\log L+\sum_{j=1}^M\frac1j\right).
\end{equation}

\end{lemma}
\begin{proof} Put $a=dd^c U$, $b'=dd^c B$, $h_\varepsilon=\log(|y|^2+\varepsilon\|(x,y)\|^2)$. Telescoping and integration by parts give

\[
\mathcal E_M(U,B)=\int (U-B)dd^c h_\varepsilon\sum_{i=0}^{M-1}a^i(b')^{M-1-i}
 +\int(U-h_\varepsilon)a^M-\int(B-h_\varepsilon)(b')^M .
\]

For example, subtract $b'$ from $dd^c h_\varepsilon$ in the first integral and
transfer $dd^c$ to $U-B$. The first term tends to the restricted energy: $dd^c
h_\varepsilon\to[H]$, and wedging successively with continuous-potential factors
commutes with this convergence by the recursion $dd^c(uS)$, locally uniform mass
bounds (or the common cohomological masses), and continuity of $u$. The resulting
products on $[H]$ are the products of the restrictions by the same recursion. On the
unit sphere $h_\varepsilon\le B+D_0+o(1)$ for fixed data, so the last term
contributes at most $D_0+o(1)$. Finally under $a^M$ the variable

\[
t= L|y|^{2/k}/(e^{U_H/k}+L|y|^{2/k})
\]

has density $M(1-t)^{M-1}dt$. Indeed project away from $x=0$, set $y=z^k$, and at a
point choose $\partial U_H=0$ in the line representative. The vertical form is $k$
times Fubini--Study in $z\sqrt L e^{-U_H/(2k)}$, with radial probability $dt$; the
horizontal block is $(1-t)dd^c U_H$. The cover degree cancels $k$ and there are $M$
choices of the vertical factor. This calculation for smooth $U_H$ passes to
continuous weights by uniform unitary regularization, since $t$ converges uniformly
and the laws are probabilities. This identifies the distribution on continuous tests
before computing its logarithmic moment. There is no mass on the omitted analytic
loci. Thus $\int (U-\log |y|^2)a^M=k(\log L+\sum_{j=1}^M1/j)$, by integrating $-\log
t$ (equivalently integrate $(1-(1-t)^M)/t$). This bounds the second term from above
and proves \eqref{eq:cut-hyperplane-energy}.
\end{proof}

\subsection{The cut law and the first moment}\label{sec:cut-energy}

\emph{Holomorphic lifts in finitely many degrees.} Work on relatively compact smooth
family charts, shrinking them as necessary. The leading coefficients $\ell_i$ in the
frames $(dz/z)^k$ are intrinsic, since the transition factors of $dz/z$ are one on
the section. We have an exact sequence over $B$

\[
0\longrightarrow E_+\longrightarrow E\xrightarrow{(\ell_i)_{i\in J}}\cO^b\longrightarrow0 .
\]

Indeed $H^1$ of the smaller line bundle vanishes by the degree bound on $N_+$. In
particular a generic section has all these coefficients nonzero. Choose holomorphic
lifts $s_i$ of the coordinate vectors with coefficients bounded by $C^k$ in fixed
log frames, as follows. Choose numbers $t'_a>t_a$ for \emph{every} $a\notin J$ with
$\sum_{a\notin J}t'_a<K$. Fix $h$ so large that in each degree $h\le j<2h$ imposing
orders $\lceil jt'_a\rceil$ off $J$ still leaves degree at least $2g+1$ after one
additional condition at every point of $J$. In these finitely many degrees lift each
coordinate vector holomorphically on a common smaller chart by the same
surjectivity. Write $k=uh+j$, $h\le j<2h$. Multiply $u$ copies of the degree-$h$
lift by the degree-$j$ lift for the \emph{same} coordinate vector. The leading
coefficients are the required ones, the strict margin ensures orders at least $m_a$
off $J$ for large $k$, and boundedness of the finite list gives the exponential
bound.

Put $W_i=1+\int_{|z|<r_0} w\,dl\,d\theta$ in the $i$th disk. By
\eqref{eq:cut-weights} and Cauchy--Schwarz, $|\partial W_i|\le
C(W_i-1)^{1/2}W_i^{1/2}\le C W_i$, so we may use a \emph{base-constant} value
$W_i^*$ from a chart center, comparable to $W_i$ throughout a smaller chart. In
holomorphic coordinates write

\[
q=q_++\sum_{i\in J}(W_i^*)^{-k/2} y_i s_i,\qquad Y=\sum_{i\in J}|y_i|^{p_0} .
\]

The following bounds use no size restriction on $W_i$:

\begin{equation}\label{eq:cut-split-area}
Y\le Ck I(q),\qquad I(q)\le I(q_+)+CkY.
\end{equation}

Indeed submean on a fixed rim gives $|f(0)|^{p_0}\le C I(q)$ and
$|f(z)-f(0)|^{p_0}\le C I(q)|z|^{2/k}$ on a smaller disk by Cauchy's formula, using
a larger rim. Since $||u+v|^{p_0}-|u|^{p_0}|\le |v|^{p_0}$, the nonconstant part
costs $O(k I(q))$ against the bounded cut since $\int_0^\infty e^{-2l/k}dl=k/2$.
Therefore $W_i|\ell_i(q)|^{p_0}\le CkI(q)$, giving the first inequality since
$|y_i|^{p_0}=W_i^*|\ell_i(q)|^{p_0}$. On a lift $s_i$ the nonconstant parts cost
$O(k)$, its one nonzero leading coefficient costs at most $W_i$, and the other
marked disks cost $O(k)$ by factoring at least one zero of the log coefficient.
Subadditivity proves the second inequality.

\emph{Comparison weights.} In Sections~\ref{sec:cut-energy}--\ref{sec:cut-moments}
the split comparison weight denoted by $U_1$ is auxiliary; it is not the target form
$U_1(t)$. Write $a=k\log I$, $a_+^w=k\log I(q_+)$, and $a_+^1=k\log\int
|q_+|^{p_0}$; set

\[
U_w=k\log(e^{a_+^w/k}+CkY),\qquad U_1=k\log(e^{a_+^1/k}+CkY).
\]

Of the two split weights only $U_1$ will be differentiated on the base, using the
holomorphic splitting above. Here $a_+^w$ is the restriction of $a$, whereas $a_+^1$
uses uncut area. On the kernel let $\mu_*$ be the hyperbolic probability for angles
in turns $m_i^+/k$, where $m_i^+=m_i+\mathbf 1_{i\in J}$. Let $K_L$ omit depths
$l>L$ at \emph{all} marks, $s=\mu_*(K_L)$ and $\sigma_L=\mathbf1_{K_L}\mu_*/s$. For
fixed large $L$, $s\ge1/2$ by \eqref{eq:tail}. For this fixed $L$ and $k\ge k_0(L)$
choose $0<c_{k,L}\le1$ tending to one as $k$ increases with $w\ge c_{k,L}$ on $K_L$.
Define

\[
B_L(q)= k\int_{K_L}\log\frac{|q|^{p_0}}{d\sigma_L}\,d\sigma_L+k\log c_{k,L},\qquad
 B=\max\{B_L,k\log(k^{-3}Y)\} .
\]

Here $B$ denotes a comparison weight, not the moduli space, and the density ratio is
between area elements. Both $B_L$ and $B$ are continuous fiber weights of positive
curvature: the first is an average of logarithms of linear evaluations plus
constants, continuous by the moving-zero argument in the proof of
Lemma~\ref{lem:entropy}, and the maximum has no singularity along $Y=0$. Jensen and
\eqref{eq:cut-split-area} give $B\le a\le U_w$ for large $k$. On the kernel
$B|_{E_+}=B_L^+=B_L|_{E_+}\le a_+^w$ and also $B_L^+\le a_+^1$ by Jensen since
$c_{k,L}\le1$.

We claim, with estimates uniform on the smaller charts,

\begin{equation}\label{eq:cut-kernel-energy}
 \begin{gathered}
 \lim_{L\to\infty}\limsup_{k\to\infty}
 k^{-2}\mathcal E_{m_+}(a_+^1,B_L^+)=0,\\
 \limsup_k k^{-2}\mathcal E_{m_+}(a_+^w,a_+^1)\le0.
 \end{gathered}
\end{equation}

Here and below an upper-limit bound uniform on a chart means one may insert its
supremum before the upper limit. For the second statement, $0\le w\le1$ gives
$a_+^w\le a_+^1$. Monotonicity of the energy therefore gives
$\mathcal E_{m_+}(a_+^w,a_+^1)\le0$ at each level under consideration, uniformly
on the chart.

For the first statement put $u=\log(|q_+|^{p_0}/d\mu_*)$, $B_*=k\int u\,d\mu_*$. By
the \emph{upper} bound of \eqref{eq:ordering} and the independent-sampling estimate
for $(dd^cB_*)^{m_+}$ in the proof of Lemma~\ref{lem:entropy}, $\mathcal
E_{m_+}(a_+^1,B_*)=o(k^2)$; multiplying area by a fiber-constant normalization
changes both weights by the same constant. Put $\Gamma=\mu_*-\sigma_L$. Then

\[
(B_*-B_L^+)/k=\int u\,d\Gamma-\log(sc_{k,L}).
\]

In the Green representation \eqref{eq:green} the additive constant drops out,
leaving
\[
 k^{-1}\sum_{j=1}^{N_+}G_C(x,Y_j)
 -\frac{N_+}{k}\int G_C(x,y)d\mu_*(y)
\]
inside the integral against $\Gamma$. In each mixed product for $\mathcal
E_{m_+}(B_*,B_L^+)$, $m_+$ zeros are specified independently with laws $\mu_*$ or
$\sigma_L$, and only $g$ remain. Consequently the absolute value of the \emph{mean}
of $\int u\,d\Gamma$ in any such product is bounded by

\[
C\iint |G_C(x,y)|\,d|\Gamma|(x)d\mu_*(y)+O(\log(2k)/k).
\]

Indeed $\sigma_L\le2\mu_*$ controls the specified zeros, the background obeys the
same double-integral bound, and the other $g$ zeros cost only the displayed error
since $|\Gamma|\le3\mu_*$ and $\sup_y\int |G_C(x,y)|\,d\mu_*(x)=O(\log(2k))$ by
\eqref{eq:tail}. The double integral tends to zero uniformly as $L$ increases. In
each marked disk the dominating measures have density $C(1+l)^{-2}$ in cylinder
coordinates by \eqref{eq:tail}; the logarithm is bounded in absolute value by
$C+2\min(l_x,l_y)$ plus an angular logarithm with bounded angular integral. The
minimum is integrable since its tail is $O((1+l)^{-2})$ for the product measure. Off
these ends use local logarithmic integrability. Now $|\Gamma|\le
\mathbf1_{K_L^c}\mu_*+2(1-s)\mu_*$ and $1-s\to0$ uniformly. This proves
\eqref{eq:cut-kernel-energy}; Jensen gives the nonnegative lower bound for its first
energy, not for the second at a finite level.

Apply \eqref{eq:cut-hyperplane-energy} successively to the $b$ normal coordinates,
with $L$ in that lemma equal to $Ck$. The second weight can be $B$, $a$, or $U_1$:
in each case it dominates $\log|y_i|^2-O(k\log k)$ even on every intermediate
subspace, by construction and \eqref{eq:cut-split-area}. Since $b$ is fixed and
$m=O(k)$, the \emph{total} error is $O(k\log k)$. In particular

\[
0\le \mathcal E_m(a,B)\le \mathcal E_m(U_w,B)
 \le \mathcal E_{m_+}(a_+^w,B_L^+)+O(k\log k).
\]

By additivity and \eqref{eq:cut-kernel-energy}, the upper limit after division by
$k^2$ tends to zero as $L\to\infty$. Also

\[
\begin{aligned}
 \mathcal E_m(U_1,a)&\le \mathcal E_{m_+}(a_+^1,a_+^w)+O(k\log k)
 \le \mathcal E_{m_+}(a_+^1,B_L^+)+O(k\log k),\\
 \mathcal E_m(a,U_1)&\le\mathcal E_m(U_w,U_1)
 \le\mathcal E_{m_+}(a_+^w,a_+^1)+O(k\log k).
 \end{aligned}
\]

By antisymmetry $\mathcal E_m(U_1,a)=o(k^2)$ locally uniformly. For the sampling
estimate the left inequality in \eqref{eq:cut-energy-ordering} gives

\[
0\le\EE[(a-B)/k]\le\frac{\mathcal E_m(a,B)}{k(m+1)} ,
\]

which tends to zero in the same iterated sense since $(m+1)/k\to V$. Where $B=B_L$
the relative entropy satisfies

\[
D(\sigma_L\Vert\nu)=(a-B_L)/k+\log c_{k,L}-\int\log w\,d\sigma_L\le(a-B)/k .
\]

Where $B>B_L$, \eqref{eq:cut-split-area} gives $(a-B)/k\ge2\log k-\log C\ge\log k$
eventually. Markov's inequality discards this branch. Pinsker's inequality on the
other branch, $\mu_*\to\mu$ in variation by \eqref{eq:tail} and the uniform tail
bound prove the first assertion of \eqref{eq:cut-concentration}.

\emph{Recovering the zeros.} Scale $q$ so that $k^{-1}\log\|q\|^2$ in a smooth
metric on $L_k$ has mean zero for a smooth probability area. Its Green
representation has $N$ terms $G_C(\cdot,Y_j)/k$ and a smooth background term with a
smooth limit, by choosing smoothly convergent weights on $L_k/k$. Thus it is bounded
above and along any weakly convergent sequence of empirical measures it converges in
every finite $L^s$ on the curve (the Green kernel depends continuously on the pole
into these spaces). Away from the marks the same holds for the physical log area
density; the cut tends to one there. Consider such a sequence with $\nu\to\mu$ in
variation. On a fixed off-mark disk the exponential has a positive finite limiting
integral by the upper bound. Dividing the cut integral there by the disk mass of
$\nu$, which tends to the positive $\mu$-mass, determines a positive finite limit of
$I$. Hence on the punctured curve the limiting normalized log density is $\log\rho$
for $d\mu=\rho\,dx\,dy$. There $dd^c\log\rho_0=Z_q/k$ and $dd^c\log\rho=V\mu$, so
$V$ times the empirical limit equals $V\mu$ off the marks. This exhausts its mass,
so there are no atoms at marks. Compactness gives the probabilistic assertion. The
same Green argument with the differentiated kernel gives $a_q\to\partial_z\log\rho$
in local $L^s$ off the marks for $1<s<2$ along these deterministic sequences.

\emph{The signed first moment.} For $D>0$ consider $U_1$ in the holomorphic
splitting. It has a lower curvature bound by a smooth base form locally at each
level, by log-sum positivity after a common shift, with continuous extension across
$q_+=0$. The normal coefficients $Ck$ and the rescalings $W_i^*$ are constant on the
chart. We compute

\[
p_*(dd^c U_1)^{m+1}=p_{+*}(dd^c a_+^1)^{m_++1}.
\]

Indeed add one normal variable at a time. For the resulting projective dimension $M$
project away from $x=0$ and use the coordinates of \eqref{eq:cut-hyperplane-energy}.
In full degree $M+1$ the single vertical factor and the remaining $M$ horizontal
factors give $(M+1)\int_0^1(1-t)^Mdt=1$ after cancellation of the cover degree. This
calculation holds on the ordinary kernel locus away from coordinate hyperplanes; the
omitted analytic loci have no mass by the continuous product rules. Telescoping the
two powers on the full bundle gives $dd^c\mathcal E_m(U_1,a)$ after pushforward, by
the projection formula: each term is a continuous weight difference times a closed
product, so $dd^c$ commutes with proper pushforward. Thus

\begin{equation}\label{eq:cut-first-moment}
T_1-T_1^+=k^{-2}dd^c\mathcal E_m(U_1,a)\longrightarrow0 \quad\text{in currents on }B.
\end{equation}

Only a scalar potential tending to zero is differentiated distributionally. No
fixed-dimensional continuity assertion was used as $m$ grew.

\subsection{Uniform moments without a depth factor}\label{sec:cut-moments}

\begin{lemma}[Uniform moments independent of the cutoff depths]\label{lem:cut-moments}
Fix $g,n$, a relatively compact smooth family chart, and a compact set of angle
lists in $V>0$ containing the order ratios $(m_1/k,\ldots,m_n/k)$. For every fixed
$1\le s<\infty$ and all sufficiently large $k$,

\begin{equation}\label{eq:cut-moments}
\sup_C\EE\|G_q\|^s\le C_s.
\end{equation}

The constant $C_s$ and the threshold for $k$ depend only on the chosen family chart,
$g,n$, the angle compact set and $s$, with the defining norms fixed. They are
independent of all cutoff depths $R_{i,k}$ and of their relative growth rates. In
particular, the constants may depend on a positive lower bound for $V$ on the angle
compact set.
\end{lemma}
\begin{proof}

Use a smooth probability area $\sigma$, smooth metrics for pointwise norms, and a
smooth function $\psi$ positive except at the marks, equal to squared coordinate
distance near each. For $g>0$ put

\[
\lambda=\min_{\|\eta\|_{L^2}=1}\frac1N\sum_j\psi(Y_j)|\eta(Y_j)|^2
\]

over holomorphic one-forms. For $g=0$ set $\lambda=1$. The minimum is positive on
the ordinary locus. As in the Green normalization above, the smooth log norm has
mean zero. Then $I\ge c>0$ by Jensen on a fixed off-mark disk: the Green kernel has
a uniformly bounded absolute integral there for every pole. In each marked disk the
uncut density $\rho_0=dA/(dx\,dy)$ is at most $C|z|^{-2}$, and elsewhere it is
bounded. Constants here and below are for this normalization, independent of the
depths. The logarithmic derivative $a_q$ has bounded local $L^u$ norms for $1<u<2$
by the differentiated Green representation, including the prescribed poles.

\emph{Deterministic estimate.} We have $\|G_q\|\le C(1+\lambda^{-2})$. To see it,
choose the representatives $B_X$ supported off all marks. As in the lift argument in
Appendix~\ref{app:moments}, impose the $g$ constraints of \eqref{eq:source} by using
the values at the zeros of a linear combination $U$ of the fields
$\psi\eta_j^\sharp$ for an orthonormal basis of one-forms (conjugate metric duals).
The obstruction before adding the point sources is bounded by the $L^u$ estimate,
and the correction matrix is the empirical Gram matrix times $\pi N/k$. Thus the
coefficients are $O(\lambda^{-1})$. Set $U=0$ if $g=0$. Then a feasible lift is

\begin{equation}\label{eq:cut-lift}
F=\partial_z U+a_q U+R,\qquad
 \bar\partial R=\partial_z B_X+a_q B_X-\partial_{\bar z}\partial_z U-a_q\partial_{\bar z}U .
\end{equation}

The marking delta terms vanish since $U$ vanishes there, and the zero delta terms
are exactly those required. The mean-zero remainder has $W^{1,u}$ norm
$O(1+\lambda^{-1})$. Near a mark $R=R_0+zR_1$ with $R_0$ bounded and $R_1$ in $L^2$,
with this same bound: $\partial_{\bar z}U$ is $z$ times a smooth coefficient, so
solve separately for the smooth part and for $z$ times the $L^u$ part by the local
Cauchy transform, using the interior estimate on the holomorphic remainder. Since
$|z|^2\rho_0$ is bounded and $\nu$ has mass one, this bounds the cost of $R$. For
$\zeta$ a smooth nonnegative chart cutoff,

\[
\int \zeta|U|^2|a_q|^2\rho_0\,dx\,dy=\int \rho_0\,\partial_{z\bar z}(\zeta|U|^2)\,dx\,dy .
\]

Use the \emph{uncut} density in this identity: it holds off the divisor by log
harmonicity, at simple zeros by vanishing flux, and at an order-$k$ pole the flux
tends to zero because $|U|^2=O_q(|z|^4)$, $\rho_0=O_q(|z|^{-2})$,
$|\nabla\rho_0|=O_q(|z|^{-3})$. The integrand on the right is bounded near the marks
by $C\lambda^{-2}|z|^2\rho_0$; no unweighted integral of $\rho_0$ there is needed.
Together with bounded $w$, \eqref{eq:cut-variation} and the uniform bound preceding
\eqref{eq:cut-weight-errors}, this proves the deterministic estimate.

\emph{Ordered zeros and splitting off the innermost disks.} It remains to control
$\lambda^{-1}$ if $g>0$. Work on the ordinary ordered Abel fiber $S\subset C^N$ of
$L_k$, of dimension $m$, covering the ordinary projective fiber with degree $N!$.
The Abel differential is onto since a nonzero one-form cannot vanish at $N>2g-2$
distinct points. All matrix inequalities below are in smooth unit frames; universal
form normalization constants may be absorbed in $C$. A tangent vector $\dot Y$
gives, modulo constants,

\begin{equation}\label{eq:cut-zero-kernels}
\dot q/q=\sum_j K_j(z)\dot Y_j,
 \qquad |K_j(z)|\le C/\operatorname{dist}(z,Y_j),\quad
 |\nabla_z K_j(z)|\le C/\operatorname{dist}(z,Y_j)^2 .
\end{equation}

Use the harmonic-projected right inverse of $\bar\partial$ on each point source.
Equivalently cut off the principal part $-1/(z-Y_j)$ on a fixed coordinate ball and
correct the smooth annular error after harmonic projection by the mean-zero inverse.
The correction is uniformly smooth by elliptic estimates, and the harmonic
obstructions cancel on $TS$. This gives both estimates in
\eqref{eq:cut-zero-kernels}.

Fix an off-mark disk of possible anchors $p'$ and use a local log frame there for
evaluation $q(p')$. For each normalized $q$ a set of anchors of $\sigma$-measure at
least $c>0$ satisfies

\begin{equation}\label{eq:cut-anchors}
c\le |q(p')|^{p_0}\le C,\qquad \min_j\operatorname{dist}(p',Y_j)\ge1/k.
\end{equation}

Indeed the absolute integral of the normalized logarithm on that disk and the
pointwise upper bound are controlled by the Green representation, and the excluded
balls have area $O(N/k^2)$. For now work on this good set, with $p'$ fixed when
differentiating. Put

\begin{equation}\label{eq:cut-residue-weights}
h_i=\ell_i(q)/q(p'),\qquad A_i=W_i |h_i|^{p_0},\qquad 1+A_i\le Ck I .
\end{equation}

The inequality follows from \eqref{eq:cut-split-area}, \eqref{eq:cut-anchors} and
$I\ge c$. The ratios are invariant under scaling of $q$.

In each marked disk let $l_j=l(Y_j)$, taking zero outside that disk, and
$l_{\max}=\max_j l_j$ for the disk. Take disjoint disks with slightly larger
coordinate extensions. For $i\in J$ let $D_i$ be the inner disk $l>l_{\max}+\log 2$.
There every factor $|1-z/Y_j|$ for a zero in the marked disk is at most $3/2$. In
particular

\begin{equation}\label{eq:cut-inner-area}
\int_{D_i} w\,dA\le C W_i |\ell_i|^{p_0}\le C A_i .
\end{equation}

For detail, writing $q=f(z)(dz/z)^k$ at this mark of order $-k$, the function
$\log|f(z)|^{p_0}$ is a smooth term with uniformly bounded oscillation plus
$k^{-1}\sum_{Y_j\text{ in disk}}\log|z-Y_j|^2$ on the half disk; poles of the Green
representation outside that disk have uniformly bounded oscillation on the half
disk, and $N/k$ is bounded. Compare to the value at its center. This proves
\eqref{eq:cut-inner-area} also when there are no zeros in that disk.

Let $O$ be the complement of these $b$ inner disks. Bound the variance in the
vertical Hessian by the square after subtraction of the value at $p'$. On $D_i$
split this difference at $x_i$: the constant piece is $d\log h_i$ because the value
of the variation at the center in the log frame is $\dot\ell_i/\ell_i$. Put
$K(z)\dot Y=\sum K_j(z)\dot Y_j$. On the ambient $N$ coordinates define nonnegative
Hermitian forms

\[
\begin{aligned}
 Q_0(\dot Y)&=k^{-1}\left(\int_O |K(z)\dot Y|^2w\,dA+
 \sum_{i\in J}\int_{D_i}|(K(z)-K(x_i))\dot Y|^2w\,dA\right),\\
 Q_p(\dot Y)&=k^{-1}\left(\int_O w\,dA\right)|K(p')\dot Y|^2,\qquad Q=Q_0+Q_p.
 \end{aligned}
\]

By \eqref{eq:cut-inner-area}, on $TS$ the vertical form satisfies

\begin{equation}\label{eq:cut-rank-one-split}
\alpha_{\rm vert}\ \preceq\ \frac C I\left(Q+\frac1k\sum_{i\in J} A_i |d\log h_i|^2\right).
\end{equation}

The point of \eqref{eq:cut-rank-one-split} is to retain the singular directions as
rank one, not to bound them by their diagonals. The partition into disks is made
pointwise after taking the Hessian; no moving disk is differentiated.

\emph{Diagonal bounds for the remaining matrix.} Fix $0<c_1\le1$ with $c_1N/k\le1$.
For $y=Y_j$ in a marked disk put

\[
B_j(L)=\frac{c_1}{k}\sum_{s\ne j}\min(L,l_s),\qquad
 d_j=|y|^{-2}\exp\big(-c_1 l_j/k-B_j(l_j)\big),
\]

and take $d_j=1$ off the disks. Then $d_j\ge c>0$ and

\begin{equation}\label{eq:cut-diagonal-bounds}
(Q_0)_{jj}\le C d_j,\qquad (Q_p)_{jj}\le C k^2,\qquad \operatorname{rank}Q_p\le1 .
\end{equation}

Here are the radial details, including the part where an uncut positive order is
unavailable. In a disk let $e=1$ at a positive order and $e=0$ at an order zero.
Extracting the $j$th zero in the Green representation, and using $|z-Y_s|\le
2\max(|z|,|Y_s|)$ for the others, gives

\begin{equation}\label{eq:cut-radial-density}
\rho_0(z)\le C\operatorname{dist}(z,y)^{2/k}|z|^{-2}
 \exp(-2e l/k-B_j(l)).
\end{equation}

Without extraction use the analogous sum over all zeros. Thus $\int_O w\,dA=O(k)$:
for $e=1$ use the radial power; for $e=0$ and $0\le l\le l_{\max}$ the deepest zero
supplies $e^{-c_1 l/k}$, and the extra interval has length $\log 2$. This proves the
second bound of \eqref{eq:cut-diagonal-bounds} by \eqref{eq:cut-anchors}.

For the first bound, on $|y|/2\le|z|\le2|y|$ the integral of $|z-y|^{-2+2/k}$ is
$O(k|y|^{2/k})$ and $B_j$ is $1$-Lipschitz. On $|z|>2|y|$, use $B_j(l_j)-B_j(l)\le
l_j-l$ and integrate $|z|^{-4+2/k}(|z|/|y|)$ against plane area, giving
$O(|y|^{-2+2/k})$ for large $k$, before the common factor $e^{-B_j(l_j)}$. On $O$
with $|z|<|y|/2$ one needs a radial integral of length $O(k)$ \emph{after
weighting}. For $e=1$ use the radial power. For $e=0$ the interval is empty if
$l_j=l_{\max}$; otherwise a different deepest zero gives $B_j(l)-B_j(l_j)\ge
c_1(l-l_j)/k$ up to $l_{\max}$, with only $\log2$ more to integrate. The extracted
factor is $O(|y|^{2/k})$ there. On $D_i$ use instead $|K_j(z)-K_j(0)|\le C|z|/|y|^2$
from \eqref{eq:cut-zero-kernels}. Since the inner radius is at most $|y|/2$, the
integral there is $O(|y|^{-2+2/k}e^{-B_j(l_j)})$ before division by $k$.
Contributions from separated disks cost $O(k)$ before division, using $\int_O
w\,dA=O(k)$ and the $O(|z|)$ kernel difference at separated centers. For $y$ near a
rim or off the disks use the local extracted factor on a fixed ball off the marks,
with integral $O(k)$, and the separated estimates elsewhere. This proves
\eqref{eq:cut-diagonal-bounds}.

For any coordinate set $I'$ the principal determinant of $Q$ on it is bounded by
$C^N\prod_{j\in I'}d_j$. Indeed expand the rank-one update: the determinant of $Q_0$
is bounded by Hadamard, and each cofactor by the geometric mean of the two
corresponding principal cofactors by positivity of the exterior matrix. With $d_j\ge
c$ the loss from the update is at most polynomial in $N,k$, absorbed in $C^N$ since
$N/k\to V>0$. This is why the possibly large anchor entries have not been included
in every diagonal.

\emph{Joint projections.} For $L'\subseteq J$ put $h=|L'|$ and retain $M=m-h$ zero
coordinates indexed by $I'$. Define

\[
\Pi_{I',L'}=( (Y_j)_{j\in I'}, (h_i)_{i\in L'}),\qquad
 d\gamma_i(u)=\frac{W_i|u|^{2/k}}{(1+W_i|u|^{2/k})^2}\frac{\mathrm i\,du\wedge d\bar u}{|u|^2}.
\]

Let $d_j^{I'}$ omit all indices outside $I'$ in $B_j$. On the good anchor set
\eqref{eq:cut-rank-one-split} implies

\begin{equation}\label{eq:cut-joint-projection}
\frac{\alpha_{\rm vert}^m}{N!}\le C^N\sum_{L',I'}
 \Big(\prod_{j\in I'}d_j^{I'}\Big)\Pi_{I',L'}^*
 \left(\sigma^{\otimes M}\otimes\bigotimes_{i\in L'}d\gamma_i\right).
\end{equation}

To check the volume factors, let $P_{I',L'}$ denote the determinant on $TS$ of the
$M$ retained unit coordinate differentials followed by $dh_i/h_i$ for $i\in L'$. The
ratio block in \eqref{eq:cut-rank-one-split} is diagonal; the same subset $L'$
occurs on both sides of the Hermitian product, each logarithmic differential at most
once. By the exterior-power expansion the term for $L'$ is bounded, apart from the
common volume and $C^m$, by

\[
\frac{m!}{N!}I^{-m}k^{-h}\prod_{i\in L'}A_i
 \sum_{|I'|=|J'|=M}|\det Q_{I',J'}|\,|P_{I',L'}P_{J',L'}| .
\]

Indeed $\binom mh h!M!=m!$ and $N!$ is the covering degree. By positivity of the
exterior matrix, the principal bounds and Cauchy--Schwarz, the double sum is at most

\[
C^N\binom NM\sum_{|I'|=M}\Big(\prod_{j\in I'}d_j\Big)|P_{I',L'}|^2 .
\]

The squared determinant is precisely the joint projection volume density with the
factors $|h_i|^{-2}$ included. There is no further factorial for product measure. To
insert the denominators of $d\gamma_i$ use

\[
I^{-m}k^{-h}\prod_{i\in L'}(1+A_i)^2\le C^{2h} k^h I^{2h-m}\le C_1^N,
\]

by \eqref{eq:cut-residue-weights}, $I\ge c$, $m\ge2b$, and fixed $b$. Omitting
interactions increases the bound. This proves \eqref{eq:cut-joint-projection}
without any lower bound on the distance of a free zero from a mark.

\emph{Sheet count and averaging.} For each fixed anchor, the joint projection has at
most $(g+h)!$ regular sheets. In fact given its image, the section satisfies $M$
linear vanishing conditions and $h$ linear equations $\ell_i(q)=h_i q(p')$. At a
regular point these $m$ conditions must be independent: otherwise a nontrivial
projective variation would preserve them infinitesimally, and by simplicity of the
zeros have zero differential under the projection. Thus the projective section is
unique and only the omitted $g+h$ zeros can be permuted. Critical points contribute
zero projection volume. The integral of each $d\gamma_i$ over $\CC^*$ is $2\pi k$,
\emph{independent of $W_i$}, by the substitution $v=W_i |u|^{2/k}$.

To apply \eqref{eq:cut-joint-projection}, average over the good anchors of
\eqref{eq:cut-anchors}, using their uniform positive measure on the left. On the
right use Tonelli. For each fixed anchor enlarge the domain by dropping goodness,
keeping $q(p')\ne0$, and use change of variables on regular sheets. Thus for an
event on the ordered fiber, take in each summand any condition on its retained
coordinates \emph{implied by the event}. Its product-volume integral with the
displayed $d_j^{I'}$, multiplied by $C^N$ and summed over the choices, bounds the
original probability. No independence on the Abel fiber is asserted.

\emph{Tail of the inverse Gram matrix.} We give the last estimates to specify how
much of the loss in \eqref{eq:cut-joint-projection} is harmless. With $a$ retained
points in one disk and $l_1\ge\cdots\ge l_a$, the product bound after angular
integration is

\[
C^a\exp\left(-\frac{c_1}{k}\sum_{j=1}^a(2j-1)l_j\right)\prod_j dl_j.
\]

Indeed the factors $|y|^{-2}$ cancel radial area and the double sum of minima counts
$2(j-1)l_j$. Half the exponent, with $\sum(2j-1)l_j=\sum j^2(l_j-l_{j+1})$ and
$l_{a+1}=0$, integrates after counting orders to at most $C^a(2k/c_1)^a/a!\le C^a
e^{2k/c_1}$. The other half supplies $e^{-c_2 N L}$ if a fixed positive fraction of
$N$ has depths above $L$ in this disk. There are only finitely many disks.

For unit holomorphic one-forms there is a $\delta>0$ with $\sigma\{|\eta|^2<4\sqrt
u\}\le C u^\delta$ for $0<u<1$. Indeed for $g\ge2$ the Green representation of
$\log|\eta|^2$ gives $|\eta|^2\ge c r^{4g-4}$ outside the radius-$r$ disks about its
$2g-2$ zeros, counted with multiplicity, as in the lift estimate in
Appendix~\ref{app:moments}. The disks have total area $O(r^2)$; for $g=1$ there is a
uniform positive lower bound on the chart. If $\lambda<u$, at least half of all
zeros satisfy $\psi|\eta|^2<2u$ for one unit form. A net of size $O(u^{-g})$ at
radius a small constant times $\sqrt u$ changes this threshold to $4u$ by estimating
the error in $\sqrt\psi|\eta|$. Since only $g+h\le g+b$ coordinates have been
omitted, at least $N/3$ retained points still satisfy the latter condition for large
$k$. Fix $0<\beta<\min(1/2,\delta/2)$. Either a fixed fraction have $\psi<u^\beta$,
forcing a fixed fraction in one disk at depths $>(\beta/2)\log(1/u)-O(1)$, or a
fixed fraction have $\psi\ge u^\beta$ and $|\eta|^2<4\sqrt u$. In the latter case
drop their interactions, use $d_j^{I'}\le C u^{-\beta}$ there, and pay at most $C
u^{\delta-\beta}$ per such point; integrate the others as above. Subset choices,
disk assignments, and all fixed polynomial losses are absorbed in $C^N$. Thus for
some $c_3>0$,

\[
\Pr(\lambda<u)\le C^N u^{c_3 N-g} .
\]

For any fixed $s$, integrate $2s\,u^{-2s-1}\Pr(\lambda<u)$ below a fixed $u_0$ with
$Cu_0^{c_3/2}<1$, using the trivial probability bound above $u_0$. This gives
uniformly bounded inverse moments of order $2s$ for large enough $k$. The
deterministic bound proves \eqref{eq:cut-moments}.
\end{proof}

\subsection{Horizontal concentration and local powers}\label{sec:cut-powers}

We check the one-sided comparison at the level of individual sequences. On a fixed
curve suppose \eqref{eq:cut-concentration} holds deterministically. Fix a smooth
lift $X$ as in \eqref{eq:cut-weight-errors}, use a smooth trial function $f$
supported off all marks and let

\[
c_*=\pi V,\quad a_\rho=\partial_z\log\rho,\quad A_B=\partial_z B_X+a_\rho B_X,\qquad
 U=(\bar\partial f-A_B)/(c_*\rho).
\]

As in Proposition~\ref{prop:lower}, prescribe $U(Y_j)$ in \eqref{eq:source}. The
right hand side tends to $\bar\partial f$ by \eqref{eq:cut-concentration}, $\pi
N/k\to c_*$ and the local $L^u$ convergence of $a_q$. Make the constraints exact by
adding to $U$ an $o(1)$ combination of $g$ fixed smooth vector fields supported off
the marks with invertible matrix of $\mu$-pairings with the holomorphic one-forms.
Such fields exist by independence on an open disk; their empirical matrices
converge. Call the result $U_k$. In \eqref{eq:cut-lift} the right hand side for
$R_k$ converges in $L^u$, $1<u<2$, to $\bar\partial(f-\partial_z U-a_\rho U)$ since
$\partial_{\bar z}a_\rho=c_*\rho$. Fix constants to obtain convergence of $R_k$ to
that function in $W^{1,u}$, hence in $L^2$, and uniformly on smaller marked disks by
holomorphicity.

On compact sets off the marks let $r=\rho_0/I$. Then $r$ is uniformly bounded,
$r\to\rho$ in $L^1$ by \eqref{eq:cut-concentration}, and

\[
r a_q=\partial_z r,\qquad r|a_q|^2=\partial_{z\bar z}r\rightharpoonup \rho|a_\rho|^2+c_*\rho^2.
\]

The second equality before the limit holds in distributions by the vanishing flux at
simple zeros; it gives convergence of positive measures and weak local $L^2$
convergence of the first expression since $\int|ra_q|^2\le\sup r\int r|a_q|^2$ on
each compact set. Multiplication by $w\to1$ locally preserves these limits; one must
not identify the log derivative of the cut density with $a_q$. Expanding the square
of \eqref{eq:cut-lift}, using the strong convergence of the remainders, their
uniform convergence near the marks and the probability mass bound there, gives

\[
\lim\int |F_k|^2d\nu=\int |f|^2d\mu+c_*\int|U|^2\rho^2 dx\,dy
 =\int |f|^2d\mu+c_*^{-1}\int |\bar\partial f-A_B|^2dx\,dy .
\]

By \eqref{eq:cut-weight-errors} adding $P$ costs $o(1)$. Now use
\eqref{eq:cut-variation} and the approximation in Lemma~\ref{lem:lift}, including at
cusps. With $\Omega=V\Phi(G)/(2\pi)$ we obtain

\[
\liminf G_q(v,v)\ge G(v,v).
\]

For any smooth local vector field $v$ the negative part of $G_q(v,v)-G(v,v)$ thus
tends to zero in probability on each fiber by \eqref{eq:cut-concentration}
(otherwise choose a violating sequence satisfying the two convergences). By
\eqref{eq:cut-moments} its expectation tends to zero also after integration against
any smooth compactly supported nonnegative density. But \eqref{eq:cut-first-moment},
the finite-area first moment of Proposition~\ref{prop:first} on $E_+$,
\eqref{eq:cut-fiber-split} and $(m+1)/(2\pi k)\to V/(2\pi)$ show that the
\emph{signed} difference tends to zero against the same density. Consequently the
joint absolute first moment tends to zero there, since $|Y|=Y+2Y_-$ for the real
difference $Y=G_q(v,v)-G(v,v)$. Polarization and interpolation using higher moments
in \eqref{eq:cut-moments} imply joint convergence of the matrices in every fixed
finite $L^p$ locally in base times fiber law. Hölder gives the corresponding
convergence for each fixed exterior power. Conditional expectation in
\eqref{eq:cut-fiber-split} and $\binom{m+d}{d}(2\pi k)^{-d}\to(V/(2\pi))^d/d!$ give
the asserted local coefficient convergence. This use of the mean does not require
the test formed from $v$ and the density to be closed.

\subsection{Transfer to the stable compactification}\label{sec:cut-boundary}

If $D=0$ this is the fiber mass identity. Otherwise use
$H,\tau,\Lambda=H-c\,dd^c\tau$ as in \eqref{eq:cusp}, with $H$ a smooth Kähler form
on $X$. At each of the two endpoints use its own projection and projective fiber
dimension $m'$: either $(p,m,\alpha)$ or $(p_+,m_+,\alpha_+)$. Denote the relevant
curvature by $\alpha'$ and write, with a common sufficiently large \emph{constant}
shift $\lambda_0$,

\[
A'=\alpha'/k+\lambda_0\Lambda,\qquad M_j(A')=k^{m'-j}p'_*(A'^{m'+j}),\quad 0\le j\le D.
\]

The shifted forms are positive by \eqref{eq:cut-positive-shift}. Write $A,A_+$ for
the two choices. We compare the positive measures $M_j(A)\Lambda^{D-j}$ and
$M_j(A_+)\Lambda^{D-j}$; their integrals need not coincide at finite level.

\emph{Fixed-level replacement.} Principalize the determinant ideals as in
Section~\ref{sec:mass} and write $Y$ for a common smooth
modification with extended subbundles $E'$ of the ambient log bundle. The jet
construction in Section~\ref{sec:ord} allows zero orders; they simply impose no
jets. Let

\[
F'=k^{-1}dd^c\log\|q\|^2+\lambda_0 H
\]

on the corresponding $\PP E'$ over $Y$, with the smooth ambient norm in
Lemma~\ref{lem:model} and Appendix~\ref{app:metric}. Its semipositivity on the
subbundle uses only the ambient estimate, not positivity of the prescribed orders.
Pullbacks are suppressed. We claim that at each sufficiently large fixed level

\begin{equation}\label{eq:cut-fixed-level}
\int_B M_j(A')\Lambda^{D-j}=\int_Y M_j(F')H^{D-j}.
\end{equation}

Indeed on the full endpoint the potential of $A'-F'$ is $h=\log
I-k^{-1}\log\|q\|^2-\lambda_0 c\tau$. On the other endpoint use the ordinary finite
area of $q_+$. The thick-part disks used for the norm in Appendix~\ref{app:metric}
are separated from the marked centers. Submean on slightly larger disks, where the
cutoff is bounded below, bounds $I/\|q\|^{2/k}$ below by a positive constant. The
log-frame supremum estimate there and on the collars gives

\[
I/\|q\|^{2/k}\le C\Big(1+\sum_e l_e+k+\sum_{i\in J} W_i\Big),\qquad l_e=-\log|s_e|^2,
\]

where $s_e$ are the smoothing parameters. A node collar costs its logarithmic
length; positive log order gives at least the decay $e^{-2l/k}$ by factoring a zero
in a marked disk. A zero order costs the cutoff integral bounded by $W_i$. At fixed
$k$ each $W_i$ is bounded on the finite chart cover, even if it grows arbitrarily
fast with $k$. For $E_+$ the last sum is absent. Thus
$|h|=O_k(1+\tau)=o(L_\partial)$ for the logarithmic boundary exhaustion of
Section~\ref{sec:mass}. This is exactly the fixed-level hypothesis of the comparison
preceding \eqref{eq:mix}, applied on the projective bundle. Replace $A'$ by $F'$ and
$\Lambda$ by $H$ as in \eqref{eq:fixedfiber}. The smooth comparison has finite
masses even with $H$ added, and continuous potentials give no mass on the omitted
analytic sets. This proves \eqref{eq:cut-fixed-level} without any estimate uniform
in depth on $h$.

\emph{Comparison of the two totals.} For $\xi=c_1(\cO(1))$ one has
$k[F']=\xi+k\lambda_0[H]$. Expanding the right hand side of
\eqref{eq:cut-fixed-level} gives

\[
\sum_{a=0}^j \binom{m'+j}{j-a}(\lambda_0/k)^{j-a}\, k^{-2a}
\int_{\PP E'}\xi^{m'+a} H^{D-a}.
\]

Each integral is the incidence pairing in \eqref{eq:class}, by the projection
formula. For $a=0$ its normalized value is $\int_X H^D$. For $a\ge1$ use
\eqref{eq:uniformclosed} with one list of degree $a$ and closed test $H^{D-a}$. Both
data sets satisfy the algebraic degree hypothesis since $N_+/k\to V>0$. The full
orders are nonnegative, and the raised orders differ from them by at most one per
entry. The two normalized pairings therefore have the same limit $(-1)^a\int_B
U_a(t)H^{D-a}$, by continuity of the leading term in
Theorem~\ref{thm:uniformclosed}. The scalar coefficients are bounded and have the
same limit because $m'/k\to V$ at both endpoints. In fact their differences and the
differences of the normalized pairings are $O(1/k)$ by the fixed shift, the bounded
gradient in Theorem~\ref{thm:uniformclosed} and \eqref{eq:uniformclosed}. In
particular,

\begin{equation}\label{eq:cut-total-masses}
\int_B M_j(A)\Lambda^{D-j}-\int_B M_j(A_+)\Lambda^{D-j}\longrightarrow0.
\end{equation}

This step invokes no analytic identification at an uncut zero order.

\emph{Tightness.} On $B$ the binomial expansion gives

\[
M_j(A)=\sum_{d=0}^j\binom{m+j}{j-d}(\lambda_0/k)^{j-d}(-1)^d T_d\Lambda^{j-d}.
\]

For $A_+$ use $m_+,T_d^+$. By Section~\ref{sec:cut-powers} and the finite-area
convergence on $E_+$, the two positive measures in \eqref{eq:cut-total-masses}
differ by $o(1)$ in total variation on every compact subset of $B$. The raised
endpoint measures are tight by the one-group $\nu_Y$ estimate in the proof of
Proposition~\ref{prop:mixed}, applied with positive orders $m_i^+$ (for $j=0$ use
integrability of $\Lambda^D$). Subtracting the integral of a compactly supported
cutoff from the two total masses in \eqref{eq:cut-total-masses} transfers tightness
to the full endpoint. Finally,

\[
T_d=(-1)^d\sum_{j=0}^d\binom{m+d}{d-j}(-\lambda_0/k)^{d-j}M_j(A)\Lambda^{d-j}.
\]

The scalar coefficients are bounded. The trace against $H^{D-d}$ of each positive
product is dominated by a constant times $M_j(A)\Lambda^{D-j}$ since $H\le
C\Lambda$. Positive trace controls the absolute values of the chart coefficients.
The target is integrable by the finite-area theorem. Exhaustion and
Section~\ref{sec:cut-powers} now give the coefficient $L^1$ convergence in
\eqref{eq:cut-comparison} on relatively compact stable charts.

\subsection{Compact uniformity in the angles}\label{sec:cut-angles}

The map $t\mapsto U_d(t)$ is continuous in stable-chart coefficient $L^1$. If
$t^{[a]}\to t$ in $V>0$, approximate each $U_d(t^{[a]})$ to within $1/a$ by a
finite-area pushforward using orders $\max(1,\lceil k_a t_i^{[a]}\rceil)$ at
strictly increasing levels. Theorem~\ref{thm:comparison} for positive log orders
gives these approximations, and its sequential assertion gives convergence of the
same pushforwards to $U_d(t)$.

A contrary sequence for the ceiling prescription has a subsequence with $t^{[a]}\to
t$ and a fixed set $J$ of actual zero angles along the subsequence. Any additional
limiting zeros have positive orders on that subsequence. If $J$ is empty use
Theorem~\ref{thm:comparison}. Otherwise the fixed norms and diverging minimum depth
give \eqref{eq:cut-weights} and convergence off the selected sections.
Sections~\ref{sec:cut-orders}--\ref{sec:cut-boundary} along this sequence and the
continuity just proved yield a contradiction. \end{proof}


\raggedbottom
\clearpage
\section*{Use of artificial intelligence}
OpenAI models provided substantial assistance with the development of
mathematical arguments, the preparation and revision of the manuscript,
and the design and testing of the accompanying code. The authors take
full responsibility for the content, correctness, and conclusions of
this paper.

\end{document}